\documentclass{article}

\usepackage[margin = 1in]{geometry}

\usepackage{titlesec} % for redefining section headings

\usepackage{tikz}
\usepackage{tikz-cd}
\usetikzlibrary{cd, arrows.meta, calc}
\usepackage{url, hyperref}
\usepackage{float}

\tikzset{->-/.style={decoration={
  markings,
  mark=at position .45 with {\arrow{>}}},postaction={decorate}}}
\usepackage{amsmath}
\usepackage{stmaryrd}
\usepackage{amssymb}
\usepackage{enumitem}
\usepackage{graphicx}
\usepackage{mathdots}
\usepackage{color}
\usepackage{diagbox}
\usepackage{array, makecell}
\usepackage{rotating}
\usepackage{amsthm}
\usepackage{dsfont}
\usepackage{adjustbox}
\usetikzlibrary{arrows}
\usepackage{mathtools}

\def\A{{\mathbb A}}
\def\N{{\mathbb{N}}}

\def\Ev{{\mathsf{Ev}}}
\def\cM{{\overline{\mathcal{M}}}}

\def\cW{\mathcal{W}}

\def\oM{\overline{\mathcal{M}}}
\def\cM{{\mathcal{M}}}

\def\C{\mathbb{C}}
\def\R{\mathbb{R}}
\def\Q{\mathbb{Q}}
\def\d{\partial}

\def\b1{{\bf 1}}

\def\Aut{{\rm Aut}}

\def\wEv{\widetilde{\mathsf{Ev}}}

\def\WG{\mathcal{W}_{\Gamma}}

\def\P{\mathbb{P}}

\newcount\colveccount
\newcommand*\colvec[1]{
        \global\colveccount#1
        \begin{pmatrix}
        \colvecnext
}
\def\colvecnext#1{
        #1
        \global\advance\colveccount-1
        \ifnum\colveccount>0
                \\
                \expandafter\colvecnext
        \else
                \end{pmatrix}
        \fi
}

\usepackage{amsthm}
\usepackage{esvect}
\newtheorem{definition}{Definition}[section]
\newtheorem{theorem}[definition]{Theorem}
\newtheorem{example}[definition]{Example}
\newtheorem{proposition}[definition]{Proposition}
\newtheorem{corollary}[definition]{Corollary}
\newtheorem{lemma}[definition]{Lemma}
\newtheorem{remark}[definition]{Remark}

\newtheorem{notation}[definition]{Notation}

\usepackage{amsmath,calligra,mathrsfs}
\DeclareMathOperator{\cHom}{\mathscr{H}\text{\kern -3pt {\calligra\large om}}\,}

\usepackage{blkarray}
\usepackage{booktabs}
\usepackage{verbatim}
\usepackage{subcaption}

\newcommand{\trop}{\operatorname{trop}}

\newcommand{\gp}{\mathsf{gp}}

\newcommand{\nn}{n^{\operatorname{Aut}}}

\DeclareMathOperator {\Hom}{Hom}

\newcommand{\Ale}[1]{{\color{red}A: #1}}
\newcommand{\erin}[1]{{\color{magenta}E: #1}}

\definecolor{lightgreen}{HTML}{E8F9E2}
\definecolor{lightblue}{HTML}{ADD8E6}
\definecolor{lightcyan}{HTML}{E0FFFF}
\definecolor{lightred}{HTML}{ffcccb}
\definecolor{lightpink}{HTML}{ffe6e6}
\definecolor{coralpink}{HTML}{F88379}
\definecolor{burntsiena}{HTML}{E97451}
\definecolor{forestgreen}{HTML}{228B22}
\definecolor{skyblue}{HTML}{448EE4}
\definecolor{darkgreen}{HTML}{006400}
\definecolor{darkblue}{HTML}{00008B}
\definecolor{darkorchid}{HTML}{9932CC}

\title{Tropically counting planar elliptic curves with fixed skeleton}

\author{Alessio Cela, Erin Dawson and Hannah Markwig}

\date{ }

\usepackage{graphicx}

\begin{document}

\maketitle

\begin{abstract}
 Building on the Cela–Koyama correspondence theorem, we establish a correspondence between algebraic and tropical counts of genus-one maps to toric varieties of any dimension, with the source curve fixed together with any chosen subset of its markings. We apply this correspondence to compute the resulting enumerative invariants of $\mathbb{P}^2$ when the complex structure and two marked points on the source curve are fixed. These invariants can be viewed as a generalization of Tevelev degrees. They satisfy a simple recursive formula and can be expressed in terms of invariants previously computed by Vakil, Pandharipande, and Kontsevich, yielding an unexpected relation among these invariants. Our analysis requires a classification of all contributing strata of codimension zero and one in the moduli space of well-spaced tropical stable maps of genus one and fixed degree. Along the way, we also prove that our tropical counts satisfy the local invariance property in the moduli space of well-spaced tropical stable maps of genus one and of fixed degree. 
 
\end{abstract}
\tableofcontents

\section{Introduction}

\subsection{Our counting problem and its context}

Counts of plane curves that satisfy point conditions and that have a fixed complex structure are being studied for decades. For example, one can express the number $E_d$ of elliptic plane curves of degree $d$ that pass through $3d-1$ general point conditions and have a given $j$-invariant in terms of the famous count $N_d$ of rational plane curves of degree $d$ passing through $3d-1$ general points: $E_d=\binom{d-1}{2}N_d$ \cite{Pan97}. This result was obtained by algebraic methods.
Similar results for genus $2$ and $3$ or in higher dimensions are obtained using a more symplectic approach \cite{Ion98, KQR98, Zin03, Zin04, Zin04a, Zin05}. The fact that results only exist for small genus and quickly get more complicated demonstrates that this problem is, in general, very intricate.

In recent years, tropical geometry has proved to be a successful tool for enumerative problems, starting with Mikhalkin's correspondence theorem for the numbers $N_d$ \cite{Mi03}. Also the count of elliptic curves of degree $d$ with fixed $j$-invariant was revisited in the tropical world, where the role of the $j$-invariant is played by the cycle length \cite{Mi06}. However, some detour was taken because of the foundational realizability problem in tropical geometry, which roughly asks: which objects that, at first glance, look like tropicalization really are tropicalizations of algebraic varieties? The first tropical count of $E_d$ was carried out on the combinatorial side, trying to reverse-engineer to the realizability problem \cite{KM09}. It turned out however that the properties one wishes for on the tropical side --- the invariance of the count, i.e.\ the fact that the number of tropical plane curves that satisfy point conditions and have a given $j$-invariant does not depend on the choice of the points or the $j$-invariant --- do not suffice to characterize realizability.
Only after the realizability problem was answered in genus one \cite{Spe14, RSPW19a, RSPW19b, CK26}, a tropical count which really reflects the tropicalization of the corresponding algebraic count was given \cite{LR18, CK26, CK26b}.

Recall that in (tropical) Gromov-Witten theory, we consider abstract curves together with maps into the plane $f:\mathcal{C}\mapsto \mathbb{P}^2$ (resp.\ $f:C\rightarrow \mathbb{R}^2$ on the tropical side), so that point conditions can be imposed in terms of evaluation maps. Fixing the complex structure then amounts to fixing properties of the source curve $\mathcal{C}$ (resp.\ $C$).
Accordingly, we can generalize the problem by asking for Gromov-Witten invariants which count curves that satisfy evaluation conditions and for which the source curve has fixed properties.

An instance of this problem is the computation of \emph{Tevelev degrees},
which count maps from a fixed pointed curve to a fixed target with
prescribed images of the markings. Motivated by Tevelev's work on
scattering amplitudes \cite{Tev25}, their recent enumerative study was
initiated by Cela--Pandharipande--Schmitt \cite{CPS:Tevdeg} and continued
by Farkas--Lian \cite{FL23}. Fixed-domain counts for Grassmannians have a longer history at the
intersection of mathematics and physics and are computed by
the celebrated Vafa--Intriligator formula
\cite{Vaf92,Int9,BDW96,Ber94,ST97,MO07}. The well-understood realizability problem for covers
\cite{ABBR15,ABBR15b,CMR16} enables tropical computations of Tevelev
degrees and their generalizations for one-dimensional targets
\cite{troptev,Daw26}. Tropical methods also compute Tevelev counts of rational plane curves \cite{CL24}.

The goal of this paper is threefold. First, we study a new variant
of the Tevelev degree problem, counting genus-one curves satisfying
$n$ point conditions while fixing the isomorphism class of the source
together with $k\leq n$ marked points.

Second, we prove a correspondence between tropical and algebraic
curves satisfying these constraints, extending the recent theorem
of Cela--Koyama \cite{CK26}. This correspondence concerns geometric
rather than virtual counts. In the virtual setting,
Abramovich--Chen--Gross--Siebert \cite{ACGS20} established a
decomposition formula indexed by tropical curves, whose contributions
involve further Gromov--Witten invariants. Differently from the virtual setting, our multiplicities,
as in \cite{CK26}, are explicitly combinatorial.

Finally, we apply the correspondence to count plane elliptic curves
with fixed complex structure and two fixed marked points on the source.
We obtain two closed formulas in terms of Pandharipande's one-cusp
counts \cite{Pan99}, Vakil's counts of rational plane curves with a
prescribed node \cite{Vak98}, and the classical Kontsevich numbers
\cite{KM94}. Comparing these formulas yields an unexpected relation
among these classical counts.

%With this paper, we initiate the study of a new variant of the Tevelev degree problem by counting plane curves of genus one satisfying $n$ point conditions and for which we fix the structure of $k\leq n$ points on the source (i.e.\ we apply the forgetful map to $M_{1,k}$, keeping only $k$ of the marked points of the source).
%(Of course, $k$ and $n$ must be chosen such that we obtain a morphism between moduli spaces of the same dimension.) \Ale{Said this way the attention seem to fall into this count. Perhaps it is better to say something about the general correspoondence theorem, and the relation among the previous counts as well. I will edit it a bit? }

%We study this counting problem by means of tropical geometry, with a particular focus on the case $k=2$, for which we can deduce nice structural results and formulas.
%Since the tropical approach can only be successful in a context where realizability is understood, and, since it is not yet fully understood for plane curves of genus $g\geq 2$, we focus on genus one.

\subsection{Definition of the counting problem in algebraic and tropical geometry}

We begin by defining our counting problem.
Let $X$ be a smooth projective toric variety of dimension $r$ over
$\mathbb{C}$, with cocharacter lattice $N$ and fan
$\Sigma_X \subseteq N_{\mathbb{R}}$.
Ranganathan--Santos-Parker--Wise~\cite{RSPW19a,RSPW19b} introduced
the moduli space $\mathcal{W}_{\Gamma}(X)$ of genus-one well-spaced
stable maps to $X$ with prescribed contact orders along the toric
boundary $\partial X$ and $n$ additional free markings.
Here $\Gamma$ records the discrete data: the genus, the number
of free markings, and the contact orders along $\partial X$.  
The curve class $A \in H_2(X)$ is determined by these contact orders. The source curve carries $n+m$ markings: $m$ boundary markings $z_j$ with contact vectors $\delta_j \in N$, and $n$ free markings $p_i$ with zero contact order. In this paper, we regard the boundary markings as unordered.

% {\color{blue} remove the visible labels from equations}

\begin{example}\label{ex-P2}
    For $X=\mathbb{P}^2$, the maximal tangency condition for degree $d$ curves corresponds to the multiset $\delta_d$ containing $d$ copies of the primitive ray generator for each ray in the fan $\Sigma(\mathbb{P}^2)$:
\[
\delta_d = \{ \underbrace{e_1, \dots, e_1}_d, \underbrace{e_2, \dots, e_2}_d, \underbrace{-e_1-e_2, \dots, -e_1-e_2}_d \}.
\]
\end{example}

The moduli stack $\mathcal{W}_{\Gamma}(X)$ is proper, logarithmically smooth, and pure of dimension 
\begin{equation}\label{eqn: dimension-W}
\dim \mathcal{W}_{\Gamma}(X) = n + m + \big(r - \dim_{\mathbb{R}} \operatorname{Span}_\mathbb{R}(\delta_1,\ldots,\delta_m)\big).
\end{equation}

It comes with an evaluation map and a stabilization map:
\[
\mathrm{ev} \times \mathsf{st}: \mathcal{W}_\Gamma(X) \to X^n \times \overline{\mathcal{M}}_{1,n},
\]
yielding invariants that are always enumerative \cite[Proposition 1.2]{CK26}.

Composing with $\oM_{1,n} \to \oM_{1,k}$ for $k \in \{0,\ldots,n\}$ (when $k=0$, we unconventionally set $\oM_{1,k}= \mathrm{pt}$), one obtains a morphism
$$
\tau_{\Gamma,k}= \mathrm{ev} \times \mathsf{st}_k: \mathcal{W}_\Gamma(X) \to X^n \times \overline{\mathcal{M}}_{1,k}.
$$

\begin{definition}\label{def-classicaldegree}
    In the setting above, let $n$ and $k$ be such that domain and codomain of $\tau_{\Gamma,k}$ have equal dimension.
    We define $T_{\Gamma,k}$ to be the degree of $\tau_{\Gamma,k}$.
\end{definition}
\begin{notation}
    In the special case where $X=\mathbb{P}^2$ and we impose generic intersection with the boundary, as in Example \ref{ex-P2}, we use the notation $T_{d,2}$ for the degree of the map \eqref{def-classicaldegree}.
\end{notation}

The analogous definition can be given on the tropical side. Let $W_\Gamma(N_\R)$ be the moduli space of well-spaced tropical curves of genus one, with number of markings and contacted orders at infinity specified by $\Gamma$. We consider the map
\begin{equation} \label{eqn:trop-tau}
\tau_{\Gamma,k}^{\trop}\colon W_\Gamma(N_\R)
\longrightarrow (N_\R)^n\times M_{1,k}^{\mathrm{trop}},
\qquad
[h\colon\mathsf C\to N_\R]
\longmapsto
\bigl(h(p_1),\ldots,h(p_n),\mathsf{st}_k(\mathsf C)\bigr),
\end{equation}
where $\mathsf{st}_k$ forgets all boundary markings and all but the first $k$ free markings, then stabilizes the resulting abstract curve.
As before, we require the source and target spaces in \eqref{eqn:trop-tau} to have the same dimension.

We now want to define the degree of $\tau_{\Gamma,k}^{\trop}$ to be $T_{\Gamma,k}^{\trop}$, however, as common in tropical geometry, we have to count preimages with multiplicity, and some care has to be taken to define these multiplicities correctly. For this, we have to introduce an additional combinatorial quantity to deal with automorphisms.

Let $\mathsf{C}$ be a stable $n$-pointed genus $1$ graph. For a maximal cone $\sigma$ of $W_\Gamma(N_\R)$, denote by $\mathsf{C}_\sigma$ the stabilized graph. Every isomorphism $\varphi \colon \mathsf{C}_\sigma \to \mathsf{C}$ induces an integral linear map
\[
\tau_{\sigma,\varphi} \colon \sigma \to N_\mathbb{R}^n \times \mathbb{R}_{>0}^{E(\Gamma)}
\]
given by the evaluation map and the edge lengths of the stabilized curve identified with $\mathsf{C}$ via $\varphi$.
Let $W \in N_{\mathbb{R}}^n \times \mathbb{R}_{>0}^{E(\Gamma)}$
be a general displacement vector. We define 
\begin{equation}\label{eqn: def-b}
b_\sigma(W) \coloneqq \left| \left\{ \varphi \colon \mathsf{C}_\sigma \xrightarrow{\sim} \mathsf{C} \;\middle|\; W \in \tau_{\sigma,\varphi} (\mathring{\sigma}) \right\} \right|.
\end{equation}

See also Lemma \ref{lemma: comb-equalities} for another description of the combinatorial quantity $b_\sigma(W)$.

Finally, each maximal cone $\sigma$ of $W_\Gamma(N_{\mathbb{R}})$ carries the weight
\begin{equation}\label{eqn:cone-weight}
    w(\sigma)=\operatorname{loop}(\sigma)\,n^{\mathrm{Aut}}(\sigma),
\end{equation}
as in \cite[Corollary~1.7]{CK26}; see also
\cite[Remark~4.7]{CK26b}, where this weight is denoted by $m(\sigma)$.
Here $\operatorname{loop}(\sigma)$ is the loop multiplicity defined in
\cite[Definition~1.5]{CK26} and recalled in Equation~\eqref{eqn: loop-mult}.
The factor $n^{\mathrm{Aut}}(\sigma)$ is the automorphism-weighted algebraic lift count defined in \cite[\S 8.3]{CK26} and computed explicitly in \cite[Theorem~D]{CK26}.
Table~\ref{tab:lift-factors} lists the explicit values of $n^{\mathrm{Aut}}(\sigma)$ in the planar case.

\begin{definition}\label{def-tropicaldegree}
    Let $\tau$ be any maximal cone in $M_{1,n}^{trop}$. Let $\Gamma$ be the underlying stable graph and $W \in N_\mathbb{R}^n \times \mathbb{R}_{>0}^{E(\Gamma)}$ be a generic displacement vector. Then, we define the degree of the tropical map $\tau_{\Gamma,k}^{\trop}$ to be
    \[
    T_{\Gamma,k}^{\trop} = \sum_\sigma w(\sigma) b_\sigma(W) [N^n \times N_\tau \colon \tau_{\Gamma,k}^{\trop}(N_\sigma)],
    \]
    where the sum runs over the maximal cones of $\mathsf{W}_{\mathsf{\Gamma}}(N_\mathbb{R})$, and $[N^n \times N_\tau \colon \tau_{\Gamma,k}^{\trop}(N_\sigma)]$ denotes the index of the image of the lattice $N_\sigma$ associated with $\sigma$ inside the lattice $N^n \times N_\tau$ associated with $\tau$ under the tropical map~\eqref{eqn:trop-tau}.
\end{definition}
 Similar to the algebraic side, we use $T_{d,k}^{\trop}$ for the count of tropical curves in the plane of degree $d$.

\subsection{Overview of results}
We can now state our main results concerning the invariants $T_{\Gamma,k}$ and $T_{\Gamma,k}^{\trop}$: we prove
\begin{enumerate}
    \item[(1)] a \emph{correspondence theorem} (see Sections \ref{sec-intro-corres} and \ref{sec-corres});
    \item[(2)] the \emph{local invariance} of the tropical count $T_{\Gamma,2}$ for $k=2$ (see Sections \ref{sec-intro-invariance} and \ref{sec-invariance}); and
    \item[(3)] \emph{formulas} to express $T_{d,2}$ in terms of various counts of rational curves (see Sections \ref{sec-intro-formulas} and \ref{sec-formula}).
\end{enumerate}
In the following subsections, we explain more details concerning our three main results.

\subsection{Correspondence between tropical and algebraic count}\label{sec-intro-corres}

Our first main result is a general correspondence theorem for our new invariants:
\begin{theorem}\label{thm-corres}
    For the invariants from Definition \ref{def-classicaldegree} and \ref{def-tropicaldegree}, we have the correspondence:
    $$T_{\Gamma,k}=T_{\Gamma,k}^{\trop}.$$\end{theorem}

The case where $k\leq 1$ is due to Cela-Koyama \cite{CK26}.
 The case of $\mathbb{P}^2$, or a Hirzebruch surface and $k=1$ is covered in \cite{KM09, LR18, CK26b}.

\begin{figure}
    \centering

\tikzset{every picture/.style={line width=0.75pt}} %set default line width to 0.75pt        

\begin{tikzpicture}[x=0.75pt,y=0.75pt,yscale=-1,xscale=1]
%uncomment if require: \path (0,784); %set diagram left start at 0, and has height of 784

%Straight Lines [id:da016447938328634115] 
\draw  [dash pattern={on 4.5pt off 4.5pt}]  (130,50) -- (220,150) ;
%Straight Lines [id:da3591125117866364] 
\draw  [dash pattern={on 0.84pt off 2.51pt}]  (130,50) -- (220,50) ;
%Straight Lines [id:da7458296321896659] 
\draw    (220,150) -- (220,50) ;
%Straight Lines [id:da7386292111401367] 
\draw    (220,150) -- (310,150) ;
%Shape: Ellipse [id:dp1173901358655427] 
\draw   (180,72) .. controls (180,67.58) and (184.48,64) .. (190,64) .. controls (195.52,64) and (200,67.58) .. (200,72) .. controls (200,76.42) and (195.52,80) .. (190,80) .. controls (184.48,80) and (180,76.42) .. (180,72) -- cycle ;

\draw (180,85) node [anchor=north west][inner sep=0.75pt]   [align=left] {(I)};

%Straight Lines [id:da5318923740005524] 
\draw    (180,70) -- (170,60) ;
%Straight Lines [id:da8459736425344013] 
\draw    (210,60) -- (200,70) ;
%Shape: Circle [id:dp4891213078079035] 
\draw   (245,125) .. controls (245,122.24) and (247.24,120) .. (250,120) .. controls (252.76,120) and (255,122.24) .. (255,125) .. controls (255,127.76) and (252.76,130) .. (250,130) .. controls (247.24,130) and (245,127.76) .. (245,125) -- cycle ;

\draw (255,115) node [anchor=north west][inner sep=0.75pt]   [align=left] {(II)};

%Straight Lines [id:da8274284734305811] 
\draw    (250,110) -- (250,120) ;
%Straight Lines [id:da3245160166338289] 
\draw    (260,100) -- (250,110) ;
%Straight Lines [id:da6027929447372531] 
\draw    (240,100) -- (250,110) ;
%Curve Lines [id:da11598201930177698] 
\draw  [dash pattern={on 0.84pt off 2.51pt}]  (220,50) .. controls (274.4,54.87) and (310.4,117.87) .. (310,150) ;

\end{tikzpicture}

     \caption{A sketch of $\mathcal{M}_{1,2}^{\trop}$.}
    \label{fig:M12}
\end{figure}
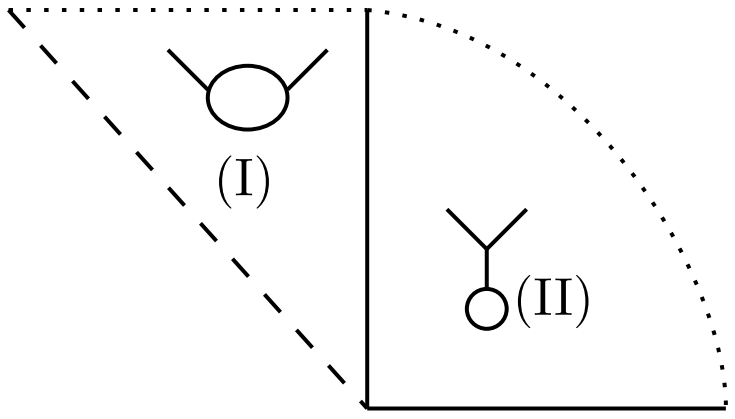

When $k=2$, one can obtain an even more explicit expression for  $T_{\Gamma,2}$ in terms of tropical curves.
The space $M_{1,2}^{\mathrm{trop}}$ parametrizes stable abstract
genus-one tropical curves with two labeled marked ends. Stability
means that $2g(V)-2+\operatorname{val}(V)>0$ at every vertex, with
a loop counted twice in the valency. There are two maximal
combinatorial types, each with two bounded edges:
\begin{enumerate}[label=(\Roman*)]
    \item The \emph{banana curve}: two vertices joined by two cycle
    edges, with one marked end at each vertex.
    \item The \emph{curve with a loop and a bridge}: a vertex with a
    self-loop is joined by a bridge to a vertex carrying both marked
    ends.
\end{enumerate}
They are shown in Figure~\ref{fig:M12}. The two length parameters
are the cycle-edge lengths in type~(I), and the loop and bridge
lengths in type~(II).

\begin{corollary}\label{cor: correspondence-M12}
    Suppose $k=2$. Then, the following hold:
    \begin{itemize}
        \item If $\tau$ is the maximal cone of $M_{1,2}^{\mathrm{trop}}$ corresponding to the tropical curve with one loop and one bridge, then
        \[
       T_{\Gamma,2}= \mathrm{deg}(\tau_{\Gamma,k}) = 2 \left( \sum_\sigma w(\sigma) [N^n \times N_\tau \colon \tau_{\Gamma,k}^{\trop}(N_\sigma)] \right);
        \]
        \item If $\tau$ is the maximal cone of $M_{1,2}^{\mathrm{trop}}$ corresponding to the banana curve, then
        \[
        T_{\Gamma,2}=\mathrm{deg}(\tau_{\Gamma,k}) = \sum_\sigma w(\sigma) [N^n \times N_\tau \colon \tau_{\Gamma,k}^{\trop}(N_\sigma)] \left(\mathds{1}_{W \in \tau_{\Gamma,k}^{\trop}(\sigma)} + \mathds{1}_{W' \in \tau_{\Gamma,k}^{\trop}(\sigma)}\right),
        \]
        where $W'$ denotes the image of $W$ after swapping the coordinates corresponding to the two edge lengths of the banana curve in $\mathbb{R}_{>0}^{E(\Gamma)}$.
    \end{itemize}
\end{corollary}

\subsection{Local invariance}\label{sec-intro-invariance}

For the sake of keeping the combinatorics in a more manageable range, we  focus on the case $k=2$.
Of course, the \emph{global} invariance is a consequence of the correspondence Theorem \ref{thm-corres}.
However, we prove a stronger tropical invariance statement, namely the \emph{local invariance} within the moduli space of well-spaced tropical curves of genus one of our degree:
\begin{theorem}\label{thm-invariance}
    Consider the tropical map $\tau_{\Gamma,2}^{\trop}$ from Definition \ref{def-tropicaldegree}, and fix conditions for which we consider a fiber.
    Let $[h:C\rightarrow \mathbb{R}^2]\in W_{\Gamma}(\mathbb{R}^2)$ be a tropical curve in the fiber. Varying the conditions, the number of tropical curves in the vicinity of $[h:C\rightarrow \mathbb{R}^2]$ (counted with multiplicity) does not change. 
\end{theorem}

Notice that not all cases where we can deduce a global invariance on the tropical side via a correspondence theorem also satisfy this kind of local invariance. An example is the count of Welschinger invariants, the signed count of real curves satisfying real and pairs of complex conjugate point conditions \cite{Wel05}. The corresponding tropical count is not locally invariant, even though it inherits global invariance via the corres-pondence theorem in \cite{Shu06b}. The reason is that several local non-invariances happen at the same instant and cancel each other \cite{GMS11}. 

Tropical proofs of local invariances can be adapted to situations where there is no correspondence theorem at hand. For example, Itenberg-Kharlamov-Shustin used a tropical invariance proof to build a recursive formula for the computation of Welschinger invariants \cite{IKS06}. For the purpose of the recursion, they expanded the set of tropical curve counts to be treated beyond the realm of correspondence theorems. The tropical invariance statement was then used to prove the recursion, which  computes the larger set of tropical curve counts, strictly including the ones they originally cared for, which were known to be in correspondence to Welschinger numbers.

With this motivation, we go beyond the consequences implied by the correspondence theorem and prove the local tropical invariance for our curve count in Section \ref{sec-invariance}.

To prove Theorem~\ref{thm-invariance}, we classify all cones of codimension zero and one in the tropical moduli space of well-spaced maps relevant to our count (see
Propositions~\ref{prop-codim0cases} and \ref{prop: classification-cod-1-strata}). This classification also plays a crucial role in
\S\ref{sec-formula}, where we derive explicit formulas for our counts.

%\Ale{Should we remove this part?YE}The proof in principle follows the standard techniques: we identify walls in the moduli space which lead to a change of combinatorial types in the count, and then prove the local invariance for each such type of wall. However, compared to the standard situation of a tropical invariance, the number of types of walls that have to be considered increases tremendously. This is one reason why we restrict this study to the case $k=2$.

\subsection{Formulas}\label{sec-intro-formulas}

Our final main contribution consists of two formulas for the numbers
$T_{d,2}$ (see \S\ref{sec-formula}). These are obtained by pulling back
points of $M_{1,2}^{\trop}$ corresponding to the two combinatorial
types shown in Figure~\ref{fig:M12}. The formulas involve the
following classical counts of rational plane curves:
\begin{itemize}
    \item the Kontsevich numbers $N_d$, counting irreducible rational
    plane curves of degree $d$ through $3d-1$ general points
    \cite{KM94};
    \item Pandharipande's counts $C_d$ of irreducible rational plane
    curves of degree $d$ with one cusp and otherwise only nodes,
    through $3d-2$ general points
    \cite[\S4.5, Proposition~5]{Pan99}; and
    \item Vakil's counts $NP_d$ of irreducible rational plane curves
    of degree $d$ with a node at a fixed point, through $3d-3$
    additional general points \cite[\S5.1]{Vak98}.
\end{itemize}
We prove the two formulas in Section \ref{sec-formula}.
Since both formulas produce a way to express $T_{d,2}^{\trop}$, we can set both sides equal to obtain the an interesting relation between the rational curve counts mentioned above:
\begin{theorem}\label{thm: formulas}[\ref{prop-formula2}, \ref{prop-formula1}]
 For $d\geq 3$, we have:  
    \begin{align*}T_{d,2}=&C_d+\sum_{(d_1,d_2)} 2 \binom{d_1-1}{2} d_1d_2 \binom{3d-4}{3d_2-3} N_{d_1}N_{d_2} \\=&2\cdot \Big(2\cdot NP_d+\sum_{(d_1,d_2)}\binom{d_1d_2}{2}\binom{3d-4}{3d_1-2} N_{d_1}N_{d_2}\Big).\end{align*}
    Here, the sums go over ordered pairs $(d_1,d_2)$ satisfying $d_1,d_2>0$ and $d_1+d_2=d$.
\end{theorem}

Since all the rational curve counts $C_d$ and $NP_d$ mentioned above can be recursively expressed in terms of the $N_d$, we can furthermore conclude:

\begin{corollary}
    The numbers $T_{d,2}$ can be expressed in terms of the numbers $N_d$.
\end{corollary}

We view this as an interesting structural result concerning our new curve counts. A natural question is whether it holds for all $1 \leq k \leq n$. This would reduce the full genus-one enumerative theory to genus-zero counts. For virtual invariants, such a reduction follows by pulling back the class of an irreducible nodal genus-one curve and applying the splitting axiom. An analogous reduction for the enumerative invariants defined using well-spaced curves would be surprising.

The proof of Theorem \ref{thm: formulas} is purely tropical. In order to achieve this we rely on Ganor-Shustin correspondence theorem for the counts $C_d$ \cite{GS22} and establish a correspondence theorem for the counts $NP_d$. See Proposition \ref{prop-NPtrop}.

We end the section with a list of numbers we computed using the recursions above:

\hspace{0.2cm}

\begin{center}
\begin{tabular}{c|r}
$d$ & $T_{d,2}$ \\
\hline
1 & 0 \\
2 & 0 \\
3 & 24 \\
4 & 2376 \\
5 & 473808 \\
6 & 180008256 \\
\end{tabular}
    \end{center}

\subsection*{Conventions}
We work in the category of schemes of finite type over $\C$. 

We denote log schemes by $X = (\underline{X}, \mathcal{M}_X)$, and we generally avoid underlining ordinary schemes unless we wish to emphasize the absence of a log structure. Similarly, for a morphism $f$ of log schemes, we sometimes write $\underline{f}$ for the underlying morphism of schemes.

The ghost sheaf (also called the characteristic sheaf) associated to a log structure $\cM$ is denoted
$
\oM := \cM / \mathcal{O}_X^{\times}.
$
We write $\cM$ multiplicatively and $\oM$ additively.

Unless otherwise stated, logarithmic schemes will always be fine and saturated over the trivial log point.

For a monoid $Q$, we write
$
Q^{\vee} := \operatorname{Hom}(Q, \mathbb{N})
$
for its dual in the category of monoids, $Q^{\mathrm{gp}}$ for the associated abelian group, and
$
Q^{*} := \operatorname{Hom}(Q, \mathbb{Z}).
$

We use $\mathbf{Cones}$ to denote the category of cones. Objects in  $\mathbf{Cones}$ are pairs $\sigma = (\sigma_{\mathbb{R}}, N)$, where $N \simeq \mathbb{Z}^n$ is a lattice and 
$
    \sigma_{\mathbb{R}} \subset N_{\mathbb{R}} := N \otimes_{\mathbb{Z}} \mathbb{R}
$
is a top-dimensional strictly convex rational polyhedral cone. We use $M_\sigma$ to denote $N_\sigma^*$. Finally, we write $P_\sigma = \sigma^\vee \cap M_\sigma = \mathrm{Hom}(\sigma \cap N_\sigma, \N)$.

\subsection{AI declaration}
% AI was used in the computation of examples. {\color{blue} we should probably state more precisely which model etc? I have used Claude Fable 5.}  
We used Claude (Anthropic, Fable 5) to assist with the computation of examples and ChatGPT (OpenAI, various models) to assist with preparing TikZ figures, identifying typos, improving sentence wording, and checking that the case analyses in the local invariance proof were exhaustive. All mathematical content and writing are the work of the authors who take full responsibility for the mathematical correctness and content of the manuscript.

\subsection{Acknowledgements}
The first author is supported by EPSRC Horizon Europe Guarantee EP/Y037162/1. The second author acknowledges support by the Alexander von Humboldt Foundation. The third author acknowledges support by the Deutsche Forschungsgemeinschaft (DFG, German Research Foundation), Project-ID 286237555, TRR 195.  

We would like to thank Renzo Cavalieri, Dhruv Ranganathan and Sae Koyama for useful discussions.

\section{Well-spaced tropical curves }\label{sec-prelim}

We recall the tropical definitions used in this paper, following
\cite[Section~3]{CK26} and \cite[Section~4]{CK26b}.
We use $w(\sigma)$ for the cone weight denoted by $m(\sigma)$ in
\cite{CK26b}.

\subsection{Tropical curves and maps}

A tropical curve is a tuple $\mathsf{C}=(G,g,p,z,\ell)$, where $G$ is a finite
connected graph, $g\colon V(G)\to\mathbb Z_{\geq 0}$ assigns a genus to
each vertex, $p_1,\ldots,p_n,z_1,\ldots,z_m$ label all unbounded ends,
and $\ell(e)>0$ is the length of each bounded edge. Its genus is
\[
g(\mathsf{C})=b_1(G)+\sum_{V\in V(G)}g(V).
\]
The curve is stable if every vertex of genus zero has valency at least
three, where marked ends contribute to the valency.

Let $N$ be a lattice of rank $r$ and $N_{\mathbb R}=N\otimes_{\mathbb Z}
\mathbb R$. A parametrized tropical curve is a continuous map
$h\colon \mathsf{C}\to N_{\mathbb R}$ that is integral affine on every edge.
For a half-edge $\zeta$ adjacent to a vertex $V$, let $v_\zeta\in N$
be its direction vector, pointing away from $V$. We require
\[
\sum_{\zeta\ni V}v_\zeta=0,\qquad
v_{p_i}=0,\qquad v_{z_j}=\delta_j.
\]
Thus the free markings are contracted, and the degree markings have
prescribed directions $\delta=(\delta_1,\ldots,\delta_m)$, with
$\sum_j\delta_j=0$. We write $\Gamma=(g,n,m,\delta)$ for the discrete
data. Isomorphisms preserve the map, the metric, vertex genera, and all
marking labels.

For a nonzero vector $v\in N$, we write $v=w_v\bar v$, where
$\bar v$ is primitive and $w_v\in\mathbb Z_{>0}$ is the edge weight.
In $N=\mathbb Z^2$, this is $w_v=\gcd(|v_x|,|v_y|)$.

The space $M^{\mathrm{trop}}_\Gamma(N_{\mathbb R})$ parametrizes stable
tropical maps with discrete data $\Gamma$. Fixing the graph, vertex
genera, marking labels, and direction vectors gives a combinatorial
type. This tropical moduli space has the structure of a cone complex, where each combinatorial type corresponds to a cone in the cone complex. Its parameters are the image of a chosen root vertex and the
bounded edge lengths, subject to the cycle-closure equations.  Faces are obtained by contracting edges of length zero;
contracting a circuit adds its genus to the resulting vertex.

\subsection{Well-spacedness}

Suppose $g(\mathsf{C})=1$. The core $\mathsf{C}_0$ is the minimal connected subgraph of
genus one. It is either a vertex of genus one or when all vertex
genera vanish, the unique circuit.
A circuit can have positive length even when its image under $h$ is a
point.

The neighborhood of the core consists of the core, with each half-edge
leaving it replaced by an unbounded leg with the same direction vector.
For an affine hyperplane $H\subseteq N_{\mathbb R}$, let
\[
\mathcal F_H(h)=
\left\{\zeta\ \middle|\
\begin{array}{l}
\zeta\text{ is adjacent to a vertex }V,\\
h(V)\in H\text{ and the germ }h(\zeta)\text{ is not contained in }H
\end{array}\right\}.
\]
Set $d(\zeta,\mathsf{C}_0)=\operatorname{dist}(V,\mathsf{C}_0)$ for a half-edge based at
$V$, using the abstract edge lengths.

\begin{definition}
A genus-one tropical map $h\colon \mathsf{C}\to N_{\mathbb R}$ is
\emph{well-spaced} if, for every affine line $H\subseteq \R^2$, one of the following holds: 
\begin{itemize}
    \item the neighborhood of the core is not contained in $H$
    \item the neighborhood of the core is contained in $H$ and  whenever
$\mathcal F_H(h)\neq\varnothing$, the minimum
\[
\min_{\zeta\in\mathcal F_H(h)}d(\zeta,C_0)
\]
is attained by at least three half-edges.
\end{itemize}
\end{definition}

Subdividing according to the ordering of the distances of vertices
from $\mathsf{C}_0$ gives a subdivision called the radial alignment subdivision. The well-spaced locus in this subdivision is denoted by $W_\Gamma(N_{\mathbb R})$.
It is a pure-dimensional generalized cone complex, of dimension
\[
\dim W_\Gamma(N_{\mathbb R})
=n+m+r-\dim_{\mathbb R}\operatorname{Span}_{\mathbb R}
(\delta_1,\ldots,\delta_m).
\]
For a cone $\sigma$, we denote its integral lattice by $N_\sigma$;
the distance equalities defining $\sigma$ are included among its
integral relations.

The corresponding algebraic moduli stack $\mathcal W_\Gamma(X)$
parametrizes radially aligned genus-one logarithmic stable maps to
$X$ satisfying the factorization condition of
Ranganathan--Santos-Parker--Wise. We refer to
\cite[Section~4]{CK26} for its construction. This is the proper,
logarithmically smooth stack used in the correspondence theorem.

For the plane degree $\delta_d$ and the two retained markings considered
here, the equal-dimension condition gives $n=3d-2$. In this case
$\Gamma=(1,3d-2,3d,\delta_d)$ and
$\dim W_\Gamma(\mathbb R^2)=6d-2$.

\subsection{Loop multiplicities and cone weights}

For a genus-one tropical map, choose an orientation for each edge of
the core and write $v_e$ for its direction vector. Set
\[
H_0=\operatorname{Span}_{\mathbb R}\{v_e:e\in E(\mathsf{C}_0)\}.
\]
Following \cite[Definition~1.5]{CK26}, the \emph{loop multiplicity} is
\[
\operatorname{loop}(\sigma)
=\left[H_0\cap N:\sum_{e\in E(\mathsf{C}_0)}\mathbb Z v_e\right].
\]
It depends only on the combinatorial type and not on the chosen
orientations. If the core is contracted, this is the index of the zero
lattice in itself, so $\operatorname{loop}(\sigma)=1$.
For $N=\mathbb Z^2$, it can be computed as
\begin{equation}\label{eqn: loop-mult}
\operatorname{loop}(\sigma)=
\begin{cases}
\gcd\{\,|\det(v_e,v_{e'})|:e,e'\in E(\mathsf{C}_0)\,\},
    &\dim H_0=2,\\[2pt]
\gcd\{\,w_{v_e}:e\in E(\mathsf{C}_0),\ v_e\neq 0\,\},
    &\dim H_0=1,\\[2pt]
1,&\dim H_0=0.
\end{cases}
\end{equation}

For each maximal cone $\sigma$ of $W_\Gamma(N_{\mathbb R})$, we use
the weight
\[
w(\sigma)=n^{\mathrm{Aut}}(\sigma)\operatorname{loop}(\sigma).
\]
Here $n^{\mathrm{Aut}}(\sigma)$ is the automorphism-weighted lift
factor of \cite[Theorem~D]{CK26}. It is determined combinatorially by
the neighborhood of the core. This is the normalization for maps to
$N_{\mathbb R}$ in \cite[Corollary~1.7]{CK26}.

Values of this factor are listed below in Figure \ref{tab:lift-factors},
following \cite[Proposition~1.15]{CK26}. Let $H_1$ be the span of the
direction vectors of all half-edges based at vertices of $\mathsf{C}_0$, and
let $\operatorname{def}(\sigma)=2-\dim H_0$.
Here $\operatorname{Aut}(\sigma)$ is the tropical automorphism group of the tropical types parametrized by $\sigma$. All rows concern maximal cones with
a circuit.

\begin{table}[htbp]
\centering
\renewcommand{\arraystretch}{1.5}
\begin{tabular}{c|p{0.58\textwidth}|c}
$\operatorname{def}(\sigma)$ & Neighborhood of the core
& $n^{\mathrm{Aut}}(\sigma)$\\
\hline
0 & The core spans $\mathbb R^2$. & $1$\\
1 & $H_1=\mathbb R^2$; the unique $4$-valent vertex is on the core.
& $\displaystyle\frac{|\det(v,\bar v_0)|-1}
{|\operatorname{Aut}(\sigma)|}$\\
1 & $H_1=H_0$ is a line.
& $\displaystyle\frac{1}{|\operatorname{Aut}(\sigma)|}$\\
2 & $H_1=\mathbb R^2$; there is one $5$-valent vertex $V$ on the core.
& $\displaystyle\frac{2i(T_V)}{|\operatorname{Aut}(\sigma)|}$\\
2 & $H_1=\mathbb R^2$; there are two $4$-valent vertices on the core.
& $\displaystyle\frac{i(P)}{|\operatorname{Aut}(\sigma)|}$\\
2 & $\dim H_1=1$; the non-contracted directions at the $4$-valent
vertex on the core are $v,-v$.
& $\displaystyle\frac{w_v-1}{|\operatorname{Aut}(\sigma)|}$\\
2 & $H_1=0$.
& $\displaystyle\frac{1}{|\operatorname{Aut}(\sigma)|}$
\end{tabular}
\caption{Automorphism-weighted lift factors for planar genus-one tropical curves.}
\label{tab:lift-factors}
\end{table}

In the second row, $\bar v_0$ is a primitive direction of the core
and $v$ is one of the directions leaving the core at the $4$-valent
vertex. We write $i(Q)$ for the number of interior lattice points of
a lattice polygon $Q$. The triangle $T_V$ in the fourth row is dual to the three
non-contracted branches at $V$.
In the fifth row, the non-contracted directions at the two vertices
are $\pm v_1$ and $\pm v_2$, and
$P=\operatorname{conv}\{0,v_1,v_1+v_2,v_2\}$.

%In particular, a contracted self-loop has an automorphism interchanging
%its two half-edges. When this is the only automorphism, a contracted
%self-loop at a vertex with three non-contracted branches has weight
%$i(T_V)$; at a vertex with two non-contracted directions $v,-v$ it
%has weight $(w_v-1)/2$; and when its entire neighborhood is contracted
%it has weight $1/2$.

\section{The correspondence theorem}

In this section we prove Theorem \ref{thm-corres}.

\label{sec-corres}
\subsection{Subdivisions and stabilizers}\label{sec:stab}

In order to prove the correspondence theorem, we need to understand how stabilizers behave under subdivisions. This section develops the preliminary results needed for this analysis.

Let $\mathcal{Z}$ be an fs log-smooth Deligne--Mumford stack, and let $\bar{x}\in\mathcal{Z}$ be a geometric point lying in a $0$-dimensional stratum corresponding to a maximal cone $\tau$. Let $G_{\bar{x}}$ denote the stabilizer of $\bar{x}$.

Let $\operatorname{Aut}(\tau)$ denote the group of integral linear automorphisms of $N_\tau$ preserving $\tau$. There is a natural homomorphism
$G_{\bar{x}}\longrightarrow \operatorname{Aut}(\tau).$ Denote its kernel by $K_\tau$ and its image by $H_\tau$. Notice that $\operatorname{Aut}(\tau)$ acts faithfully on the set of rays of $\tau$; when $\tau$ is a smooth orthant, it is simply the symmetric group on its rays.

Let $\mathcal{Z}'\longrightarrow\mathcal{Z}$ be a subdivision not involving any lattice scaling, and write $\tau=\bigcup_{j=1}^{\ell}\tau_j$ for the resulting subdivision of $\tau$ into maximal cones. We have the fs Cartesian diagram
\[
\begin{tikzcd}[column sep=large, row sep=large]
F \arrow[r] \arrow[d]
  & {[F/G_{\bar{x}}]} \arrow[r] \arrow[d]
  & \mathcal{Z}' \arrow[d] \\
\bar{x} \arrow[r]
  & BG_{\bar{x}} \arrow[r]
  & \mathcal{Z}.
\arrow[ul, phantom, "\lrcorner", very near start]
\arrow[from=2-3, to=1-2, phantom, "\lrcorner", very near start]
\end{tikzcd}
\]

The $0$-dimensional strata of $F$ consist of $\ell$ points, one for each maximal cone $\tau_j$. The group $G_{\bar{x}}$ permutes these points, and its action on this set factors through $H_\tau$. 

More precisely, if $\tau_j$ is one of the maximal cones and
$H_{\tau_j}:=\operatorname{Stab}_{H_\tau}(\tau_j),$ then the corresponding point of $[F/G_{\bar{x}}]$ has stabilizer
\[
G_{\tau_j}
=
\{g\in G_{\bar{x}}:\bar g(\tau_j)=\tau_j\},
\]
where $\bar g$ denotes the image of $g$ in $H_\tau$. Equivalently, $G_{\tau_j}$ is the inverse image of $H_{\tau_j}$ in $G_{\bar{x}}$, and the corresponding $0$-dimensional stratum is the gerbe $BG_{\tau_j}.$

In particular, if the action of $H_\tau$ on the maximal cones $\tau_j$ is free, then every $H_\tau$-orbit has $|H_\tau|$ elements. Hence the $\ell$ points of $F$ give $\frac{\ell}{|H_\tau|}$ distinct $0$-dimensional strata of $[F/G_{\bar{x}}]$, and each of these is a $BK_\tau$-gerbe.

\begin{lemma}\label{lemma: simple-stab-persist}
With the notation above, assume that the action of $H_\tau$ on the collection $\{\tau_j\}$ of maximal cones in the subdivision of $\tau$ induced by $\mathcal{Z}'\to\mathcal{Z}$ is free. Let $\mathcal{Z}''\to\mathcal{Z}'$ be a further subdivision. Then the action of $H_\tau$ on the collection of maximal cones in the induced subdivision of $\tau$ in $\Sigma(\mathcal{Z}'')$ is also free.
\end{lemma}

\begin{proof}
Let $\theta$ be a maximal cone in the induced subdivision of $\tau$, and suppose that $h\in H_\tau$ satisfies $h(\theta)=\theta$. The relative interior of $\theta$ is contained in the relative interior of a unique maximal cone $\tau_j$ of the subdivision induced by $\mathcal{Z}'$. It follows that $h(\tau_j)=\tau_j.$ Since the action of $H_\tau$ on the collection $\{\tau_j\}$ is free, we conclude that $h=1$.
\end{proof}

\subsection{Functoriality of Artin fans of mapping spaces}

For $k\in\{1,\ldots,n\}$, let $\mathsf{Ev}\coloneq X^n\times\oM_{1,k}$. The proof of the next result will be given at the end of this section. The intervening subsections develop the preliminary steps needed for the proof. 

\begin{theorem}\label{thm: existence-commutative-diagram}
There exist logarithmic modifications $\widetilde{\WG(X)}$ and $\widetilde{\Ev}$ of $\WG(X)$ and $\Ev$, respectively, together with a commutative diagram
\begin{equation}\label{eqn: subdivided-artin-fan-diagram}
\begin{tikzcd}
\widetilde{\cW_{\Gamma}(X)}
\arrow[r, "\tau"]
\arrow[d]
&
\widetilde{\Ev}
\arrow[d]
\\
\mathcal{A}_{\widetilde{\cW_{\Gamma}(X)}}
\arrow[r, "\mathcal{A}(\tau)"]
&
\mathcal{A}_{\widetilde{\Ev}}
\end{tikzcd}
\end{equation}
such that:
\begin{itemize}
    \item[(i)] the cone complex of $\widetilde{\Ev}$ is the fan of a smooth toric variety;
    \item[(ii)] the map $\widetilde{\WG(X)}\to\mathcal{A}_{\widetilde{\Ev}}$ is flat;
    \item[(iii)] for every cone $\sigma$ of $\Sigma(\cW_\Gamma(X))$, the action of $H_\sigma$ on the maximal cones of the induced subdivision of $\sigma$ is free. Similarly, for every cone $\tau$ of $\Sigma(\Ev)$, the action of $H_\tau$ on the maximal cones of the induced subdivision of $\tau$ is free.
\end{itemize}
\end{theorem}

%\begin{proposition}
%    There is a commutative digram
%    \begin{equation}\label{eqn: artin-fan-diagram}
%    \begin{tikzcd}
%    \cW_{\Gamma}(X) 
%    \arrow[r, "\tau"] 
%    \arrow[d]               
%    & \Ev
%    \arrow[d]     \\
%    \mathcal{A}_{\cW_{\Gamma}(X) } 
%    \arrow[r, "\mathcal{A}(\tau)"] 
%    & \mathcal{A}_{\Ev}
%    \end{tikzcd}
%    \end{equation}
%\end{proposition}

\begin{remark}\label{rmk: homo-Artin-fans}
    Note that the existence of such a commutative diagram is not formal.
    When $X$ is a logarithmic scheme with a Zariski log structure and $Y$ is a scheme,\cite[Proposition~2.8]{ACGS20} establishes its existence for any map $X \to Y$. In general, however, monodromy introduces obstructions; see \cite[\S4.6.2]{ACGS20}.
    
    In \cite[Theorem 7.2]{CK26}, the authors prove the existence of a commutative diagram analogous to in Equation \eqref{eqn: subdivided-artin-fan-diagram} for $k\leq 1$ with no subdivisions involved. The main step in their proof is to define the map $\mathcal{A}(\tau): \mathcal{A}_{\cW_{\Gamma}(X)} \to \mathcal{A}_{\mathsf{Ev}}$ using the identity
    $$
    \mathrm{Hom}_{\mathsf{fs}}( \mathcal{A}_{\cW_{\Gamma}(X)}, \mathcal{A}_{\mathsf{Ev}}) = \mathrm{Hom}_{\mathsf{Mon}}(\Sigma(\cW_{\Gamma}(X)), \Sigma(\mathsf{Ev}))
    $$
    valid whenever $\Sigma(\mathsf{Ev})$ is the fan of a Zariski log scheme \cite[Proposition 7.1]{CK26}. When $ k >1$, $\Sigma(\Ev)$ is not the fan of a toric variety. In \S\ref{sec:double-bar-sub}, we will circumvent it by subdividing $\Sigma(\mathsf{Ev})$ until it becomes the fan of a toric variety and satisfies (i) in Theorem \ref{thm: existence-commutative-diagram}. 
\end{remark}

\subsubsection{ Barycentric subdivisions}\label{sec:double-bar-sub}

The \emph{barycentric subdivision} $\operatorname{Bar}(\Sigma)$ of a generalized cone complex $\Sigma$ is obtained by introducing, for every nonzero cone $\sigma\in\Sigma$, a ray $\rho_\sigma$ generated by the point 
\[
b_\sigma=\sum_{\rho\in\sigma(1)}v_\rho,
\]
where $v_\rho$ is the primitive integral generator of the ray $\rho$.  The cones of $\operatorname{Bar}(\Sigma)$ are indexed by strict chains of nonzero faces
$\sigma_0\subsetneq\sigma_1\subsetneq\cdots\subsetneq\sigma_k$ of $\Sigma$. The cone associated to such a chain is
$\mathrm{Span}_{\R_{\geq0}} (b_{\sigma_0},b_{\sigma_1},\ldots,b_{\sigma_k})$. The face relations are induced by passing to subchains.  The resulting map
$\operatorname{Bar}(\Sigma)\longrightarrow\Sigma$ is a subdivision that is the identity on the underlying topological support.  Moreover, every cone of $\operatorname{Bar}(\Sigma)$ is simplicial, since the vectors associated to a strictly increasing chain of faces are linearly independent.

Note that the barycentric subdivision is well defined for every generalized cone complex, since it is invariant under automorphisms of its cones.

As the next lemma explains, barycentric subdivisions are useful for controlling stabilizers.

\begin{lemma}\label{lemma: stab-bar}
Let $\mathcal{Z}$ be a fs log-smooth Deligne-Mumford stack and $\mathcal{Z}' \to \mathcal{Z}$ the barycentric subdivision. Then, for every maximal cone $\tau$ of $\Sigma(\mathcal{Z})$, the action of $H_{\tau}$ on the maximal cones $\tau_j$ constituting the subdivision of $\tau$ is free.
\end{lemma}

\begin{proof}
Let $\varphi$ be an automorphism of $\tau$ fixing a maximal cone $\tau_j$ of the barycentric subdivision. The rays of $\tau_j$ correspond to the faces in a complete flag $F_1\subsetneq F_2\subsetneq\cdots\subsetneq F_r=\tau, \ \dim F_i=i.$
Since $\varphi$ permutes the faces of $\tau$ while preserving their dimensions, and $\varphi$ fixes $\tau_j$, it must fix each ray of $\tau_j$. Since $\varphi$ is an integral linear automorphism, it therefore fixes the primitive generator of each of these rays. Finally, the rays of $\tau_j$ span $(N_{\tau})_\mathbb R$, and hence $\varphi$ is the identity. It follows that the action of $H_\tau$ on the maximal cones of the barycentric subdivision is free.
\end{proof}

The main reason of interest for us for barycentric subdivision is the following result.

\begin{proposition}\label{prop: subdivision-Ev}
    Let
$
\Delta_{1,n}=\Sigma\bigl(\overline{\mathcal{M}}_{1,n}\bigr).
$
\begin{enumerate}
    \item[$\bullet$] For every $n\geq 2$, the subdivision
    $\mathrm{Bar}(\mathrm{Bar}(\Delta_{1,n}))\longrightarrow \Delta_{1,n}$ is integrally isomorphic to a smooth rational fan.

    \item[$\bullet$] For $n=2$, subdividing the banana cone along its diagonal yields a cone complex integrally isomorphic to the fan of $\mathbb{P}^{1}\times\mathbb{A}^{1}$.
\end{enumerate}
\end{proposition}

\begin{proof}
    The statement that the second barycentric subdivision of a generalized cone complex is a fan is proven in \cite[Lemma 3.4.1]{AT19}. The second assertion follows directly by inspection of $\Delta_{1,2}$.
\end{proof}

Let $\widetilde{\cM}_{1,n}$ be the logarithmic modification of $\oM_{1,n}$ induced by the double barycentric subdivision of $\Delta_{1,n}$ in Proposition \ref{prop: subdivision-Ev}. If $n=2$, we take the simpler modification in the second bullet. The space $\widetilde{\mathsf{Ev}}$ in Theorem \ref{thm: existence-commutative-diagram} will be a further subdivision of $X^n \times \widetilde{\mathcal{M}}_{1,n}$. After pulling back the subdivision $\widetilde{M}_{1,n} \to \overline{M}_{1,n}$ to $\cW_\Gamma(X)$, diagram \eqref{eqn: subdivided-artin-fan-diagram} already commutes with $X^n \times \widetilde{\mathcal{M}}_{1,n}$ in place of $\widetilde{\mathsf{Ev}}$ (see Proposition \ref{prop: first-subdivided-artin-fan-diagram}), but we will blow up this product to make the map $\widetilde{\WG(X)} \to \mathcal{A}_{\widetilde{\Ev}}$ flat. See \S\ref{sec: proof-functoriality}.

\subsubsection{Lifting morphisms to logarithmic modifications}

We will later construct a subdivision $\widetilde{\cW}_{\Gamma}(X)$ of $\cW_\Gamma(X)$, and using the material in this section we will obtain a logarithmic map $\widetilde{\cW}_{\Gamma}(X) \to X^n \times \oM_{1,n}$. Although this material is likely familiar to experts, we include it for completeness and the reader's convenience; it may be skipped on a first reading.

Let $Y$ be an fs logarithmic algebraic stack with Artin fan $a_Y: Y \to \mathcal{A}_Y$, let $ \Sigma' \longrightarrow \Sigma(Y) $ be a subdivision, and let $\mathcal{A}_{\Sigma'/\Sigma(Y)} \longrightarrow \mathcal{A}_Y$ denote the Artin-fan modification associated with this subdivision; locally on a cone chart $\sigma\to\Sigma(Y)$. We refer to \cite[Definition 4.3.1]{ACMW} for the definition of a subdivision. In particular, subdivisions do not involve any lattice scaling for us. Define $Y':=Y \times_{\mathcal{A}_Y}^{\mathrm{fs}} \mathcal{A}_{\Sigma'/\Sigma(Y)}$ to be the induced logarithmic modification. 

Let $f \colon S \longrightarrow Y$
be a logarithmic morphism from an fs logarithmic scheme.

\begin{proposition}
\label{prop:local-factorization}
Fix a geometric point $\bar{s}\to S$, put
$\bar{y}:=f(\bar{s})$,
and choose a strict \'etale Artin-cone chart
$\mathcal{A}_{\sigma}\longrightarrow\mathcal{A}_Y$
through the image of $\bar{y}$ in $\mathcal{A}_Y$. Let $u\colon P_\sigma\longrightarrow Q:= \oM_{S,\bar{s}}$
be the homomorphism induced by $f$ on characteristic monoids, and let
$u^\vee\colon\sigma_Q\longrightarrow\sigma$
be the dual map.

Then the following conditions are equivalent:
\begin{enumerate}
    \item[(i)] The morphism $f$ admits a logarithmic lift in a strict
    \'etale neighborhood of $\bar{s}$.

    \item[(ii)] There exists a cone
    $\tau\in\Sigma'|_\sigma$
    such that
    $u^\vee(\sigma_Q)\subseteq\tau$.

    \item[(iii)] There exists a cone $\tau\in\Sigma'|_\sigma$ such that
    the homomorphism
    $u\colon P_\sigma\longrightarrow Q$
    extends to a homomorphism
    $\widetilde{u}\colon P_\tau\longrightarrow Q$.
\end{enumerate}

Moreover, such a local
relative lift, whenever it exists, is unique up to unique isomorphism.
\end{proposition}

\begin{proof}
By the definition of a subdivision of an Artin fan
\cite[Definition~4.3.1]{ACMW}, base change along the chosen Artin-cone chart gives a Cartesian diagram
\[
\begin{tikzcd}
\mathcal{A}_{\Sigma'|_\sigma}
    \ar[r] \ar[d]
&
\mathcal{A}_{\Sigma'/\Sigma(Y)}
    \ar[d]
\\
\mathcal{A}_\sigma
    \ar[r]
&
\mathcal{A}_Y .
\end{tikzcd}
\]
Since
$Y'=Y\times_{\mathcal{A}_Y}^{\mathrm{fs}}
\mathcal{A}_{\Sigma'/\Sigma(Y)}$,
a lift of $f$ in a strict \'etale neighborhood of $\bar{s}$ is
equivalent to a lift of the characteristic morphism
$S\longrightarrow\mathcal{A}_Y$
in a strict \'etale neighborhood of $\bar{s}$ to
$\mathcal{A}_{\Sigma'/\Sigma(Y)}$.

After passing to a pointed strict \'etale neighborhood
$p\colon(U,\bar{u})\longrightarrow(S,\bar{s})$,
the characteristic morphism factors through
$\mathcal{A}_\sigma$. Shrinking $U$ further if necessary, we may choose
a chart
$Q\longrightarrow\Gamma(U,\overline{M}_U)$
which induces the identification
$Q\xrightarrow{\sim}\overline{M}_{U,\bar{u}}$;
see \cite[Remark~II.2.3.2]{Ogus18}.

The Artin fan $\mathcal{A}_{\Sigma'|_\sigma}$ is covered by the
Artin-cone charts $\mathcal{A}_\tau$, where
$\tau\in\Sigma'|_\sigma$. Consequently, after possibly shrinking $U$
around $\bar{u}$ once more, a lift exists if and only if the morphism
$U\longrightarrow\mathcal{A}_\sigma$
factors through $\mathcal{A}_\tau$ for some
$\tau\in\Sigma'|_\sigma$.

For a sharp fs monoid $P$, the Artin cone $\mathcal{A}_P$ represents
the functor
$T\longmapsto
\mathrm{Hom}\bigl(P,\Gamma(T,\oM_T)\bigr)$;
see \cite[Proposition~5.17]{Olsson03}. It follows that a factorization
$U\longrightarrow\mathcal{A}_\tau
\longrightarrow\mathcal{A}_\sigma$
is equivalent to an extension
$P_\tau\longrightarrow Q$
of the homomorphism $u\colon P_\sigma\to Q$. This can be seen as follows. Given $U\to\mathcal{A}_\sigma$, one gets 
$u_U\colon P_\sigma\to\Gamma(U,\oM_U)$, whose stalk at $\bar{u}$ is the homomorphism $u\colon P_\sigma\to Q$.
Suppose that $u$ extends to a homomorphism
$\widetilde{u}\colon P_\tau\to Q$.
Since
$Q=\oM_{U,\bar{u}}$ is the filtered colimit of
$\Gamma(V,\oM_V)$ over pointed strict \'etale neighborhoods
$(V,\bar{v})\to(U,\bar{u})$, and since $P_\tau$ is finitely
presented, after replacing $U$ by such a neighborhood $V$ the
homomorphism $\widetilde{u}$ is induced by a homomorphism
$\widetilde{u}_V\colon P_\tau\to\Gamma(V,\oM_V)$.
By \cite[Proposition~5.17]{Olsson03}, the homomorphism
$\widetilde{u}_V$ therefore determines a factorization
$V\to\mathcal{A}_\tau\to\mathcal{A}_\sigma$.

Conversely, any such factorization induces, by taking the stalk at
$\bar{v}$, an extension
$P_\tau\to Q$ of $u\colon P_\sigma\to Q$.
This proves the
equivalence of \emph{(i)} and \emph{(iii)}.

It remains to compare \emph{(ii)} and \emph{(iii)}. Since
$P_\sigma^{\gp}=P_\tau^{\gp}=M_\sigma$,
the homomorphism $u$ induces
$u^{\gp}\colon M_\sigma\longrightarrow Q^{\gp}$.
An extension $P_\tau\to Q$, if it exists, is necessarily the
restriction of $u^{\gp}$ to $P_\tau$. Thus, such an extension exists
if and only if
$u^{\gp}(P_\tau)\subseteq Q$.
By the duality between fs monoids and rational polyhedral cones,
\[
    Q
    =
    \left\{
        q\in Q^{\gp}
        \,\middle|\,
        v(q)\geq 0
        \text{ for every }
        v\in\Hom(Q,\mathbb{R}_{\geq 0})
    \right\};
\]
see \cite[Theorem~I.2.3.12]{Ogus18}. It follows that
$u^{\gp}(P_\tau)\subseteq Q$
if and only if
$v\bigl(u^{\gp}(m)\bigr)\geq 0$
for every $v\in\sigma_Q$ and every $m\in P_\tau$. Since
$v\bigl(u^{\gp}(m)\bigr)
=
\langle u^\vee(v),m\rangle$,
this is equivalent to
$u^\vee(\sigma_Q)\subseteq\tau$.
Hence \emph{(ii)} and \emph{(iii)} are equivalent.

Finally, the extension in \emph{(iii)}, if it exists, is necessarily unique: it must be the restriction of $u^{\gp}\colon M_\sigma\longrightarrow Q^{\gp}$ to $P_\tau$. If two lifts factor through cones $\tau_1$ and $\tau_{2}$,
then $u^\vee(\sigma_Q)\subseteq\tau_1\cap\tau_{2}.$
Since $\Sigma'_\sigma$ is a cone complex, $\tau_1\cap\tau_{2}$ is a common face of $\tau_1$ and $\tau_{2}$. Both lifts therefore factor through
$\mathcal{A}_{\tau_1\cap\tau_{\Gamma,2}}$ and correspond to the same homomorphism $P_{\tau_1\cap\tau_{2}}\longrightarrow Q.$
The functorial description of morphisms to Artin cones above shows
that the resulting isomorphism between the two lifts is unique. Thus
the relative lift is unique up to unique isomorphism.
\end{proof}

\begin{corollary} \label{cor:global-factorization} With the notation above, the following conditions are equivalent: \begin{enumerate} 
\item[(i)] The morphism $f\colon S\to Y$ admits a global logarithmic lift $\widetilde{f}\colon S\longrightarrow Y'$
\item[(ii)] For every geometric point $\bar{s}\to S$, the morphism $f$ admits a logarithmic lift in a pointed strict \'etale neighborhood of $\bar{s}$. \item[(iii)] For every geometric point $\bar{s}\to S$, and for one (or equivalently every) cone chart as in Proposition~\ref{prop:local-factorization}, there exists a cone $\tau\in\Sigma'|_\sigma$ such that $u^\vee(\sigma_Q)\subseteq\tau$. \item[(iv)] For every geometric point $\bar{s}\to S$, and for one (or equivalently every) cone chart as in Proposition~\ref{prop:local-factorization}, there exists a cone $\tau\in\Sigma'|_\sigma$ such that the characteristic homomorphism $u\colon P_\sigma\to Q$ extends to a homomorphism $P_\tau\to Q$. \end{enumerate} When these conditions hold, the global relative lift is unique up to unique isomorphism. \end{corollary} \begin{proof} The implication \emph{(i)}$\Rightarrow$\emph{(ii)} is immediate, and the equivalence of \emph{(ii)}, \emph{(iii)}, and \emph{(iv)} follows from Proposition~\ref{prop:local-factorization}. Suppose that \emph{(ii)} holds. Then (i) holds by the uniqueness in Proposition~\ref{prop:local-factorization} and strict \'etale descent for the logarithmic algebraic stack $Y'$ therefore produces a global lift $\widetilde{f}\colon S\to Y'$. Finally, since $\pi$ is a monomorphism, any two global relative lifts are uniquely isomorphic. 

%Choose a strict \'etale cover $\{U_i\to S\}$ and relative lifts $\widetilde{f}_i\colon U_i\to Y'$. Since $\pi\colon Y'\to Y$ is a monomorphism, the two pullbacks of $\widetilde{f}_i$ and $\widetilde{f}_j$ to $U_i\times_S U_j$ are related by a unique isomorphism over $Y$. On triple overlaps, the cocycle condition holds automatically because such an isomorphism is unique. Strict \'etale descent for the logarithmic algebraic stack $Y'$ therefore produces a global lift $\widetilde{f}\colon S\to Y'$. Finally, since $\pi$ is a monomorphism, any two global relative lifts are uniquely isomorphic.
\end{proof}

\begin{example}\label{ex:double-sub-curves}
We obtain the following modular interpretation of
$\widetilde{\cM}_{1,n}$ for $n\geq3$.
Let $(C,p_i)\to S$ be a log smooth family of stable genus-one
curves, with associated morphism $S\to\oM_{1,n}$.
At each geometric point $\bar{s}\to S$, write
$Q_{\bar{s}}=\oM_{S,\bar{s}}$ and denote by
$q_e\in Q_{\bar{s}}\setminus\{0\}$ the smoothing parameter
of the node corresponding to
$e\in E(\Gamma_{C_{\bar{s}}})$.
Equip $Q_{\bar{s}}$ with the partial order
\[
    a\leq b
    \quad\Longleftrightarrow\quad
    b-a\in Q_{\bar{s}}\subseteq Q_{\bar{s}}^{\mathrm{gp}}.
\]

By Corollary~\ref{cor:global-factorization}, the morphism
$S\to\oM_{1,n}$ lifts to the first barycentric subdivision
$\widetilde{\mathcal M}_{1,n}^{(1)}$ if and only if the
parameters $q_e$ are totally ordered at every geometric
point. When this holds, list their distinct values as
\[
    0=a_0<a_1<\cdots<a_j.
\]
The morphism lifts further to $\widetilde{\cM}_{1,n}$
if and only if the successive differences
\begin{equation}\label{eqn:jumps}
    a_1-a_0,\ a_2-a_1,\ \ldots,\ a_j-a_{j-1}
\end{equation}
are also totally ordered in $Q_{\bar{s}}$ at every geometric
point; equal differences are allowed.

Indeed, these differences are the coordinates in the primitive
ray basis of the corresponding cone of the first subdivision.
Thus the first subdivision records the order of the edge
lengths, and the second records the order of their successive
jumps. At smooth fibres both conditions are vacuous.

For $n=2$, the simpler modification chosen above requires
only comparability of the two smoothing parameters on the
banana stratum; no additional condition is imposed on the
other strata.
\end{example}

\subsubsection{Subdivision of $\cW_\Gamma(X)$ and key commutative diagram}

Cones in $\Sigma(\cW_{\Gamma}(X))$ correspond to combinatorial types of well-spaced tropical curves. We refer to \cite[Section~3.3]{CK26} for the precise definitions. Following Example~\ref{ex:double-sub-curves}, we subdivide $\Sigma(\cW_{\Gamma}(X))$ by adding to the combinatorial type of a tropical map$ [h:\mathsf{C}\longrightarrow \Sigma(X)]$ first the order of the edge lengths of the stabilized domain curve and then the order among the successive jumps between the distinct edge lengths, as in Equation~\eqref{eqn:jumps}.\footnote{Recall from \cite[Section~4.3]{CK26} that $\cW_{\Gamma}(X)$ was already obtained as an open substack of a subdivision of the Abramovich--Chen--Gross--Siebert moduli stack, obtained by adding to the combinatorial type the order among the distances of the vertices from the cycle.} Let $\Sigma(\cW_{\Gamma}(X))' \longrightarrow \Sigma(\cW_{\Gamma}(X))$ be the resulting subdivision, and let $ \cW_\Gamma(X)' \longrightarrow \cW_\Gamma(X)
$ be the corresponding logarithmic modification. Then we have a natural map
\begin{equation}\label{eqn:trop-ev-map}
\Sigma(\cW_{\Gamma}(X))' \longrightarrow \Sigma(\mathsf{Ev}')
\end{equation}
induced by the tropical evaluation map together with the tropical stabilization map. Here, we denote by $\mathsf{Ev}'$ the product $X^n \times \widetilde{\mathcal M}_{1,n}.$ 

Because $\Sigma(\mathsf{Ev}')$ is the fan of a toric variety, by \cite[Proposition~7.1]{CK26} (see also Remark \ref{rmk: homo-Artin-fans} above), the morphism \eqref{eqn:trop-ev-map} induces a map $\mathcal{A}_{\cW_\Gamma(X)'} \longrightarrow \mathcal{A}_{\Ev'}.
$ By definition, the diagram 
\[
\begin{tikzcd}
\Sigma(\cW_\Gamma(X)') \ar[r] \ar[d] & \Sigma(\Ev') \ar[d] \\
\Sigma(\cW_\Gamma(X)) \ar[r]       & \Sigma(\Ev)
\end{tikzcd}
\]
commutes and the bottom map agrees with the map of cones complexes induced by the evaluation map $\cW_\Gamma(X) \to \Ev$ (see \cite[Theorem 7.2]{CK26}). By Corollary \ref{cor:global-factorization} and Example \ref{ex:double-sub-curves}, the composition $\cW_\Gamma(X)' \to \cW_\Gamma(X) \to \Ev$ lifts to a map $\cW_\Gamma(X) \to \Ev'$.

\begin{proposition}\label{prop: first-subdivided-artin-fan-diagram} The diagram \begin{equation}\label{eqn: first-subdivided-artin-fan-diagram} \begin{tikzcd} \cW_{\Gamma}(X)' \arrow[r, "\tau"] \arrow[d] & \Ev' \arrow[d] \\ \mathcal{A}_{\cW_{\Gamma}(X)' } \arrow[r] & \mathcal{A}_{\Ev'} \end{tikzcd} \end{equation} is commutative. \end{proposition}
\begin{proof}
The proof is similar to that of \cite[Theorem~7.2]{CK26}, and we only indicate the differences. By \cite[Proposition~7.1]{CK26}, it is enough
to check the commutativity after restriction to strict closed points.

Let
\[
\mathrm{Spec}(Q\to\C)\longrightarrow \cW_{\Gamma}(X)'
\]
be a strict closed point, and let $\sigma=\mathrm{Hom}(Q,\R_{\geq 0})$ be the corresponding cone of $\Sigma(\cW_{\Gamma}(X))'$. By construction, the bottom horizontal morphism in \eqref{eqn: first-subdivided-artin-fan-diagram} is induced by the map of cones $\sigma\longrightarrow\Sigma(\Ev')$ given by the tropical evaluation map together with the tropical stabilization map.

On the other hand, consider the composition
\[
\mathrm{Spec}(Q\to\C)\longrightarrow
\cW_{\Gamma}(X)'
\overset{\tau}{\longrightarrow}
\Ev'
\longrightarrow
\mathcal A_{\Ev'}.
\]
For the factors $X^n$, the argument of
\cite[Theorem~7.2]{CK26} applies verbatim: the induced map on
characteristic monoids is dual to evaluation of the tropical map at
the vertices carrying the free markings.

The only difference concerns the stabilization factor. In
\cite[Theorem~7.2]{CK26}, the stabilization map takes values in
$\oM_{1,1}$ and its tropicalization records the tropical
$j$-invariant. Here the stabilization map takes values in $\widetilde{\mathcal M}_{1,n}$. By the construction of the morphism 
$\cW_{\Gamma}(X)' \to \widetilde{\mathcal M}_{1,n}$, the induced map on cone complexes is precisely the stabilized tropical curve together with the ordering of the edge lengths and the ordering of their successive jumps.
Consequently, the map $\sigma\longrightarrow\Sigma(\Ev')$ induced by the upper and right-hand morphisms in
\eqref{eqn: first-subdivided-artin-fan-diagram} agrees with the map
defining the lower horizontal morphism.

Thus the two logarithmic morphisms $\cW_{\Gamma}(X)'\longrightarrow\mathcal A_{\Ev'}$ induce the same map of cone complexes. By
\cite[Proposition~7.1]{CK26}, they coincide, and the diagram
\eqref{eqn: first-subdivided-artin-fan-diagram} is commutative.
\end{proof}

\subsubsection{Proof of functoriality of Artin fans for mapping spaces}\label{sec: proof-functoriality}

We now prove Theorem \ref{thm: existence-commutative-diagram}

\begin{proof}[Proof of Theorem \ref{thm: existence-commutative-diagram}]

Starting from \eqref{eqn: first-subdivided-artin-fan-diagram}, subdivide $\cW_\Gamma(X)'$ in such a way that (iii) in Theorem \ref{thm: existence-commutative-diagram} holds. This is always possible by Lemma \ref{lemma: stab-bar}. Call $\cW_\Gamma(X)'' \to \cW_\Gamma(X)'$ the resulting subdivision. Next, subdivide $\Ev'$ in such a way that the image of every cone of $\Sigma(\cW_\Gamma(X)'')$ is union of cones of $\Sigma(\Ev')$ and that $\Sigma(\Ev')$ is the fan of a smooth toric variety. Finally pullback the subdivision $\Sigma(\widetilde{\Ev}) \to \Sigma(\Ev')  $ to a subdivision $\widetilde{\cW}_\Gamma(X) \to \cW_\Gamma(X)''$. The next diagram summarizes the various subdivisions. We use the notation $\mathcal{A}'$ to denote the relative Artin fans associated to the different subdivisions and the notation $\mathcal{A}_X$ for the Artin fan of $X$.

%Then pullback the resulting subdivision to  $\Sigma(\cW_\Gamma(X)'')$. This yields a fs cartesian diagram
%$$
%\begin{tikzcd} \widetilde{\mathcal A}_{\cW_\Gamma(X)'} \arrow[r] \arrow[d] & \widetilde{\mathcal A}_{\Ev'} \arrow[d] \\ \mathcal A_{\cW_\Gamma(X)'} \arrow[r] & \mathcal A_{\Ev'}. \end{tikzcd}
%$$
%where the vertical arrows are logarithmic modifications. 

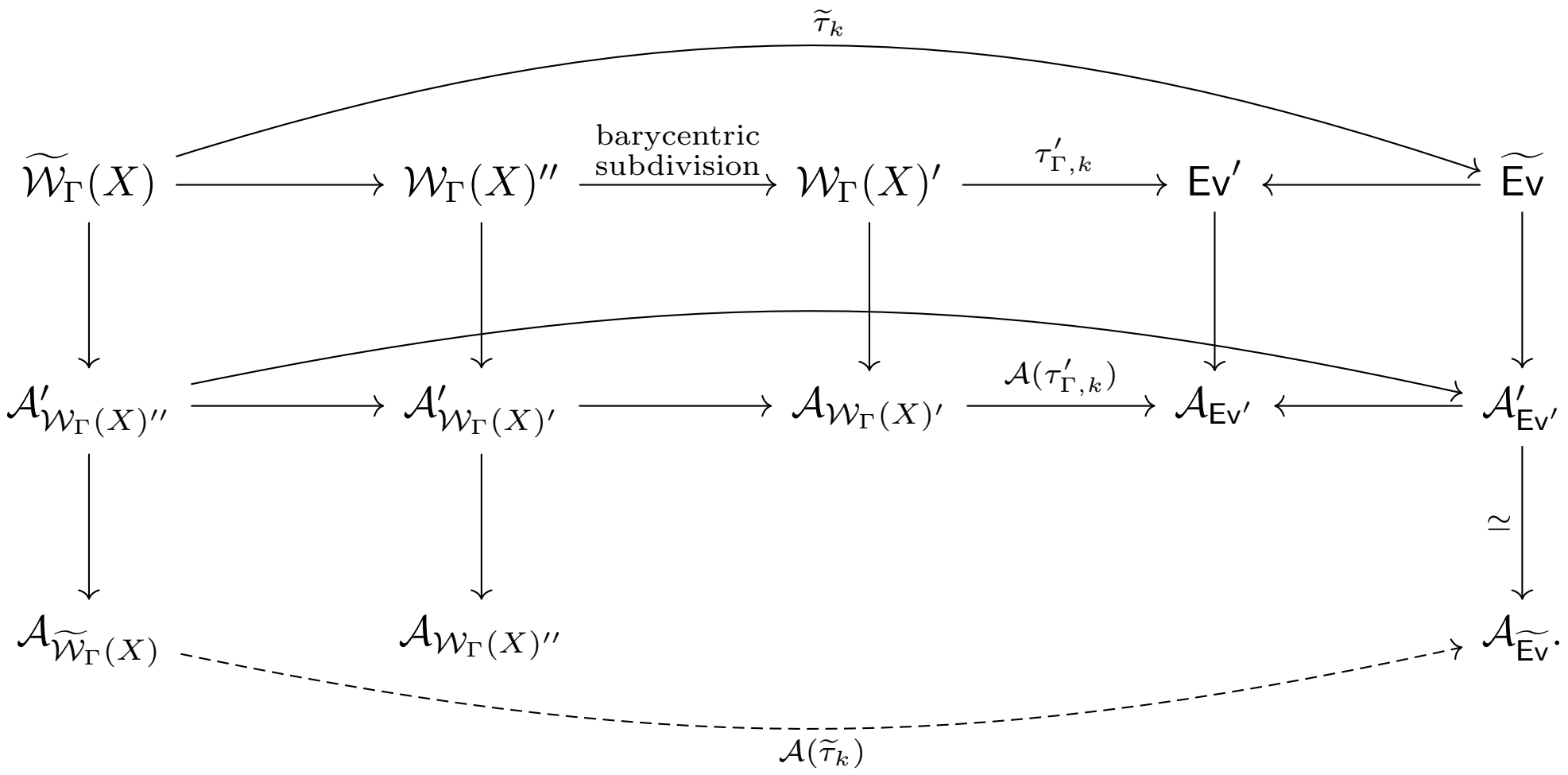
\[
\begin{tikzcd}[
    column sep=4.5em,
    row sep=3.5em
]
\widetilde{\cW}_\Gamma(X)
    \arrow[r]
    \arrow[d]
    \arrow[rrrr, bend left=18, "\widetilde{\tau}_k"]
&
\cW_\Gamma(X)''
    \arrow[r, "\substack{\text{barycentric}\\\text{subdivision}}"]
    \arrow[d]
&
\cW_\Gamma(X)'
    \arrow[r, "\tau_{\Gamma,k}'"]
    \arrow[d]
&
\Ev'
    \arrow[d]
&
\widetilde{\Ev}
    \arrow[l]
    \arrow[d]
\\
\mathcal A'_{\cW_\Gamma(X)''}
    \arrow[r]
    \arrow[d]
    \arrow[rrrr, bend left=12]
&
\mathcal A'_{\cW_\Gamma(X)'}
    \arrow[r]
    \arrow[d]
&
\mathcal A_{\cW_\Gamma(X)'}
    \arrow[r, "\mathcal A(\tau_{\Gamma,k}')"]
&
\mathcal A_{\Ev'}
&
\mathcal A'_{\Ev'}
    \arrow[l]
    \arrow[d, "\simeq"']
\\
\mathcal A_{\widetilde{\cW}_\Gamma(X)}
    \arrow[rrrr, bend right=12, dashed,
        "\mathcal A(\widetilde{\tau}_k)"']
&
\mathcal A_{\cW_\Gamma(X)''}
&&&
\mathcal A_{\widetilde{\Ev}} .
\end{tikzcd}
\]

%Set
%$$
%\widetilde{\cW}_\Gamma(X) = \cW_\Gamma(X)' \times^{\mathsf{fs}}_{\mathcal{A}_{\cW_\Gamma(X)'}} \widetilde{\mathcal A}_{\cW_\Gamma(X)'} \quad \text{and} \quad \widetilde{\Ev} = \Ev' \times^{\mathsf{fs}}_{\mathcal A_{\Ev'}} \widetilde{\mathcal A}_{\Ev'}
%$$
%to be the fs base changes. %We have a factorization
%$$
%\begin{tikzcd}[column sep=large,row sep=large] 
%\widetilde{\cW}_\Gamma(X) \arrow[r] & \widetilde{\mathcal A}_{\cW_\Gamma(X)'} \arrow[r] \arrow[d] & \mathcal A_{\widetilde{\cW}_\Gamma(X)} \arrow[dl, dashed] \\ & \widetilde{\mathcal A}_{\Ev'} \cong \mathcal{A}_{\widetilde{\Ev}} & \end{tikzcd}
%$$
The isomorphism $\mathcal A'_{\Ev'} \cong \mathcal{A}_{\widetilde{\Ev}}$ and the existence of the dotted arrow are because $\Sigma({\widetilde{\Ev}})$ is monodromy free \footnote{In general, the Artin fan of a logarithmic modification need not coincide with the corresponding modification of the Artin fan, and a compatible morphism between the associated Artin fans need not exist. See \cite[Section~5.4.1]{ACMUW16} for an explicit
example arising from monodromy.}. A diagram chase shows that this yields a commutative diagram as in Equation \eqref{eqn: subdivided-artin-fan-diagram}. The map $\widetilde{\cW}_\Gamma(X) \to \mathcal{A}_{\widetilde{\Ev}}$ is flat because it is integral by \cite[Proposition 2.4]{Mirror-GS} and log flat. Condition (iii) holds thanks to Lemmas \ref{lemma: simple-stab-persist} and \ref{lemma: stab-bar}
\end{proof}

\subsection{Proof of the correspondence theorem}

Let us introduce some natural quantities that will play a crucial role in what follows.

Let $\tau$ be a maximal cone of $M_{1,k}^{\trop}$ and let $W\in N_\R^n\times\tau$ be a general displacement vector. Let $G_\tau$ denote the stabilizer of the geometric point corresponding to $\tau$.

\begin{lemma}
We have
\[
G_\tau\cong\operatorname{Aut}(\mathsf{C}_\tau).
\]
where $\mathsf{C}_\tau$ denotes the tropical stable curve corresponding to $\tau$.
\end{lemma}

\begin{proof}
Since $\tau$ is maximal dimensional, the stable curve corresponding to $\tau$ is maximally degenerate. In particular, each of its irreducible components is isomorphic to $\P^1$ and has exactly three special points. In particular, its automorphism group is equal to that of its dual graph.
\end{proof}

Let $\sigma$ be a maximal cone of $\Sigma(\cW_\Gamma(X))$, of any subdivision thereof, or of $\mathsf{W}_\Gamma(\Sigma(X))$. Denote by $\mathsf{C}_\tau$ the stable graph associated to $\tau$, and define
\[
m_\sigma(W)
=
\bigl|
\bigl\{
g\in\operatorname{Aut}(\mathsf{C}_\tau)
\ \big|\
g\cdot W\in \tau_{\Gamma,k}^{\trop}(\mathring{\sigma})
\bigr\}
\bigr|
\]
and
\[
c_\sigma(W)
=
\bigl|
\bigl\{
g\in H_\tau
\ \big|\
g\cdot W\in \tau_{\Gamma,k}^{\trop}(\mathring{\sigma})
\bigr\}
\bigr|.
\]
Here, $\mathring{\sigma}$ denotes the relative interior of $\sigma$ and $H_\tau$ is the image of the natural map $G_\tau \to \mathrm{Aut}(\tau)$. Denote by $K_\tau$ the kernel of the same map (see also \S\ref{sec:stab} for the notation).

\begin{lemma}\label{lemma: comb-equalities}
The following equalities hold:
\begin{itemize}
    \item[(i)] $m_\sigma(W)=b_\sigma(W)$, where $b_\sigma(W)$ is defined in Equation~\eqref{eqn: def-b};
    \item[(ii)] 
    $c_\sigma(W)=m_\sigma(W)/|K_\tau|.
    $
\end{itemize}
\end{lemma}

\begin{proof}
The first equality follows directly from the definition of $b_\sigma(W)$ and the identification $G_\tau\cong\operatorname{Aut}(\Gamma_\tau)$.

For the second, the action of $G_\tau$ on $N_\R^n\times\tau$ factors through $H_\tau$, with kernel $K_\tau$. Hence every element of $H_\tau$ counted by $c_\sigma(W)$ has exactly $|K_\tau|$ lifts in $G_\tau$, all of which are counted by $m_\sigma(W)$.
\end{proof}
\begin{lemma}\label{lemma: Hsigma-to-Htau}
Suppose that $W\in \tau_{\Gamma,k}^{\trop}(\mathring{\sigma})$. Then the homomorphism $\theta_\sigma:G_\sigma\longrightarrow G_\tau$ satisfies $\theta_\sigma^{-1}(K_\tau)=K_\sigma.$ Moreover, the induced homomorphism $H_\sigma\longrightarrow H_\tau$
is injective.
\end{lemma}

\begin{proof}
Since $W$ is general and $W\in\tau_{\Gamma,k}^{\trop}(\mathring{\sigma}),$ the linear map $\tau_{\Gamma,k}^{\trop}|_\sigma:N_{\sigma,\R}\longrightarrow N_{\tau,\R}$ has full rank. Since the source and target have the same dimension, it is injective on $N_{\sigma,\R}$.

Let $g\in G_\sigma$ and suppose that $\theta_\sigma(g)\in K_\tau$. By equivariance,
\[
\tau_{\Gamma,k}^{\trop}(g\cdot x)
=
\theta_\sigma(g)\cdot\tau_{\Gamma,k}^{\trop}(x)
=
\tau_{\Gamma,k}^{\trop}(x)
\]
for every $x\in\sigma$. Since $\tau_{\Gamma,k}^{\trop}|_\sigma$ is injective, it follows that $g\cdot x=x$ for every $x\in\sigma$, and hence $g\in K_\sigma$.

Conversely, if $g\in K_\sigma$, then $g$ fixes $\sigma$ pointwise. By equivariance, $\theta_\sigma(g)$ fixes $\tau_{\Gamma,k}^{\trop}(\sigma)$ pointwise. Since $\tau_{\Gamma,k}^{\trop}(\sigma)$ spans $N_{\tau,\R}$, it follows that $\theta_\sigma(g)\in K_\tau$. Thus
$
\theta_\sigma^{-1}(K_\tau)=K_\sigma.
$

Passing to the quotients by $K_\sigma$ and $K_\tau$ therefore gives an injective homomorphism $
H_\sigma\longrightarrow H_\tau.$
\end{proof}

The importance of the quantity $m_\sigma(W)$ is explained by the following lemma.

\begin{lemma}\label{lemma: number-sigma-tilde}
Let $\widetilde{\tau}\subseteq N_\R^n\times\tau$ be the unique maximal cone of the induced subdivision whose relative interior contains $W$. Then, for every maximal cone $\sigma$ of $\Sigma(\cW_\Gamma(X))$ whose image is contained in $N_\R^n\times\tau$ and such that $W\in\tau_{\Gamma,k}^{\trop}(\mathring{\sigma}),$ there are precisely
\[
\frac{c_\sigma(W)}{|H_\sigma|}
\]
maximal cones $\widetilde{\sigma}$ in the subdivision of $\sigma$ in $\Sigma(\widetilde{\cW}_\Gamma(X))$ mapping to the cone of $\Sigma(\widetilde{\Ev})$ represented by $\widetilde{\tau}$.
\end{lemma}

\begin{proof}
Let $\gamma$ be the unique maximal cone of $\Sigma(X)^n$ such that $\widetilde{\tau}\subseteq\gamma\times\tau.$ Write $\gamma\times\tau=\bigcup_j\tau_j$ for the induced subdivision, and assume that $\tau_0=\widetilde{\tau}$. Let
\[
q:\gamma\times\tau\longrightarrow\Sigma(\Ev)
\]
be the natural map to the colimit.

Since the toric factor $X^n$ has no monodromy, the effective automorphism group of the cone $\gamma\times\tau$ is naturally identified with $H_\tau$ and acts trivially on the $\gamma$-factor. By the definition of the generalized cone complex as a colimit, every $h\in H_\tau$ is identified with the identity in the colimit. Thus
\[
q\circ h=q
\qquad\text{for every }h\in H_\tau.
\]
The induced map $ \widetilde q:\bigcup_j\tau_j\longrightarrow\Sigma(\widetilde{\Ev}) $ is therefore also $H_\tau$-invariant. In particular,
\[
\widetilde q(h\cdot\widetilde{\tau})
=
\widetilde q(\widetilde{\tau})
\qquad\text{for every }h\in H_\tau.
\]

As explained in Section~\ref{sec:stab}, the $0$-dimensional strata of $\widetilde{\Ev}$ lying above the stratum corresponding to $\gamma\times\tau$ are indexed by the $H_\tau$-orbits of the maximal cones $\{\tau_j\}_j$.

For every $h\in H_\tau$ such that $ h\cdot W\in\tau_{\Gamma,k}^{\trop}(\mathring{\sigma}),$ the cone
\begin{equation}\label{eqn: relevant-cones}
\widetilde{\sigma}_h
:=
\sigma\cap(\tau_{\Gamma,k}^{\trop})^{-1}(h\cdot\widetilde{\tau})
\end{equation}
is a maximal cone in the induced subdivision of $\sigma$.  Moreover, $\widetilde q(h\cdot\widetilde{\tau})
=
\widetilde q(\widetilde{\tau}),$ so $\widetilde{\sigma}_h$ maps to the cone of $\Sigma(\widetilde{\Ev})$ represented by $\widetilde{\tau}$. Conversely, every maximal cone in the subdivision of $\sigma$ mapping to this cone arises in this way.

Hence the cones in \eqref{eqn: relevant-cones} are indexed, before taking the colimit on the source, by the set
\[
\left\{
h\in H_\tau
\ \middle|
h\cdot W\in\tau_{\Gamma,k}^{\trop}(\mathring{\sigma})
\right\},
\]
which has cardinality $c_\sigma(W)$.

The natural homomorphism $H_\sigma\to H_\tau$ makes $H_\sigma$ act on this set by left multiplication, and two cones $\widetilde{\sigma}_h$ and $\widetilde{\sigma}_{h'}$ determine the same cone of $\Sigma(\widetilde{\cW}_\Gamma(X))$ precisely when $h$ and $h'$ lie in the same $H_\sigma$-orbit. By Lemma \ref{lemma: Hsigma-to-Htau}, this action is free. Therefore, because the action of $H_\tau$ on the collection $\{\tau_j\}$ is also free, every orbit has cardinality $|H_\sigma|$, and the number of resulting cones in $\Sigma(\cW_\Gamma(X))$ is
\[
\frac{c_\sigma(W)}{|H_\sigma|}.
\]
\end{proof}

\subsubsection{Proof of the correspondence theorem}

\begin{proof}[Proof of Theorem \ref{thm-corres}]

For every maximal cone $\widetilde{\tau}\subseteq N_\R^n\times\tau$ of
$\Sigma(\widetilde{\mathsf{Ev}})$, one has
\[
\mathsf{pt}_{\widetilde{\mathsf{Ev}}}
=
|K_\tau|\,[V(\widetilde{\tau})].
\]
Here $K_\tau\cong G_{\widetilde{\tau}}$ is the stabilizer of the geometric
point corresponding to $\widetilde{\tau}$, as described in
Lemma~\ref{lemma: stab-bar} and in the discussion of \S\ref{sec:stab}.

Therefore, by \cite[Proposition~1.17]{CK26}, and using
$G_{\widetilde{\sigma}}\cong K_\sigma$ and
$G_{\widetilde{\tau}}\cong K_\tau$, we obtain
\[
\begin{aligned}
\int_{\widetilde{\cW}_{\Gamma}(X)}
\widetilde{\tau}_k^*
\bigl(\mathsf{pt}_{\widetilde{\mathsf{Ev}}}\bigr)
&=
\sum_{\widetilde{\sigma}}
\left[
N_{\widetilde{\tau}}:
\Sigma(\widetilde{\tau}_k)(N_{\widetilde{\sigma}})
\right]
\frac{|G_{\widetilde{\tau}}|}{|G_{\widetilde{\sigma}}|}
\\
&=
\sum_{\widetilde{\sigma}}
\frac{|K_\tau|}{|K_\sigma|}
\left[
N_{\widetilde{\tau}}:
\Sigma(\widetilde{\tau}_k)(N_{\widetilde{\sigma}})
\right],
\end{aligned}
\]
where the sum is over the maximal cones $\widetilde{\sigma}$ of
$\Sigma(\widetilde{\cW}_\Gamma(X))$ mapping to the cone represented by
$\widetilde{\tau}$.

By Lemma~\ref{lemma: number-sigma-tilde}, this can be rewritten as a sum over
the maximal cones $\sigma$ of $\Sigma(\cW_\Gamma(X))$ whose image contain $W$, giving
\[
\begin{aligned}
\sum_{\sigma}
\frac{|K_\tau|}{|K_\sigma|}
\frac{c_\sigma(W)}{|H_\sigma|}
\left[
N^n\times N_\tau:
\tau_{\Gamma,k}^{\trop}(N_\sigma)
\right]
&=
\sum_{\sigma}
\frac{m_\sigma(W)}{|G_\sigma|}
\left[
N^n\times N_\tau:
\tau_{\Gamma,k}^{\trop}(N_\sigma)
\right].
\end{aligned}
\]

Here we have used that $\left[
N^n\times N_\tau:
\tau_{\Gamma,k}^{\trop}(N_\sigma)
\right]= \left[
N^n\times N_\tau:
\tau_{\Gamma,k}^{\trop}(N_{\widetilde{\sigma}})
\right]$ if $\widetilde{\sigma} \subseteq \sigma$. In \cite[Theorem~C]{CK26}, the authors showed that the map
$\tau_{\Gamma,k}^{\trop}$ factors through $\mathsf{W}_\Gamma(N_\R)$ and that, for every
maximal cone $\sigma$ of $\mathsf{W}_\Gamma(N_\R)$,
\[
\sum_{\sigma'\to\sigma}
\frac{1}{|G_{\sigma'}|}
\left[
N^n\times N_\tau:
\tau_{\Gamma,k}^{\trop}(N_{\sigma'})
\right]
=
w(\sigma)
\left[
N^n\times N_\tau:
\tau_{\Gamma,k}^{\trop}(N_\sigma)
\right],
\]
where the sum is over the maximal cones $\sigma'$ of
$\Sigma(\cW_\Gamma(X))$ mapping to $\sigma$.

Finally, by Lemma~\ref{lemma: comb-equalities}, the factor
$m_{\sigma'}(W)$ is equal to $b_\sigma(W)$ for every $\sigma'$ mapping to
$\sigma$. Grouping the terms in the previous sum according to their image in
$\mathsf{W}_\Gamma(N_\R)$ therefore gives
\[
\sum_{\sigma}
w(\sigma)b_\sigma(W)
\left[
N^n\times N_\tau:
\tau_{\Gamma,k}^{\trop}(N_\sigma)
\right],
\]
which is the desired formula.

\end{proof}

\subsubsection{Specialization to $\oM_{1,2}$}

\begin{proof}[Proof of Corollary \ref{cor: correspondence-M12}]
\begin{proof}
This follows immediately from Theorem~\ref{thm-corres} by computing the action of
$\Aut(\mathsf{C}_\tau)$ in the two cases.

For the loop-with-bridge graph, $\Aut(\mathsf{C}_\tau)\cong \mu_2$ is generated by the
automorphism interchanging the two half-edges of the loop. This automorphism acts trivially on
the edge lengths and hence fixes $W$. Therefore, for every contributing cone $\sigma$,
\[
b_\sigma(W)=2,
\]
and the first formula follows.

For the banana graph, $\Aut(\mathsf{C}_\tau)\cong \mu_2$, with the nontrivial
automorphism interchanging the two edges of the banana. Thus the orbit of $W$ consists of
$W$ and $W'$, and consequently
\[
b_\sigma(W)
=
\mathds{1}_{W\in\tau_{\Gamma,k}^{\trop}(\sigma)}
+
\mathds{1}_{W'\in\tau_{\Gamma,k}^{\trop}(\sigma)}.
\]
The second formula now follows from Theorem~\ref{thm-corres} as well. 
\end{proof}

\end{proof}

\section{The invariance statement}\label{sec-invariance}
As before, let $W_\Gamma(\mathbb R^2)$  be the moduli space of well-spaced tropical curves of genus one, with number of markings and contacted orders at infinity specified by $\Gamma$. 
and consider the map $\tau_{\Gamma,2}^{\trop}$ from equation \eqref{eqn:trop-tau}. %Thus $N=\mathbb Z^2$ and
%$\Gamma=(1,n,3d,\delta_d)$. %All markings are labeled, including the degree markings, and $\mathrm{st}_2$ retains $p_1$ and $p_2$.
For general conditions $P=(q_1,\ldots,q_n,C')$, write
$T^{\mathrm{trop}}_{\Gamma,2}(P)$ for the count in
Definition~\ref{def-tropicaldegree}. Ordering the two bounded edges
of $C'$ gives a representative $W$ of $P$ in the corresponding
edge-length chart.

By Theorem~\ref{thm-corres}, this count equals $\deg(\tau_{\Gamma, 2})$.
When we vary $P$, we need to cross walls of conditions which are not in general position. Among the preimages of such a wall in the space of conditions is a tropical stable map whose combinatorial type is of codimension one. 
To prove the local invariance stated in Section~\ref{sec-intro-invariance},
we compare the contributions of the maximal cones adjacent to each cone of codimension one.
Throughout, the total cycle length is positive. The comparisons include
the common ray of types~(I) and~(II), obtained by contracting one edge
of the banana or the bridge of the loop-with-bridge curve (see Figure \ref{fig:M12}).

\paragraph{Determinants and weights.}
Fix a maximal cone $\sigma$ on which the local map has full rank and
a compatible graph identification $\phi$. In integral lattice bases,
the lattice index in Definition~\ref{def-tropicaldegree} is the absolute
determinant of the chart map $\tau_{\sigma,\phi}$.
In the matrices below, we instead keep the image of a root vertex
and all bounded edge lengths as columns. The evaluation rows are
obtained by following paths from the root to each marking, and the
two stabilization rows record the lengths in $\mathsf C'$.
We append the independent cycle-closure and well-spacedness
equations and denote this square matrix by $A_{\sigma,\varphi}$, the augmented evaluation matrix.
An evaluation row displayed for a group of markings represents two
scalar rows for each marking in that group, and the root vertex
represents two columns, with identity block $E_2$ in the evaluation
rows.

We write the closure equations in an integral basis of $H_0\cap N$,
and the well-spacedness equations as independent equalities of
vertex distances from the core. Then
\begin{equation}\label{eq:matrix-loop-index}
|\det A_{\sigma,\varphi}|
=\operatorname{loop}(\sigma)
\left[N^n\times N_\tau:\tau_{\Gamma,2}^{\trop}(N_\sigma)\right].
\end{equation}
Indeed, the closure map has image of index
$\operatorname{loop}(\sigma)$. The distance equalities have index one:
replacing the off-core edge lengths by vertex distances is unimodular,
and an independent system of differences of these distances is
surjective onto its relation lattice. The two sets of equations
involve disjoint sets of edge lengths. The combined constraint map
therefore has image of index $\operatorname{loop}(\sigma)$, giving
\eqref{eq:matrix-loop-index} by a block triangular determinant calculation in a basis adapted to its kernel.

The loop multiplicity is therefore included in
$|\det A_{\sigma,\varphi}|$. Using the definition of $w(\sigma)$, the contribution for a fixed graph identification is
\[
n^{\mathrm{Aut}}(\sigma)|\det A_{\sigma,\varphi}|.
\]
We compare these terms first and group the compatible identifications afterwards, obtaining the factor $b_\sigma(W)$.

\paragraph{The local comparison.}
Let $\eta$ be a codimension-one cone in $W_\Gamma(\mathbb R^2)$, and consider the adjacent maximal cones. Each term is indexed by a cone $\sigma_i$ and a graph identification $\varphi_i$. We choose common coordinates along $\eta$ and a transverse parameter $l_i$ that vanishes on $\eta$ and is positive in $\sigma_i$. It is usually the length of a new edge; at a well-spacedness wall it may be a difference of lengths.

After column operations and Laplace expansion, we arrange the comparison in terms of matrices $A_i$ with common columns except for one column $c_i$. We write the contribution as
\[
w_i|\det A_i|,
\]
where $w_i$ is the remaining nonnegative coefficient after all determinant factors and lattice indices have been accounted for. In particular, before further reductions this coefficient is $n^{\mathrm{Aut}}(\sigma_i)$. The row and column orders are chosen compatibly with the orientations of the original local maps.

When the comparison has this form, we show that $\sum_i w_i c_i$ is zero after adding multiples of the common columns. Multilinearity then gives
\[
\sum_i w_i\det A_i
=\det\!\left(\text{common columns}\,\middle|\,
\sum_i w_i c_i\right)=0.
\]
To determine the sides of the wall, we use the original local maps. Let $J_i$ be their matrices in common target coordinates and the source coordinates chosen above. For a nearby displacement $W$,
Cramer's rule gives
\[
l_i=\frac{\det J_W}{\det J_i},
\]
where $J_W$ replaces the transverse column by $W$ and is independent of $i$. Its numerator changes sign across the wall. Keeping the orientation signs through the determinant reductions therefore turns the signed identity into equality of the weighted contributions on the two sides.

When the target changes between types~(I) and~(II), we use total cycle length together with the signed length of the contracting edge as local target coordinates. We compare the compatible graph identifications using the factors $b_\sigma(W)$ described above.

\begin{figure}[htbp]
\centering
     \resizebox{\textwidth}{!}{\input{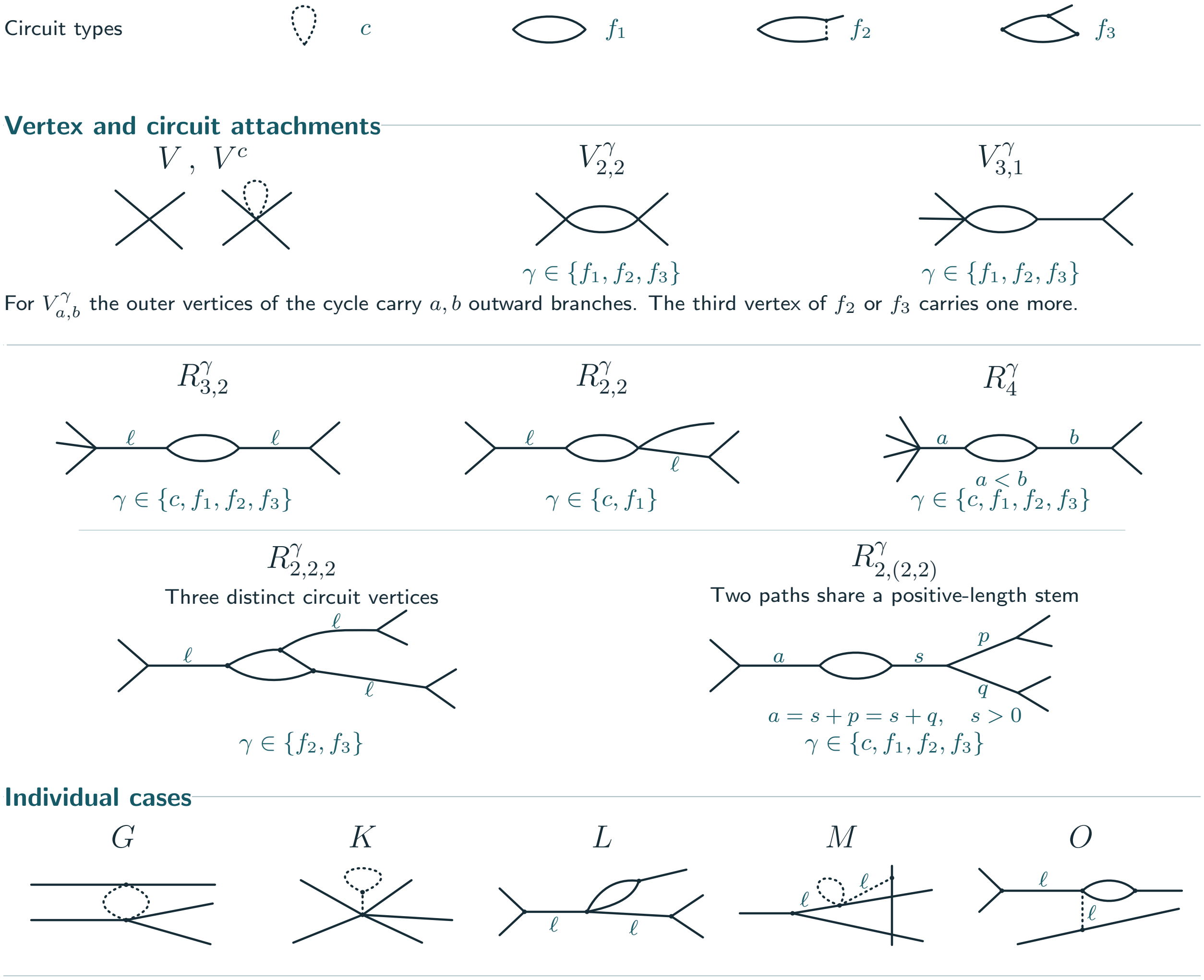}}
\caption{Local configurations considered in the codimension-one
comparisons in $W_\Gamma(\mathbb R^2)$. Each drawing represents the circuit types $\gamma$ listed beneath it. The symbol $c$ denotes a contracted self-loop, and $f_1,f_2,f_3$ denote the three flat circuits shown at the top. Dotted edges have slope zero and may have positive length in the source.
The $V$-families record how the branches attach to the circuit. In $V_{a,b}^{\gamma}$, the two indicated circuit vertices carry $a$ and $b$ exterior branches, respectively. For $f_2$ and $f_3$, the third circuit vertex carries one further branch.
The $R$-families record the vertices at which the minimum distance
in the well-spacedness condition is attained. Distances are measured
from the circuit in the source, and each subscript entry counts the
outward half-edges at one such vertex.
In $R_{2,2,2}^{\gamma}$ their paths
start at three distinct circuit vertices. In $R_{2,(2,2)}^{\gamma}$
the parentheses group the two paths that share a stem of length
$s>0$, so the three distances are $a=s+p=s+q$. The bottom row shows
the individual cases $G,K,L,M,$ and $O$.
}
\label{fig:codim1cases}
\end{figure}

The local configurations considered below are shown in Figure~\ref{fig:codim1cases}. Since the target cycle length stays positive, only source curves with a circuit occur. 

To prove Theorem \ref{thm-invariance}, we need to show the invariance around every cone of codimension one in $W_\Gamma(\mathbb R^2)$ for which at least one top-dimensional neighbour appears with a non-zero contribution. We thus need to classify all these codimension one cones. We start by classifying all top-dimensional cones in $W_\Gamma(\mathbb R^2)$ which allow a non-zero contribution to the count $T_{\Gamma,2}^{\trop}$.

\begin{proposition}\label{prop-codim0cases}
    The top-dimensional cones in $W_\Gamma(\mathbb R^2)$ which contribute with a non-zero multiplicity to the count of $T_{\Gamma,2}^{\trop}$ correspond to:
    \begin{enumerate}
        \item[(I)] $3$-valent combinatorial types for which the image of the cycle spans $\mathbb{R}^2$.
        \item[(II)] Types with a flat cycle as in Figure \ref{fig-casesforflatcycle} which then satisfy a well-spacedness condition for which there are 6 possibilities (see Figure \ref{fig:wellspacedflatcycles}):
\begin{enumerate}
    \item[(1)] The flat cycle is adjacent to a vertex whose adjacent edge directions span $\mathbb{R}^2$. Such a vertex needs to be $4$-valent.
    \item[(2)] The cycle is adjacent to two flat $3$-valent vertices which again end at $3$-valent vertices and its two neighboring edges satisfy a well-spacedness relation.
\item[(3)] The cycle is adjacent to two flat $3$-valent vertices of which the shorter ends at a $4$-valent vertex whose other edges are not parallel to the cycle line.
    \item[(4)] The cycle is adjacent to a flat $3$-valent vertex, whose other two adjacent edges end at $3$-valent vertices and satisfy a well-spaced relation. 
    \item[(5)] The cycle is adjacent to a flat $3$-valent vertex such that the shorter of the two other adjacent edges ends at a $4$-valent vertex.
    \item [(6)] The cycle is adjacent to a $3$-valent vertex with a contracted edge, which satisfies a well-spaced relation.
\end{enumerate}
\item[(III)] Types for which the cycle is contracted. Here we can have:
\begin{enumerate}
    \item[(1)] A contracted loop not adjacent to any other contracted edge, either adjacent to a $5$-valent vertex whose adjacent edge directions span $\mathbb{R}^2$, or adjacent to a $4$-valent vertex which then satisfies a well-spacedness condition analogous to the above.
    \item[(2)] A contracted loop adjacent to another contracted edge. This edge can then be adjacent to a $5$-valent vertex such that none of the $4$ non-contracted edges are of parallel direction, or it can be adjacent to a $4$-valent vertex with $3$ parallel edges of which two need to have the same length.
    \item[(3)] A cycle consisting of two contracted edges, which either connect two $4$-valent vertices, or are adjacent to one other contracted edge whose length is governed by a well-spaced relation.
\end{enumerate}
    \end{enumerate}
\end{proposition}

\begin{proof}
    The classification can be organized in terms of the cycle:
it is possible that the cycle spans the plane. Then, for dimension reasons, all vertices in a top-dimensional type are $3$-valent.

It is also possible that the cycle is mapped to a line. 

First we claim that a flat cycle cannot consist of more than three edges.
Assume there were four or more edges in a flat cycle, then there are also four or more vertices which are all mapped to the same image line. The position of the two exterior vertices can be imposed by well-spacedness or a bridge length condition. There remain at least two vertices, and their positions cannot be fixed by our conditions.

Thus, a flat cycle can either consist of two parallel edges, or two parallel edges and a contracted edge, or three non-contracted edges that are mapped to the same line (see Figure \ref{fig-casesforflatcycle}).

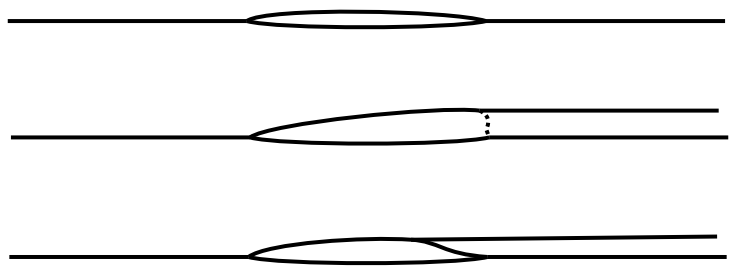
\begin{figure}
    \centering

\tikzset{every picture/.style={line width=0.75pt}} %set default line width to 0.75pt        

\begin{tikzpicture}[x=0.75pt,y=0.75pt,yscale=-1,xscale=1]
%uncomment if require: \path (0,784); %set diagram left start at 0, and has height of 784

%Straight Lines [id:da4738970101654405] 
\draw    (90,80) -- (150,80) ;
%Straight Lines [id:da08378544060324034] 
\draw    (210,80) -- (270,80) ;
%Straight Lines [id:da9877460567679397] 
\draw    (190.4,105.67) -- (267.2,104.87) ;
%Straight Lines [id:da010818190088419666] 
\draw    (207.6,73.27) -- (267.6,73.27) ;
%Curve Lines [id:da11846870938344256] 
\draw    (150,80) .. controls (154.8,76.47) and (196.4,72.07) .. (207.6,73.27) ;
%Curve Lines [id:da10534634022455991] 
\draw    (150,80) .. controls (157.6,82.07) and (201.2,82.07) .. (210,80) ;
%Straight Lines [id:da05965213378331624] 
\draw    (89.6,110) -- (149.6,110) ;
%Straight Lines [id:da9371051888468706] 
\draw    (209.6,110) -- (269.6,110) ;
%Curve Lines [id:da24185497616897067] 
\draw    (149.6,110) .. controls (154.4,106.47) and (178.8,104.87) .. (190.4,105.67) ;
%Curve Lines [id:da7348942451935291] 
\draw    (149.6,110) .. controls (157.2,112.07) and (200.8,112.07) .. (209.6,110) ;
%Straight Lines [id:da8970546313677391] 
\draw    (89.2,50.8) -- (149.2,50.8) ;
%Straight Lines [id:da9376171501306034] 
\draw    (209.2,50.8) -- (269.2,50.8) ;
%Curve Lines [id:da636661688567764] 
\draw    (149.2,50.8) .. controls (154,47.27) and (200,48.07) .. (209.2,50.8) ;
%Curve Lines [id:da9810109296721037] 
\draw    (149.2,50.8) .. controls (156.8,52.87) and (200.4,52.87) .. (209.2,50.8) ;
%Straight Lines [id:da5671980600631948] 
\draw  [dash pattern={on 0.75pt off 0.75pt}]  (207.6,73.27) .. controls (209.73,74.28) and (210.29,75.85) .. (209.28,77.98) -- (210,80) -- (210,80) ;
%Curve Lines [id:da6925702552147011] 
\draw    (190.4,105.67) .. controls (197.6,106.07) and (198,109.2) .. (209.6,110) ;

\end{tikzpicture}

    \caption{Cases for a flat cycle.}
    \label{fig-casesforflatcycle}
\end{figure}

In any case, without any well-spaced condition,  a type with a flat cycle would be of too high dimension, more precisely, the dimension is one higher than expected. To get the dimension down by one, we have the 6 options listed in the statement (see Figure \ref{fig:wellspacedflatcycles}).
Notice that it is not possible to iterate the procedure taking us from case (2) to (4) (resp.\ (3) to (5)) further, as this would lead again to too many vertices whose image is contained in the same line and whose position we cannot fix by our choice of conditions. Neither can we impose a $4$-valent vertex instead of the well-spacedness relation for case (6), as this does not happen through generic point conditions.

\begin{figure}
    \centering

\tikzset{every picture/.style={line width=0.75pt}} %set default line width to 0.75pt        

\begin{tikzpicture}[x=0.75pt,y=0.75pt,yscale=-1,xscale=1]
%uncomment if require: \path (0,784); %set diagram left start at 0, and has height of 784

%Straight Lines [id:da8970546313677391] 
\draw    (138,38.07) -- (149.2,50.8) ;
%Straight Lines [id:da9376171501306034] 
\draw    (209.2,50.8) -- (269.2,50.8) ;
%Curve Lines [id:da636661688567764] 
\draw    (149.2,50.8) .. controls (154,47.27) and (200,48.07) .. (209.2,50.8) ;
%Curve Lines [id:da9810109296721037] 
\draw    (149.2,50.8) .. controls (156.8,52.87) and (200.4,52.87) .. (209.2,50.8) ;
%Straight Lines [id:da2818373950583464] 
\draw    (90.4,80.4) -- (150.4,80.4) ;
%Straight Lines [id:da7930297820961684] 
\draw    (210.4,80.4) -- (270.4,80.4) ;
%Curve Lines [id:da49397642121084884] 
\draw    (150.4,80.4) .. controls (155.2,76.87) and (201.2,77.67) .. (210.4,80.4) ;
%Curve Lines [id:da7170969002723122] 
\draw    (150.4,80.4) .. controls (158,82.47) and (201.6,82.47) .. (210.4,80.4) ;
%Straight Lines [id:da8263703921353488] 
\draw    (128.8,110.47) -- (150.4,110.4) ;
%Straight Lines [id:da9532567329511318] 
\draw    (210.4,110.4) -- (270.4,110.4) ;
%Curve Lines [id:da40294959442919664] 
\draw    (150.4,110.4) .. controls (155.2,106.87) and (201.2,107.67) .. (210.4,110.4) ;
%Curve Lines [id:da46859746268813884] 
\draw    (150.4,110.4) .. controls (158,112.47) and (201.6,112.47) .. (210.4,110.4) ;
%Straight Lines [id:da9245611051786703] 
\draw    (226,139.27) -- (261.6,138.87) ;
%Curve Lines [id:da8329601090901866] 
\draw    (210,140.07) .. controls (214.8,136.53) and (216.8,136.53) .. (226,139.27) ;
%Curve Lines [id:da47087477029831515] 
\draw    (210,140.07) .. controls (217.6,142.13) and (217.2,141.33) .. (226,139.27) ;
%Straight Lines [id:da030678497808457994] 
\draw    (149.2,50.8) -- (136,59.67) ;
%Straight Lines [id:da9306881532878912] 
\draw    (79.2,67.67) -- (90.4,80.4) ;
%Straight Lines [id:da27936013756267775] 
\draw    (90.4,80.4) -- (77.2,89.27) ;
%Straight Lines [id:da20153663737648086] 
\draw    (283.6,71.53) -- (270.4,80.4) ;
%Straight Lines [id:da7186612629444228] 
\draw    (270.4,80.4) -- (281.6,93.13) ;
%Straight Lines [id:da3297658358258624] 
\draw    (283.6,101.53) -- (270.4,110.4) ;
%Straight Lines [id:da5024491331267312] 
\draw    (270.4,110.4) -- (281.6,123.13) ;
%Straight Lines [id:da7991735958757523] 
\draw    (117.6,97.73) -- (128.8,110.47) ;
%Straight Lines [id:da4441383463698203] 
\draw    (114,103.67) -- (128.8,110.47) ;
%Straight Lines [id:da2575109605735998] 
\draw    (117.6,118.07) -- (128.8,110.47) ;
%Curve Lines [id:da9271087244214272] 
\draw    (193.2,143.27) .. controls (202.4,140.07) and (204,139.33) .. (210,140.07) ;
%Straight Lines [id:da3736990121376622] 
\draw    (193.2,143.27) -- (266.4,142.87) ;
%Straight Lines [id:da8213724573107394] 
\draw    (266.4,142.87) -- (277.6,155.6) ;
%Straight Lines [id:da10285097509421803] 
\draw    (279.6,134) -- (266.4,142.87) ;
%Straight Lines [id:da8473868959435866] 
\draw    (120,143.67) -- (193.2,143.27) ;
%Straight Lines [id:da710330524108733] 
\draw    (108.8,130.93) -- (120,143.67) ;
%Straight Lines [id:da49514847732856326] 
\draw    (120,143.67) -- (106.8,152.53) ;
%Straight Lines [id:da8057825471908571] 
\draw    (225.2,176.47) -- (260.8,176.07) ;
%Curve Lines [id:da8635105619196535] 
\draw    (209.2,177.27) .. controls (214,173.73) and (216,173.73) .. (225.2,176.47) ;
%Curve Lines [id:da11826097892189358] 
\draw    (209.2,177.27) .. controls (216.8,179.33) and (216.4,178.53) .. (225.2,176.47) ;
%Curve Lines [id:da7348302274532006] 
\draw    (192.4,180.47) .. controls (201.6,177.27) and (203.2,176.53) .. (209.2,177.27) ;
%Straight Lines [id:da8768446829175791] 
\draw    (192.4,180.47) -- (265.6,180.07) ;
%Straight Lines [id:da4192194513279538] 
\draw    (265.6,180.07) -- (276.8,192.8) ;
%Straight Lines [id:da9557697244268752] 
\draw    (278.8,171.2) -- (265.6,180.07) ;
%Straight Lines [id:da9666097948835277] 
\draw    (171.2,180.47) -- (192.8,180.4) ;
%Straight Lines [id:da40938939022701104] 
\draw    (160,167.73) -- (171.2,180.47) ;
%Straight Lines [id:da6032187393267069] 
\draw    (156.4,173.67) -- (171.2,180.47) ;
%Straight Lines [id:da30734352921379027] 
\draw    (160,188.07) -- (171.2,180.47) ;
%Straight Lines [id:da7619238569227552] 
\draw    (232.4,223.27) -- (268,222.87) ;
%Curve Lines [id:da749337051379931] 
\draw    (216.4,224.07) .. controls (221.2,220.53) and (223.2,220.53) .. (232.4,223.27) ;
%Curve Lines [id:da9197983450662711] 
\draw    (216.4,224.07) .. controls (224,226.13) and (223.6,225.33) .. (232.4,223.27) ;
%Curve Lines [id:da014634873752862099] 
\draw    (199.6,227.27) .. controls (208.8,224.07) and (210.4,223.33) .. (216.4,224.07) ;
%Straight Lines [id:da3441248568839903] 
\draw    (191,258.67) -- (212.2,231.87) ;
%Straight Lines [id:da32492988338428985] 
\draw    (177.6,227.67) -- (199.6,227.27) ;
%Straight Lines [id:da18062300793921682] 
\draw    (166.4,214.93) -- (177.6,227.67) ;
%Straight Lines [id:da3020196768253579] 
\draw    (177.6,227.67) -- (164.4,236.53) ;
%Straight Lines [id:da018810366832861303] 
\draw  [dash pattern={on 0.84pt off 2.51pt}]  (199.6,227.27) -- (201.6,245.27) ;

\end{tikzpicture}

    \caption{The 6 cases of how to obtain well-spacedness in the presence of a flat cycle in our counting problem. In each picture, the flat cycle can be replaced by one of the other two types from Figure \ref{fig-casesforflatcycle}.}
    \label{fig:wellspacedflatcycles}
\end{figure}
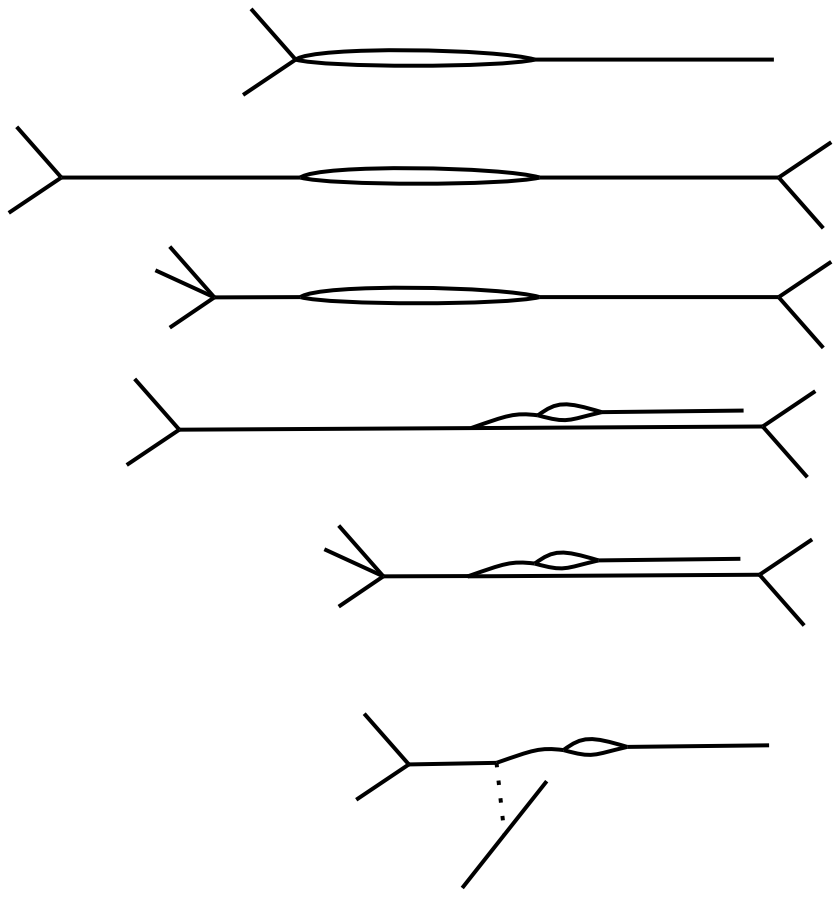

Finally, the cycle can be contracted. Assume first the cycle consists of just one contracted edge and is not adjacent to more contracted edges. For the position of this contracted loop, we have the six analogous options as for flat cycles (see Figure \ref{fig:wellspacedflatcycles}).

The contracted loop could also be adjacent to yet another contracted edge. This edge can then be adjacent to a $5$-valent vertex whose $4$ non-contracted adjacent edges are not mapped to the same line, or to a $4$-valent vertex whose $3$ non-contracted adjacent edges are mapped to the same parallel line. In the latter case, well-spacedness imposes a relation on the length of two of the adjacent edges, resp.\ forces the existence of another $4$-valent vertex adjacent to the shorter edge.

We claim that a contracted loop adjacent to a contracted edge cannot be adjacent to more contracted edges to count nontrivially for our counting problem. Assume, to the contrary, there is a contracted loop, adjacent to a contracted edge, which then is yet again adjacent to two more contracted edges. Well-spacedness can impose at most one condition on the lengths of these two edges, but their lengths is not imposed by our counting problem. Thus there is one degree of freedom left and we cannot have a nonzero multiplicity for such a curve. 

Now we assume that the cycle is formed by two adjacent contracted edges. These two contracted edges can connect two $4$-valent vertices (with two non-contracted adjacent edges each).
The two adjacent contracted edges  can also be adjacent to one more contracted edge whose length is governed by a well-spaced condition. 

If the two contracted cycle edges were adjacent to two more contracted edges, then as above we would gain a degree of freedom to vary lengths without changing the conditions, leading to a nonzero multiplicity.
The cycle can also not be formed by more then two adjacent contracted edges, because we only evaluate two lengths of the skeleton and this would lead to an extra degree of freedom again.

\end{proof}

\begin{proposition}\label{prop: classification-cod-1-strata}
To prove the invariance statement from Theorem \ref{thm-invariance}, it suffices to consider the codimension-one-walls depicted in 
 Figure \ref{fig:codim1cases}.
\end{proposition}
\begin{proof}
    We use the classification of top-dimensional well-spaced combinatorial types that can contribute nontrivially to our counting problem from Proposition \ref{prop-codim0cases}. 
    The cases in Figure \ref{fig:codim1cases} occur as specializations of those.
    %The cases ($V$), ($V_{2,2}^{f_1}$), ($V^c$), ($V_{3,1}^{f_1}$), ($R_{2,2}^c$), ($R_{3,2}^{f_1}$), (G), ($R_{2,2}^{f_1}$), ($V_{2,2}^{f_2}$), and (K) then appear as specializations of those.
    
Assume first that the cycle of a top-dimensional type spans $\mathbb{R}^2$ as in \ref{prop-codim0cases}(I). There are three different options for a neighbouring type of codimension one:
\begin{enumerate}
    \item The cycle still spans the plane. Then there has to be exactly one $4$-valent vertex. This is case ($V$).
    \item The cycle is mapped to a line. Then we had two parallel edges in the cycle before, which must be connected by two more edges that shrink as we go to the boundary of the type. We thus produce two $4$-valent vertices adjacent to the flat cycle, case ($V_{2,2}^{f_1}$), ($V_{2,2}^{f_2}$) or ($V_{2,2}^{f_3}$).
\item The cycle is contracted. Then there was at least one contracted edge in the cycle before, and the cycle was formed by three additional edges which all shrink as we move to the boundary. If there was exactly one contracted edge in the cycle, we are in case ($V^c$). If there were two, we are in case (G). %We cannot have more than three contracted edges in a cycle that gets fully contracted as we move to the boundary in codimension one.
\end{enumerate}

Next, we consider a top-dimensional type with a flat cycle as in Proposition \ref{prop-codim0cases}(II).
We consider the boundaries obtained by shrinking edges.
 We do not shrink the cycle (since we fix a skeleton of maximal type).  If we shrink an edge which is not in the vicinity of the cycle, we obtain case ($V$).

We distinguish the following cases:
\begin{enumerate}
    \item In case (II)(1) above, we can introduce a second $4$-valent vertex directly adjacent to the cycle, as in case ($V_{2,2}^{f_1}$), ($V_{2,2}^{f_2}$) and ($V_{2,2}^{f_3}$). We can also shrink such that the $4$-valent vertex becomes $5$-valent, case ($V_{3,1}^{\gamma}$). 
  If the cycle had three edges, we can also shrink one of the edges (e.g.\ the contracted edge for $f_2$). We then obtain  ($R_{2,2}^{f_1}$) or similar cases, where the well-spacedness is not envoked by an equality of lengths but rather by the existence of higher-valent vertices. For the latter, since we do not have a row for well-spacedness in the augmented evaluation matrix, the argument is even easier, analogous to ($V$), the resolution of a $4$-valent vertex.

    \item In case (II)(2) above, we can either produce a $4$-valent vertex at one of the two edges with the well-spacedness relation, case ($R_{3,2}^{\gamma}$). We can also simultaneously shrink the two edges with the well-spacedness relation, case ($V_{2,2}^{\gamma}$).

 If the cycle contains a contracted edge, we can also shrink the contracted edge, leading to case ($R_{2,2}^{f_1}$), or the two parallel edges, case ($R_{2,2}^c$). If the cycle consists of three non-contracted edges, shrinking one of them also takes us to case ($R_{2,2}^{f_1}$), ($R^{\gamma}_{2,2,2}$ ) or ($L$). 
 % {\color{blue} THE NEW CASE (L) (which is very harmless)}.

\item In case (II)(3) above, we can either produce a $5$-valent vertex from the $4$-valent vertex, case (K). We can also get to ($R_{3,2}^{\gamma}$) or ($V_{3,1}^{\gamma}$).

     We can also get cases similar to ($R_{2,2}^{f_1}$) as in case (II)(1) which can be treated the same.
 \item In case (II)(4) above, shrinking the edge adjacent to the cycle takes us to (L), shrinking the two edges with the well-spaced relation to (K).
 Producing a $4$-valent vertex at the end of one of the two edges satisfying the well-spaced relation is  like case ($R_{3,2}^{f_1}$). We can also get to $(R^{\gamma}_{2,(2,2)})$.

 \item In case (II)(5) above, we can either produce a $5$-valent vertex, case (K). We also get cases analogous  to ($R_{3,2}^{\gamma}$) or (L).

\item In case (II)(6) above, we can either get to (K) or (O).

\end{enumerate}

Finally, we consider codimension one neighbours of a top-dimensional type with a contracted cycle, as in Proposition \ref{prop-codim0cases}(III). Assume first the cycle consists of just one contracted edge and is not adjacent to more contracted edges, case (III)(1). For the position of this contracted loop, we have the six analogous options as for flat cycles (see Figure \ref{fig:wellspacedflatcycles}).
For (1), we can get to ($V^c$) or ($V^c$, two opposite pairs).
For (2), we can get to case ($V^c$), ($V^c$, two opposite pairs) or to ($R_{3,2}^{c}$). 
For (3) we can get to ($R_{3,2}^{c}$) or ($V^c$).
For (4), we can get to ($R_{3,2}^c$), $(R^c_{2,(2,2)})$ or (K).
For (5), we can get to  ($R_{3,2}^c$) or (K).
For (6), we can go to  case (M) or (K).

\begin{comment}

This contracted loop can sit at a $4$-valent vertex, with two non-contracted adjacent edges. Either the shorter of these edges ends at a $4$-valent vertex, or both end at $3$-valent vertices satisfying a well-spacedness relation. The possibilities for codimension one neighbours are analogous to cases 2. and 3. for flat cycles.

. All other vertices must be $3$-valent. To get to codimension one, we either produce a $4$-valent vertex somewhere else (case (A)), involving one of the edges with a relation {\color{blue} (case (F')) that looks like case (F), only with a contracted loop in the middle rather than a flat cycle. The computation works the same.} or we shrink edges involved in the relation simultaneously, taking us to case (C), (H) or (E).

The contracted loop can also sit at a $5$-valent vertex, with $3$ adjacent non-contracted edges. Shrinking one of the neighboring edges, we obtain case (C) or (H). Shrinking another edge is case (A).
\end{comment}

The contracted loop could also be adjacent to yet another contracted edge. This edge can then be adjacent to a $5$-valent vertex whose $4$ non-contracted adjacent edges are not mapped to the same line, or to a $4$-valent vertex whose $3$ non-contracted adjacent edges are mapped to the same parallel line, case (III)(2).

In the first case, shrinking the contracted non-loop edge takes us to case ($V^c$). Shrinking one of the neighboring edges takes us to case (K). In the second case, shrinking the contracted non-loop edge takes us to case ($R_{2,2}^c$). Simultaneously shrinking the edges with the well-spaced relation (resp.\ the smaller edge) takes us to case (K).

Now we assume that the cycle is formed by two adjacent contracted edges, case (III)(3). Assume these two contracted edges connect two $4$-valent vertices (with two non-contracted adjacent edges each).
Shrinking one of these adjacent edges takes us to case (G).
Shrinking one of the two contracted edges takes us to case ($V^c$, two opposite pairs).
Shrinking any other edge is case ($V$).

Assume the two adjacent contracted edges  are adjacent to one more contracted edge whose length is governed by a well-spaced condition. Shrinking this edge and the related edge simultaneously takes us to case (G) again.
Shrinking one of the cycle edges takes us to case (M).

\end{proof}

% \begin{figure}[htbp]
% \centering
% \inputTikZ{\textwidth}{Figures/codim1cases}
% \caption{Local configurations considered in the codimension-one
% comparisons in $W_\Gamma(\mathbb R^2)$. \erin{OLD}}
% \label{fig:codim1casesold}
% \end{figure}

We now carry out these comparisons in the cases below.

\subsection{Case $(V)$: $4$-valent vertex} \label{sec:case-A}
The cycle can either contain 2 ends of the 4-valent vertex or the it can occur behind one of the ends. Both of these cases have the following subcases corresponding to the location of the two marked points $1$ and $2$ remembered by the forgotful map:
\begin{enumerate}
    \item Both marked points behind a single edge not corresponding to the cycle.
    \item Each marked point behind a different edge, both of which do not correspond to the cycle.
    \item One marked point lies on an edge corresponding to the cycle and the other on an edge not corresponding to the cycle. 
    \item Both marked points on edge(s) corresponding to the cycle. 
\end{enumerate}

\begin{figure}
    \centering

\tikzset{every picture/.style={line width=0.75pt}} %set default line width to 0.75pt        

\tikzset{every picture/.style={line width=0.75pt}} %set default line width to 0.75pt        

\begin{tikzpicture}[x=0.75pt,y=0.75pt,yscale=-1,xscale=1]
%uncomment if require: \path (0,784); %set diagram left start at 0, and has height of 784

%Straight Lines [id:da5949789215730739] 
\draw    (120,90) -- (160,90) ;
%Straight Lines [id:da5412756629112906] 
\draw    (160,130) -- (160,90) ;
%Straight Lines [id:da45998423072787586] 
\draw    (160,90) -- (180,50) ;
%Straight Lines [id:da4166085474954848] 
\draw    (160,90) -- (200,70) ;
%Straight Lines [id:da952583573045668] 
\draw    (280,90) -- (320,90) ;
%Straight Lines [id:da07009317730670084] 
\draw    (320,130) -- (320,90) ;
%Straight Lines [id:da04503642277041653] 
\draw    (330,80) -- (350,40) ;
%Straight Lines [id:da9157848638278057] 
\draw    (330,80) -- (370,60) ;
%Straight Lines [id:da8146080620541128] 
\draw    (370,80) -- (410,80) ;
%Straight Lines [id:da010423271488876229] 
\draw    (420,130) -- (420,90) ;
%Straight Lines [id:da46021101879791804] 
\draw    (410,80) -- (430,40) ;
%Straight Lines [id:da7159026935184857] 
\draw    (420,90) -- (460,70) ;
%Straight Lines [id:da1599054721715023] 
\draw    (480,80) -- (520,80) ;
%Straight Lines [id:da23257728048866833] 
\draw    (530,130) -- (530,90) ;
%Straight Lines [id:da7742556382144595] 
\draw    (530,90) -- (550,50) ;
%Straight Lines [id:da4036698654533395] 
\draw    (520,80) -- (560,60) ;
%Straight Lines [id:da6455067011136418] 
\draw    (320,90) -- (330,80) ;
%Straight Lines [id:da7534779056525363] 
\draw    (420,90) -- (410,80) ;
%Straight Lines [id:da6163193177545623] 
\draw    (530,90) -- (520,80) ;
%Straight Lines [id:da4066780456301651] 
\draw    (140,80) -- (112,80) ;
\draw [shift={(110,80)}, rotate = 360] [color={rgb, 255:red, 0; green, 0; blue, 0 }  ][line width=0.75]    (10.93,-3.29) .. controls (6.95,-1.4) and (3.31,-0.3) .. (0,0) .. controls (3.31,0.3) and (6.95,1.4) .. (10.93,3.29)   ;
%Straight Lines [id:da5575033111566672] 
\draw    (160,70) -- (169.11,51.79) ;
\draw [shift={(170,50)}, rotate = 116.57] [color={rgb, 255:red, 0; green, 0; blue, 0 }  ][line width=0.75]    (10.93,-3.29) .. controls (6.95,-1.4) and (3.31,-0.3) .. (0,0) .. controls (3.31,0.3) and (6.95,1.4) .. (10.93,3.29)   ;
%Straight Lines [id:da1539596300287578] 
\draw    (180,90) -- (198.21,80.89) ;
\draw [shift={(200,80)}, rotate = 153.43] [color={rgb, 255:red, 0; green, 0; blue, 0 }  ][line width=0.75]    (10.93,-3.29) .. controls (6.95,-1.4) and (3.31,-0.3) .. (0,0) .. controls (3.31,0.3) and (6.95,1.4) .. (10.93,3.29)   ;
%Straight Lines [id:da037657776437135415] 
\draw    (170,100) -- (170,128) ;
\draw [shift={(170,130)}, rotate = 270] [color={rgb, 255:red, 0; green, 0; blue, 0 }  ][line width=0.75]    (10.93,-3.29) .. controls (6.95,-1.4) and (3.31,-0.3) .. (0,0) .. controls (3.31,0.3) and (6.95,1.4) .. (10.93,3.29)   ;

% Text Node
\draw (151,141) node [anchor=north west][inner sep=0.75pt]   [align=left] {$\displaystyle V $};
% Text Node
\draw (318,142) node [anchor=north west][inner sep=0.75pt]   [align=left] {$\displaystyle \alpha _{1}$};
% Text Node
\draw (411,142) node [anchor=north west][inner sep=0.75pt]   [align=left] {$\displaystyle \alpha _{2}$};
% Text Node
\draw (521,142) node [anchor=north west][inner sep=0.75pt]   [align=left] {$\displaystyle \alpha _{3}$};
% Text Node
\draw (111,61) node [anchor=north west][inner sep=0.75pt]   [align=left] {$\displaystyle v_{1}$};
% Text Node
\draw (142,41) node [anchor=north west][inner sep=0.75pt]   [align=left] {$\displaystyle v_{2}$};
% Text Node
\draw (191,91) node [anchor=north west][inner sep=0.75pt]   [align=left] {$\displaystyle v_{3}$};
% Text Node
\draw (181,121) node [anchor=north west][inner sep=0.75pt]   [align=left] {$\displaystyle v_{4}$};

\end{tikzpicture}

    \caption{The three resolutions of a $4$-valent vertex.}
    \label{fig:4valent}
\end{figure}
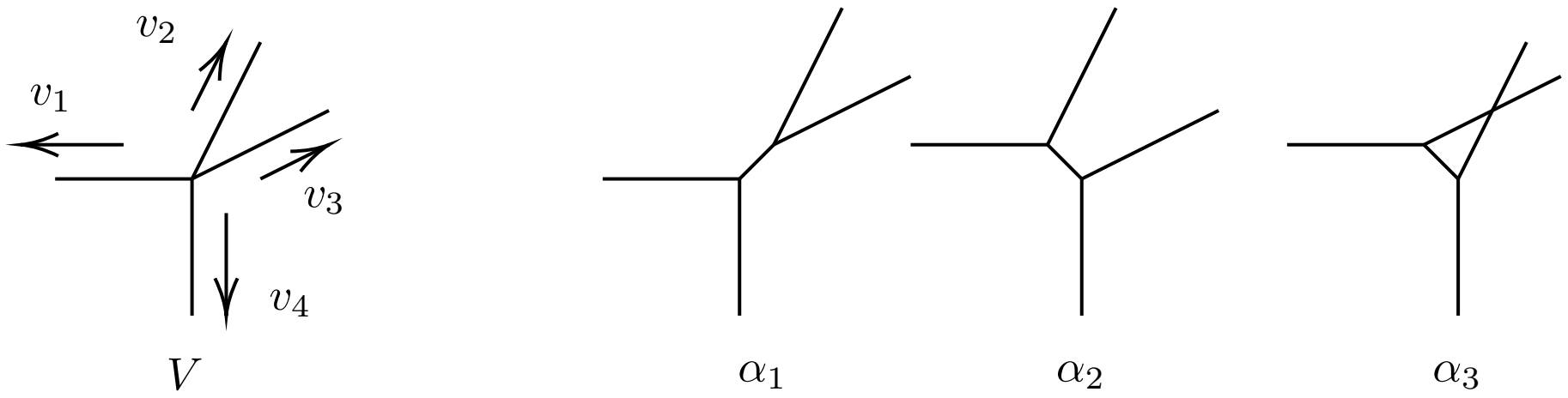

 Let $e_i$ with $i\in\{1,2,3,4\}$ be the edges of the $4-$valent vertex each with length $l_i$. We pick the vertex adjacent to $e_1$ and the new edge to be the root vertex. 

First, we look at the case of the cycle containing two ends of the $4-$valent vertex, without loss of generality let it be $e_1$ and $e_2$, with one of marked points $1$ and $2$ behind each of $e_3$ and $e_4$. We use the matrix representation of $\tau_{\Gamma,2}^{\trop}$. We list the column for each type $\alpha_i$ with vertical lines to demonstrate that they are the three possible options for the rightmost column of the matrix representation of $\tau_{\Gamma,2}^{\trop}$. 
\begin{center}
\resizebox{\textwidth}{!}{%
\begin{tabular}{ c|cccccc|c|c|c } 
  & root vertex & $l_1$ &$l_2$ & $l_3$&$l_4$ &other edges&$l_{\alpha_1}$&$l_{\alpha_2}$&$l_{\alpha_3}$\\ 
 \hline
 marked points behind $e_1$ & $E_2$ & $v_1$ & 0& 0&$-v_4$ &*&0&$0$&$0$\\ 
 marked points behind $e_2$ & $E_2$ & 0 & $v_2$& 0&$-v_4$ &*&$v_2+v_3$&$0$&$-(v_1+v_3)$\\ 
marked points behind $e_3$ & $E_2$ & 0 & 0& $v_3$&0 &*&$v_2+v_3$&$v_3+v_4$&0\\ 
 marked points behind $e_4$ & $E_2$ & 0 & 0&0 &$v_4$&* &0&$v_3+v_4$&$-(v_1+v_3)$\\ 
 cycle length & 0 & 1 & 1&0 &0 &*&0&0&0\\ 
 bridge length/2nd cycle length & 0 & 0 &0 &0 &0 &0&1&1&1\\ 
 cycle equations & 0 & $v_1$ &$-v_2$ &0 &0 &*&$-(v_2+v_3)$&0&$v_1+v_3$\\ 

\end{tabular}}
\end{center}

In this case, $\alpha_1$ and $\alpha_3$ map to a tropical curve of type (I), while $\alpha_2$ maps to type (II) (see Figure \ref{fig:M12}). Type (I) has an automorphism factor of $2$, so the multiplicities of type $\alpha_1$ and $\alpha_3$ must be counted with a factor of $\frac{1}{2}$. In all three cases, since the two marked points lie behind different edges, after applying the forgetful morphism and stabilization, the only edge contributing to the bridge length (or 2nd cycle length) is $e_{\alpha_i}$. Therefore, all three $l_{\alpha_i}$ columns can be removed from their respective matrices with the bridge length/2nd cycle length row without changing the determinant. Thus, all three determinants are equal. Counting with the automorphism factors:\[ \frac{1}{2} |\det(A_{\alpha_1})|+\frac{1}{2} |\det(A_{\alpha_3})|=|\det(A_{\alpha_2})|\]
where $A_{\alpha_i}$ is the matrix corresponding to each type. Since resolving the $4$-valent vertex corresponds to a path in $\mathcal{M}_{1,2}^{\trop}$ that goes from type (I) to type (II), with $\alpha_1$ and $\alpha_3$ mapping to type (I) and $\alpha_2$ to type (II), the invariance for this case follows. 

Next, we again look at the case of the cycle containing two ends of the $4-$valent vertex, $e_1$ and $e_2$, and both of the marked points $1$ and $2$ behind $e_4$. Then, all three resolutions of the $4$-valent vertex map to type (II) in $\mathcal{M}_{1,2}^{\trop}$. 

We have the following matrix representation of $\tau_{\Gamma,2}^{\trop}$:
\begin{center}
\resizebox{\textwidth}{!}{%
\begin{tabular}{ c|cccccc|c|c|c } 
  & root vertex & $l_1$ &$l_2$ & $l_3$&$l_4$ &other edges&$l_{\alpha_1}$&$l_{\alpha_2}$&$l_{\alpha_3}$\\ 
 \hline
 marked points behind $e_1$ & $E_2$ & $v_1$ & 0& 0&0 &*&0&0&0\\ 
 marked points behind $e_2$ & $E_2$ & 0 & $v_2$& 0&0 &*&$v_2+v_3$&0&$-(v_1+v_3)$\\ 
marked points behind $e_3$ & $E_2$ & 0 & 0& $v_3$&0 &*&$v_2+v_3$&$-(v_1+v_2)$&0\\ 
 marked points behind $e_4$ & $E_2$ & 0 & 0&0 &$v_4$&* &0&$v_3+v_4$&$-(v_1+v_3)$\\ 
 cycle length & 0 & 1 & 1&0 &0 &*&1&0&1\\ 
 bridge length & 0 & 0 &0 &0 &1 &*&0&1&0\\ 
 cycle equations & 0 & $v_1$ &$-v_2$ &0 &0 &*&$-(v_2+v_3)$&0&$v_1+v_3$\\ 
\end{tabular}}
\end{center}
We take the sum of the three columns $l_{\alpha_i}$ and use the resulting column as the rightmost column of our matrix representation to compute the sum of determinants of the three types due to the linearity of determinants.
\begin{center}
\begin{tabular}{ c|cccccc|c } 
  & root vertex & $l_1$ &$l_2$ & $l_3$&$l_4$ &other edges&$l_{\alpha_1}+l_{\alpha_2}+l_{\alpha_3}$\\ 
 \hline
 marked points behind $e_1$ & $E_2$ & $v_1$ & 0& 0&0 &*&0\\ 
 marked points behind $e_2$ & $E_2$ & 0 & $v_2$& 0&0 &*&$v_2-v_1$\\ 
marked points behind $e_3$ & $E_2$ & 0 & 0& $v_3$&0 &*&$v_3-v_1$\\ 
 marked points behind $e_4$ & $E_2$ & 0 & 0&0 &$v_4$&* &$-v_1+v_4$\\ 
 cycle length & 0 & 1 & 1&0 &0 &*&2\\ 
 bridge length & 0 & 0 &0 &0 &1 &*&1\\ 
 cycle equations & 0 & $v_1$ &$-v_2$ &0 &0 &*&$-v_2+v_1$\\ 

\end{tabular}
\end{center}
We subtract columns $l_1$, $l_2$ $l_3$ and $l_4$ from the column $l_{\alpha_1}+l_{\alpha_2}+l_{\alpha_3}$ and then add $v_1$ times the root vertex columns to the column $l_{\alpha_1}+l_{\alpha_2}+l_{\alpha_3}$. The rightmost column becomes an all zero column thus the sum of the three determinants equals zero. 
Since the map $\tau_{\Gamma,2}^{\trop}$ is locally linear, given a fixed image $\mathcal{P}$ in $(\mathbb{R}^2)^n\times \mathcal{M}_{1,2}^{\trop}$, for each of the types $\alpha_i$ there is either one or none preimage under $\tau_{\Gamma,2}^{\trop}$ in the corresponding polyhedron. Whether there is a preimage or not depends on whether the length coordinates that we obtain from $A_{\alpha_i}^{-1}\cdot \mathcal{P}$ are positive.
Since $\mathcal{P}$ is close to a point configuration for which a tropical stable map with the $4$-valent vertex is a preimage, by continuity, the lengths of all edges except the newly created one resolving the $4$-valent vertex have to be positive. Thus, the question which resolutions arise in the preimage of $\mathcal{P}$ is equivalent to the question for which of the three matrices $A_{\alpha_i}$ the coordinate corresponding to $l_{\alpha_i}$ is positive in $A_{\alpha_i}^{-1}\cdot \mathcal{P}$. By Cramer's rule, the latter equals $\det(A_{\mathcal{P}})/\det(A_{\alpha_i})$, where $A_{\mathcal{P}}$ is the matrix with the $l_{\alpha_i}$-column replaced by $\mathcal{P}$. Since $A_{\mathcal{P}}$ does not depend on the resolution, the question whether there is a preimage for a given $\mathcal{P}$ only depends on the sign of the determinant of $A_{\alpha_i}$. Accordingly, the fact that the three determinants sum up to zero yields the requested invariance.

The same technique of producing the $l_{\alpha_1}+l_{\alpha_2}+l_{\alpha_3}$ column and then using the same column operations can be used to show that the sum of the three determinants equals zero for the rest of the $4-$valent vertex cases: if $1$ is behind $v_1$ and $2$ behind $v_2$, or if $1$ and $2$ are behind $v_1$, all three resolutions map to type (I), and the invariance equality above has to be multiplied with a global factor of $\frac{1}{2}$ for the automorphism.

\subsection{Cases $V_{2,2}^{f_i}$ for $i=1,2,3$}\label{sec:case-B}

\begin{figure}[htbp]
    \centering
     \resizebox{.8\textwidth}{!}{\tikzset{every picture/.style={line width=0.75pt}} %set default line width to 0.75pt        

\begin{tikzpicture}[x=0.75pt,y=0.75pt,yscale=-1,xscale=1]
%uncomment if require: \path (0,300); %set diagram left start at 0, and has height of 300

%Straight Lines [id:da5919665487441524] 
\draw    (250.9,42.07) -- (232.65,20.57) ;
%Straight Lines [id:da5942323558222495] 
\draw    (250.9,42.07) -- (232.15,61.57) ;
%Straight Lines [id:da12744217784801393] 
\draw    (303.4,42.07) -- (322.9,62.07) ;
%Straight Lines [id:da7619470916481468] 
\draw    (303.4,42.07) -- (320.9,20.07) ;
%Straight Lines [id:da8747400118479663] 
\draw    (266.9,43.07) -- (290.4,43.07) ;
%Straight Lines [id:da9802249814095554] 
\draw    (267.9,41.07) -- (289.4,41.07) ;
%Straight Lines [id:da5504039663552655] 
\draw    (252.03,140.67) -- (233.78,119.17) ;
%Straight Lines [id:da07261785035903001] 
\draw    (252.03,140.67) -- (233.28,160.17) ;
%Straight Lines [id:da41988997076546664] 
\draw    (304.53,140.27) -- (324.03,160.27) ;
%Straight Lines [id:da6220963516547483] 
\draw    (304.53,140.27) -- (322.03,118.27) ;
%Straight Lines [id:da9416851164807317] 
\draw    (252.03,140.67) -- (279.53,140.67) ;
%Straight Lines [id:da9968425577394976] 
\draw    (250.03,138.67) -- (279.28,138.67) ;
%Straight Lines [id:da020332533780726858] 
\draw    (279.53,139.67) -- (304.53,140.27) ;
%Straight Lines [id:da668477036664663] 
\draw    (279.28,138.67) -- (279.53,140.67) ;
%Straight Lines [id:da3975599542678586] 
\draw    (304.46,231.45) -- (323.05,252.67) ;
%Straight Lines [id:da8952114277213042] 
\draw    (304.46,231.45) -- (322.91,211.66) ;
%Straight Lines [id:da5385029216031186] 
\draw    (251.97,232.27) -- (232.16,212.57) ;
%Straight Lines [id:da1501980398096715] 
\draw    (251.97,232.27) -- (234.81,254.54) ;
%Straight Lines [id:da7202760820153113] 
\draw    (304.46,231.45) -- (276.97,231.88) ;
%Straight Lines [id:da5469581376215897] 
\draw    (306.5,233.42) -- (277.25,233.88) ;
%Straight Lines [id:da8305875180446985] 
\draw    (276.98,232.88) -- (251.97,232.27) ;
%Straight Lines [id:da5174833815077013] 
\draw    (277.25,233.88) -- (276.97,231.88) ;
%Straight Lines [id:da43158751078381774] 
\draw    (78.5,142.4) -- (60.25,120.9) ;
%Straight Lines [id:da9050934093065688] 
\draw    (78.5,142.4) -- (59.75,161.9) ;
%Straight Lines [id:da9954717780341459] 
\draw    (131,142.4) -- (150.5,162.4) ;
%Straight Lines [id:da3322767903501247] 
\draw    (131,142.4) -- (148.5,120.4) ;
%Straight Lines [id:da5528584972789533] 
\draw    (78.5,142.4) -- (133,142.4) ;
%Straight Lines [id:da9431823804107554] 
\draw    (76.5,140.4) -- (133,140.4) ;
%Straight Lines [id:da534044036556563] 
\draw    (267.9,41.07) -- (266.9,43.07) ;
%Straight Lines [id:da4508312949676183] 
\draw    (289.4,41.07) -- (290.4,43.07) ;
%Straight Lines [id:da09895509800674118] 
\draw    (250.9,42.07) -- (266.9,42.07) ;
%Straight Lines [id:da41304231789177837] 
\draw    (303.4,42.07) -- (290.4,42.07) ;
%Straight Lines [id:da6422740059416633] 
\draw    (400.5,48.4) -- (382.25,26.9) ;
%Straight Lines [id:da8882293633368423] 
\draw    (399.67,90.33) -- (380.92,109.83) ;
%Straight Lines [id:da8659392742172072] 
\draw    (452.33,89.67) -- (471.83,109.67) ;
%Straight Lines [id:da7233449511149002] 
\draw    (453,48.4) -- (470.5,26.4) ;
%Straight Lines [id:da917184240563617] 
\draw    (400.5,48.4) -- (454,48.4) ;
%Straight Lines [id:da9071545416301499] 
\draw    (399.67,90.33) -- (452.33,89.67) ;
%Straight Lines [id:da42752208595123764] 
\draw    (400.5,48.4) -- (399.67,90.33) ;
%Straight Lines [id:da04173967392633515] 
\draw    (453,48.4) -- (452.33,89.67) ;
%Straight Lines [id:da040123934193656896] 
\draw    (399.83,190.4) -- (381.58,168.9) ;
%Straight Lines [id:da7886142327069648] 
\draw    (399,232.33) -- (380.25,251.83) ;
%Straight Lines [id:da4216565715419003] 
\draw    (451.67,231.67) -- (471.17,251.67) ;
%Straight Lines [id:da15482574821352302] 
\draw    (452.33,190.4) -- (469.83,168.4) ;
%Straight Lines [id:da053347400401345] 
\draw    (399.83,190.4) -- (453.33,190.4) ;
%Straight Lines [id:da43586151747303026] 
\draw    (399,232.33) -- (451.67,231.67) ;
%Straight Lines [id:da011509701103366021] 
\draw    (399.83,190.4) -- (399,232.33) ;
%Straight Lines [id:da06907218680628391] 
\draw    (452.33,190.4) -- (451.67,231.67) ;

% Text Node
\draw (50.67,111.07) node [anchor=north west][inner sep=0.75pt]  [font=\tiny]  {$e_{1}$};
% Text Node
\draw (223.33,12.4) node [anchor=north west][inner sep=0.75pt]  [font=\tiny]  {$e_{1}$};
% Text Node
\draw (223.33,110.4) node [anchor=north west][inner sep=0.75pt]  [font=\tiny]  {$e_{1}$};
% Text Node
\draw (224,203.73) node [anchor=north west][inner sep=0.75pt]  [font=\tiny]  {$e_{1}$};
% Text Node
\draw (370.67,17.73) node [anchor=north west][inner sep=0.75pt]  [font=\tiny]  {$e_{1}$};
% Text Node
\draw (371.33,160.4) node [anchor=north west][inner sep=0.75pt]  [font=\tiny]  {$e_{1}$};
% Text Node
\draw (150.67,111.73) node [anchor=north west][inner sep=0.75pt]  [font=\tiny]  {$e_{2}$};
% Text Node
\draw (322.67,11.73) node [anchor=north west][inner sep=0.75pt]  [font=\tiny]  {$e_{2}$};
% Text Node
\draw (323.33,111.07) node [anchor=north west][inner sep=0.75pt]  [font=\tiny]  {$e_{2}$};
% Text Node
\draw (324.67,203.07) node [anchor=north west][inner sep=0.75pt]  [font=\tiny]  {$e_{2}$};
% Text Node
\draw (472.67,17.73) node [anchor=north west][inner sep=0.75pt]  [font=\tiny]  {$e_{2}$};
% Text Node
\draw (473.17,255.07) node [anchor=north west][inner sep=0.75pt]  [font=\tiny]  {$e_{3}$};
% Text Node
\draw (152.5,165.8) node [anchor=north west][inner sep=0.75pt]  [font=\tiny]  {$e_{3}$};
% Text Node
\draw (324.9,65.47) node [anchor=north west][inner sep=0.75pt]  [font=\tiny]  {$e_{3}$};
% Text Node
\draw (326.03,163.67) node [anchor=north west][inner sep=0.75pt]  [font=\tiny]  {$e_{3}$};
% Text Node
\draw (325.05,256.07) node [anchor=north west][inner sep=0.75pt]  [font=\tiny]  {$e_{3}$};
% Text Node
\draw (473.83,113.07) node [anchor=north west][inner sep=0.75pt]  [font=\tiny]  {$e_{3}$};
% Text Node
\draw (471.17,160.47) node [anchor=north west][inner sep=0.75pt]  [font=\tiny]  {$e_{2}$};
% Text Node
\draw (49.83,162.47) node [anchor=north west][inner sep=0.75pt]  [font=\tiny]  {$e_{4}$};
% Text Node
\draw (221.17,63.13) node [anchor=north west][inner sep=0.75pt]  [font=\tiny]  {$e_{4}$};
% Text Node
\draw (221.83,161.13) node [anchor=north west][inner sep=0.75pt]  [font=\tiny]  {$e_{4}$};
% Text Node
\draw (224.5,256.47) node [anchor=north west][inner sep=0.75pt]  [font=\tiny]  {$e_{4}$};
% Text Node
\draw (371.83,109.8) node [anchor=north west][inner sep=0.75pt]  [font=\tiny]  {$e_{4}$};
% Text Node
\draw (369.17,252.47) node [anchor=north west][inner sep=0.75pt]  [font=\tiny]  {$e_{4}$};
% Text Node
\draw (100.5,129.8) node [anchor=north west][inner sep=0.75pt]  [font=\tiny]  {$e_{5}$};
% Text Node
\draw (274.5,31.8) node [anchor=north west][inner sep=0.75pt]  [font=\tiny]  {$e_{5}$};
% Text Node
\draw (258.5,129.13) node [anchor=north west][inner sep=0.75pt]  [font=\tiny]  {$e_{5}$};
% Text Node
\draw (286.5,221.8) node [anchor=north west][inner sep=0.75pt]  [font=\tiny]  {$e_{5}$};
% Text Node
\draw (423.17,39.13) node [anchor=north west][inner sep=0.75pt]  [font=\tiny]  {$e_{5}$};
% Text Node
\draw (420.5,235.13) node [anchor=north west][inner sep=0.75pt]  [font=\tiny]  {$e_{5}$};
% Text Node
\draw (101.17,147.13) node [anchor=north west][inner sep=0.75pt]  [font=\tiny]  {$e_{6}$};
% Text Node
\draw (273.83,46.47) node [anchor=north west][inner sep=0.75pt]  [font=\tiny]  {$e_{6}$};
% Text Node
\draw (257.83,143.8) node [anchor=north west][inner sep=0.75pt]  [font=\tiny]  {$e_{6}$};
% Text Node
\draw (286.5,235.8) node [anchor=north west][inner sep=0.75pt]  [font=\tiny]  {$e_{6}$};
% Text Node
\draw (421.83,93.13) node [anchor=north west][inner sep=0.75pt]  [font=\tiny]  {$e_{6}$};
% Text Node
\draw (421.17,181.13) node [anchor=north west][inner sep=0.75pt]  [font=\tiny]  {$e_{6}$};
% Text Node
\draw (270.67,67.73) node [anchor=north west][inner sep=0.75pt]  [font=\scriptsize]  {$B _{1}$};
% Text Node
\draw (269.33,163.73) node [anchor=north west][inner sep=0.75pt]  [font=\scriptsize]  {$B _{2}$};
% Text Node
\draw (271.33,255.73) node [anchor=north west][inner sep=0.75pt]  [font=\scriptsize]  {$B _{3}$};
% Text Node
\draw (420,115.73) node [anchor=north west][inner sep=0.75pt]  [font=\scriptsize]  {$B _{4}$};
% Text Node
\draw (420.67,256.4) node [anchor=north west][inner sep=0.75pt]  [font=\scriptsize]  {$B _{5}$};
% Text Node
\draw (253.83,33.13) node [anchor=north west][inner sep=0.75pt]  [font=\tiny]  {$e_{7}$};
% Text Node
\draw (287.17,130.8) node [anchor=north west][inner sep=0.75pt]  [font=\tiny]  {$e_{7}$};
% Text Node
\draw (259.83,222.8) node [anchor=north west][inner sep=0.75pt]  [font=\tiny]  {$e_{7}$};
% Text Node
\draw (387.17,65.8) node [anchor=north west][inner sep=0.75pt]  [font=\tiny]  {$e_{7}$};
% Text Node
\draw (385.83,206.8) node [anchor=north west][inner sep=0.75pt]  [font=\tiny]  {$e_{7}$};
% Text Node
\draw (292.5,33.13) node [anchor=north west][inner sep=0.75pt]  [font=\tiny]  {$e_{8}$};
% Text Node
\draw (455.17,65.47) node [anchor=north west][inner sep=0.75pt]  [font=\tiny]  {$e_{8}$};
% Text Node
\draw (453.83,206.47) node [anchor=north west][inner sep=0.75pt]  [font=\tiny]  {$e_{8}$};
% Text Node
\draw (99.33,171.73) node [anchor=north west][inner sep=0.75pt]  [font=\scriptsize]  {$V_{2,2}^{f_1}$};

\end{tikzpicture}}
    \caption{The five local resolutions of $V_{2,2}^{f_1}$.}
    \label{fig:flatcycleoptions}
\end{figure}
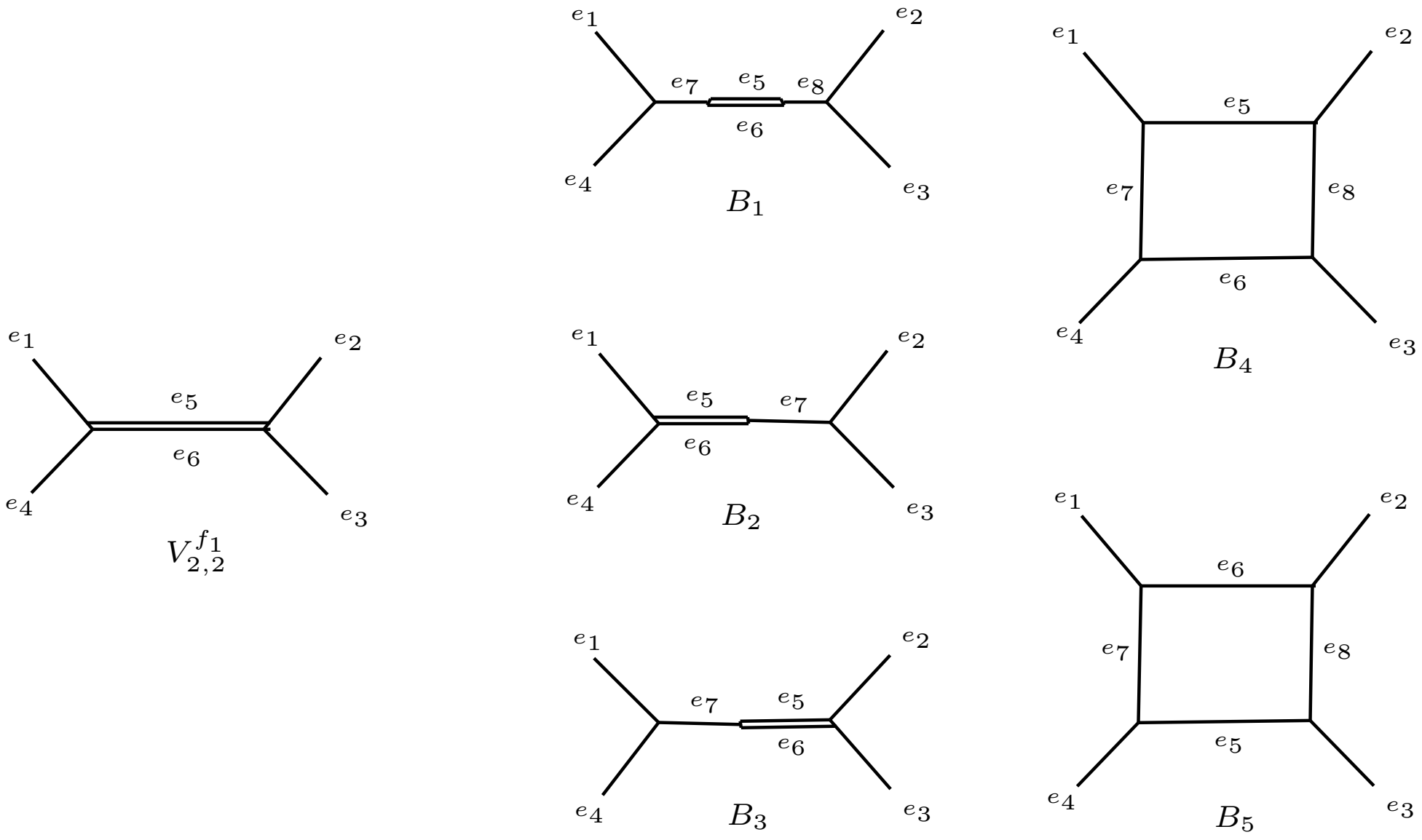

We first consider $V_{2,2}^{f_1}$. Let $B_1,\ldots,B_5$ be the five
resolutions shown in Figure~\ref{fig:flatcycleoptions}. We work out the
following placements of marked points $1$ and $2$.
\begin{enumerate}
    \item Marked point $1$ is behind $e_1$ and marked point $2$ is behind $e_2$ or $e_3$.
    \item Marked point $1$ is behind $e_1$ and marked point $2$ is behind $e_4$.
    \item Marked points $1$ and $2$ are both behind the same edge.
    \item Marked point $1$ lies on the cycle and the other marked point is behind an edge.
\end{enumerate}

For $f_1$, let the weights on $e_5$ and $e_6$ be $w_1$ and $w_2$, respectively.
After a change of coordinates, we may assume that their primitive
direction from the left vertex to the right vertex is $(1,0)$. Balancing gives
\[
 v_1+v_4=-(w_1+w_2)(1,0),\qquad
 v_2+v_3=(w_1+w_2)(1,0).
\]
We write $v_{i,1}$ and $v_{i,2}$ for the two coordinates of $v_i$.

We use the augmented matrices introduced in the paragraph on determinants
and weights at the start of this section. Each row for a group of marked points stands for
the two evaluation rows for every marked point in that group. The root vertex
stands for two columns, with $E_2$ denoting the identity block in each pair of
evaluation rows. The entries $*$ denote the columns of the other edges.
These columns agree in all resolutions when we use the same paths outside
the local picture.

For the cone $\sigma_i$ of resolution $B_i$ and a chosen graph
identification $\varphi_i$, we also write $B_i$ for the augmented
matrix $A_{\sigma_i,\varphi_i}$. We keep the displayed row and column order when computing
signed determinants. The coefficients below are the remaining factors from
$w(\sigma)$ after the cycle indices have been included in the augmented
determinants; factors from unchanged parts of the curve are common and are
suppressed. We use the labeled local resolutions in the figure. Isomorphic
resolutions are grouped with the source automorphism weights contained in
$w(\sigma)$.

For the target, type $(I)$ denotes the banana curve and type $(II)$ denotes
the curve with a loop and a bridge. We first work with fixed graph
identifications, as in the introduction, and then group their contributions
using $b_\sigma(W)$. In particular, the two cycle lengths of a banana target
are ordered while making each local comparison.

\paragraph{Subcase $(1)$.}

Assume that marked point $1$ is behind $e_1$ and marked point $2$ is behind
$e_2$. We choose the vertex adjacent to $e_1$ as the root vertex. For $B_1$,
we obtain:

\begin{center}
\resizebox{\textwidth}{!}{%
\begin{tabular}{c|cccccccc|cc}
$B_1$ matrix & root vertex & $l_1$ & $l_2$ & $l_3$ & $l_4$ & $l_5$ & $l_6$ & other edges & $l_7$ & $l_8$\\
\hline
marked points behind $e_1$ & $E_2$ & $v_1$ & $0$ & $0$ & $0$ & $0$ & $0$ & $*$ & $0$ & $0$\\
marked points behind $e_2$ & $E_2$ & $0$ & $v_2$ & $0$ & $0$ & $w_1(1,0)$ & $0$ & $*$ & $(w_1+w_2)(1,0)$ & $(w_1+w_2)(1,0)$\\
marked points behind $e_3$ & $E_2$ & $0$ & $0$ & $v_3$ & $0$ & $w_1(1,0)$ & $0$ & $*$ & $(w_1+w_2)(1,0)$ & $(w_1+w_2)(1,0)$\\
marked points behind $e_4$ & $E_2$ & $0$ & $0$ & $0$ & $v_4$ & $0$ & $0$ & $*$ & $0$ & $0$\\
cycle length 1 & $0$ & $0$ & $0$ & $0$ & $0$ & $1$ & $0$ & $0$ & $0$ & $0$\\
cycle length 2 & $0$ & $0$ & $0$ & $0$ & $0$ & $0$ & $1$ & $0$ & $0$ & $0$\\
cycle equation & $0$ & $0$ & $0$ & $0$ & $0$ & $w_1$ & $-w_2$ & $0$ & $0$ & $0$\\
well-spacedness & $0$ & $0$ & $0$ & $0$ & $0$ & $0$ & $0$ & $0$ & $1$ & $-1$\\
\end{tabular}}
\end{center}

For $f_1$, the cycle equation row is $w_1$ times the cycle length $1$ row minus
$w_2$ times the cycle length $2$ row. Therefore the determinant is zero and
$B_1$ does not contribute. The same row dependence occurs for $B_2$ and $B_3$,
so their determinants are also zero.

% {Keep this vanishing argument specific to $f_1$. For $f_2$ and $f_3$,
% write $x$ for the length of the direct arc and $y,z$ for the lengths
% along the other arc. With signed slopes $q,r,s$ oriented from the left
% vertex to the right vertex, the target lengths here are $x$ and $y+z$,
% and closure is $qx-ry-sz=0$. For the pictured $f_2$, $z>0$ and $s=0$.
% For $f_3$, the extra branch can give $r\ne s$. When $r\ne s$, these
% three rows are independent. Use the common argument at the end of the
% subsection for these cases.}

Next, we look at $B_4$ and $B_5$. In the following table, the first two new
columns belong to $B_4$ and the last two belong to $B_5$. We use one pair at a
time, together with all of the common columns.

\begin{center}
\resizebox{\textwidth}{!}{%
\begin{tabular}{c|cccccccc|cc|cc}
matrices & root vertex & $l_1$ & $l_2$ & $l_3$ & $l_4$ & $l_5$ & $l_6$ & other edges & $l_7^{B_4}$ & $l_8^{B_4}$ & $l_7^{B_5}$ & $l_8^{B_5}$\\
\hline
marked points behind $e_1$ & $E_2$ & $v_1$ & $0$ & $0$ & $0$ & $0$ & $0$ & $*$ & $0$ & $0$ & $0$ & $0$\\
marked points behind $e_2$ & $E_2$ & $0$ & $v_2$ & $0$ & $0$ & $w_1(1,0)$ & $0$ & $*$ & $0$ & $0$ & $v_4+w_1(1,0)$ & $-v_3+w_1(1,0)$\\
marked points behind $e_3$ & $E_2$ & $0$ & $0$ & $v_3$ & $0$ & $w_1(1,0)$ & $0$ & $*$ & $0$ & $w_1(1,0)-v_2$ & $v_4+w_1(1,0)$ & $0$\\
marked points behind $e_4$ & $E_2$ & $0$ & $0$ & $0$ & $v_4$ & $0$ & $0$ & $*$ & $v_4+w_2(1,0)$ & $0$ & $v_4+w_1(1,0)$ & $0$\\
cycle length 1 & $0$ & $0$ & $0$ & $0$ & $0$ & $1$ & $0$ & $0$ & $0$ & $0$ & $1$ & $1$\\
cycle length 2 & $0$ & $0$ & $0$ & $0$ & $0$ & $0$ & $1$ & $0$ & $1$ & $1$ & $0$ & $0$\\
cycle equations & $0$ & $0$ & $0$ & $0$ & $0$ & $w_1(1,0)$ & $-w_2(1,0)$ & $0$ & $-v_4-w_2(1,0)$ & $v_3-w_2(1,0)$ & $v_4+w_1(1,0)$ & $-v_3+w_1(1,0)$\\
\end{tabular}}
\end{center}

For $B_4$, we subtract column $l_6$ from each of columns $l_7$ and $l_8$.
For $B_5$, we subtract column $l_5$ from each of these columns. The two cycle
length rows now each contain a single $1$. Expanding along these rows removes
columns $l_5$ and $l_6$. The remaining matrices are block triangular. Their
common evaluation block is the same, while their cycle blocks are
\[
 \begin{pmatrix}-v_4&v_3\end{pmatrix}
 \qquad\text{and}\qquad
 \begin{pmatrix}v_4&-v_3\end{pmatrix},
\]
respectively. Both columns of the second block are the negatives of the
corresponding columns of the first. Therefore
\[
 |\det(B_4)|=|\det(B_5)|.
\]

To compare the sides of the wall, we keep the two target cycle lengths
ordered. After fixing these lengths, the remaining cycle equations have
opposite coefficient blocks for $(l_7,l_8)$ in $B_4$ and $B_5$. Their
solutions are therefore negatives of one another. In the direction
configuration of Figure~\ref{fig:flatcycleoptions}, $v_{4,2}$ and $v_{3,2}$
have the same sign, and the second cycle equation gives
\[
 l_8=\frac{v_{4,2}}{v_{3,2}}l_7.
\]
Thus both new lengths are positive on one side for $B_4$ and on the other
side for $B_5$. Their remaining local factors are equal, so the equality of
absolute determinants proves the required equality of contributions. If the
cycle block is singular, both determinants vanish.

We make the same comparison after exchanging the two target cycle lengths.
Grouping the graph identifications then gives the factors $b_\sigma(W)$.
This also accounts for the folding of the banana cone when the two lengths
are equal. The calculation with marked point $2$ behind $e_3$ follows by
interchanging $e_2$ and $e_3$.

\paragraph{Subcase $(2)$.}

Next, assume that marked points $1$ and $2$ are behind $e_1$ and $e_4$,
respectively. We choose the labels and the vertical orientation so that
$v_{1,2}>0$ and $v_{2,2}>0$. The type $B_2$ maps to the codimension one
target cone where the bridge has length zero. It therefore does not
contribute for general conditions. The types $B_1$ and $B_3$ map to
type $(II)$, while $B_4$ and $B_5$ map to type $(I)$.

Below is the matrix for $B_1$:

\begin{center}
\resizebox{\textwidth}{!}{%
\begin{tabular}{c|cccccccc|cc}
$B_1$ matrix & root vertex & $l_1$ & $l_2$ & $l_3$ & $l_4$ & $l_5$ & $l_6$ & other edges & $l_7$ & $l_8$\\
\hline
marked points behind $e_1$ & $E_2$ & $v_1$ & $0$ & $0$ & $0$ & $0$ & $0$ & $*$ & $0$ & $0$\\
marked points behind $e_2$ & $E_2$ & $0$ & $v_2$ & $0$ & $0$ & $w_1(1,0)$ & $0$ & $*$ & $(w_1+w_2)(1,0)$ & $(w_1+w_2)(1,0)$\\
marked points behind $e_3$ & $E_2$ & $0$ & $0$ & $v_3$ & $0$ & $w_1(1,0)$ & $0$ & $*$ & $(w_1+w_2)(1,0)$ & $(w_1+w_2)(1,0)$\\
marked points behind $e_4$ & $E_2$ & $0$ & $0$ & $0$ & $v_4$ & $0$ & $0$ & $*$ & $0$ & $0$\\
cycle length & $0$ & $0$ & $0$ & $0$ & $0$ & $1$ & $1$ & $0$ & $0$ & $0$\\
bridge length & $0$ & $0$ & $0$ & $0$ & $0$ & $0$ & $0$ & $0$ & $1$ & $0$\\
cycle equation & $0$ & $0$ & $0$ & $0$ & $0$ & $w_1$ & $-w_2$ & $0$ & $0$ & $0$\\
well-spacedness & $0$ & $0$ & $0$ & $0$ & $0$ & $0$ & $0$ & $0$ & $1$ & $-1$\\
\end{tabular}}
\end{center}

Expanding along the bridge length row removes column $l_7$. We then
expand along the well-spacedness row and remove column $l_8$. Up to sign,
the determinant is the product of a common evaluation determinant and the
cycle determinant:
\[
 \det\begin{pmatrix}
    E_2 & v_1 & 0 & 0 & 0 & *\\
    E_2 & 0 & v_2 & 0 & 0 & *\\
    E_2 & 0 & 0 & v_3 & 0 & *\\
    E_2 & 0 & 0 & 0 & v_4 & *
 \end{pmatrix}
 \cdot
 \det\begin{pmatrix}
    1 & 1\\
    w_1 & -w_2
 \end{pmatrix}.
\]
Let the first matrix be called $M$. It consists of the root vertex
columns, the columns $l_1,\ldots,l_4$, and the other edge columns. Hence
\[
 |\det(B_1)|=|\det(M)|(w_1+w_2).
\]

Next, the matrix for $B_3$:

\begin{center}
\resizebox{\textwidth}{!}{%
\begin{tabular}{c|cccccccc|c}
$B_3$ matrix & root vertex & $l_1$ & $l_2$ & $l_3$ & $l_4$ & $l_5$ & $l_6$ & other edges & $l_7$\\
\hline
marked points behind $e_1$ & $E_2$ & $v_1$ & $0$ & $0$ & $0$ & $0$ & $0$ & $*$ & $0$\\
marked points behind $e_2$ & $E_2$ & $0$ & $v_2$ & $0$ & $0$ & $w_1(1,0)$ & $0$ & $*$ & $(w_1+w_2)(1,0)$\\
marked points behind $e_3$ & $E_2$ & $0$ & $0$ & $v_3$ & $0$ & $w_1(1,0)$ & $0$ & $*$ & $(w_1+w_2)(1,0)$\\
marked points behind $e_4$ & $E_2$ & $0$ & $0$ & $0$ & $v_4$ & $0$ & $0$ & $*$ & $0$\\
cycle length & $0$ & $0$ & $0$ & $0$ & $0$ & $1$ & $1$ & $0$ & $0$\\
bridge length & $0$ & $0$ & $0$ & $0$ & $0$ & $0$ & $0$ & $0$ & $1$\\
cycle equation & $0$ & $0$ & $0$ & $0$ & $0$ & $w_1$ & $-w_2$ & $0$ & $0$\\
\end{tabular}}
\end{center}

Expanding along the bridge length row gives the same factorization,
so $|\det(B_3)|=|\det(M)|(w_1+w_2)$. Next, we set up the matrices for
$B_4$ and $B_5$, displaying the two cycle equations separately:

\begin{center}
\resizebox{\textwidth}{!}{%
\begin{tabular}{c|cccccccc|cc|cc}
matrices & root vertex & $l_1$ & $l_2$ & $l_3$ & $l_4$ & $l_5$ & $l_6$ & other edges & $l_7^{B_4}$ & $l_8^{B_4}$ & $l_7^{B_5}$ & $l_8^{B_5}$\\
\hline
marked points behind $e_1$ & $E_2$ & $v_1$ & $0$ & $0$ & $0$ & $0$ & $0$ & $*$ & $0$ & $0$ & $0$ & $0$\\
marked points behind $e_2$ & $E_2$ & $0$ & $v_2$ & $0$ & $0$ & $w_1(1,0)$ & $0$ & $*$ & $0$ & $0$ & $v_4+w_1(1,0)$ & $-v_3+w_1(1,0)$\\
marked points behind $e_3$ & $E_2$ & $0$ & $0$ & $v_3$ & $0$ & $w_1(1,0)$ & $0$ & $*$ & $0$ & $w_1(1,0)-v_2$ & $v_4+w_1(1,0)$ & $0$\\
marked points behind $e_4$ & $E_2$ & $0$ & $0$ & $0$ & $v_4$ & $0$ & $0$ & $*$ & $v_4+w_2(1,0)$ & $0$ & $v_4+w_1(1,0)$ & $0$\\
cycle length 1 & $0$ & $0$ & $0$ & $0$ & $0$ & $1$ & $1$ & $0$ & $0$ & $1$ & $0$ & $1$\\
cycle length 2 & $0$ & $0$ & $0$ & $0$ & $0$ & $0$ & $0$ & $0$ & $1$ & $0$ & $1$ & $0$\\
$x$ cycle equation & $0$ & $0$ & $0$ & $0$ & $0$ & $w_1$ & $-w_2$ & $0$ & $v_{1,1}+w_1$ & $-v_{2,1}+w_1$ & $-v_{1,1}-w_2$ & $v_{2,1}-w_2$\\
$y$ cycle equation & $0$ & $0$ & $0$ & $0$ & $0$ & $0$ & $0$ & $0$ & $v_{1,2}$ & $-v_{2,2}$ & $-v_{1,2}$ & $v_{2,2}$\\
\end{tabular}}
\end{center}

For each of $B_4$ and $B_5$, we expand along the second cycle length row
and then along the $y$ cycle equation row. This removes columns $l_7$ and
$l_8$, with the latter expansion contributing a factor $v_{2,2}$ in absolute
value. The remaining matrix has the same evaluation block $M$ and the same
$2\times2$ cycle block as above. Thus
\[
 |\det(B_4)|=|\det(B_5)|
 =|\det(M)|(w_1+w_2)v_{2,2}.
\]

The remaining local factors are $1$ for $B_1$, $v_{2,2}-1$ for $B_3$,
and $1$ for each of $B_4$ and $B_5$. For a nearby loop-with-bridge target,
there are two graph identifications for each contributing cone, so
$b_\sigma(W)=2$. For a nearby banana target with one short arc, there is one
compatible graph identification for each of the two local resolutions.
Therefore the two total contributions are
\[
\begin{aligned}
 \text{type $(II)$:}\quad
 &2|\det(B_1)|+2(v_{2,2}-1)|\det(B_3)|\\
 &=2|\det(M)|(w_1+w_2)v_{2,2},\\[2pt]
 \text{type $(I)$:}\quad
 &|\det(B_4)|+|\det(B_5)|\\
 &=2|\det(M)|(w_1+w_2)v_{2,2}.
\end{aligned}
\]
This gives the required equality counted as
in the introduction.

\paragraph{Subcase $(3)$.}

Next, assume that marked points $1$ and $2$ are both behind $e_1$.
We choose the vertical orientation and the labels so that
$v_{1,2}<0<v_{3,2}$. We choose the root vertex in the component behind
$e_4$ and use the same paths through this component for all five resolutions.
We keep the full matrices, so the calculation also applies when the
component containing marked points $1$ and $2$ is not fixed.

The bridge from the cycle to the marked points $1$ and $2$ contains $e_1$
and possibly other unchanged edges. We denote the coefficients of these
other edges in the bridge length row by $\beta$. Each entry of $\beta$ is
$1$ if the corresponding edge lies on this bridge and $0$ otherwise.

The remaining factors multiplying the augmented absolute determinants are
$1$, $-v_{1,2}-1$, $v_{3,2}-1$, $1$, and $1$ for
$B_1,B_2,B_3,B_4,B_5$, respectively. All five types map to the
loop-with-bridge target, so the common factor $b_\sigma(W)=2$ can be
suppressed in this comparison. We first prove the signed determinant
identity and then put it in the form required by the argument at the
start of this section.

Starting with $B_1$, we obtain:

\begin{center}
\resizebox{\textwidth}{!}{%
\begin{tabular}{c|cccccccccc}
$B_1$ matrix & root vertex & $l_1$ & $l_2$ & $l_3$ & $l_4$ & $l_5$ & $l_6$ & other edges & $l_7$ & $l_8$\\
\hline
marked points behind $e_1$ & $E_2$ & $v_1$ & $0$ & $0$ & $-v_4$ & $0$ & $0$ & $*$ & $0$ & $0$\\
marked points behind $e_2$ & $E_2$ & $0$ & $v_2$ & $0$ & $-v_4$ & $0$ & $w_2(1,0)$ & $*$ & $(w_1+w_2)(1,0)$ & $(w_1+w_2)(1,0)$\\
marked points behind $e_3$ & $E_2$ & $0$ & $0$ & $v_3$ & $-v_4$ & $0$ & $w_2(1,0)$ & $*$ & $(w_1+w_2)(1,0)$ & $(w_1+w_2)(1,0)$\\
marked points behind $e_4$ & $E_2$ & $0$ & $0$ & $0$ & $0$ & $0$ & $0$ & $*$ & $0$ & $0$\\
cycle length & $0$ & $0$ & $0$ & $0$ & $0$ & $1$ & $1$ & $0$ & $0$ & $0$\\
bridge length & $0$ & $1$ & $0$ & $0$ & $0$ & $0$ & $0$ & $\beta$ & $1$ & $0$\\
$x$ cycle equation & $0$ & $0$ & $0$ & $0$ & $0$ & $w_1$ & $-w_2$ & $0$ & $0$ & $0$\\
well-spacedness & $0$ & $0$ & $0$ & $0$ & $0$ & $0$ & $0$ & $0$ & $1$ & $-1$\\
\end{tabular}}
\end{center}

The matrices for $B_2$ and $B_3$ have only one new edge column:

\begin{center}
\resizebox{\textwidth}{!}{%
\begin{tabular}{c|ccccccccc}
$B_2$ matrix & root vertex & $l_1$ & $l_2$ & $l_3$ & $l_4$ & $l_5$ & $l_6$ & other edges & $l_7$\\
\hline
marked points behind $e_1$ & $E_2$ & $v_1$ & $0$ & $0$ & $-v_4$ & $0$ & $0$ & $*$ & $0$\\
marked points behind $e_2$ & $E_2$ & $0$ & $v_2$ & $0$ & $-v_4$ & $0$ & $w_2(1,0)$ & $*$ & $(w_1+w_2)(1,0)$\\
marked points behind $e_3$ & $E_2$ & $0$ & $0$ & $v_3$ & $-v_4$ & $0$ & $w_2(1,0)$ & $*$ & $(w_1+w_2)(1,0)$\\
marked points behind $e_4$ & $E_2$ & $0$ & $0$ & $0$ & $0$ & $0$ & $0$ & $*$ & $0$\\
cycle length & $0$ & $0$ & $0$ & $0$ & $0$ & $1$ & $1$ & $0$ & $0$\\
bridge length & $0$ & $1$ & $0$ & $0$ & $0$ & $0$ & $0$ & $\beta$ & $0$\\
$x$ cycle equation & $0$ & $0$ & $0$ & $0$ & $0$ & $w_1$ & $-w_2$ & $0$ & $0$\\
\end{tabular}}
\end{center}

\begin{center}
\resizebox{\textwidth}{!}{%
\begin{tabular}{c|ccccccccc}
$B_3$ matrix & root vertex & $l_1$ & $l_2$ & $l_3$ & $l_4$ & $l_5$ & $l_6$ & other edges & $l_7$\\
\hline
marked points behind $e_1$ & $E_2$ & $v_1$ & $0$ & $0$ & $-v_4$ & $0$ & $0$ & $*$ & $0$\\
marked points behind $e_2$ & $E_2$ & $0$ & $v_2$ & $0$ & $-v_4$ & $0$ & $w_2(1,0)$ & $*$ & $(w_1+w_2)(1,0)$\\
marked points behind $e_3$ & $E_2$ & $0$ & $0$ & $v_3$ & $-v_4$ & $0$ & $w_2(1,0)$ & $*$ & $(w_1+w_2)(1,0)$\\
marked points behind $e_4$ & $E_2$ & $0$ & $0$ & $0$ & $0$ & $0$ & $0$ & $*$ & $0$\\
cycle length & $0$ & $0$ & $0$ & $0$ & $0$ & $1$ & $1$ & $0$ & $0$\\
bridge length & $0$ & $1$ & $0$ & $0$ & $0$ & $0$ & $0$ & $\beta$ & $1$\\
$x$ cycle equation & $0$ & $0$ & $0$ & $0$ & $0$ & $w_1$ & $-w_2$ & $0$ & $0$\\
\end{tabular}}
\end{center}

Next, we set up the matrices for $B_4$ and $B_5$:

\begin{center}
\resizebox{\textwidth}{!}{%
\begin{tabular}{c|cccccccccc}
$B_4$ matrix & root vertex & $l_1$ & $l_2$ & $l_3$ & $l_4$ & $l_5$ & $l_6$ & other edges & $l_7$ & $l_8$\\
\hline
marked points behind $e_1$ & $E_2$ & $v_1$ & $0$ & $0$ & $-v_4$ & $0$ & $0$ & $*$ & $v_1+w_1(1,0)$ & $0$\\
marked points behind $e_2$ & $E_2$ & $0$ & $v_2$ & $0$ & $-v_4$ & $0$ & $w_2(1,0)$ & $*$ & $0$ & $v_2-w_1(1,0)$\\
marked points behind $e_3$ & $E_2$ & $0$ & $0$ & $v_3$ & $-v_4$ & $0$ & $w_2(1,0)$ & $*$ & $0$ & $0$\\
marked points behind $e_4$ & $E_2$ & $0$ & $0$ & $0$ & $0$ & $0$ & $0$ & $*$ & $0$ & $0$\\
cycle length & $0$ & $0$ & $0$ & $0$ & $0$ & $1$ & $1$ & $0$ & $1$ & $1$\\
bridge length & $0$ & $1$ & $0$ & $0$ & $0$ & $0$ & $0$ & $\beta$ & $0$ & $0$\\
$x$ cycle equation & $0$ & $0$ & $0$ & $0$ & $0$ & $w_1$ & $-w_2$ & $0$ & $v_{1,1}+w_1$ & $v_{3,1}-w_2$\\
$y$ cycle equation & $0$ & $0$ & $0$ & $0$ & $0$ & $0$ & $0$ & $0$ & $v_{1,2}$ & $v_{3,2}$\\
\end{tabular}}
\end{center}

\begin{center}
\resizebox{\textwidth}{!}{%
\begin{tabular}{c|cccccccccc}
$B_5$ matrix & root vertex & $l_1$ & $l_2$ & $l_3$ & $l_4$ & $l_5$ & $l_6$ & other edges & $l_7$ & $l_8$\\
\hline
marked points behind $e_1$ & $E_2$ & $v_1$ & $0$ & $0$ & $-v_4$ & $0$ & $0$ & $*$ & $v_1+w_2(1,0)$ & $0$\\
marked points behind $e_2$ & $E_2$ & $0$ & $v_2$ & $0$ & $-v_4$ & $0$ & $w_2(1,0)$ & $*$ & $v_1+w_2(1,0)$ & $0$\\
marked points behind $e_3$ & $E_2$ & $0$ & $0$ & $v_3$ & $-v_4$ & $0$ & $w_2(1,0)$ & $*$ & $v_1+w_2(1,0)$ & $v_3-w_1(1,0)$\\
marked points behind $e_4$ & $E_2$ & $0$ & $0$ & $0$ & $0$ & $0$ & $0$ & $*$ & $0$ & $0$\\
cycle length & $0$ & $0$ & $0$ & $0$ & $0$ & $1$ & $1$ & $0$ & $1$ & $1$\\
bridge length & $0$ & $1$ & $0$ & $0$ & $0$ & $0$ & $0$ & $\beta$ & $0$ & $0$\\
$x$ cycle equation & $0$ & $0$ & $0$ & $0$ & $0$ & $w_1$ & $-w_2$ & $0$ & $-v_{1,1}-w_2$ & $-v_{3,1}+w_1$\\
$y$ cycle equation & $0$ & $0$ & $0$ & $0$ & $0$ & $0$ & $0$ & $0$ & $-v_{1,2}$ & $-v_{3,2}$\\
\end{tabular}}
\end{center}

The columns for the other edges agree because the resolutions only
change the local picture. Every path used for evaluation has the same part
outside this picture. The unchanged part of the bridge is also the same,
which gives the same row $\beta$. This remains true when the component
containing marked points $1$ and $2$ is not fixed. We therefore do not need
to factor out this component.

We expand along the well-spacedness row for $B_1$ and along the $y$ cycle
equation row for $B_4$ and $B_5$. These are the last rows, and $l_7,l_8$
are the last two columns, so their cofactor signs are $-1$ and $+1$.
We aim to prove
\begin{equation}\label{eq:caseB-signed}
 -\det(B_1)+(-v_{1,2}-1)\det(B_2)
 +(v_{3,2}-1)\det(B_3)+\det(B_4)-\det(B_5)=0.
\end{equation}

After expansion, all eight minors agree except in their last column.
We simplify the last columns of the minors from $B_4$ and $B_5$ using the
following column subtractions:
\begin{center}
\begin{tabular}{c|c|l}
 type & column retained & columns subtracted\\
 \hline
 $B_4$ & $l_8$ & $l_2$ and $l_6$\\
 $B_4$ & $l_7$ & $l_1$ and $l_5$\\
 $B_5$ & $l_8$ & $l_3$ and $l_5$\\
 $B_5$ & $l_7$ & $l_4$ and $l_6$
\end{tabular}
\end{center}
For the last subtraction, we use $-v_4=v_1+(w_1+w_2)(1,0)$.
The remaining rows are ordered as the four evaluation groups, cycle length,
bridge length, and the $x$ cycle equation. The last columns and their
coefficients in \eqref{eq:caseB-signed}, including the cofactor signs, are:

\[
\resizebox{.7\textwidth}{!}{$\displaystyle
\begin{array}{c|cccc}
 \text{type} & B_1\ (l_8) & B_1\ (l_7) & B_2 & B_3\\[2pt]
 \text{coefficient} & 1 & 1 & -v_{1,2}-1 & v_{3,2}-1\\[4pt]
 \text{last column}
 &\begin{pmatrix}
 0\\(w_1+w_2)(1,0)\\(w_1+w_2)(1,0)\\0\\0\\0\\0
 \end{pmatrix}
 &\begin{pmatrix}
 0\\(w_1+w_2)(1,0)\\(w_1+w_2)(1,0)\\0\\0\\1\\0
 \end{pmatrix}
 &\begin{pmatrix}
 0\\(w_1+w_2)(1,0)\\(w_1+w_2)(1,0)\\0\\0\\0\\0
 \end{pmatrix}
 &\begin{pmatrix}
 0\\(w_1+w_2)(1,0)\\(w_1+w_2)(1,0)\\0\\0\\1\\0
 \end{pmatrix}
\end{array}$}
\]
\[
\resizebox{.7\textwidth}{!}{$\displaystyle
\begin{array}{c|cccc}
 \text{type} & B_4\ (l_8) & B_4\ (l_7) & B_5\ (l_8) & B_5\ (l_7)\\[2pt]
 \text{coefficient} & -v_{1,2} & v_{3,2} & -v_{1,2} & v_{3,2}\\[4pt]
 \text{last column}
 &\begin{pmatrix}
 0\\-(w_1+w_2)(1,0)\\-w_2(1,0)\\0\\0\\0\\v_{3,1}
 \end{pmatrix}
 &\begin{pmatrix}
 w_1(1,0)\\0\\0\\0\\0\\-1\\v_{1,1}
 \end{pmatrix}
 &\begin{pmatrix}
 0\\0\\-w_1(1,0)\\0\\0\\0\\-v_{3,1}
 \end{pmatrix}
 &\begin{pmatrix}
 -w_1(1,0)\\-(w_1+w_2)(1,0)\\-(w_1+w_2)(1,0)\\0\\0\\0\\-v_{1,1}
 \end{pmatrix}
\end{array}$}
\]

Adding these columns with the displayed coefficients gives zero.
For example, the bridge length row gives
$1+(v_{3,2}-1)-v_{3,2}=0$, and the $x$ cycle equation row gives
\[
 -v_{1,2}v_{3,1}+v_{3,2}v_{1,1}
 +v_{1,2}v_{3,1}-v_{3,2}v_{1,1}=0.
\]
The evaluation rows cancel in the same way. Multilinearity therefore
proves \eqref{eq:caseB-signed}.

To apply the general argument with a positive transverse parameter, we
reduce the original matrices before making the column subtractions in the
table. For $B_1$, well-spacedness gives $l_8=l_7$. For $B_4$ and $B_5$,
the $y$ cycle equation gives
\[
 l_8=-\frac{v_{1,2}}{v_{3,2}}l_7.
\]
The coefficient is positive, so both new lengths are positive precisely
when $l_7>0$. Substituting these equations gives reduced matrices
$A_1,\ldots,A_5$, with common old columns and determinants
\[
\begin{aligned}
 \det(A_1)&=-\det(B_1),&
 \det(A_2)&=\det(B_2),&
 \det(A_3)&=\det(B_3),\\
 \det(A_4)&=\frac{\det(B_4)}{v_{3,2}},&
 \det(A_5)&=-\frac{\det(B_5)}{v_{3,2}}.
\end{aligned}
\]
Their remaining nonnegative factors are, respectively,
\[
 1,\qquad -v_{1,2}-1,\qquad v_{3,2}-1,\qquad
 v_{3,2},\qquad v_{3,2}.
\]
Thus \eqref{eq:caseB-signed} is the required weighted determinant identity
for matrices whose last column corresponds to $l_7>0$. The Cramer's-rule
argument from the introduction to this section proves equality of the
contributions across the wall.

\paragraph{Subcase $(4)$.}

Finally, assume that marked point $1$ lies in the interior of $e_5$
and marked point $2$ is behind $e_1$. We choose the vertical orientation
and labels so that $v_{1,2}>0$ and $v_{2,2}>0$, and choose the vertex
adjacent to $e_1$ as the root vertex.

The marking splits the old edge $e_5$ into two edges. We keep the label
$e_5$ for the piece from the left endpoint to marked point $1$ and use
$e_9$ for the piece from marked point $1$ to the right endpoint.
Their lengths are $l_5$ and $l_9$, respectively, and both direction vectors
from left to right are $w_1(1,0)$. Thus the length of the old edge $e_5$
is now $l_5+l_9$. The other old cycle edge still has length $l_6$ and
weight $w_2$.

All five types map to type $(I)$. After forgetting the other markings, the
path from the cycle to marked point $2$ becomes part of its unbounded marked
end. It does not give a bounded bridge. Therefore we use two cycle length
rows and no bridge length row. We order the two target arcs so that the
first is $l_5$ at the wall. Their lengths are:
\begin{center}
\begin{tabular}{c|cc}
 type & cycle length 1 & cycle length 2\\
 \hline
 $B_1$ & $l_5$ & $l_9+l_6$\\
 $B_2$ & $l_5$ & $l_9+l_6$\\
 $B_3$ & $l_5$ & $l_9+l_6$\\
 $B_4$ & $l_5$ & $l_9+l_8+l_6+l_7$\\
 $B_5$ & $l_7+l_5$ & $l_9+l_8+l_6$
\end{tabular}
\end{center}

In particular, for $B_1$ and $B_3$, the new edge on the $e_1$ side contributes
to the evaluation of marked point $1$, but not to either target cycle
length. This is because that edge is outside the cycle.
We obtain the following matrices:

\begin{center}
\resizebox{\textwidth}{!}{%
\begin{tabular}{c|ccccccccccc}
$B_1$ matrix & root vertex & $l_1$ & $l_2$ & $l_3$ & $l_4$ & $l_5$ & $l_6$ & $l_9$ & other edges & $l_7$ & $l_8$\\
\hline
marked points behind $e_1$ & $E_2$ & $v_1$ & $0$ & $0$ & $0$ & $0$ & $0$ & $0$ & $*$ & $0$ & $0$\\
marked points behind $e_2$ & $E_2$ & $0$ & $v_2$ & $0$ & $0$ & $w_1(1,0)$ & $0$ & $w_1(1,0)$ & $*$ & $(w_1+w_2)(1,0)$ & $(w_1+w_2)(1,0)$\\
marked points behind $e_3$ & $E_2$ & $0$ & $0$ & $v_3$ & $0$ & $w_1(1,0)$ & $0$ & $w_1(1,0)$ & $*$ & $(w_1+w_2)(1,0)$ & $(w_1+w_2)(1,0)$\\
marked points behind $e_4$ & $E_2$ & $0$ & $0$ & $0$ & $v_4$ & $0$ & $0$ & $0$ & $*$ & $0$ & $0$\\
marked point $1$ & $E_2$ & $0$ & $0$ & $0$ & $0$ & $w_1(1,0)$ & $0$ & $0$ & $0$ & $(w_1+w_2)(1,0)$ & $0$\\
cycle length 1 & $0$ & $0$ & $0$ & $0$ & $0$ & $1$ & $0$ & $0$ & $0$ & $0$ & $0$\\
cycle length 2 & $0$ & $0$ & $0$ & $0$ & $0$ & $0$ & $1$ & $1$ & $0$ & $0$ & $0$\\
$x$ cycle equation & $0$ & $0$ & $0$ & $0$ & $0$ & $w_1$ & $-w_2$ & $w_1$ & $0$ & $0$ & $0$\\
well-spacedness & $0$ & $0$ & $0$ & $0$ & $0$ & $0$ & $0$ & $0$ & $0$ & $-1$ & $1$\\
\end{tabular}}
\end{center}

\begin{center}
\resizebox{\textwidth}{!}{%
\begin{tabular}{c|cccccccccc}
$B_2$ matrix & root vertex & $l_1$ & $l_2$ & $l_3$ & $l_4$ & $l_5$ & $l_6$ & $l_9$ & other edges & $l_7$\\
\hline
marked points behind $e_1$ & $E_2$ & $v_1$ & $0$ & $0$ & $0$ & $0$ & $0$ & $0$ & $*$ & $0$\\
marked points behind $e_2$ & $E_2$ & $0$ & $v_2$ & $0$ & $0$ & $w_1(1,0)$ & $0$ & $w_1(1,0)$ & $*$ & $(w_1+w_2)(1,0)$\\
marked points behind $e_3$ & $E_2$ & $0$ & $0$ & $v_3$ & $0$ & $w_1(1,0)$ & $0$ & $w_1(1,0)$ & $*$ & $(w_1+w_2)(1,0)$\\
marked points behind $e_4$ & $E_2$ & $0$ & $0$ & $0$ & $v_4$ & $0$ & $0$ & $0$ & $*$ & $0$\\
marked point $1$ & $E_2$ & $0$ & $0$ & $0$ & $0$ & $w_1(1,0)$ & $0$ & $0$ & $0$ & $0$\\
cycle length 1 & $0$ & $0$ & $0$ & $0$ & $0$ & $1$ & $0$ & $0$ & $0$ & $0$\\
cycle length 2 & $0$ & $0$ & $0$ & $0$ & $0$ & $0$ & $1$ & $1$ & $0$ & $0$\\
$x$ cycle equation & $0$ & $0$ & $0$ & $0$ & $0$ & $w_1$ & $-w_2$ & $w_1$ & $0$ & $0$\\
\end{tabular}}
\end{center}

\begin{center}
\resizebox{\textwidth}{!}{%
\begin{tabular}{c|cccccccccc}
$B_3$ matrix & root vertex & $l_1$ & $l_2$ & $l_3$ & $l_4$ & $l_5$ & $l_6$ & $l_9$ & other edges & $l_7$\\
\hline
marked points behind $e_1$ & $E_2$ & $v_1$ & $0$ & $0$ & $0$ & $0$ & $0$ & $0$ & $*$ & $0$\\
marked points behind $e_2$ & $E_2$ & $0$ & $v_2$ & $0$ & $0$ & $w_1(1,0)$ & $0$ & $w_1(1,0)$ & $*$ & $(w_1+w_2)(1,0)$\\
marked points behind $e_3$ & $E_2$ & $0$ & $0$ & $v_3$ & $0$ & $w_1(1,0)$ & $0$ & $w_1(1,0)$ & $*$ & $(w_1+w_2)(1,0)$\\
marked points behind $e_4$ & $E_2$ & $0$ & $0$ & $0$ & $v_4$ & $0$ & $0$ & $0$ & $*$ & $0$\\
marked point $1$ & $E_2$ & $0$ & $0$ & $0$ & $0$ & $w_1(1,0)$ & $0$ & $0$ & $0$ & $(w_1+w_2)(1,0)$\\
cycle length 1 & $0$ & $0$ & $0$ & $0$ & $0$ & $1$ & $0$ & $0$ & $0$ & $0$\\
cycle length 2 & $0$ & $0$ & $0$ & $0$ & $0$ & $0$ & $1$ & $1$ & $0$ & $0$\\
$x$ cycle equation & $0$ & $0$ & $0$ & $0$ & $0$ & $w_1$ & $-w_2$ & $w_1$ & $0$ & $0$\\
\end{tabular}}
\end{center}

\begin{center}
\resizebox{\textwidth}{!}{%
\begin{tabular}{c|ccccccccccc}
$B_4$ matrix & root vertex & $l_1$ & $l_2$ & $l_3$ & $l_4$ & $l_5$ & $l_6$ & $l_9$ & other edges & $l_7$ & $l_8$\\
\hline
marked points behind $e_1$ & $E_2$ & $v_1$ & $0$ & $0$ & $0$ & $0$ & $0$ & $0$ & $*$ & $0$ & $0$\\
marked points behind $e_2$ & $E_2$ & $0$ & $v_2$ & $0$ & $0$ & $w_1(1,0)$ & $0$ & $w_1(1,0)$ & $*$ & $0$ & $0$\\
marked points behind $e_3$ & $E_2$ & $0$ & $0$ & $v_3$ & $0$ & $w_1(1,0)$ & $0$ & $w_1(1,0)$ & $*$ & $0$ & $w_1(1,0)-v_2$\\
marked points behind $e_4$ & $E_2$ & $0$ & $0$ & $0$ & $v_4$ & $0$ & $0$ & $0$ & $*$ & $v_4+w_2(1,0)$ & $0$\\
marked point $1$ & $E_2$ & $0$ & $0$ & $0$ & $0$ & $w_1(1,0)$ & $0$ & $0$ & $0$ & $0$ & $0$\\
cycle length 1 & $0$ & $0$ & $0$ & $0$ & $0$ & $1$ & $0$ & $0$ & $0$ & $0$ & $0$\\
cycle length 2 & $0$ & $0$ & $0$ & $0$ & $0$ & $0$ & $1$ & $1$ & $0$ & $1$ & $1$\\
$x$ cycle equation & $0$ & $0$ & $0$ & $0$ & $0$ & $w_1$ & $-w_2$ & $w_1$ & $0$ & $v_{1,1}+w_1$ & $-v_{2,1}+w_1$\\
$y$ cycle equation & $0$ & $0$ & $0$ & $0$ & $0$ & $0$ & $0$ & $0$ & $0$ & $-v_{1,2}$ & $v_{2,2}$\\
\end{tabular}}
\end{center}

\begin{center}
\resizebox{\textwidth}{!}{%
\begin{tabular}{c|ccccccccccc}
$B_5$ matrix & root vertex & $l_1$ & $l_2$ & $l_3$ & $l_4$ & $l_5$ & $l_6$ & $l_9$ & other edges & $l_7$ & $l_8$\\
\hline
marked points behind $e_1$ & $E_2$ & $v_1$ & $0$ & $0$ & $0$ & $0$ & $0$ & $0$ & $*$ & $0$ & $0$\\
marked points behind $e_2$ & $E_2$ & $0$ & $v_2$ & $0$ & $0$ & $w_1(1,0)$ & $0$ & $w_1(1,0)$ & $*$ & $v_4+w_1(1,0)$ & $-v_3+w_1(1,0)$\\
marked points behind $e_3$ & $E_2$ & $0$ & $0$ & $v_3$ & $0$ & $w_1(1,0)$ & $0$ & $w_1(1,0)$ & $*$ & $v_4+w_1(1,0)$ & $0$\\
marked points behind $e_4$ & $E_2$ & $0$ & $0$ & $0$ & $v_4$ & $0$ & $0$ & $0$ & $*$ & $v_4+w_1(1,0)$ & $0$\\
marked point $1$ & $E_2$ & $0$ & $0$ & $0$ & $0$ & $w_1(1,0)$ & $0$ & $0$ & $0$ & $v_4+w_1(1,0)$ & $0$\\
cycle length 1 & $0$ & $0$ & $0$ & $0$ & $0$ & $1$ & $0$ & $0$ & $0$ & $1$ & $0$\\
cycle length 2 & $0$ & $0$ & $0$ & $0$ & $0$ & $0$ & $1$ & $1$ & $0$ & $0$ & $1$\\
$x$ cycle equation & $0$ & $0$ & $0$ & $0$ & $0$ & $w_1$ & $-w_2$ & $w_1$ & $0$ & $-v_{1,1}-w_2$ & $v_{2,1}-w_2$\\
$y$ cycle equation & $0$ & $0$ & $0$ & $0$ & $0$ & $0$ & $0$ & $0$ & $0$ & $-v_{1,2}$ & $v_{2,2}$\\
\end{tabular}}
\end{center}

We expand along the last row for $B_1$, $B_4$, and $B_5$.
For $B_1$, this is the sum of the two minors retaining $l_7$ and $l_8$.
For each of $B_4$ and $B_5$, it is $v_{2,2}$ times the minor retaining
$l_7$, plus $v_{1,2}$ times the minor retaining $l_8$.
The matrices for $B_2$ and $B_3$ already have the required size.
Thus all eight minors agree except in their last column.

The remaining local factors for $B_1,\ldots,B_5$ are
$1$, $v_{1,2}-1$, $v_{2,2}-1$, $1$, and $1$, respectively.
We aim to show
\begin{equation}\label{eq:B4identity}
 \det(B_1)+(v_{1,2}-1)\det(B_2)+(v_{2,2}-1)\det(B_3)
 +\det(B_4)+\det(B_5)=0.
\end{equation}
Adding the last columns from the expansions with these factors and using
balancing gives, in the displayed row order,
\[
\begin{pmatrix}
0\\
-v_{2,2}v_1+v_{1,2}v_2+(v_{1,2}+v_{2,2})w_1(1,0)\\
-v_{2,2}v_1+v_{1,2}v_3+(v_{1,2}+v_{2,2})w_1(1,0)\\
v_{2,2}(v_4-v_1)\\
v_{2,2}\bigl(w_1(1,0)-v_1\bigr)\\
v_{2,2}\\
2v_{1,2}+v_{2,2}\\
(v_{1,2}+v_{2,2})(w_1-w_2)
\end{pmatrix}.
\]
From this column, we subtract $v_{2,2}$ times each of columns $l_1,l_4,l_5$,
$v_{1,2}$ times each of columns $l_2,l_3,l_9$, and
$v_{1,2}+v_{2,2}$ times column $l_6$.
We then add $v_{2,2}v_1$ times the root vertex columns, meaning
$v_{2,2}v_{1,1}$ times the root $x$ column and
$v_{2,2}v_{1,2}$ times the root $y$ column. The last column is now zero,
which proves \eqref{eq:B4identity} by multilinearity.

As in subcase $(3)$, we reduce the original matrices using
\[
 l_8=l_7\quad\text{for }B_1,\qquad
 l_8=\frac{v_{1,2}}{v_{2,2}}l_7\quad\text{for }B_4,B_5.
\]
Both new lengths are positive precisely when $l_7>0$.
The resulting matrices $A_1,\ldots,A_5$ agree except in their last column,
and
\[
\begin{aligned}
 \det(A_1)&=\det(B_1),&
 \det(A_2)&=\det(B_2),&
 \det(A_3)&=\det(B_3),\\
 \det(A_4)&=\frac{\det(B_4)}{v_{2,2}},&
 \det(A_5)&=\frac{\det(B_5)}{v_{2,2}}.
\end{aligned}
\]
Their remaining nonnegative factors are
\[
 1,\qquad v_{1,2}-1,\qquad v_{2,2}-1,\qquad
 v_{2,2},\qquad v_{2,2}.
\]
Consequently, \eqref{eq:B4identity} has the form required by the general
Cramer's-rule argument and proves equality across the wall for each fixed
graph identification. Summing over the identifications gives the factors
$b_\sigma(W)$ and completes this subcase.

\begin{figure}[htbp]
    \centering
     \resizebox{.8\textwidth}{!}{% Matching wall and resolution figure for the uploaded f_1 diagram.
% Input this file with \inputTikZ; only the tikz package is required.
% e_7,e_8 are resolving edges.  The old e_5 arc is replaced by
% e_5--Z--e_9, with exterior branch e_10 at the trivalent vertex Z.
% In f_2, e_9 has slope zero and positive abstract length.
% The drawings separate edges schematically; they are not metric images.
\begin{tikzpicture}[x=0.75pt,y=0.75pt,yscale=-1,xscale=1,
  line width=0.75pt,line cap=round,line join=round,
  edge label/.style={font=\scriptsize,inner sep=0.75pt},
  panel label/.style={font=\small,inner sep=0.75pt},
  contracted/.style={densely dotted}]

% wall: flat circuit.
\begin{scope}[shift={(80,165)}]
  \draw (-30,0) -- (-53,-21);
  \draw (-30,0) -- (-53,21);
  \node[edge label] at (-61,-27) {$e_{1}$};
  \node[edge label] at (-61,27) {$e_{4}$};
  \draw (30,0) -- (54,-6);
  \draw (30,0) -- (53,21);
  \node[edge label] at (64,-9) {$e_{2}$};
  \node[edge label] at (61,27) {$e_{3}$};
  \draw (-30,0) .. controls (-24,-19) and (-6,-19) .. (30,-19);
  \draw[contracted] (30,-19) -- (30,0);
  \draw (30,-19) -- (65,-19);
  \node[edge label] at (-5,-29) {$e_{5}$};
  \node[edge label] at (40,-9) {$e_{9}$};
  \node[edge label] at (48,-29) {$e_{10}$};
  \draw (-30,0) -- (30,0);
  \node[edge label] at (0,12) {$e_{6}$};
  \node[panel label] at (0,46) {$V_{2,2}^{f_2}$};
\end{scope}

% B1: flat circuit.
\begin{scope}[shift={(270,52)}]
  \draw (-55,0) -- (-78,-21);
  \draw (-55,0) -- (-78,21);
  \node[edge label] at (-86,-27) {$e_{1}$};
  \node[edge label] at (-86,27) {$e_{4}$};
  \draw (55,0) -- (79,-6);
  \draw (55,0) -- (78,21);
  \node[edge label] at (89,-9) {$e_{2}$};
  \node[edge label] at (86,27) {$e_{3}$};
  \draw (-30,0) .. controls (-24,-19) and (-6,-19) .. (30,-19);
  \draw[contracted] (30,-19) -- (30,0);
  \draw (30,-19) -- (65,-19);
  \node[edge label] at (-5,-29) {$e_{5}$};
  \node[edge label] at (40,-9) {$e_{9}$};
  \node[edge label] at (48,-29) {$e_{10}$};
  \draw (-30,0) -- (30,0);
  \node[edge label] at (0,12) {$e_{6}$};
  \draw (-55,0) -- (-30,0);
  \node[edge label] at (-42.5,-10) {$e_{7}$};
  \draw (30,0) -- (55,0);
  \node[edge label] at (42.5,12) {$e_{8}$};
  \node[panel label] at (0,46) {$B_{1}$};
\end{scope}

% B2: flat circuit.
\begin{scope}[shift={(270,165)}]
  \draw (-30,0) -- (-53,-21);
  \draw (-30,0) -- (-53,21);
  \node[edge label] at (-61,-27) {$e_{1}$};
  \node[edge label] at (-61,27) {$e_{4}$};
  \draw (55,0) -- (79,-6);
  \draw (55,0) -- (78,21);
  \node[edge label] at (89,-9) {$e_{2}$};
  \node[edge label] at (86,27) {$e_{3}$};
  \draw (-30,0) .. controls (-24,-19) and (-6,-19) .. (30,-19);
  \draw[contracted] (30,-19) -- (30,0);
  \draw (30,-19) -- (65,-19);
  \node[edge label] at (-5,-29) {$e_{5}$};
  \node[edge label] at (40,-9) {$e_{9}$};
  \node[edge label] at (48,-29) {$e_{10}$};
  \draw (-30,0) -- (30,0);
  \node[edge label] at (0,12) {$e_{6}$};
  \draw (30,0) -- (55,0);
  \node[edge label] at (42.5,12) {$e_{7}$};
  \node[panel label] at (0,46) {$B_{2}$};
\end{scope}

% B3: flat circuit.
\begin{scope}[shift={(270,278)}]
  \draw (-55,0) -- (-78,-21);
  \draw (-55,0) -- (-78,21);
  \node[edge label] at (-86,-27) {$e_{1}$};
  \node[edge label] at (-86,27) {$e_{4}$};
  \draw (30,0) -- (54,-6);
  \draw (30,0) -- (53,21);
  \node[edge label] at (64,-9) {$e_{2}$};
  \node[edge label] at (61,27) {$e_{3}$};
  \draw (-30,0) .. controls (-24,-19) and (-6,-19) .. (30,-19);
  \draw[contracted] (30,-19) -- (30,0);
  \draw (30,-19) -- (65,-19);
  \node[edge label] at (-5,-29) {$e_{5}$};
  \node[edge label] at (40,-9) {$e_{9}$};
  \node[edge label] at (48,-29) {$e_{10}$};
  \draw (-30,0) -- (30,0);
  \node[edge label] at (0,12) {$e_{6}$};
  \draw (-55,0) -- (-30,0);
  \node[edge label] at (-42.5,-10) {$e_{7}$};
  \node[panel label] at (0,46) {$B_{3}$};
\end{scope}

% B_4: spanning circuit.
\begin{scope}[shift={(470,94)}]
  \draw (-30,-22) -- (-53,-43);
  \draw (-30,22) -- (-53,43);
  \node[edge label] at (-61,-49) {$e_{1}$};
  \node[edge label] at (-61,49) {$e_{4}$};
  \draw (30,-22) -- (54,-28);
  \draw (30,22) -- (53,43);
  \node[edge label] at (64,-31) {$e_{2}$};
  \node[edge label] at (61,49) {$e_{3}$};
  \draw (-30,-22) .. controls (-24,-41) and (-6,-41) .. (30,-41);
  \draw[contracted] (30,-41) -- (30,-22);
  \draw (30,-41) -- (65,-41);
  \node[edge label] at (-5,-51) {$e_{5}$};
  \node[edge label] at (40,-31) {$e_{9}$};
  \node[edge label] at (48,-51) {$e_{10}$};
  \draw (-30,22) -- (30,22);
  \node[edge label] at (0,33) {$e_{6}$};
  \draw (-30,-22) -- (-30,22);
  \draw (30,-22) -- (30,22);
  \node[edge label] at (-43,0) {$e_{7}$};
  \node[edge label] at (43,0) {$e_{8}$};
  \node[panel label] at (0,64) {$B_{4}$};
\end{scope}

% B_5: spanning circuit.
\begin{scope}[shift={(470,245)}]
  \draw (-30,-22) -- (-53,-43);
  \draw (-30,22) -- (-53,43);
  \node[edge label] at (-61,-49) {$e_{1}$};
  \node[edge label] at (-61,49) {$e_{4}$};
  \draw (30,-22) -- (53,-43);
  \draw (30,22) -- (54,28);
  \node[edge label] at (61,-49) {$e_{2}$};
  \node[edge label] at (64,31) {$e_{3}$};
  \draw (-30,22) .. controls (-24,41) and (-6,41) .. (30,41);
  \draw[contracted] (30,41) -- (30,22);
  \draw (30,41) -- (65,41);
  \node[edge label] at (-5,51) {$e_{5}$};
  \node[edge label] at (40,31) {$e_{9}$};
  \node[edge label] at (48,51) {$e_{10}$};
  \draw (-30,-22) -- (30,-22);
  \node[edge label] at (0,-33) {$e_{6}$};
  \draw (-30,-22) -- (-30,22);
  \draw (30,-22) -- (30,22);
  \node[edge label] at (-43,0) {$e_{7}$};
  \node[edge label] at (43,0) {$e_{8}$};
  \node[panel label] at (0,76) {$B_{5}$};
\end{scope}

\end{tikzpicture}}
    \caption{The wall $V_{2,2}^{f_2}$ and its five local
    resolutions. The dotted edge $e_9$ is a contracted edge. }
    \label{fig:flatcycleoptions-f2}
\end{figure}
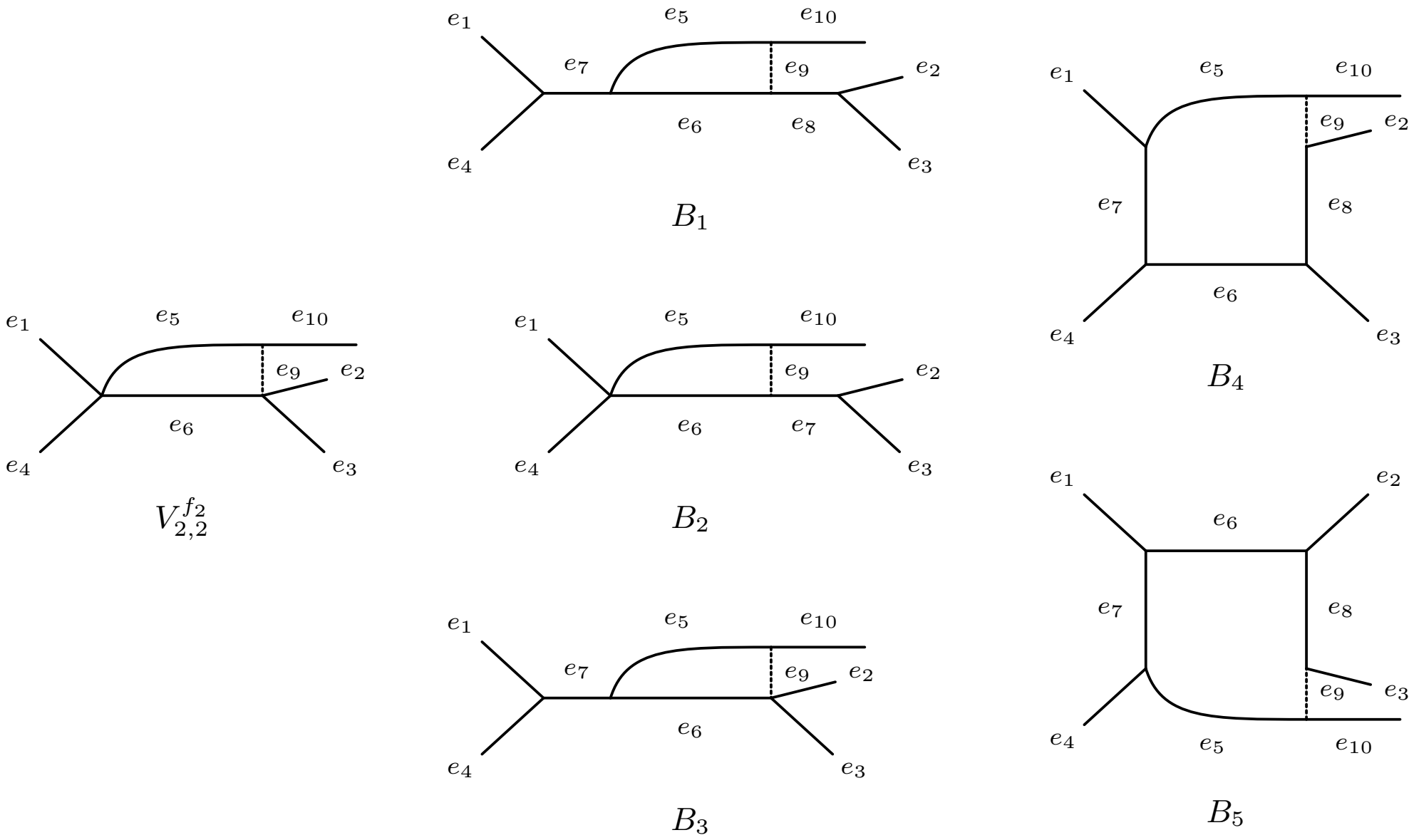

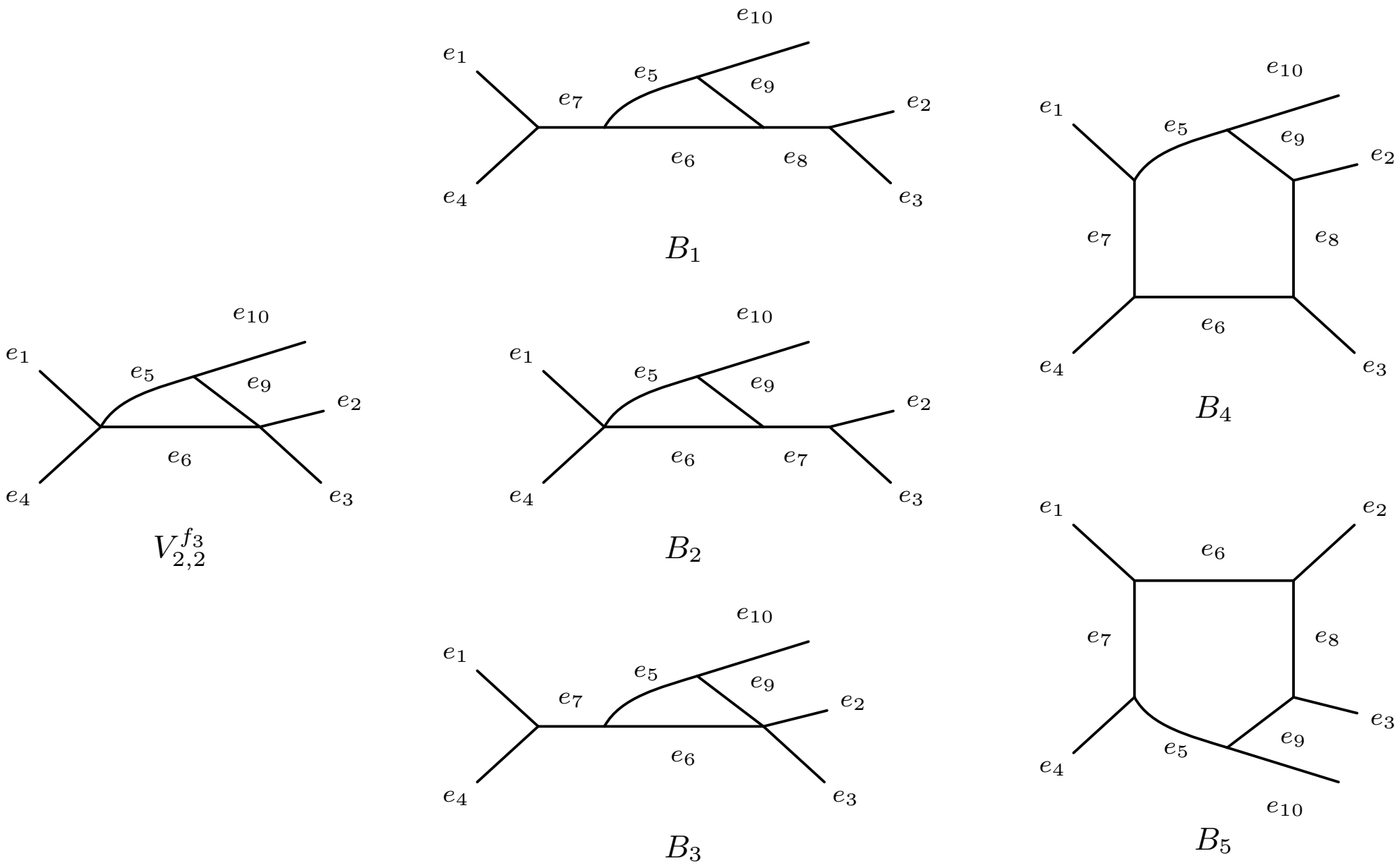
\begin{figure}[htbp]
    \centering
     \resizebox{.8\textwidth}{!}{% Matching wall and resolution figure for the uploaded f_1 diagram.
% Input this file with \inputTikZ; only the tikz package is required.
% e_7,e_8 are resolving edges.  The old e_5 arc is replaced by
% e_5--Z--e_9, with exterior branch e_10 at the trivalent vertex Z.
% In f_3, all three original circuit edges are noncontracted.
% The drawings separate edges schematically; they are not metric images.
\begin{tikzpicture}[x=0.75pt,y=0.75pt,yscale=-1,xscale=1,
  line width=0.75pt,line cap=round,line join=round,
  edge label/.style={font=\scriptsize,inner sep=0.75pt},
  panel label/.style={font=\small,inner sep=0.75pt},
  contracted/.style={densely dotted}]

% wall: flat circuit.
\begin{scope}[shift={(80,165)}]
  \draw (-30,0) -- (-53,-21);
  \draw (-30,0) -- (-53,21);
  \node[edge label] at (-61,-27) {$e_{1}$};
  \node[edge label] at (-61,27) {$e_{4}$};
  \draw (30,0) -- (54,-6);
  \draw (30,0) -- (53,21);
  \node[edge label] at (64,-9) {$e_{2}$};
  \node[edge label] at (61,27) {$e_{3}$};
  \draw (-30,0) .. controls (-24,-11) and (-9,-14.6667) .. (5,-19);
  \draw (5,-19) -- (30,0);
  \draw (5,-19) -- (47,-32);
  \node[edge label] at (-14,-20) {$e_{5}$};
  \node[edge label] at (30,-16) {$e_{9}$};
  \node[edge label] at (27,-42) {$e_{10}$};
  \draw (-30,0) -- (30,0);
  \node[edge label] at (0,12) {$e_{6}$};
  \node[panel label] at (0,46) {$V_{2,2}^{f_3}$};
\end{scope}

% B1: flat circuit.
\begin{scope}[shift={(270,52)}]
  \draw (-55,0) -- (-78,-21);
  \draw (-55,0) -- (-78,21);
  \node[edge label] at (-86,-27) {$e_{1}$};
  \node[edge label] at (-86,27) {$e_{4}$};
  \draw (55,0) -- (79,-6);
  \draw (55,0) -- (78,21);
  \node[edge label] at (89,-9) {$e_{2}$};
  \node[edge label] at (86,27) {$e_{3}$};
  \draw (-30,0) .. controls (-24,-11) and (-9,-14.6667) .. (5,-19);
  \draw (5,-19) -- (30,0);
  \draw (5,-19) -- (47,-32);
  \node[edge label] at (-14,-20) {$e_{5}$};
  \node[edge label] at (30,-16) {$e_{9}$};
  \node[edge label] at (27,-42) {$e_{10}$};
  \draw (-30,0) -- (30,0);
  \node[edge label] at (0,12) {$e_{6}$};
  \draw (-55,0) -- (-30,0);
  \node[edge label] at (-42.5,-10) {$e_{7}$};
  \draw (30,0) -- (55,0);
  \node[edge label] at (42.5,12) {$e_{8}$};
  \node[panel label] at (0,46) {$B_{1}$};
\end{scope}

% B2: flat circuit.
\begin{scope}[shift={(270,165)}]
  \draw (-30,0) -- (-53,-21);
  \draw (-30,0) -- (-53,21);
  \node[edge label] at (-61,-27) {$e_{1}$};
  \node[edge label] at (-61,27) {$e_{4}$};
  \draw (55,0) -- (79,-6);
  \draw (55,0) -- (78,21);
  \node[edge label] at (89,-9) {$e_{2}$};
  \node[edge label] at (86,27) {$e_{3}$};
  \draw (-30,0) .. controls (-24,-11) and (-9,-14.6667) .. (5,-19);
  \draw (5,-19) -- (30,0);
  \draw (5,-19) -- (47,-32);
  \node[edge label] at (-14,-20) {$e_{5}$};
  \node[edge label] at (30,-16) {$e_{9}$};
  \node[edge label] at (27,-42) {$e_{10}$};
  \draw (-30,0) -- (30,0);
  \node[edge label] at (0,12) {$e_{6}$};
  \draw (30,0) -- (55,0);
  \node[edge label] at (42.5,12) {$e_{7}$};
  \node[panel label] at (0,46) {$B_{2}$};
\end{scope}

% B3: flat circuit.
\begin{scope}[shift={(270,278)}]
  \draw (-55,0) -- (-78,-21);
  \draw (-55,0) -- (-78,21);
  \node[edge label] at (-86,-27) {$e_{1}$};
  \node[edge label] at (-86,27) {$e_{4}$};
  \draw (30,0) -- (54,-6);
  \draw (30,0) -- (53,21);
  \node[edge label] at (64,-9) {$e_{2}$};
  \node[edge label] at (61,27) {$e_{3}$};
  \draw (-30,0) .. controls (-24,-11) and (-9,-14.6667) .. (5,-19);
  \draw (5,-19) -- (30,0);
  \draw (5,-19) -- (47,-32);
  \node[edge label] at (-14,-20) {$e_{5}$};
  \node[edge label] at (30,-16) {$e_{9}$};
  \node[edge label] at (27,-42) {$e_{10}$};
  \draw (-30,0) -- (30,0);
  \node[edge label] at (0,12) {$e_{6}$};
  \draw (-55,0) -- (-30,0);
  \node[edge label] at (-42.5,-10) {$e_{7}$};
  \node[panel label] at (0,46) {$B_{3}$};
\end{scope}

% B_4: spanning circuit.
\begin{scope}[shift={(470,94)}]
  \draw (-30,-22) -- (-53,-43);
  \draw (-30,22) -- (-53,43);
  \node[edge label] at (-61,-49) {$e_{1}$};
  \node[edge label] at (-61,49) {$e_{4}$};
  \draw (30,-22) -- (54,-28);
  \draw (30,22) -- (53,43);
  \node[edge label] at (64,-31) {$e_{2}$};
  \node[edge label] at (61,49) {$e_{3}$};
  \draw (-30,-22) .. controls (-24,-33) and (-9,-36.6667) .. (5,-41);
  \draw (5,-41) -- (30,-22);
  \draw (5,-41) -- (47,-54);
  \node[edge label] at (-14,-42) {$e_{5}$};
  \node[edge label] at (30,-38) {$e_{9}$};
  \node[edge label] at (27,-64) {$e_{10}$};
  \draw (-30,22) -- (30,22);
  \node[edge label] at (0,33) {$e_{6}$};
  \draw (-30,-22) -- (-30,22);
  \draw (30,-22) -- (30,22);
  \node[edge label] at (-43,0) {$e_{7}$};
  \node[edge label] at (43,0) {$e_{8}$};
  \node[panel label] at (0,64) {$B_{4}$};
\end{scope}

% B_5: spanning circuit.
\begin{scope}[shift={(470,245)}]
  \draw (-30,-22) -- (-53,-43);
  \draw (-30,22) -- (-53,43);
  \node[edge label] at (-61,-49) {$e_{1}$};
  \node[edge label] at (-61,49) {$e_{4}$};
  \draw (30,-22) -- (53,-43);
  \draw (30,22) -- (54,28);
  \node[edge label] at (61,-49) {$e_{2}$};
  \node[edge label] at (64,31) {$e_{3}$};
  \draw (-30,22) .. controls (-24,33) and (-9,36.6667) .. (5,41);
  \draw (5,41) -- (30,22);
  \draw (5,41) -- (47,54);
  \node[edge label] at (-14,42) {$e_{5}$};
  \node[edge label] at (30,38) {$e_{9}$};
  \node[edge label] at (27,64) {$e_{10}$};
  \draw (-30,-22) -- (30,-22);
  \node[edge label] at (0,-33) {$e_{6}$};
  \draw (-30,-22) -- (-30,22);
  \draw (30,-22) -- (30,22);
  \node[edge label] at (-43,0) {$e_{7}$};
  \node[edge label] at (43,0) {$e_{8}$};
  \node[panel label] at (0,76) {$B_{5}$};
\end{scope}

\end{tikzpicture}}
    \caption{The wall $V_{2,2}^{f_3}$ and its five local
    resolutions.}
    \label{fig:flatcycleoptions-f3}
\end{figure}

\paragraph{The flat cycle types $f_2$ and $f_3$.}
Moving to the alternate flat cycle types $f_2$ and $f_3$, $V_{2,2}^{f_i}$ has similar five local resolution patterns $B_1,\ldots,B_5$, shown in figures \ref{fig:flatcycleoptions-f2} ($i=2)$ and \ref{fig:flatcycleoptions-f3} $(i=3)$.
The circuit in the codimension $1$ case now consists of $e_5,e_6,e_9$, with the additional branch $e_{10}$; in type $f_2$, $e_9$ remains contracted in every
resolution. 

For these types, retain the additional circuit-edge column $l_9$
in each matrix $B_1,\ldots,B_5$. Writing the oriented direction
of $e_9$ as $w_3(1,0)$, the horizontal cycle equation becomes
\[
w_1l_5-w_2l_6+w_3l_9=0,
\]
and we know
$v_2+v_3=(w_2+w_3)(1,0)$.
For $f_2$, we have $w_3=0$, but $l_9$ still contributes to
stabilization. Include the evaluation rows for markings behind
$e_{10}$ throughout.

In subcases~(1),
the additional column is
\[
q_9=
\begin{pmatrix}
0\\ w_3u\\ w_3u\\ 0\\ 0\\ 1\\ 0\\ w_3
\end{pmatrix},
\]
where the rows are the evaluation groups behind
$e_1,e_2,e_3,e_4,e_{10}$, followed by the two cycle-length
rows and the horizontal cycle equation.
In particular, this column is retained when $w_3=0$.

Set $a=|v_{1,2}|$ and $b=|v_{2,2}|$, and write the reduced matrices
as $A_i=(Q\mid c_i)$, where $Q$ contains the common columns. After the same determinant reductions, let $c_i$ denote
the remaining new-edge column for $B_i$. Using balancing,
the weighted column
\[
c_1+(a-1)c_2+(b-1)c_3+bc_4+bc_5
\]
is eliminated by column operations using the common old
columns, including $q_9$. Multilinearity therefore gives
\[
\det A_1+(a-1)\det A_2+(b-1)\det A_3
+b\det A_4+b\det A_5=0.
\]
The same sign argument proves invariance. Subcases (3) and (4) follow from the same argument. 

In subcase~(2), after expansions, the same matrix as in $f_1$ case, now including $l_9$, remains in $B_1,B_3,B_4,B_5$.
Let $D_\gamma$ be the absolute value of its determinant.
\[
|\det B_1|=|\det B_3|=D,\qquad
|\det B_4|=|\det B_5|=bD.
\]
The type $B_2$ still maps to the target wall, and the weighted comparison remains
\[
2\bigl(D+(b-1)D\bigr)=bD+bD.
\]
This proves invariance for both additional flat loop types. The same
column calculation covers markings behind $e_{10}$ or on
$e_9$, using their corresponding stabilization entries.

 \subsection{Case $(V^c)$: $6$-valent vertex with a contracted loop}
\label{sec:case-C}

\begin{figure}[h]
    \centering
     \resizebox{.8\textwidth}{!}{\input{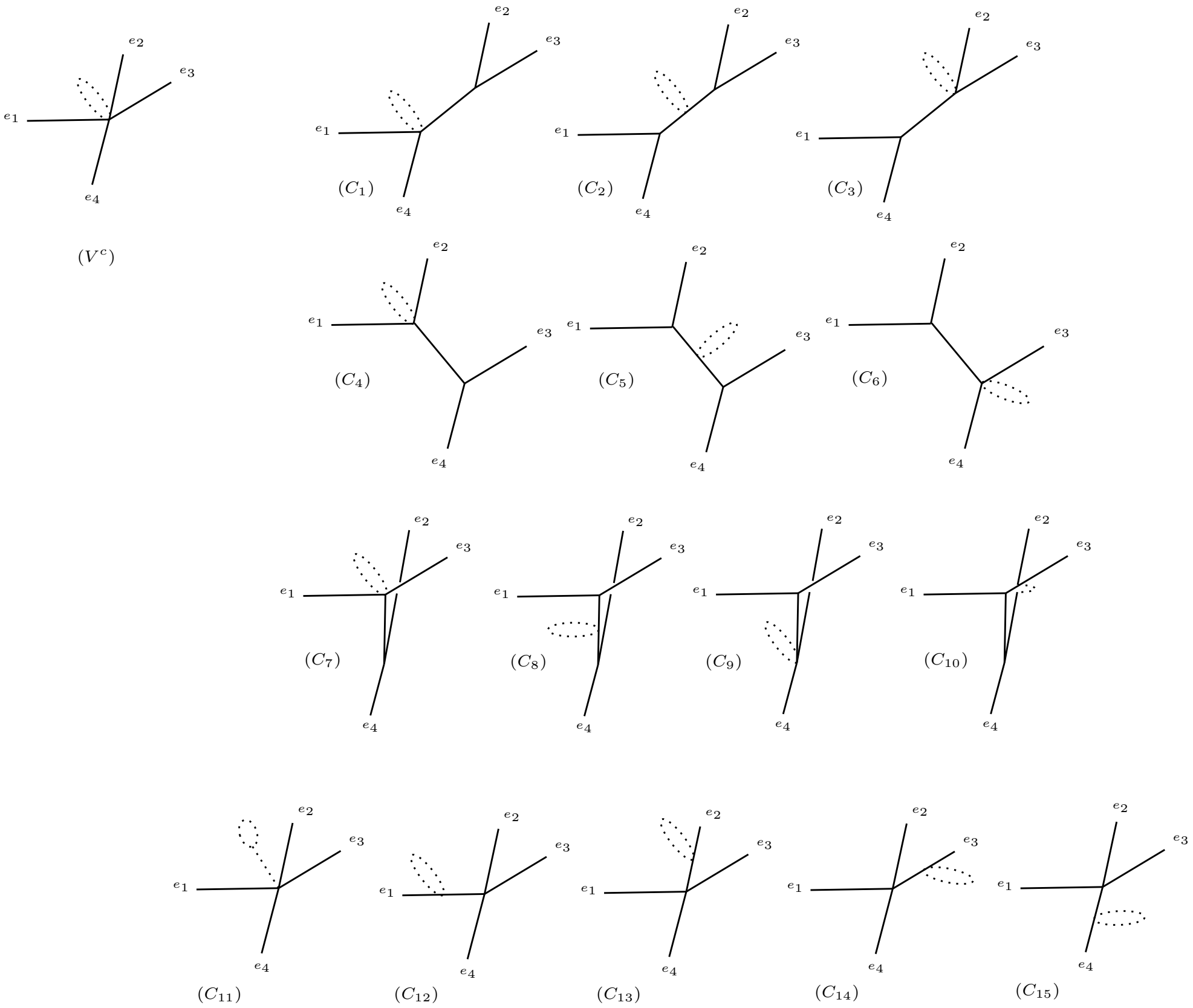}}
    \caption{The fifteen local resolutions of case $(V^c)$.}
    \label{fig:caseCresolutions}
\end{figure}

We use the notation and matrix conventions from the previous case. The directions
point outward from the unresolved vertex and satisfy
\[
 v_1+v_2+v_3+v_4=0.
\]
We write $w_v$ for the lattice weight of a direction vector $v$ and use the
direction configuration in Figure~\ref{fig:caseCresolutions}, with
\[
 \det(v_3,v_2)>0,\qquad
 \det(v_3,v_1)>0,\qquad
 \det(v_4,v_2)>0.
\]
There are two subcases, according to whether marked points $1$ and $2$
lie behind different edges or behind the same edge.

\paragraph{Subcase $(1)$.}
Assume that marked points $1$ and $2$ are behind $e_1$ and $e_4$,
respectively. The relevant resolutions are
$C_2,C_3,C_{10},C_{11},C_{13},C_{14}$.
Let $M$ be their common evaluation block, with the columns of the new edges
and the contracted loop omitted. Expanding along the length and
well-spacedness rows gives absolute determinant $|\det(M)|$ for all these
types except $C_{10}$. For $C_{10}$, the remaining local block is
\[
 \begin{pmatrix}
   -v_2&v_3&0&v_1+v_3\\
   0&0&0&1\\
   1&1&1&0
 \end{pmatrix},
\]
where the first displayed row represents two scalar rows. Its absolute
determinant is $\det(v_3,v_2)$.

The remaining local factors satisfy
\[
\begin{aligned}
 &\frac{w_{v_1+v_4}-1}{2}
 +\left(\frac{\det(v_3,v_2)-w_{v_2}-w_{v_3}-w_{v_1+v_4}}{2}+1\right)\\
 &\qquad+\frac12+\frac{w_{v_2}-1}{2}+\frac{w_{v_3}-1}{2}
 =\frac{\det(v_3,v_2)}{2}.
\end{aligned}
\]
The types other than $C_{10}$ map to the loop-with-bridge target, with
$b_\sigma(W)=2$, while $C_{10}$ maps to the banana target, with one
compatible graph identification near this wall. Thus both sides contribute
$\det(v_3,v_2)|\det(M)|$.

\paragraph{Subcase $(2)$.}
Assume that both marked points are behind $e_1$. We take marked point $1$
as the root. As in case $(B)$, $\beta$ records the coefficients of the
unchanged edges in the bridge length. All fifteen resolutions are relevant
to this local comparison. They map to the loop-with-bridge target, so the
common factor $b_\sigma(W)=2$ can be suppressed.

After removing the cycle-length row and the column $l_7$, we arrange the
reduced matrices as follows:
\begin{center}
{%
\begin{tabular}{c|cccccc|c}
 & root vertex & $l_1$ & $l_2$ & $l_3$ & $l_4$ & other edges & $c_i$\\
\hline
marked points behind $e_1$ & $E_2$ & $0$ & $0$ & $0$ & $0$ & $*$ & $0$\\
marked points behind $e_2$ & $E_2$ & $-v_1$ & $v_2$ & $0$ & $0$ & $*$ & $*$\\
marked points behind $e_3$ & $E_2$ & $-v_1$ & $0$ & $v_3$ & $0$ & $*$ & $*$\\
marked points behind $e_4$ & $E_2$ & $-v_1$ & $0$ & $0$ & $v_4$ & $*$ & $*$\\
bridge length & $0$ & $1$ & $0$ & $0$ & $0$ & $\beta$ & $*$
\end{tabular}}
\end{center}

For $C_2,C_5,C_8$, well-spacedness gives $l_5=l_6$, so the two new columns
are replaced by their sum. For $C_{10}$, expansion along the cycle equations
gives coefficients
\[
 \det(v_3,v_1),\qquad \det(v_4,v_2),\qquad \det(v_3,v_2)
\]
for the minors retaining $l_5,l_6,l_8$, respectively. The first two minors
vanish because their last columns equal the common $l_2$ and $l_3$ columns.
We absorb the coefficient of the remaining minor into its prefactor.

The last columns and remaining prefactors are listed below. The first
evaluation block is zero in every column and is omitted from the table.
The entries headed $e_j$ refer to marked points behind that edge.
\begin{center}
{%
\renewcommand{\arraystretch}{1.4}
\begin{tabular}{c|cccc|c}
type & $e_2$ & $e_3$ & $e_4$ & bridge & prefactor $w_i$\\
\hline
$C_1$ & $-v_1-v_4$ & $-v_1-v_4$ & $0$ & $0$
 & $\frac{\det(v_1,v_4)-w_{v_1}-w_{v_4}-w_{v_1+v_4}}{2}+1$\\
$C_2$ & $-2v_1-2v_4$ & $-2v_1-2v_4$ & $0$ & $1$
 & $\frac{w_{v_1+v_4}-1}{2}$\\
$C_3$ & $-v_1-v_4$ & $-v_1-v_4$ & $0$ & $1$
 & $\frac{\det(v_3,v_2)-w_{v_2}-w_{v_3}-w_{v_1+v_4}}{2}+1$\\
$C_4$ & $0$ & $-v_1-v_2$ & $-v_1-v_2$ & $0$
 & $\frac{\det(v_2,v_1)-w_{v_1}-w_{v_2}-w_{v_1+v_2}}{2}+1$\\
$C_5$ & $0$ & $-2v_1-2v_2$ & $-2v_1-2v_2$ & $1$
 & $\frac{w_{v_1+v_2}-1}{2}$\\
$C_6$ & $0$ & $-v_1-v_2$ & $-v_1-v_2$ & $1$
 & $\frac{\det(v_4,v_3)-w_{v_3}-w_{v_4}-w_{v_1+v_2}}{2}+1$\\
$C_7$ & $-v_1-v_3$ & $0$ & $-v_1-v_3$ & $0$
 & $\frac{\det(v_3,v_1)-w_{v_1}-w_{v_3}-w_{v_1+v_3}}{2}+1$\\
$C_8$ & $-2v_1-2v_3$ & $0$ & $-2v_1-2v_3$ & $1$
 & $\frac{w_{v_1+v_3}-1}{2}$\\
$C_9$ & $-v_1-v_3$ & $0$ & $-v_1-v_3$ & $1$
 & $\frac{\det(v_4,v_2)-w_{v_2}-w_{v_4}-w_{v_1+v_3}}{2}+1$\\
$C_{10}$ & $-v_1-v_3$ & $0$ & $-v_1-v_3$ & $0$
 & $\det(v_3,v_2)$\\
$C_{11}$ & $0$ & $0$ & $0$ & $1$ & $\frac12$\\
$C_{12}$ & $-v_1$ & $-v_1$ & $-v_1$ & $0$ & $\frac{w_{v_1}-1}{2}$\\
$C_{13}$ & $v_2$ & $0$ & $0$ & $1$ & $\frac{w_{v_2}-1}{2}$\\
$C_{14}$ & $0$ & $v_3$ & $0$ & $1$ & $\frac{w_{v_3}-1}{2}$\\
$C_{15}$ & $0$ & $0$ & $v_4$ & $1$ & $\frac{w_{v_4}-1}{2}$
\end{tabular}}
\end{center}

Write $\operatorname{col}_{l_j}$ for the common column corresponding to
$l_j$. Collecting the terms in the table and using balancing gives
\[
 \sum_{i=1}^{15}w_i c_i
 =\frac12\sum_{j=1}^{4}
 \left(
   \det(v_1,v_4)+\det(v_3,v_2)
   -\sum_{\substack{k=1\\k\ne j}}^{4}w_{v_k}+1
 \right)\operatorname{col}_{l_j}.
\]
Thus the weighted last column becomes zero after subtracting the displayed
multiples of the common columns. Multilinearity gives the required weighted
signed determinant identity.

For $C_{10}$, the cycle equations give
\[
 l_5=\frac{\det(v_3,v_1)}{\det(v_3,v_2)}l_8,
 \qquad
 l_6=\frac{\det(v_4,v_2)}{\det(v_3,v_2)}l_8.
\]
Both ratios are positive in the chosen direction configuration. Hence the
reduced matrices use positive transverse parameters: $l_5$ for the
one-edge and well-spaced resolutions, and $l_8$ for $C_{10}$.
The Cramer's-rule argument at the start of the section therefore gives
equality of the contributions on the two sides of the wall.

Having illustrated the matrix computations in cases $(V_{2,2}^{f_i})$ and $(V^c)$,
we treat the remaining cases more briefly. For each case, we give one
representative placement of marked points $1$ and $2$ and one representative case for all possible $\gamma$ for $V^\gamma$ and $R^\gamma$. We display only
the columns that differ between the resolutions and the remaining
multiplicity factors.

For any fixed placement of the retained markings, the columns
corresponding to unchanged edges agree across the resolutions.
The evaluation rows are determined by paths from the root, and the
two length rows are determined by stabilization after forgetting
the other markings. We remove the cycle and well-spacedness equations
using the same reductions as above.

For each of the other marking placements, the corresponding weighted
sum of the differing columns also becomes zero after adding multiples
of the common columns. We omit these repeated calculations.
After choosing positive transverse parameters, the argument at the
start of this section gives equality of the contributions across
the wall. Graph identifications are counted through $b_\sigma(W)$,
as before.

\subsubsection{Subcase: $2$ edges with a contracted loop at their intersection}

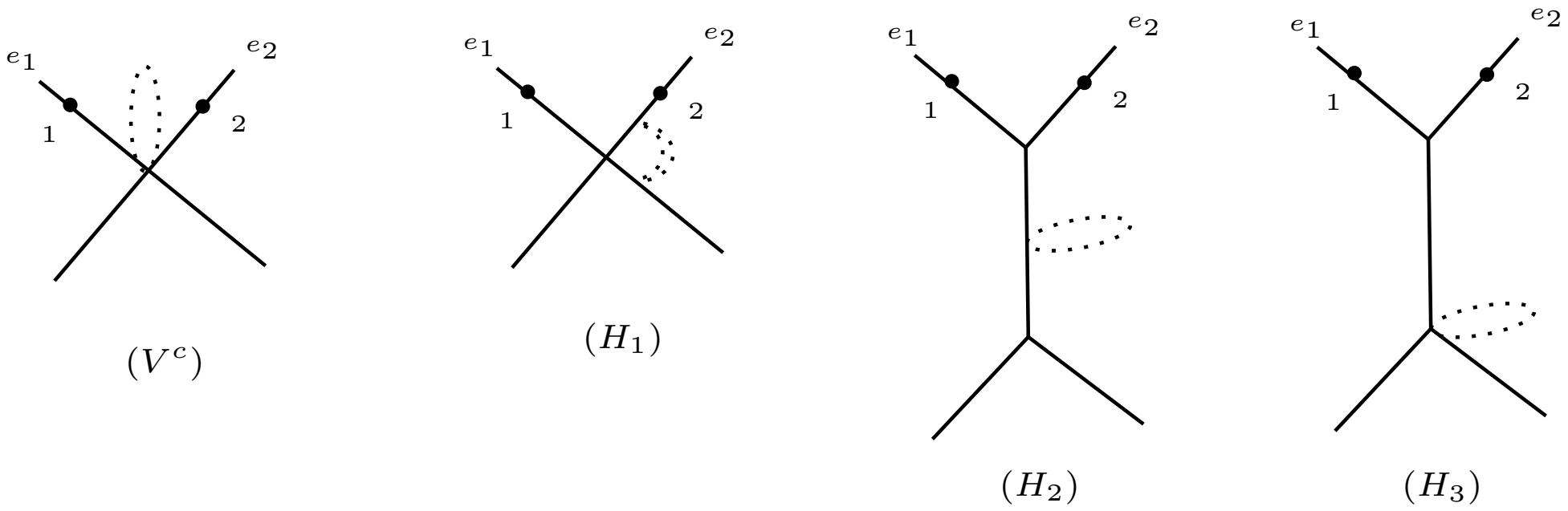
\begin{figure}[htbp]
    \centering
     \resizebox{.8\textwidth}{!}{\tikzset{every picture/.style={line width=0.75pt}} %set default line width to 0.75pt        

\begin{tikzpicture}[x=0.75pt,y=0.75pt,yscale=-1,xscale=1]
%uncomment if require: \path (0,796); %set diagram left start at 0, and has height of 796

%Straight Lines [id:da4881721448871722] 
\draw    (107.12,94.69) -- (45,44) ;
%Straight Lines [id:da2432401029025083] 
\draw    (49.21,98.81) -- (98.51,40.89) ;
%Shape: Arc [id:dp5111188197649716] 
\draw  [draw opacity=0][dash pattern={on 0.84pt off 2.51pt}] (73.8,68.7) .. controls (71.77,68.17) and (70.16,61.93) .. (70.16,54.31) .. controls (70.16,46.35) and (71.92,39.9) .. (74.08,39.9) .. controls (76.24,39.9) and (78,46.35) .. (78,54.32) .. controls (77.99,61.93) and (76.39,68.16) .. (74.36,68.69) -- (74.08,54.32) -- cycle ; \draw  [dash pattern={on 0.84pt off 2.51pt}] (73.8,68.7) .. controls (71.77,68.17) and (70.16,61.93) .. (70.16,54.31) .. controls (70.16,46.35) and (71.92,39.9) .. (74.08,39.9) .. controls (76.24,39.9) and (78,46.35) .. (78,54.32) .. controls (77.99,61.93) and (76.39,68.16) .. (74.36,68.69) ;  
%Shape: Circle [id:dp3376673209202895] 
\draw  [fill={rgb, 255:red, 0; green, 0; blue, 0 }  ,fill opacity=1 ] (52,50.5) .. controls (52,49.67) and (52.67,49) .. (53.5,49) .. controls (54.33,49) and (55,49.67) .. (55,50.5) .. controls (55,51.33) and (54.33,52) .. (53.5,52) .. controls (52.67,52) and (52,51.33) .. (52,50.5) -- cycle ;
%Shape: Circle [id:dp9620951398050537] 
\draw  [fill={rgb, 255:red, 0; green, 0; blue, 0 }  ,fill opacity=1 ] (88.4,50.9) .. controls (88.4,50.07) and (89.07,49.4) .. (89.9,49.4) .. controls (90.73,49.4) and (91.4,50.07) .. (91.4,50.9) .. controls (91.4,51.73) and (90.73,52.4) .. (89.9,52.4) .. controls (89.07,52.4) and (88.4,51.73) .. (88.4,50.9) -- cycle ;
%Straight Lines [id:da03222831183447139] 
\draw    (232.72,91.09) -- (170.6,40.4) ;
%Straight Lines [id:da44166855377174175] 
\draw    (174.81,95.21) -- (224.11,37.29) ;
%Shape: Circle [id:dp5365755460218173] 
\draw  [fill={rgb, 255:red, 0; green, 0; blue, 0 }  ,fill opacity=1 ] (177.6,46.9) .. controls (177.6,46.07) and (178.27,45.4) .. (179.1,45.4) .. controls (179.93,45.4) and (180.6,46.07) .. (180.6,46.9) .. controls (180.6,47.73) and (179.93,48.4) .. (179.1,48.4) .. controls (178.27,48.4) and (177.6,47.73) .. (177.6,46.9) -- cycle ;
%Shape: Circle [id:dp9011571911124125] 
\draw  [fill={rgb, 255:red, 0; green, 0; blue, 0 }  ,fill opacity=1 ] (214,47.3) .. controls (214,46.47) and (214.67,45.8) .. (215.5,45.8) .. controls (216.33,45.8) and (217,46.47) .. (217,47.3) .. controls (217,48.13) and (216.33,48.8) .. (215.5,48.8) .. controls (214.67,48.8) and (214,48.13) .. (214,47.3) -- cycle ;
%Shape: Arc [id:dp6634042822787242] 
\draw  [draw opacity=0][dash pattern={on 0.84pt off 2.51pt}] (211.02,56.28) .. controls (214.37,57.38) and (216.55,60.7) .. (216.08,64.3) .. controls (215.59,67.95) and (212.52,70.66) .. (208.93,70.84) -- (208.59,63.37) -- cycle ; \draw  [dash pattern={on 0.84pt off 2.51pt}] (211.02,56.28) .. controls (214.37,57.38) and (216.55,60.7) .. (216.08,64.3) .. controls (215.59,67.95) and (212.52,70.66) .. (208.93,70.84) ;  
%Shape: Arc [id:dp8970529883450287] 
\draw  [draw opacity=0][dash pattern={on 0.84pt off 2.51pt}] (210.82,55.56) .. controls (215.93,56.78) and (219.47,60.63) .. (218.93,64.68) .. controls (218.47,68.15) and (215.14,70.76) .. (210.87,71.38) -- (208.15,63.34) -- cycle ; \draw  [dash pattern={on 0.84pt off 2.51pt}] (210.82,55.56) .. controls (215.93,56.78) and (219.47,60.63) .. (218.93,64.68) .. controls (218.47,68.15) and (215.14,70.76) .. (210.87,71.38) ;  
%Straight Lines [id:da6409179968712793] 
\draw    (315.8,62.2) -- (285.3,36.85) ;
%Straight Lines [id:da7352864111197343] 
\draw    (315.8,62.2) -- (340.51,34.39) ;
%Shape: Arc [id:dp44598306607458804] 
\draw  [draw opacity=0][dash pattern={on 0.84pt off 2.51pt}] (316.15,88.22) .. controls (316.3,86.13) and (322.15,83.43) .. (329.64,82.06) .. controls (337.47,80.63) and (344.14,81.2) .. (344.53,83.32) .. controls (344.92,85.45) and (338.88,88.34) .. (331.05,89.77) .. controls (323.56,91.13) and (317.14,90.68) .. (316.25,88.78) -- (330.35,85.91) -- cycle ; \draw  [dash pattern={on 0.84pt off 2.51pt}] (316.15,88.22) .. controls (316.3,86.13) and (322.15,83.43) .. (329.64,82.06) .. controls (337.47,80.63) and (344.14,81.2) .. (344.53,83.32) .. controls (344.92,85.45) and (338.88,88.34) .. (331.05,89.77) .. controls (323.56,91.13) and (317.14,90.68) .. (316.25,88.78) ;  
%Shape: Circle [id:dp2394748081857211] 
\draw  [fill={rgb, 255:red, 0; green, 0; blue, 0 }  ,fill opacity=1 ] (294,44) .. controls (294,43.17) and (294.67,42.5) .. (295.5,42.5) .. controls (296.33,42.5) and (297,43.17) .. (297,44) .. controls (297,44.83) and (296.33,45.5) .. (295.5,45.5) .. controls (294.67,45.5) and (294,44.83) .. (294,44) -- cycle ;
%Shape: Circle [id:dp22241793043277613] 
\draw  [fill={rgb, 255:red, 0; green, 0; blue, 0 }  ,fill opacity=1 ] (330.4,44.4) .. controls (330.4,43.57) and (331.07,42.9) .. (331.9,42.9) .. controls (332.73,42.9) and (333.4,43.57) .. (333.4,44.4) .. controls (333.4,45.23) and (332.73,45.9) .. (331.9,45.9) .. controls (331.07,45.9) and (330.4,45.23) .. (330.4,44.4) -- cycle ;
%Straight Lines [id:da8765517922019426] 
\draw    (315.8,62.2) -- (316.5,114.25) ;
%Straight Lines [id:da4873388829855273] 
\draw    (348.12,138.19) -- (316.5,114.25) ;
%Straight Lines [id:da4402623857600946] 
\draw    (290.21,142.31) -- (316.5,114.25) ;
%Straight Lines [id:da6672762857968273] 
\draw    (426.3,59.95) -- (395.8,34.6) ;
%Straight Lines [id:da8841313448648587] 
\draw    (426.3,59.95) -- (451.01,32.14) ;
%Shape: Arc [id:dp7929366944297318] 
\draw  [draw opacity=0][dash pattern={on 0.84pt off 2.51pt}] (427,112) .. controls (427.15,109.91) and (433,107.21) .. (440.49,105.84) .. controls (448.33,104.41) and (454.99,104.97) .. (455.38,107.1) .. controls (455.77,109.23) and (449.73,112.11) .. (441.9,113.54) .. controls (434.41,114.91) and (427.99,114.45) .. (427.1,112.55) -- (441.2,109.69) -- cycle ; \draw  [dash pattern={on 0.84pt off 2.51pt}] (427,112) .. controls (427.15,109.91) and (433,107.21) .. (440.49,105.84) .. controls (448.33,104.41) and (454.99,104.97) .. (455.38,107.1) .. controls (455.77,109.23) and (449.73,112.11) .. (441.9,113.54) .. controls (434.41,114.91) and (427.99,114.45) .. (427.1,112.55) ;  
%Shape: Circle [id:dp7143454136459191] 
\draw  [fill={rgb, 255:red, 0; green, 0; blue, 0 }  ,fill opacity=1 ] (404.5,41.75) .. controls (404.5,40.92) and (405.17,40.25) .. (406,40.25) .. controls (406.83,40.25) and (407.5,40.92) .. (407.5,41.75) .. controls (407.5,42.58) and (406.83,43.25) .. (406,43.25) .. controls (405.17,43.25) and (404.5,42.58) .. (404.5,41.75) -- cycle ;
%Shape: Circle [id:dp7068072338117115] 
\draw  [fill={rgb, 255:red, 0; green, 0; blue, 0 }  ,fill opacity=1 ] (440.9,42.15) .. controls (440.9,41.32) and (441.57,40.65) .. (442.4,40.65) .. controls (443.23,40.65) and (443.9,41.32) .. (443.9,42.15) .. controls (443.9,42.98) and (443.23,43.65) .. (442.4,43.65) .. controls (441.57,43.65) and (440.9,42.98) .. (440.9,42.15) -- cycle ;
%Straight Lines [id:da34908993077878947] 
\draw    (426.3,59.95) -- (427,112) ;
%Straight Lines [id:da8332910609370906] 
\draw    (458.62,135.94) -- (427,112) ;
%Straight Lines [id:da9293805699847969] 
\draw    (400.71,140.06) -- (427,112) ;

% Text Node
\draw (67,115.4) node [anchor=north west][inner sep=0.75pt]  [font=\scriptsize]  {$(V^c)$};
% Text Node
\draw (34,34.4) node [anchor=north west][inner sep=0.75pt]  [font=\tiny]  {$e_{1}$};
% Text Node
\draw (100,31.4) node [anchor=north west][inner sep=0.75pt]  [font=\tiny]  {$e_{2}$};
% Text Node
\draw (44,54.8) node [anchor=north west][inner sep=0.75pt]  [font=\tiny]  {$1$};
% Text Node
\draw (96,52) node [anchor=north west][inner sep=0.75pt]  [font=\tiny]  {$2$};
% Text Node
\draw (192.6,108.8) node [anchor=north west][inner sep=0.75pt]  [font=\scriptsize]  {$( H_{1})$};
% Text Node
\draw (159.6,30.8) node [anchor=north west][inner sep=0.75pt]  [font=\tiny]  {$e_{1}$};
% Text Node
\draw (225.6,27.8) node [anchor=north west][inner sep=0.75pt]  [font=\tiny]  {$e_{2}$};
% Text Node
\draw (169.6,51.2) node [anchor=north west][inner sep=0.75pt]  [font=\tiny]  {$1$};
% Text Node
\draw (221.6,48.4) node [anchor=north west][inner sep=0.75pt]  [font=\tiny]  {$2$};
% Text Node
\draw (307,149.4) node [anchor=north west][inner sep=0.75pt]  [font=\scriptsize]  {$( H_{2})$};
% Text Node
\draw (276,27.9) node [anchor=north west][inner sep=0.75pt]  [font=\tiny]  {$e_{1}$};
% Text Node
\draw (342,24.9) node [anchor=north west][inner sep=0.75pt]  [font=\tiny]  {$e_{2}$};
% Text Node
\draw (286,48.3) node [anchor=north west][inner sep=0.75pt]  [font=\tiny]  {$1$};
% Text Node
\draw (338,45.5) node [anchor=north west][inner sep=0.75pt]  [font=\tiny]  {$2$};
% Text Node
\draw (417.5,149.48) node [anchor=north west][inner sep=0.75pt]  [font=\scriptsize]  {$( H_{3})$};
% Text Node
\draw (386.5,25.65) node [anchor=north west][inner sep=0.75pt]  [font=\tiny]  {$e_{1}$};
% Text Node
\draw (452.5,22.65) node [anchor=north west][inner sep=0.75pt]  [font=\tiny]  {$e_{2}$};
% Text Node
\draw (396.5,46.05) node [anchor=north west][inner sep=0.75pt]  [font=\tiny]  {$1$};
% Text Node
\draw (448.5,43.25) node [anchor=north west][inner sep=0.75pt]  [font=\tiny]  {$2$};

\end{tikzpicture}}
    \caption{The three local resolutions of this subcase of $(V^c)$ containing 2 edges intersecting.}
    \label{fig:caseHres}
\end{figure}

This is a subcase of $V^c$ with only $2$ distinct directions. This case contained $2$ subcases based on the locations of marked points 1 and 2:
\begin{enumerate}
    \item 1 and 2 on different edges 
    \item 1 and 2 on same edge.
\end{enumerate}

Assume that marked points $1$ and $2$ lie on $e_1$ and $e_2$,
respectively, and use marked point $1$ as the root. The lower arms
$e_3,e_4$ have directions $-v_1,-v_2$.
For $H_2$, well-spacedness gives $l_7=l_6$. Adding column $l_7$ to
column $l_6$ and expanding removes this constraint. Expanding along
the two target length rows then leaves the same evaluation matrix for
all three types:
\[
 M=\begin{pmatrix}
 E_2&0&0&0&0&*\\
 E_2&-v_1&v_2&0&0&*\\
 E_2&-v_1&0&-v_1&0&*\\
 E_2&-v_1&0&0&-v_2&*
 \end{pmatrix}.
\]
Consequently, $|\det(H_i)|=|\det(M)|$ for $i=1,2,3$.
We now look at the weights of each type:

\begin{center}
\renewcommand{\arraystretch}{1.8}
\begin{tabular}{c|c}
Type & Weight\\
\hline
$H_1$ &
$\displaystyle
\frac{|\det(v_1,v_2)|-w_{v_1}-w_{v_2}+1}{2}$\\

$H_2$ &
$\displaystyle
\frac{w_{v_1+v_2}-1}{2}$\\

$H_3$ &
$\displaystyle
\frac{|\det(v_1,v_2)|-w_{v_1}-w_{v_2}-w_{v_1+v_2}}{2}+1$
\end{tabular}
\end{center}

Type $H_1$ maps to type (I) and types $H_2$ and $H_3$ map to type (II). Since all determinants are equal, we compare the weights: 
\[\frac{|\det(v_1,v_2)|-w_{v_1}-w_{v_2}+1}{2}=\frac{w_{v_1+v_2}-1}{2}+\frac{|\det(v_1,v_2)|-w_{v_1}-w_{v_2}-w_{v_1+v_2}}{2}+1.\] Therefore this subcase is invariant.

\subsection{Case $(V_{3,1}^{\gamma})$:}

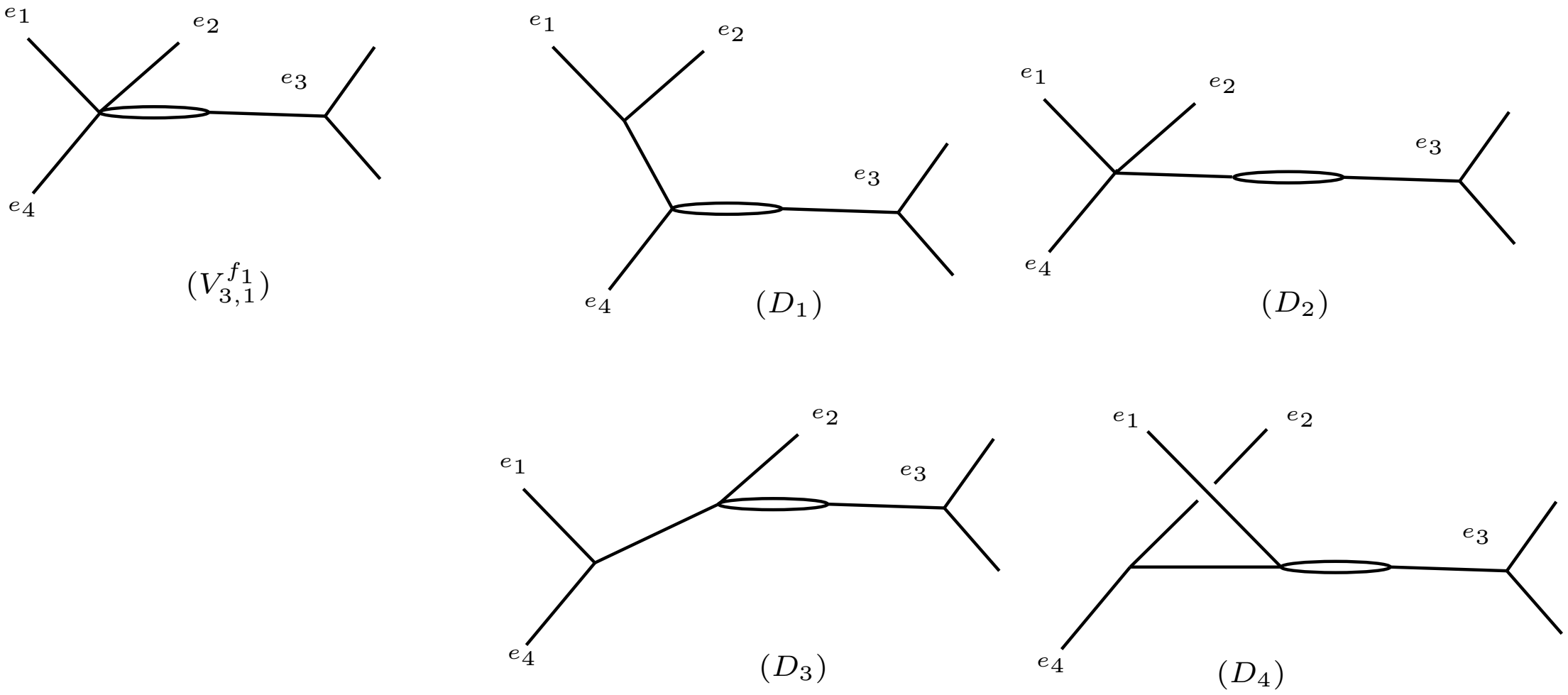
\begin{figure}[htbp]
    \centering
     \resizebox{.9\textwidth}{!}{\tikzset{every picture/.style={line width=0.75pt}} %set default line width to 0.75pt        

\begin{tikzpicture}[x=0.75pt,y=0.75pt,yscale=-1,xscale=1]
%uncomment if require: \path (0,306); %set diagram left start at 0, and has height of 306

%Straight Lines [id:da8889565084033239] 
\draw    (50.15,60.18) -- (27.37,36.67) ;
%Straight Lines [id:da5471517605223698] 
\draw    (75.5,38) -- (50.15,60.18) ;
%Shape: Ellipse [id:dp900124228284341] 
\draw   (50.15,60.18) .. controls (50.15,61.17) and (57.93,61.97) .. (67.52,61.97) .. controls (77.12,61.97) and (84.89,61.17) .. (84.89,60.18) .. controls (84.89,59.19) and (77.12,58.39) .. (67.52,58.39) .. controls (57.93,58.39) and (50.15,59.19) .. (50.15,60.18) -- cycle ;
%Straight Lines [id:da7845555359875016] 
\draw    (84.89,60.18) -- (122,61.4) ;
%Straight Lines [id:da143847290084548] 
\draw    (122,61.4) -- (139.5,81.4) ;
%Straight Lines [id:da4585727369460464] 
\draw    (122,61.4) -- (137.71,39.4) ;
%Straight Lines [id:da9748335061265313] 
\draw    (217.15,62.85) -- (194.37,39.33) ;
%Straight Lines [id:da2766976921025748] 
\draw    (242.5,40.67) -- (217.15,62.85) ;
%Shape: Ellipse [id:dp39798407089880994] 
\draw   (232.49,90.85) .. controls (232.49,91.83) and (240.26,92.63) .. (249.86,92.63) .. controls (259.45,92.63) and (267.23,91.83) .. (267.23,90.85) .. controls (267.23,89.86) and (259.45,89.06) .. (249.86,89.06) .. controls (240.26,89.06) and (232.49,89.86) .. (232.49,90.85) -- cycle ;
%Straight Lines [id:da8122317787566864] 
\draw    (267.23,90.85) -- (304.33,92.07) ;
%Straight Lines [id:da8032772337283657] 
\draw    (304.33,92.07) -- (321.83,112.07) ;
%Straight Lines [id:da9959878095103502] 
\draw    (304.33,92.07) -- (320.04,70.07) ;
%Straight Lines [id:da8043103133545544] 
\draw    (217.15,62.85) -- (232.49,90.85) ;
%Straight Lines [id:da7374496273171649] 
\draw    (373.49,79.51) -- (350.71,56) ;
%Straight Lines [id:da407989642003855] 
\draw    (398.83,57.33) -- (373.49,79.51) ;
%Shape: Ellipse [id:dp9007660061145419] 
\draw   (411.15,80.85) .. controls (411.15,81.83) and (418.93,82.63) .. (428.52,82.63) .. controls (438.12,82.63) and (445.89,81.83) .. (445.89,80.85) .. controls (445.89,79.86) and (438.12,79.06) .. (428.52,79.06) .. controls (418.93,79.06) and (411.15,79.86) .. (411.15,80.85) -- cycle ;
%Straight Lines [id:da5695640152820738] 
\draw    (445.89,80.85) -- (483,82.07) ;
%Straight Lines [id:da46008457165088457] 
\draw    (483,82.07) -- (500.5,102.07) ;
%Straight Lines [id:da6373663275098842] 
\draw    (483,82.07) -- (498.71,60.07) ;
%Straight Lines [id:da9012993268878963] 
\draw    (373.49,79.51) -- (410.59,80.73) ;
%Straight Lines [id:da6242809931648731] 
\draw    (207.82,203.51) -- (185.04,180) ;
%Straight Lines [id:da8673080795056052] 
\draw    (272.5,162.67) -- (247.15,184.85) ;
%Shape: Ellipse [id:dp9574708959582255] 
\draw   (247.15,184.85) .. controls (247.15,185.83) and (254.93,186.63) .. (264.52,186.63) .. controls (274.12,186.63) and (281.89,185.83) .. (281.89,184.85) .. controls (281.89,183.86) and (274.12,183.06) .. (264.52,183.06) .. controls (254.93,183.06) and (247.15,183.86) .. (247.15,184.85) -- cycle ;
%Straight Lines [id:da1732506545711986] 
\draw    (281.89,184.85) -- (319,186.07) ;
%Straight Lines [id:da23333703973395892] 
\draw    (319,186.07) -- (336.5,206.07) ;
%Straight Lines [id:da7624454295048004] 
\draw    (319,186.07) -- (334.71,164.07) ;
%Straight Lines [id:da6772154184372161] 
\draw    (247.15,184.85) -- (207.82,203.51) ;
%Straight Lines [id:da1083884018604876] 
\draw    (426.15,204.85) -- (383.67,161.67) ;
%Straight Lines [id:da2840101167651131] 
\draw    (399.67,183.67) -- (378.15,204.85) ;
%Straight Lines [id:da2395993909389118] 
\draw    (378.15,204.85) -- (356.33,231) ;
%Shape: Ellipse [id:dp4306494354650062] 
\draw   (426.15,204.85) .. controls (426.15,205.83) and (433.93,206.63) .. (443.52,206.63) .. controls (453.12,206.63) and (460.89,205.83) .. (460.89,204.85) .. controls (460.89,203.86) and (453.12,203.06) .. (443.52,203.06) .. controls (433.93,203.06) and (426.15,203.86) .. (426.15,204.85) -- cycle ;
%Straight Lines [id:da8076863507920136] 
\draw    (460.89,204.85) -- (498,206.07) ;
%Straight Lines [id:da17125730805150474] 
\draw    (498,206.07) -- (515.5,226.07) ;
%Straight Lines [id:da5550587046397562] 
\draw    (498,206.07) -- (513.71,184.07) ;
%Straight Lines [id:da32681322826769665] 
\draw    (378.15,204.85) -- (426.15,204.85) ;
%Straight Lines [id:da3008353591920374] 
\draw    (405,178.33) -- (421.67,161) ;
%Straight Lines [id:da7624285398623738] 
\draw    (50.82,59.85) -- (29,86) ;
%Straight Lines [id:da05439248940724606] 
\draw    (232.49,90.85) -- (212.33,116.67) ;
%Straight Lines [id:da7804634616920109] 
\draw    (374.15,78.51) -- (352.33,104.67) ;
%Straight Lines [id:da1517329389566352] 
\draw    (207.82,203.51) -- (186,229.67) ;

% Text Node
\draw (76,106.4) node [anchor=north west][inner sep=0.75pt]  [font=\scriptsize]  {$(V_{3,1}^{f_1})$};
% Text Node
\draw (18,25.4) node [anchor=north west][inner sep=0.75pt]  [font=\tiny]  {$e_{1}$};
% Text Node
\draw (78,28.4) node [anchor=north west][inner sep=0.75pt]  [font=\tiny]  {$e_{2}$};
% Text Node
\draw (106,46.4) node [anchor=north west][inner sep=0.75pt]  [font=\tiny]  {$e_{3}$};
% Text Node
\draw (257,115.4) node [anchor=north west][inner sep=0.75pt]  [font=\scriptsize]  {$( D_{1})$};
% Text Node
\draw (185,28.07) node [anchor=north west][inner sep=0.75pt]  [font=\tiny]  {$e_{1}$};
% Text Node
\draw (245,31.07) node [anchor=north west][inner sep=0.75pt]  [font=\tiny]  {$e_{2}$};
% Text Node
\draw (288.33,77.07) node [anchor=north west][inner sep=0.75pt]  [font=\tiny]  {$e_{3}$};
% Text Node
\draw (418,115.07) node [anchor=north west][inner sep=0.75pt]  [font=\scriptsize]  {$( D_{2})$};
% Text Node
\draw (341.33,44.73) node [anchor=north west][inner sep=0.75pt]  [font=\tiny]  {$e_{1}$};
% Text Node
\draw (401.33,47.73) node [anchor=north west][inner sep=0.75pt]  [font=\tiny]  {$e_{2}$};
% Text Node
\draw (467,67.07) node [anchor=north west][inner sep=0.75pt]  [font=\tiny]  {$e_{3}$};
% Text Node
\draw (175.67,168.73) node [anchor=north west][inner sep=0.75pt]  [font=\tiny]  {$e_{1}$};
% Text Node
\draw (275,153.07) node [anchor=north west][inner sep=0.75pt]  [font=\tiny]  {$e_{2}$};
% Text Node
\draw (303,171.07) node [anchor=north west][inner sep=0.75pt]  [font=\tiny]  {$e_{3}$};
% Text Node
\draw (258.33,231.07) node [anchor=north west][inner sep=0.75pt]  [font=\scriptsize]  {$( D_{3})$};
% Text Node
\draw (404,233.07) node [anchor=north west][inner sep=0.75pt]  [font=\scriptsize]  {$( D_{4})$};
% Text Node
\draw (370.67,154.07) node [anchor=north west][inner sep=0.75pt]  [font=\tiny]  {$e_{1}$};
% Text Node
\draw (426,153.73) node [anchor=north west][inner sep=0.75pt]  [font=\tiny]  {$e_{2}$};
% Text Node
\draw (482,191.07) node [anchor=north west][inner sep=0.75pt]  [font=\tiny]  {$e_{3}$};
% Text Node
\draw (346.67,232.07) node [anchor=north west][inner sep=0.75pt]  [font=\tiny]  {$e_{4}$};
% Text Node
\draw (19.33,87.07) node [anchor=north west][inner sep=0.75pt]  [font=\tiny]  {$e_{4}$};
% Text Node
\draw (202.67,117.73) node [anchor=north west][inner sep=0.75pt]  [font=\tiny]  {$e_{4}$};
% Text Node
\draw (342.67,105.73) node [anchor=north west][inner sep=0.75pt]  [font=\tiny]  {$e_{4}$};
% Text Node
\draw (178.33,229.73) node [anchor=north west][inner sep=0.75pt]  [font=\tiny]  {$e_{4}$};

\end{tikzpicture}}
    \caption{The four local resolutions of case $(V_{3,1}^{f_1})$.}
    \label{fig:caseDresolutions}
\end{figure}
Moving on to case $(V_{3,1}^\gamma)$, we look at the case when $\gamma=f_1$. There are $4$ subcases based on the location of the first two marked points: 
\begin{enumerate}
    \item both $1$ and 2 behind same edge $e_1, e_2, e_4$
    \item both 1 and 2 behind edge $e_3$
    \item 1 and 2 behind different edges of $e_1, e_2, e_4$
    \item 1 behind $e_1, e_2, \text{ or } e_4$ and 2 behind $e_3$
\end{enumerate}

Assume that marked point $1$ is behind $e_1$ and marked point $2$ is
behind $e_4$. We choose the root in the component behind $e_1$.
Let $e_5,e_6$ be the flat-cycle edges and $e_7$ the new edge.
Only $D_2,D_3$ enter the comparison for this placement; $D_1,D_4$ do not
give contributing types of maximal dimension.

The common cycle equation is $w_1l_5-w_2l_6=0$, and the cycle length is
$l_5+l_6$. The two matrices differ only in the following column:
\begin{center}
\begin{tabular}{c|cc}
 & $l_7^{D_2}$ & $l_7^{D_3}$\\
\hline
marked points behind $e_1$ & $0$ & $0$\\
marked points behind $e_2$ & $0$ & $v_2+v_3$\\
marked points behind $e_3$ & $v_3$ & $v_2+v_3$\\
marked points behind $e_4$ & $0$ & $0$\\
cycle length & $0$ & $0$\\
bridge length & $1$ & $1$\\
cycle equation & $0$ & $0$
\end{tabular}
\end{center}
All common columns have zero bridge entry. Expanding along the bridge
length row therefore removes the differing column and gives
\[
 |\det(D_2)|=|\det(D_3)|.
\]

\subsection{Case $(R_{2,2}^\gamma)$:}

Moving on to case $(V_{2,2}^\gamma)$, we look at the case when $\gamma=c$. There are $7$ subcases based on the location of the first two marked points: 
\begin{enumerate}
    \item $1$ and $2$ lying behind edges $e_1$ and $e_4$
    \item $1$ lying behind $e_1$ or $e_4$ and $2$ lying behind $e_2$ or $e_3$ 
    \item $1$ and $2$ lying behind edges $e_2$ and $e_3$
    \item $1$ and $2$ both lying behind same edge $e_1$ or $e_4$
    \item $1$ and $2$ both lying behind same edge $e_2$ or $e_3$
    \item $1$ behind $e_7$ and $2$ behind $e_1$ or $e_4$
    \item $2$ behind $e_7$ and $2$ behind $e_2$ or $e_3$ 
   
\end{enumerate}

\begin{figure}[htbp]
    \centering
     \resizebox{.9\textwidth}{!}{\input{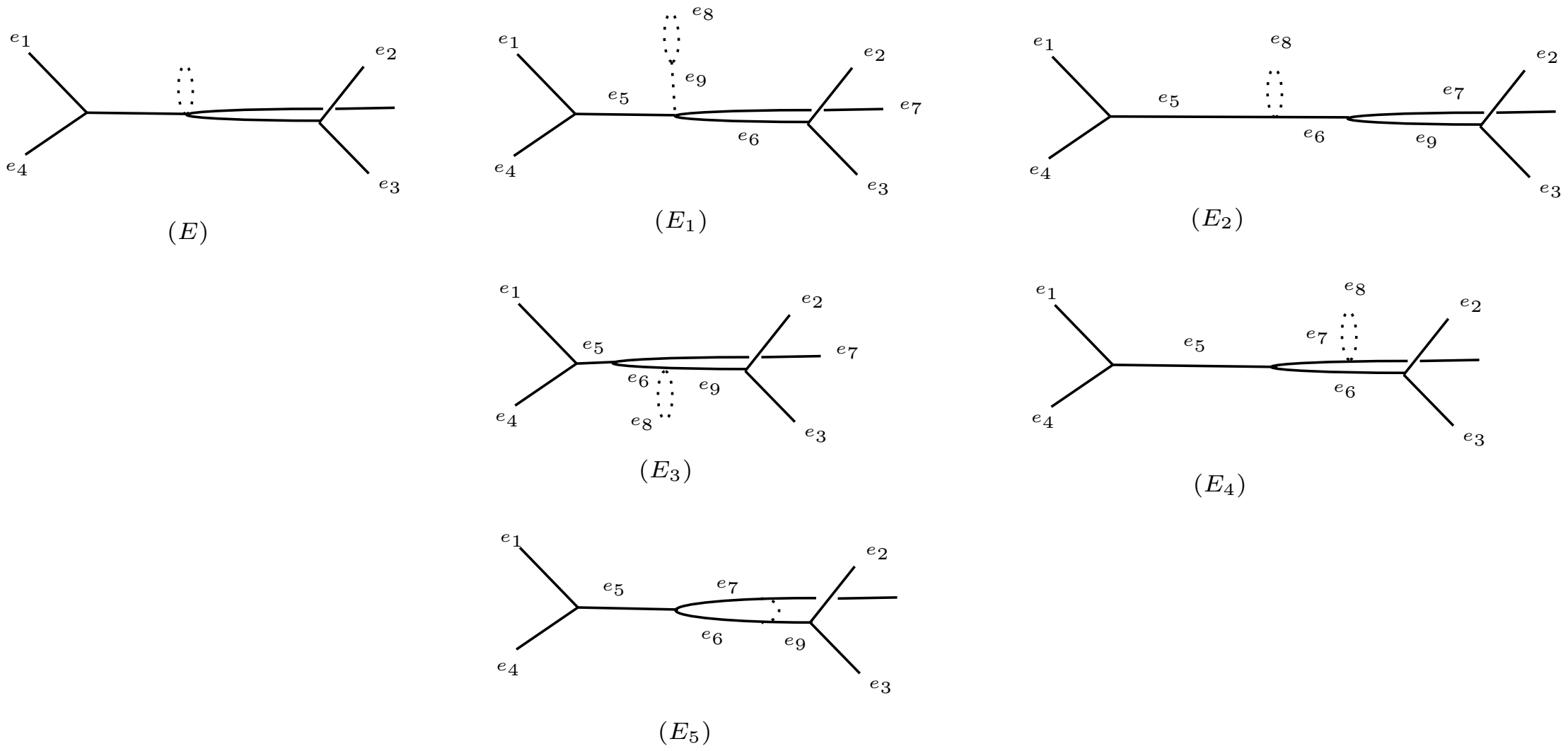}}
    \caption{The five local resolutions of case $(E)$. Note that all of these satisfy a well-spacedness condition, for example in $E_4$ we require $l_5=l_6$.}
    \label{fig:caseEresolutions}
\end{figure}

Assume that marked point $1$ is behind $e_1$ and marked point $2$ is
behind $e_4$. We use marked point $1$ as the root and write
$w=w_1+w_2$ for the horizontal weights in the local picture.
The five remaining local factors are listed below.

The local matrices in the current calculation contain evaluation rows
for a point behind $e_4$ and a point behind $e_3$. Their determinant
factors multiply the common factor
$|v_{3,2}\det(-v_1,v_4)|$. 

By \cite{CK26}, each type contributes with the following weights: 
\begin{itemize}
    \item $E_1: 1/2$
    \item $E_2: \frac{w-1}{2}$
    \item $E_3:\frac{w_1-1}{2}$
    \item $E_4:\frac{w_2-1}{2}=\frac{w-w_1-1}{2}$
    \item $E_5:1.$
\end{itemize}

We now compute the contribution of each type by multiplying each determinant with the respective weight: 
\begin{itemize}
    \item $E_1: \frac{1}{2}(w+w_1)v_{3,2}\cdot \det(-v_1,v_4)$
    \item $E_2: \frac{w-1}{2}(w-w_1)v_{3,2}\cdot \det(-v_1,v_4)$
    \item $E_3:\frac{w_1-1}{2}(w-w_1)v_{3,2}\cdot \det(-v_1,v_4)$
    \item $E_4:\frac{w_2-1}{2}(w+w_1)v_{3,2}\cdot \det(-v_1,v_4)$
    \item $E_5:w_2\cdot w_1\cdot v_{3,2}\cdot \det(-v_1,v_4)$.
\end{itemize}

To make a wall-crossing argument for this subcase, we take a path through the moduli space that keeps the loop length constant and varies the bridge length. When comparing with the bridge length of type $E$, types $E_1, E_3$ and $E_4$ have longer bridge lengths while the rest have shorter. One can compute with the contributions above that the sum of contributions with longer bridge length equals the sum of contributions with shorter bridge length. 

For $R^{f_1}_{2,2}$, resolve the flat four-valent circuit
vertex in the three usual ways. Write $d_1=d_2$ for the
well-spacedness equation at the wall. In the resolution
whose new edge lies outside the circuit, this becomes
$d_1=d_2+t$; in the two circuit-edge resolutions it remains $d_1=d_2$. Eliminating $d_2$ therefore subtracts its old column from the first new-edge column. This cancels the same old column in the ordinary three-resolution column sum, leaving only common columns. Thus case $(V)$ applies, including its comparison when the target changes type.

\subsection{Case $(R_{3,2}^{\gamma})$: $4$-valent vertex adjacent to an edge in the well-spacedness condition}

We look at the case $(R_{3,2}^{f_1})$, which contains 6 subcases based on the locations of marked points 1 and 2:
\begin{enumerate}
    \item both 1 and 2 behind same edge $e_1, e_2, e_4$
    \item both 1 and 2 behind edge $e_3$
    \item 1 and 2 behind different edges of $e_1, e_2, e_4$
    \item 1 behind $e_1, e_2, \text{ or } e_4$ and 2 behind $e_3$
    \item 1 behind $e_1, e_2, \text{ or } e_4$ and 2 on flat cycle 
    \item 1 on flat cycle and 2 behind $e_3$ 
\end{enumerate}
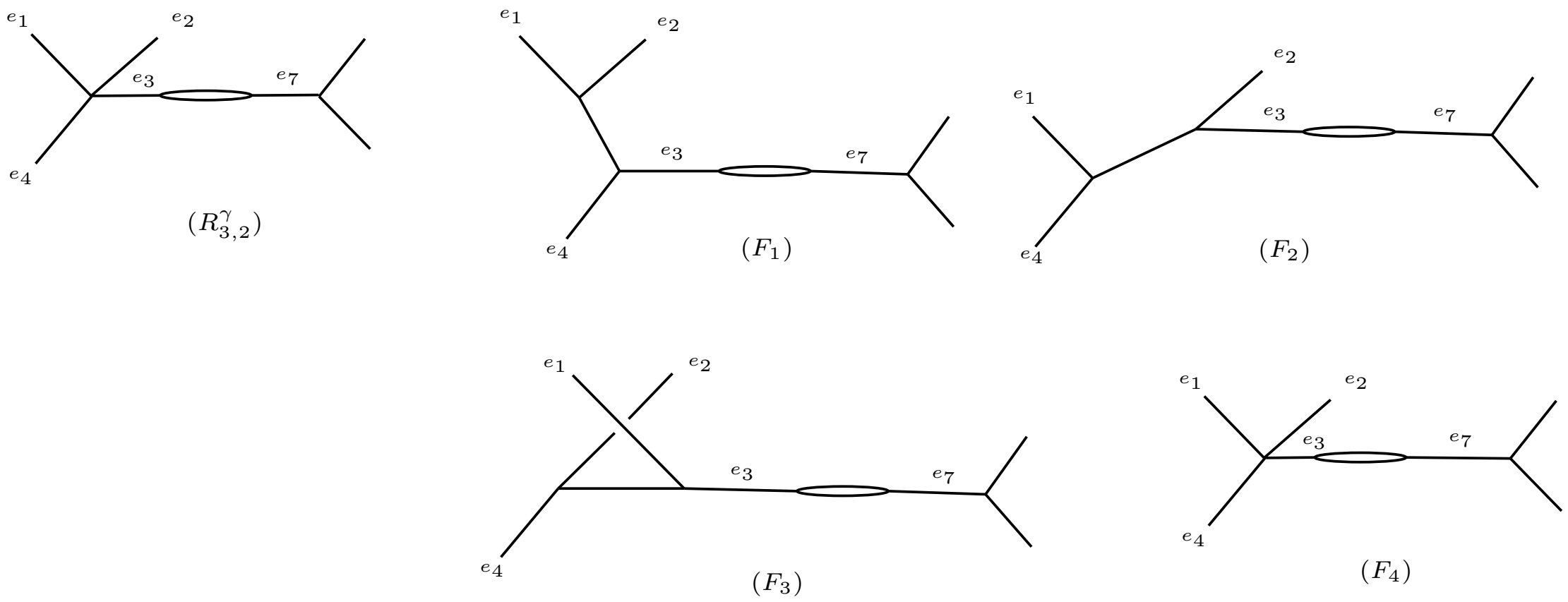
\begin{figure}[htbp]
    \centering
     \resizebox{.9\textwidth}{!}{\tikzset{every picture/.style={line width=0.75pt}} %set default line width to 0.75pt        

\begin{tikzpicture}[x=0.75pt,y=0.75pt,yscale=-1,xscale=1]
%uncomment if require: \path (0,301); %set diagram left start at 0, and has height of 301

%Shape: Ellipse [id:dp7068607124946477] 
\draw   (82.5,47) .. controls (82.5,47.99) and (90.28,48.79) .. (99.87,48.79) .. controls (109.46,48.79) and (117.24,47.99) .. (117.24,47) .. controls (117.24,46.01) and (109.46,45.21) .. (99.87,45.21) .. controls (90.28,45.21) and (82.5,46.01) .. (82.5,47) -- cycle ;
%Straight Lines [id:da5448619093398867] 
\draw    (56.89,47.18) -- (82.5,47) ;
%Straight Lines [id:da382938301953318] 
\draw    (117.24,47) -- (142.85,46.82) ;
%Straight Lines [id:da866489622893434] 
\draw    (143,47.4) -- (162.5,67.4) ;
%Straight Lines [id:da9121512654983391] 
\draw    (143,47.4) -- (160.5,25.4) ;
%Straight Lines [id:da26696925472568633] 
\draw    (56.15,47.18) -- (33.37,23.67) ;
%Straight Lines [id:da4843173360041084] 
\draw    (81.5,25) -- (56.15,47.18) ;
%Straight Lines [id:da7601440587354638] 
\draw    (56.82,46.85) -- (35,73) ;
%Straight Lines [id:da3440662621370919] 
\draw    (242.15,47.85) -- (219.37,24.33) ;
%Straight Lines [id:da5437299133333128] 
\draw    (267.5,25.67) -- (242.15,47.85) ;
%Shape: Ellipse [id:dp1982970544625835] 
\draw   (295.49,75.85) .. controls (295.49,76.83) and (303.26,77.63) .. (312.86,77.63) .. controls (322.45,77.63) and (330.23,76.83) .. (330.23,75.85) .. controls (330.23,74.86) and (322.45,74.06) .. (312.86,74.06) .. controls (303.26,74.06) and (295.49,74.86) .. (295.49,75.85) -- cycle ;
%Straight Lines [id:da054225294068844354] 
\draw    (330.23,75.85) -- (367.33,77.07) ;
%Straight Lines [id:da6131315560330858] 
\draw    (367.33,77.07) -- (384.83,97.07) ;
%Straight Lines [id:da10292208687032722] 
\draw    (367.33,77.07) -- (383.04,55.07) ;
%Straight Lines [id:da26384686430710724] 
\draw    (242.15,47.85) -- (257.49,75.85) ;
%Straight Lines [id:da15423258270544726] 
\draw    (437.82,78.51) -- (415.04,55) ;
%Straight Lines [id:da0399029084567033] 
\draw    (502.5,37.67) -- (477.15,59.85) ;
%Shape: Ellipse [id:dp9905333548973229] 
\draw   (518.15,60.85) .. controls (518.15,61.83) and (525.93,62.63) .. (535.52,62.63) .. controls (545.12,62.63) and (552.89,61.83) .. (552.89,60.85) .. controls (552.89,59.86) and (545.12,59.06) .. (535.52,59.06) .. controls (525.93,59.06) and (518.15,59.86) .. (518.15,60.85) -- cycle ;
%Straight Lines [id:da08218501861374605] 
\draw    (552.89,60.85) -- (590,62.07) ;
%Straight Lines [id:da11336528389186284] 
\draw    (590,62.07) -- (607.5,82.07) ;
%Straight Lines [id:da8686628557956797] 
\draw    (590,62.07) -- (605.71,40.07) ;
%Straight Lines [id:da5711197874542916] 
\draw    (477.15,59.85) -- (437.82,78.51) ;
%Straight Lines [id:da8672771697560043] 
\draw    (282.15,196.85) -- (239.67,153.67) ;
%Straight Lines [id:da27846515506553293] 
\draw    (255.67,175.67) -- (234.15,196.85) ;
%Straight Lines [id:da7048207081045623] 
\draw    (234.15,196.85) -- (212.33,223) ;
%Shape: Ellipse [id:dp4383967619028697] 
\draw   (325.15,197.85) .. controls (325.15,198.83) and (332.93,199.63) .. (342.52,199.63) .. controls (352.12,199.63) and (359.89,198.83) .. (359.89,197.85) .. controls (359.89,196.86) and (352.12,196.06) .. (342.52,196.06) .. controls (332.93,196.06) and (325.15,196.86) .. (325.15,197.85) -- cycle ;
%Straight Lines [id:da34906770904844553] 
\draw    (359.89,197.85) -- (397,199.07) ;
%Straight Lines [id:da6195048004808249] 
\draw    (397,199.07) -- (414.5,219.07) ;
%Straight Lines [id:da10182409556380934] 
\draw    (397,199.07) -- (412.71,177.07) ;
%Straight Lines [id:da4319701583183134] 
\draw    (234.15,196.85) -- (282.15,196.85) ;
%Straight Lines [id:da8728449399065393] 
\draw    (261,170.33) -- (277.67,153) ;
%Straight Lines [id:da864389358467787] 
\draw    (257.49,75.85) -- (237.33,101.67) ;
%Straight Lines [id:da5637009296833263] 
\draw    (437.82,78.51) -- (416,104.67) ;
%Straight Lines [id:da09584561865864305] 
\draw    (257.49,75.85) -- (295.49,75.85) ;
%Straight Lines [id:da32849833635167236] 
\draw    (477.15,59.85) -- (518.15,60.85) ;
%Straight Lines [id:da3759455498758836] 
\draw    (282.15,196.85) -- (325.15,197.85) ;
%Shape: Ellipse [id:dp15442678463467585] 
\draw   (522.5,185) .. controls (522.5,185.99) and (530.28,186.79) .. (539.87,186.79) .. controls (549.46,186.79) and (557.24,185.99) .. (557.24,185) .. controls (557.24,184.01) and (549.46,183.21) .. (539.87,183.21) .. controls (530.28,183.21) and (522.5,184.01) .. (522.5,185) -- cycle ;
%Straight Lines [id:da033989424183640704] 
\draw    (503.89,185.18) -- (522.5,185) ;
%Straight Lines [id:da17190407235525607] 
\draw    (557.24,185) -- (597,185.4) ;
%Straight Lines [id:da21353416232895805] 
\draw    (597,185.4) -- (616.5,205.4) ;
%Straight Lines [id:da4181930308777706] 
\draw    (597,185.4) -- (614.5,163.4) ;
%Straight Lines [id:da572271771144826] 
\draw    (503.15,185.18) -- (480.37,161.67) ;
%Straight Lines [id:da05819544398169818] 
\draw    (528.5,163) -- (503.15,185.18) ;
%Straight Lines [id:da04544331626152165] 
\draw    (503.82,184.85) -- (482,211) ;

% Text Node
\draw (91,89.4) node [anchor=north west][inner sep=0.75pt]  [font=\scriptsize]  {$( R_{3,2}^{\gamma})$};
% Text Node
\draw (22,14.4) node [anchor=north west][inner sep=0.75pt]  [font=\tiny]  {$e_{1}$};
% Text Node
\draw (85,14.4) node [anchor=north west][inner sep=0.75pt]  [font=\tiny]  {$e_{2}$};
% Text Node
\draw (70,37.4) node [anchor=north west][inner sep=0.75pt]  [font=\tiny]  {$e_{3}$};
% Text Node
\draw (23,74.4) node [anchor=north west][inner sep=0.75pt]  [font=\tiny]  {$e_{4}$};
% Text Node
\draw (302,99.4) node [anchor=north west][inner sep=0.75pt]  [font=\scriptsize]  {$( F_{1})$};
% Text Node
\draw (210,13.07) node [anchor=north west][inner sep=0.75pt]  [font=\tiny]  {$e_{1}$};
% Text Node
\draw (270,16.07) node [anchor=north west][inner sep=0.75pt]  [font=\tiny]  {$e_{2}$};
% Text Node
\draw (271.33,65.07) node [anchor=north west][inner sep=0.75pt]  [font=\tiny]  {$e_{3}$};
% Text Node
\draw (405.67,43.73) node [anchor=north west][inner sep=0.75pt]  [font=\tiny]  {$e_{1}$};
% Text Node
\draw (505,28.07) node [anchor=north west][inner sep=0.75pt]  [font=\tiny]  {$e_{2}$};
% Text Node
\draw (501,50.07) node [anchor=north west][inner sep=0.75pt]  [font=\tiny]  {$e_{3}$};
% Text Node
\draw (499.33,100.07) node [anchor=north west][inner sep=0.75pt]  [font=\scriptsize]  {$( F_{2})$};
% Text Node
\draw (306,227.07) node [anchor=north west][inner sep=0.75pt]  [font=\scriptsize]  {$( F_{3})$};
% Text Node
\draw (226.67,146.07) node [anchor=north west][inner sep=0.75pt]  [font=\tiny]  {$e_{1}$};
% Text Node
\draw (282,145.73) node [anchor=north west][inner sep=0.75pt]  [font=\tiny]  {$e_{2}$};
% Text Node
\draw (298,187.07) node [anchor=north west][inner sep=0.75pt]  [font=\tiny]  {$e_{3}$};
% Text Node
\draw (202.67,224.07) node [anchor=north west][inner sep=0.75pt]  [font=\tiny]  {$e_{4}$};
% Text Node
\draw (227.67,102.73) node [anchor=north west][inner sep=0.75pt]  [font=\tiny]  {$e_{4}$};
% Text Node
\draw (408.33,104.73) node [anchor=north west][inner sep=0.75pt]  [font=\tiny]  {$e_{4}$};
% Text Node
\draw (124.83,36.49) node [anchor=north west][inner sep=0.75pt]  [font=\tiny]  {$e_{7}$};
% Text Node
\draw (341.83,66.49) node [anchor=north west][inner sep=0.75pt]  [font=\tiny]  {$e_{7}$};
% Text Node
\draw (565.83,50.49) node [anchor=north west][inner sep=0.75pt]  [font=\tiny]  {$e_{7}$};
% Text Node
\draw (374.83,188.49) node [anchor=north west][inner sep=0.75pt]  [font=\tiny]  {$e_{7}$};
% Text Node
\draw (538,222.4) node [anchor=north west][inner sep=0.75pt]  [font=\scriptsize]  {$( F_{4})$};
% Text Node
\draw (469,152.4) node [anchor=north west][inner sep=0.75pt]  [font=\tiny]  {$e_{1}$};
% Text Node
\draw (532,152.4) node [anchor=north west][inner sep=0.75pt]  [font=\tiny]  {$e_{2}$};
% Text Node
\draw (516,175.4) node [anchor=north west][inner sep=0.75pt]  [font=\tiny]  {$e_{3}$};
% Text Node
\draw (470,212.4) node [anchor=north west][inner sep=0.75pt]  [font=\tiny]  {$e_{4}$};
% Text Node
\draw (571.83,174.49) node [anchor=north west][inner sep=0.75pt]  [font=\tiny]  {$e_{7}$};

\end{tikzpicture}}
    \caption{Local resolutions in case $(R_{3,2}^{\gamma})$.}
    \label{fig:caseFresolutions}
\end{figure}

Assume that marked point $1$ is behind $e_1$ and marked point $2$ is
behind $e_4$, with the root in the component behind $e_1$.
The cycle edges are $e_5,e_6$, the left stem is $e_3$, and the right
stem is $e_7$. Balancing gives
\[
 v_3=v_7=(w_1+w_2)(1,0),\qquad v_1+v_2+v_3+v_4=0.
\]
For $F_1,F_2,F_3$, the cycle and well-spacedness equations are
\[
 w_1l_5-w_2l_6=0,\qquad l_7-l_3=0.
\]
Adding column $l_7$ to column $l_3$ and expanding along the
well-spacedness row leaves common columns in which column $l_3$ has
entry $2v_3$ behind $e_7$ and entry $1$ in the bridge row.

The fourth local cone, denoted $F_4$, keeps the unresolved graph and has
$0<l_3<l_7$. We use $l_7-l_3>0$ as its transverse parameter and keep
$l_3$ as a common coordinate. Its old columns are then the same as
those of the three reduced matrices. The differing columns are:
\begin{center}
\begin{tabular}{c|cccc}
 & $c_{F_1}$ & $c_{F_2}$ & $c_{F_3}$ & $c_{F_4}$\\
\hline
marked points behind $e_1$ & $0$ & $0$ & $0$ & $0$\\
marked points behind $e_2$ & $0$ & $-v_1-v_4$ & $v_2+v_4$ & $0$\\
marked points behind $e_7$ & $-v_1-v_2$ & $-v_1-v_4$ & $0$ & $v_3$\\
marked points behind $e_4$ & $-v_1-v_2$ & $0$ & $v_2+v_4$ & $0$\\
cycle length & $0$ & $0$ & $0$ & $0$\\
bridge length & $0$ & $1$ & $0$ & $0$\\
cycle equation & $0$ & $0$ & $0$ & $0$
\end{tabular}
\end{center}
Writing $\operatorname{col}_{l_j}$ for a common column, balancing gives
\[
 c_{F_1}+c_{F_2}+c_{F_3}+c_{F_4}
 =\operatorname{col}_{l_1}+\operatorname{col}_{l_2}
  +\operatorname{col}_{l_3}+\operatorname{col}_{l_4}.
\]
Subtracting these common columns therefore gives a zero last column.

The transverse parameters are $l_8>0$ for $F_1,F_2,F_3$ and
$l_7-l_3>0$ for $F_4$. The
general argument applies to these four reduced matrices.

The same calculation applies to every allowed $\gamma$.
For $f_2,f_3$, the directions $v_3,v_7$ need not coincide:
the common $l_3$-column has entry $v_3+v_7$ behind $e_7$,
and the $F_4$-column has entry $v_7$. The displayed column
identity is therefore unchanged. The circuit columns and
the factor determined by the circuit are common to all
four resolutions.

\subsection{Case $R^\gamma_{2,2,2}$ and $R^\gamma_{2,(2,2)}$:}\
Fix the placement of marked points $1,2$ and use the same
root in all three adjacent types. Let $d_1,d_2,d_3$ be the
three distances attaining the minimum at the wall.
In the maximum dimensional types, these distances are
\[
(\ell+t,\ell,\ell),\qquad
(\ell,\ell+t,\ell),\qquad
(\ell,\ell,\ell+t),
\qquad t>0.
\]
Here $\ell$ is the common minimum and $t>0$ is the excess
of the remaining distance over $\ell$; the wall is given
by $t=0$.
After imposing these well-spacedness relations, the reduced
matrices $A_1,A_2,A_3$ agree except in the column corresponding
to $t$. Denote these columns by $c_1,c_2,c_3$ and the common
column corresponding to $\ell$ by $c_\ell$. Increasing $\ell$
increases all three distances, whereas increasing $t$ in
the $i$th type increases only $d_i$. Thus
\[
c_1+c_2+c_3=c_\ell.
\]
Subtracting the common column $c_\ell$ gives a zero last
column, so multilinearity yields
\[
\det A_1+\det A_2+\det A_3=0.
\]
The graph and directions are unchanged, so the remaining
multiplicity factor is common. Since $t>0$ in each type,
the same sign argument proves invariance.

If the paths share edges, we retain the lengths of the
shared edges as common coordinates. For example, in case
$(R_{2,(2,2)}^\gamma)$, we use $d_1=a$, $d_2=s+p$, and
$d_3=s+q$, retaining $s$ as a common coordinate. Since
each path contains a final edge belonging to neither of
the other two paths, replacing the lengths of these final
edges by $d_1,d_2,d_3$ is an integral change of coordinates
with integral inverse. Thus the same calculation applies
without an additional lattice factor.

\subsection{Case $(G)$: two contracted edges connecting an edge with a vertex}
\label{sec-caseG}

\begin{figure}[htbp]
    \centering
     \resizebox{.9\textwidth}{!}{\input{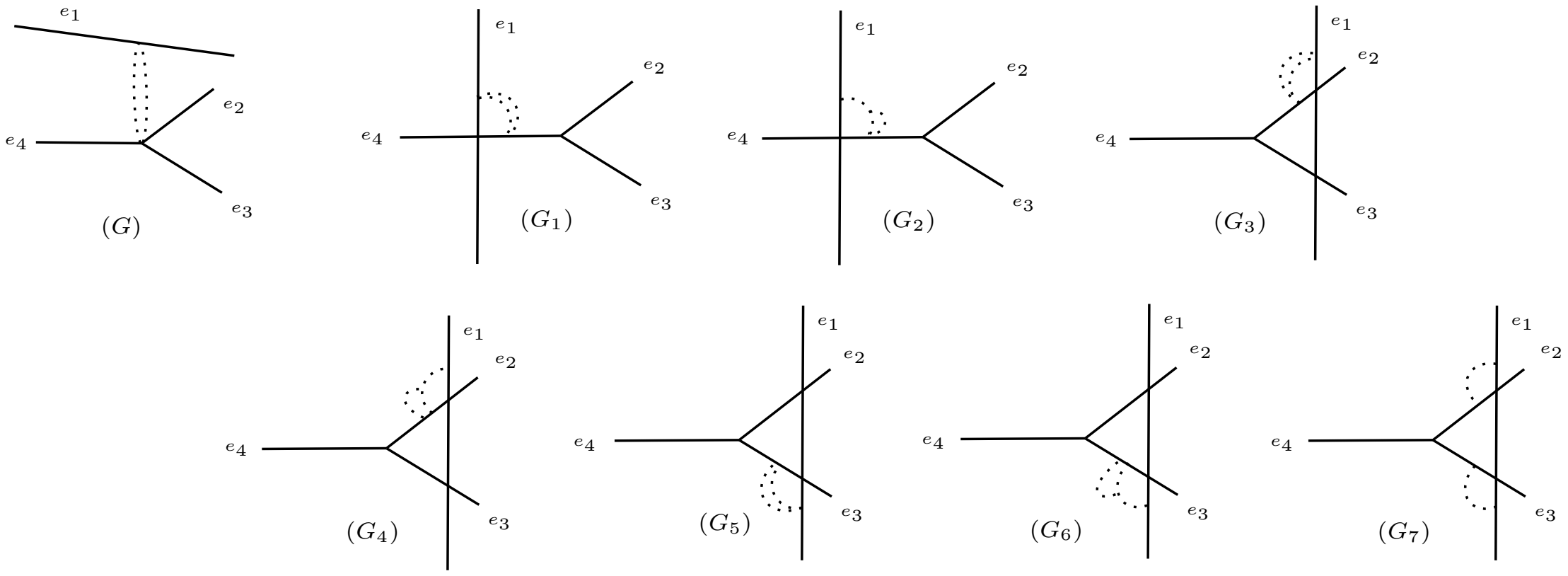}}
    \caption{The seven local resolutions of case $(G)$.}
    \label{fig:caseGresolutions}
\end{figure}

Case $G$ contains 3 subcases: 
\begin{enumerate}
    \item 1 on $e_1$ and 2 behind $e_2$
    \item 1 on $e_1$ and 2 behind $e_3$
    \item 1 on $e_1$ and 2 behind $e_4$.
\end{enumerate}

Assume that marked point $1$ lies on $e_1$ and marked point $2$ is behind
$e_4$. We use marked point $1$ as the root, above both attachment points,
and orient $v_1$ towards it. Balancing at the other vertex gives
\[
 v_2+v_3+v_4=0.
\]
We use the direction configuration with
$\det(v_3,v_1),\det(v_2,v_1),\det(v_3,v_2)>0$.
The evaluation blocks are ordered as the root side of $e_1$, the opposite
side of $e_1$, and the branches $e_2,e_3,e_4$.

We remove the two cycle-length rows, and the well-spacedness row for
$G_2,G_4,G_6$. The reduced columns agree in the pairs
$(G_1,G_2)$, $(G_3,G_4)$, and $(G_5,G_6)$, so their factors can be added.
For $G_7$, expansion along the two cycle-equation rows gives coefficients
\[
 \det(v_3,v_1),\qquad \det(v_2,v_1),\qquad \det(v_3,v_2)
\]
for the minors retaining $l_7,l_8,l_9$, respectively.
Combining these minors gives the following columns and factors:
\[
\displaystyle
\begin{array}{c|cccc}
\text{types}&G_1,G_2&G_3,G_4&G_5,G_6&G_7\\[3pt]
\text{remaining factor}
 &\frac{\det(v_1,v_4)-w_{v_1}}2
 &\frac{\det(v_2,v_1)-w_{v_1}}2
 &\frac{\det(v_3,v_1)-w_{v_1}}2
 &1\\[5pt]
\text{last column}
 &\begin{pmatrix}0\\0\\-v_4\\-v_4\\0\end{pmatrix}
 &\begin{pmatrix}0\\0\\0\\-v_2\\-v_2\end{pmatrix}
 &\begin{pmatrix}0\\0\\-v_3\\0\\-v_3\end{pmatrix}
 &\begin{pmatrix}
 0\\-\det(v_3,v_2)v_1\\0\\-\det(v_3,v_2)v_1\\-\det(v_3,v_1)v_2
 \end{pmatrix}
\end{array}
\]
Here the last column for $G_7$ includes its Laplace coefficients. We use
the identity
\[
 \det(v_3,v_1)v_2-\det(v_2,v_1)v_3=\det(v_3,v_2)v_1.
\]

The common column $l_1$ and the column of the remaining bounded segment
on the opposite side of $e_1$ are
\[
 \operatorname{col}_{l_1}
 =\begin{pmatrix}0\\-v_1\\-v_1\\-v_1\\-v_1\end{pmatrix},\qquad
 \operatorname{col}_{\mathrm{opp}}
 =\begin{pmatrix}0\\-v_1\\0\\0\\0\end{pmatrix}.
\]
For $j=2,3,4$, column $l_j$ has entry $v_j$ in the corresponding
evaluation block and zero elsewhere.

The weighted sum of the four displayed columns equals
\[
\begin{aligned}
 &\frac{\det(v_3,v_2)}2
    \bigl(\operatorname{col}_{l_1}+\operatorname{col}_{\mathrm{opp}}\bigr)\\
 &\quad+\frac{\det(v_1,v_4)+\det(v_3,v_1)-w_{v_1}}2
    \operatorname{col}_{l_2}\\
 &\quad+\frac{\det(v_1,v_4)+\det(v_2,v_1)-w_{v_1}}2
    \operatorname{col}_{l_3}
 +\frac{\det(v_1,v_4)-w_{v_1}}2\operatorname{col}_{l_4}.
\end{aligned}
\]
Thus it becomes zero after subtracting these common columns.
For $G_7$, the cycle equations give
\[
 l_7=\frac{\det(v_3,v_1)}{\det(v_3,v_2)}l_9,\qquad
 l_8=\frac{\det(v_2,v_1)}{\det(v_3,v_2)}l_9.
\]
Both ratios are positive. The Laplace-combined column is a positive
multiple of the column for $l_9$, so it gives the same wall-side sign.
For the other resolutions, the new length $l_7$ is positive, with
$l_8=l_7$ where well-spacedness is imposed. The general argument therefore
gives the local comparison for each compatible graph identification.

\subsection{Case $(K)$: a $5$-valent vertex (e.g.\ with a contracted lollipop)}

In any case with a $5$-valent vertex, the vertex has to be resolved into a $4$-valent and a $3$-valent vertex. That is, we need to divide the adjacent edges, whose direction vectors we denote by $v_1,\ldots,v_5$, into two sets, one containing $3$ edges and the other $2$. 

We first consider the base case where none of the edge directions $v_i$ nor the directions of the new edges $v_i+v_j$ are parallel. After that, we study how this base case has to be adapted in the case of parallel edges.

Of the $5$ adjacent edges, $3$ need to be fixed by point conditions (say $v_1, v_2, v_3$) and $2$ not (say $v_4,v_5$).
By genericity of the point conditions, we cannot put the $2$ nonfixed edges together to form the set of $2$, i.e.\ the new $3$-valent vertex.

Thus we have, a priori, $\binom{5}{2}-1=9$ possibilities.

In table \ref{tab:case(K)}, we list these possibilities and their local multiplicities. We always list which $3$ edges we choose to form the $4$-valent vertex.

\begin{table}[]
    \centering
    \begin{tabular}{c|c}
       1,2,4  & $|\det(v_1v_2)\cdot \det(v_3v_5)| $\\
        1,2,5 & $|\det(v_1v_2)\cdot \det(v_3v_4)| $\\
        1,3,4& $|\det(v_1v_3)\cdot \det(v_2v_5)| $\\
        1,3,5& $|\det(v_1v_3)\cdot \det(v_2v_4)| $\\
        2,3,4&$|\det(v_2v_3)\cdot \det(v_1v_5)| $\\
        2,3,5 &$|\det(v_2v_3)\cdot \det(v_1v_4)| $ \\
        2,4,5 &$|\det(v_2v_1+v_3)\cdot \det(v_1v_3)| $\\
        3,4,5& $|\det(v_3v_1+v_2)\cdot \det(v_1v_2)| $\\ 1,4,5& $|\det(v_1v_2+v_3)\cdot \det(v_2v_3)| $
    \end{tabular}
    \caption{Resolutions of a $5$-valent vertex and their local multiplicities}
    \label{tab:case(K)}
\end{table}

In table \ref{tab:case(K)}, we can sum up the first 3 pairs of lines to obtain $|\det(v_iv_j)\det(v_kv_4+v_5)|$ for each choice of $i,j,k$ among $1,2,3$. More precisely, we have to consider a signed sum taking the side of the wall into account on which a resolution exists. By Cramer's rule, the sign corresponding to the side of the wall coincides with the actual sign of the determinant. For that reason, the absolute value of the signed sum always yields $|\det(v_iv_j)\det(v_kv_4+v_5)|$.
 These are exactly the multiplicities we get when resolving the $4$-valent vertex adjacent to $v_1,v_2,v_3,v_4+v_5$. Our resolutions exist on the same side of the wall as the corresponding resolutions of the $4$-valent vertex. It follows that the first six resolutions from table \ref{tab:case(K)} produce the contribution $0$ when crossing the wall.

Similarly, the last three lines correspond to the $3$ resolutions of a $4$-valent vertex adjacent to $v_1,v_2,v_3,v_4+v_5$, and again, the sides of the wall match so that we obtain another contribution of $0$ when crossing the wall.
So, altogether, the base case (K) is invariant.

We now discuss how this base case needs to be adapted in the presence of parallel edges.
We start with the type having a contracted lollipop at the $5$-valent vertex. 

Assume first two of $v_1,\ldots,v_5$ are parallel. Notice that we cannot have more than two parallel edges, as otherwise no resolution would have a nonzero multiplicity.
We have to distinguish the cases where $v_1, v_2$ are parallel (two of the fixed edges), or $v_1, v_4$ (one fixed, one nonfixed), or $v_4, v_5$ (two nonfixed).
If $v_1,v_2$ are parallel, then by the genericity of the point conditions, we cannot have any resolution that combines $v_1,v_2$ at one vertex. We can see in table \ref{tab:case(K)} that for any such case, $\det(v_1v_2)$ is a factor of the multiplicity, so we can ignore their contributions (which become $0$ automatically) and deduce the invariance for the remaining resolutions.

If $v_1,v_4$ are parallel, the resolution with $2,3,5$ together cannot appear and, since $\det(v_1v_4)$ is a factor, automatically contributes $0$.
The other three resolutions which cannot appear are $1,2,4$, $1,3,4$ and $1,4,5$. They can be related to the three resolutions of the $4$-valent vertex $v_1+v_4,v_2,v_3,v_5$. While these three resolutions each appear with a factor being the weight of $v_1+v_4$, in our case they only appear with a factor the weight of $v_1$. But since the previous sum is zero, rescaling it also produces a zero sum and thus the remaining cases yield the invariance.

If $v_4,v_5$ are parallel it is the last three lines of table \ref{tab:case(K)} that do not contribute, but we already argued that the first six give the invariance.

We still need to discuss cases where the new edge is parallel to an old one.

Assume that for the resolution $1,2,4$ the direction of the new edge, $-(v_1+v_2+v_4)$ is parallel to one of the $v_i$, without restriction to $v_1$.
Then also $v_2+v_4$ is parallel, hence the resolution $1,3,5$ has the same problem. 

If $v_2+v_4$ has the opposite sign compared to $v_1$ but bigger weight, then $-v_1-v_2-v_4=v_3+v_5$ has the same sign as $v_1$. We can then replace the two problem types with one picture like (E1) in Figure \ref{fig:caseEresolutions}(merging the edges of direction $v_3+v_5$ and $v_1$ partially, until well-spacedness is reached). A Laplacian expansion w.r.t. the row for the well-spaced equation  for this type shows that it exactly equals the sum of the two problem resolutions.
The same holds if $v_2+v_4$ has the same sign as $v_1$, just by changing the role of $2,4$ and $3,5$.

If $v_2+v_4$ has the opposite sign compared to $v_1$ but smaller (or the same) weight, then also $-(v_1+v_2+v_4)$ has the opposite sign and smaller (or zero) weight.
The two resolutions $1,2,4$ and $1,3,5$ appear on different sides of the wall. Instead of those two types, similar to the above, we have a type like (E1) in Figure \ref{fig:caseEresolutions}, only now the flat vertex appears in the image of what used to be $v_1$, not in the interior of the newly appearing edge in the resolution. This type appears only on one side of the wall (or none), and expanding with the well-spaced row, its determinant equals the difference of the two types we are missing. Again, we recover the invariance.

\subsection{Case $(R^{\gamma}_4)$}
This case works analogously to case (K). We now need to keep the edge adjacent to the cycle at the $4$-valent vertex in the resolution. Let's say this edge is $v_1$, then in table \ref{tab:case(K)} a priori only the first 4 and the last row is possible. By merging the first 4 rows into two pairs as before, we see that the multiplicities correspond to the usual 3 resolutions of a $4$-valent vertex with edges $v_1,v_2,v_3$ and $v_4+v_5$. So the base case (assuming no parallel edges occur) is invariant. The reasoning has to be changed when some of the newly arising edges are parallel to $v_1$, in which case the type with the $4$-valent vertex would not be well-spaced. As in case (K) however, these problem types come in pairs which can be merged to a type with an additional well-spaced relation and a flat $3$-valent vertex.

\subsection{Cases $(L)$ and $(O)$.}
Resolve the indicated flat four-valent circuit vertex in
the three usual ways. If the new edge lies outside the
circuit, it belongs to both paths attaining the minimum,
so its length cancels from the well-spacedness equation:
\[
(d_1+t)-(d_2+t)=d_1-d_2.
\]
If it lies on the circuit, the two distances are unchanged.
Thus the same well-spacedness row is retained in all three
matrices, and the column calculation of case $(V)$ applies. When the target changes type, expansion along the bridge or short cycle-edge row gives equal determinants, and the case is invariant.

\subsection{Case $(M)$:} 

Assume that marking $1$ lies behind the contracted bridge and
marking $2$ behind one of the non-contracted branches.
There are three distinct resolutions: two retain a contracted
self-loop, while the third has two contracted circuit edges.
Resolving either loop half-edge gives this third resolution
up to isomorphism.

One self-loop resolution remains on the target wall and has
determinant zero. The other has target type~(II), with bridge
length equal to the new edge length $t$. The resolution with
two contracted circuit edges has target type~(I), with a short
circuit edge of length $t$.

Using total circuit length as the other stabilization
coordinate, expansion along the short-edge or bridge-length
row leaves the same determinant in both contributing cases.
Their local lift factors agree, and both have
$b_\sigma(W)=2$, so their contributions are equal.

\section{Formulas for $T_{d,2}^{\trop}$ and related enumerative invariants}\label{sec-formula}

In this section, we prove formulas (Theorem \ref{thm: formulas}) involving the numbers $T_{d,2}^{\trop}$ and other enumerative invariants which we now discuss.

\subsection{One-cuspidal curves}

\begin{definition}[{\cite[Section~4.5]{Pan99}}]
    Let $C_d$ be the number of irreducible degree $d$ rational algebraic plane curves over $\mathbb{C}$ that have one ordinary cusp, have only nodes as their other singularities, and pass through $3d-2$ fixed generic points.
\end{definition}

A tropical method for computing $C_d$ is provided by Ganor and Shustin via a lattice-path algorithm; see \cite[Theorem~2.9 and Section~3]{GS22}. Their construction builds on the lattice-path algorithm introduced by Mikhalkin \cite[Theorems~1 and~2 and Section~7.2]{Mi03} as a combinatorial method for computing tropical, and hence algebraic, counts of plane curves of prescribed degree and genus through general points. We first recall Mikhalkin's lattice-path recursion and then explain the modification introduced by Ganor and Shustin for rational curves with one cusp.

Consider the triangle $\Delta_d$ dual to the image of a degree-$d$ tropical stable map, with vertices $(0,0)$, $(d,0)$, and $(0,d)$. Label its lattice points column by column from left to right, and within each column from top to bottom. Thus, the labeling begins at $(0,d)$ and ends at $(d,0)$. This is the order induced by
\[
    \lambda(x,y)=x-\varepsilon y,
    \qquad 0<\varepsilon<1/d,\quad \varepsilon\notin\mathbb{Q}.
\]
A $\lambda$-increasing lattice path of length $n$ is a continuous map $\gamma\colon[0,n]\rightarrow\Delta_d$, affine-linear on each interval $[i-1,i]$, with $\gamma(i)\in\mathbb{Z}^2$ for every integer $i$, and $\lambda(\gamma(i))<\lambda(\gamma(j))$ for $i<j$. We further require that $\gamma(0)=(0,d)$ and $\gamma(n)=(d,0)$.

A $\lambda$-increasing lattice path has the following geometric interpretation. Choose the point conditions $x_1,\ldots,x_n$ in order along a line of negative slope $-\varepsilon$, with the distances between successive points increasing sufficiently rapidly. For such a generic, sufficiently stretched configuration, if a degree-$d$ tropical plane curve $\mathsf{C}$ of genus $g$ passes through these points, with $n=3d+g-1$, then each $x_i$ lies in the interior of an edge $e_i$ of $\mathsf{C}$. The edge $e_i$ is dual to a lattice segment in the subdivision of $\Delta_d$. These dual segments join consecutively, in the order determined by the points $x_1,\ldots,x_n$, to form a $\lambda$-increasing lattice path from $(0,d)$ to $(d,0)$; see \cite[Section~8.5]{Mi03} and \cite[Theorem~2.15 and its proof]{GM052}. This interpretation is not restricted to rational curves.

There is a recursive procedure for computing the multiplicity of a lattice path, which accounts for the possible dual subdivisions containing the path and the multiplicities of the corresponding tropical plane curves through the prescribed points. We recall the definition from \cite[Section~7.2, Definition~7.1 and equation~(11)]{Mi03}; see also \cite[Section~2.3, Definitions~2.12--2.14]{GM052}. Throughout, the \emph{normalized lattice area} of a triangle is twice its Euclidean area:
\[
    \operatorname{Area}_{\mathbb{Z}}(\operatorname{conv}\{a,b,c\})
    =\lvert\det(b-a,c-a)\rvert.
\]
The multiplicity is the product
\[
    \mu(\gamma)=\mu_+(\gamma)\mu_-(\gamma)
\]
of the positive and negative multiplicities. These are weighted sums of the possible completions of the subdivision above and below the path, respectively.

Let $\delta_+$ be the lattice path with vertices $(0,d),(1,d-1),\ldots,(d,0),$ and let $\delta_-$ be the lattice path with vertices $(0,d),(0,d-1),\ldots,(0,0),(1,0),\ldots,(d,0).$ Thus, $\delta_+$ follows the diagonal side of $\Delta_d$, whereas
$\delta_-$ follows its vertical and horizontal sides. Set $\mu_\pm(\delta_\pm)=1$. For any other path $\gamma$, let $b$ be the vertex at which the first strict left turn occurs when computing $\mu_+$, or the first strict
right turn when computing $\mu_-$. Denote by $a$ and $c$ the vertices
immediately preceding and following $b$, respectively. Suppose that the vertices of $\gamma$ are
\[
    v_0,\ldots,v_{k-1}=a,v_k=b,v_{k+1}=c,\ldots,v_n.
\]
Define $\gamma'$ to be the lattice path of length $n-1$ with vertex
sequence
\[
    v_0,\ldots,v_{k-1},v_{k+1},\ldots,v_n.
\]

Define $\gamma''$ to be the lattice path with vertex sequence
\[
    v_0,\ldots,v_{k-1},a+c-b,v_{k+1},\ldots,v_n.
\]
If $a+c-b\notin\Delta_d$, the path $\gamma''$ is inadmissible and its
multiplicity is defined to be zero. Then
\begin{equation}\label{eq:lattice-path-recursion}
    \mu_\pm(\gamma)
    =\operatorname{Area}_{\mathbb{Z}}(\operatorname{conv}\{a,b,c\})
      \mu_\pm(\gamma')+\mu_\pm(\gamma'').
\end{equation}
If there is no such turn and $\gamma\ne\delta_\pm$, the corresponding multiplicity is zero. The second term is also zero if $\gamma''$ leaves $\Delta_d$.

At each step of the recursion, the current path separates the part of
$\Delta_d$ already subdivided from the part that remains to be
subdivided. At a chosen turn $a\to b\to c$, there are two possible
steps. Replacing the two segments $[a,b]$ and $[b,c]$ by $[a,c]$
adds the triangle $T=\operatorname{conv}\{a,b,c\}$ to the subdivision and produces the path $\gamma'$. Under tropical
duality, this triangle corresponds to a $3$-valent vertex and contributes the factor $\operatorname{Area}_{\mathbb Z}(T)$.

Alternatively, replacing $b$ by $b'=a+c-b$ adds the parallelogram $Q=\operatorname{conv}\{a,b,c,b'\}$ and produces the path $\gamma''$. This parallelogram is dual to a
transverse crossing of two edges in the image of the tropical curve.

The recursion terminates when the path reaches the corresponding
boundary path $\delta_\pm$. At that stage, no region remains to be
subdivided on that side, so its multiplicity is set equal to one. 

The preceding recursion is Mikhalkin's classical lattice-path algorithm. Starting from a $\lambda$-increasing path $\gamma\subset\Delta_d$, the positive and negative recursions add polygons on the two sides of $\gamma$. When these polygons fill $\Delta_d$, they form a Newton subdivision $\Sigma$ of $\Delta_d$, dual to the image of a degree-$d$ tropical plane curve.

Ganor and Shustin modify this construction to compute the one-cuspidal tropical count by allowing exactly one exceptional step. Suppose that the current path has consecutive vertices
\[
    v_{k-1}=a,\qquad v_k=b,\qquad v_{k+1}=c
\]
at the turn selected by the positive or negative recursion. In the ordinary parallelogram branch, the replacement vertex is forced to be
\[
    b'=a+c-b.
\]
At the exceptional step, however, the replacement vertex is not defined by this formula. Instead, one chooses a lattice point
\[
    b'\in\Delta_d\cap\mathbb Z^2
\]
such that
\[
    \lambda(a)<\lambda(b')<\lambda(c),
\]
so that the path
\[
    v_0,\ldots,v_{k-1},b',
    v_{k+1},\ldots,v_n
\]
remains $\lambda$-increasing, and such that $a,b,c,b'$ are the cyclically ordered vertices of a nondegenerate convex quadrilateral. This quadrilateral is required either to have no parallel sides, corresponding to the \hyperref[case:cuspidal-A]{type~\textup{(A)} fragment described below}, or to be a trapezoid, corresponding to the \hyperref[case:cuspidal-B]{type~\textup{(B)} fragment described below}. Only choices that extend to an admissible subdivision of $\Delta_d$ are retained.

The resulting subdivision $\Sigma$ is required to contain exactly one marked exceptional cell of this form. Every other two-dimensional cell is a triangle or a parallelogram. Thus, the marked exceptional cell is dual to the unique cusp, while the remaining cells correspond to ordinary $3$-valent vertices and transverse crossings. We now describe the two exceptional cells and their multiplicities; see \cite[Section~3]{GS22}.
When counting irreducible curves, one must in addition impose connectedness after resolving the crossings dual to parallelograms; the unrestricted recursion alone also allows reducible curves.

\begin{definition}\label{def:cuspidal-tropical-count}
    Let $C_d^{\trop}$ be the weighted sum over the pairs $(\gamma,\Sigma)$
consisting of a $\lambda$-increasing lattice path of length $3d-2$ in
$\Delta_d$ and an admissible subdivision $\Sigma$ with one marked
exceptional polygon of
\hyperref[case:cuspidal-A]{type~\textup{(A)}} or
\hyperref[case:cuspidal-B]{type~\textup{(B)}}, as described below.
Each pair is counted with the multiplicity in
\eqref{eq:cuspidal-subdivision-multiplicity}. This is the lattice-path
form of the tropical cuspidal count of \cite[Section~3]{GS22}.
\end{definition}

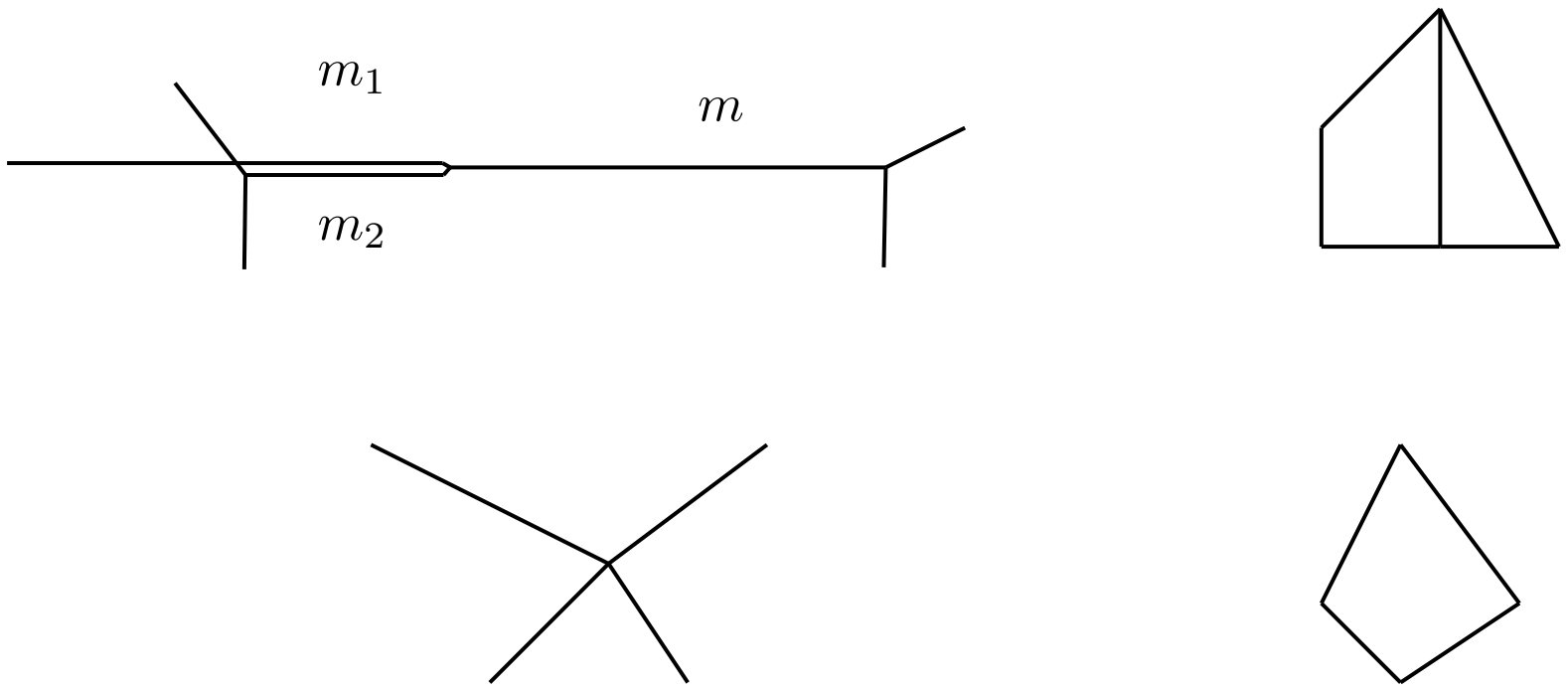
\begin{figure}
    \centering

\tikzset{every picture/.style={line width=0.75pt}} %set default line width to 0.75pt        

\begin{tikzpicture}[x=0.75pt,y=0.75pt,yscale=-1,xscale=1]
%uncomment if require: \path (0,784); %set diagram left start at 0, and has height of 784

%Straight Lines [id:da6942993707812065] 
\draw    (128.09,288.91) -- (238.09,288.91) ;
%Straight Lines [id:da660488772989773] 
\draw    (240,290) -- (350,290) ;
%Straight Lines [id:da09603654859230992] 
\draw    (188.32,291.91) -- (238.32,291.91) ;
%Straight Lines [id:da4359426707726586] 
\draw    (238.09,288.91) -- (240,290) ;
%Straight Lines [id:da6813920231281769] 
\draw    (238.32,291.91) -- (240,290) ;
%Straight Lines [id:da8491581365946177] 
\draw    (188.32,291.91) -- (188,315.72) ;
%Straight Lines [id:da9585861197563373] 
\draw    (170.5,268.72) -- (188.32,291.91) ;
%Straight Lines [id:da0640892374407831] 
\draw    (370,280) -- (350,290) ;
%Straight Lines [id:da2449493837543939] 
\draw    (350,290) -- (349.5,315.22) ;
%Straight Lines [id:da2351165361343308] 
\draw    (490,250) -- (490,310) ;
%Straight Lines [id:da012540223672277473] 
\draw    (490,250) -- (520,310) ;
%Straight Lines [id:da03596007344263785] 
\draw    (490,310) -- (520,310) ;
%Straight Lines [id:da6806155590224212] 
\draw    (490,250) -- (460,280) ;
%Straight Lines [id:da1324703226167362] 
\draw    (460,280) -- (460,310) ;
%Straight Lines [id:da47633808608460104] 
\draw    (460,310) -- (490,310) ;
%Straight Lines [id:da6775499940468055] 
\draw    (220,360) -- (280,390) ;
%Straight Lines [id:da1519809490128161] 
\draw    (280,390) -- (320,360) ;
%Straight Lines [id:da8888364868680784] 
\draw    (460,400) -- (480,360) ;
%Straight Lines [id:da6737074062439636] 
\draw    (510,400) -- (480,360) ;
%Straight Lines [id:da6958928273086165] 
\draw    (480,420) -- (460,400) ;
%Straight Lines [id:da22957074766866803] 
\draw    (510,400) -- (480,420) ;
%Straight Lines [id:da9533149472479577] 
\draw    (250,420) -- (280,390) ;
%Straight Lines [id:da9057762313761419] 
\draw    (280,390) -- (300,420) ;

% Text Node
\draw (301,271) node [anchor=north west][inner sep=0.75pt]   [align=left] {$\displaystyle m$};
% Text Node
\draw (205,262) node [anchor=north west][inner sep=0.75pt]   [align=left] {$\displaystyle m_{1}$};
% Text Node
\draw (205,301) node [anchor=north west][inner sep=0.75pt]   [align=left] {$\displaystyle m_{2}$};

\end{tikzpicture}

    \caption{Local pieces of tropical stable maps with a cusp (left) and their dual subdivisions (right): type~(B) above and type~(A) below. In type~(B), overlapping edges are separated slightly in the drawing.}
    \label{fig:tropcusp}
\end{figure}

\begin{theorem}[{\cite[Theorem~3.1, Lemma~4.1]{GS22}}]
    The number $C_d^{\trop}$ equals its algebraic counterpart:
    \[
        C_d^{\trop}=C_d.
    \]
\end{theorem}
For $d\ge4$, the statement follows from \cite[Theorem~3.1]{GS22} with $g=0$.\footnote{Theorem~3.1 assumes $0\le g<p_a(\Delta_d)-1$. Since $p_a(\Delta_d)=(d-1)(d-2)/2$, for $g=0$ this condition holds precisely when $d\ge4$.} The case $d=3$ is computed separately in \cite[Lemma~4.1]{GS22}, yielding $C_3^{\trop}=C_3=24$. For $d\le2$, no irreducible cuspidal plane curves exist, so both counts vanish.
By \cite[Definition~2.2 and Theorem~2.3]{GS22}, a rational tropical cuspidal curve contributing to the count contains one of the following fragments (see Figure~\ref{fig:tropcusp}):
\begin{enumerate}
    \item[(A)]\label{case:cuspidal-A} a $4$-valent vertex such that the primitive directions of the four adjacent edges are pairwise nonparallel;
    \item[(B)]\label{case:cuspidal-B} a $3$-valent vertex such that the primitive directions of the three adjacent edges all agree up to sign. By balancing, two edges share the same sign and have weights $m_1$ and $m_2$, while the third has the opposite sign and weight $m=m_1+m_2$. The edge of weight $m$ and at least one of the other edges are bounded; see \cite[Lemma~2.4]{GS22}.
\end{enumerate}
The remaining types in \cite[Definition~2.2]{GS22} cannot occur in genus zero: types~(C) and~(E) carry positive genus, and type~(D) contains a cycle. In type~(A), Definition~2.2 only requires distinct rays, but a pair of parallel directions gives multiplicity zero by \cite[Lemma~2.5(i)]{GS22}. This explains the stronger condition used here.

%In case~\textup{(B)}, the edge of weight $m$ and at least one of the two edges of weights $m_1,m_2$ are bounded; the latter two cannot both be ends by \cite[Lemma~2.4]{GS22}. Label them so that the edge of weight $m_2$ is bounded and terminates first along their common ray from the flat vertex. Thus, if exactly one of the two edges is an end, it is the edge of weight $m_1$; if both are bounded, their other endpoints have distinct images for generic point conditions.

In case~\textup{(B)}, the edge of weight $m$ and at least one of the two edges of weights $m_1,m_2$ are bounded ( see \cite[Lemma~2.4]{GS22}). We label these two edges as follows.
If exactly one is bounded, we denote its weight by $m_2$, so the edge of weight $m_1$ is an end. If both are bounded, let $\ell_i$ be the length of the edge of weight $m_i$. Their other endpoints have distinct images for generic point conditions, and we choose the
labelling so that
\[
    m_2\ell_2<m_1\ell_1.
\]
Equivalently, the image of the other endpoint of the edge of weight
$m_2$ is encountered first along their common image ray from the flat
vertex.

%In case~(A), the four edges adjacent to the $4$-valent vertex are dual to the four sides of a quadrilateral in the Newton subdivision. The direction of each dual side is perpendicular to the corresponding edge direction. Since the latter are pairwise nonparallel, the quadrilateral has no parallel sides.

Ganor and Shustin provide a lattice path algorithm to compute the numbers $C_d$ by counting dual Newton subdivisions which contain precisely one quadrilateral or trapezoid as above. More precisely, start with a path $\gamma$ of length $3d-2$ and carry out the positive and negative recursions. In addition to inserting triangles and parallelograms, at exactly one step allow the insertion of a convex lattice quadrilateral without parallel sides, or a trapezoid with exactly one pair of parallel sides. If the current corner is $a,b,c$, this means replacing $b$ by a lattice point $b'\in\Delta_d$ so that $a,b,c,b'$ are the cyclically ordered vertices of the inserted polygon and the new path is $\lambda$-increasing. An outcome is \emph{admissible} if the inserted polygons form a
subdivision of $\Delta_d$, every lattice point on $\partial\Delta_d$ is a vertex of the subdivision, and the graph obtained from the dual embedded tropical curve by resolving all crossings dual to parallelograms is connected.

We count pairs $(\gamma,\Sigma)$, rather than different recursion histories producing the same pair. The multiplicity of such a pair is the product of the normalized areas of all triangles in the subdivision times a factor coming from the exceptional polygon $Q$:
\begin{equation}\label{eq:cuspidal-subdivision-multiplicity}
    \mu(\gamma,\Sigma)
    =\left(\prod_{\substack{T\in\Sigma\\T\text{ a triangle}}}
      \operatorname{Area}_{\mathbb{Z}}(T)\right)\kappa(Q).
\end{equation}
Using the corrected formulas in \cite[Section~3, immediately before Theorem~3.1]{GS22}, the factor $\kappa(Q)$ is defined as follows:
\begin{comment}
\begin{enumerate}
    \item[(A)] If $Q$ has no parallel sides, then
    \[
        \kappa(Q)=\operatorname{Area}_{\mathbb{Z}}
        (\operatorname{conv}\{a,b,c\}),
    \]
    where $a,b,c$ are the three consecutive vertices of the path at the step when $Q$ is inserted.
    \item[(B)] If $Q$ is a trapezoid with parallel sides of lattice lengths $m>m_1$, put $m_2=m-m_1$. Then
    \[
        \kappa(Q)=
        \begin{cases}
            m+m_2,&\text{if the corner $b$ is incident to the long base},\\[2pt]
            \dfrac{(m+m_2)m_1}{m},&\text{if it is incident to the short base}.
        \end{cases}
    \]
\end{enumerate}

\end{comment}
\begin{enumerate}
    \item[(A)] If $Q$ has no parallel sides, then
    \[
        \kappa(Q)=\operatorname{Area}_{\mathbb{Z}}
        (\operatorname{conv}\{a,b,c\}),
    \]
    where $a,b,c$ are the three consecutive vertices of the path at the step when $Q$ is inserted.

    \item[(B)] If $Q$ is a trapezoid with parallel sides of lattice lengths $m>m_1$, put $m_2=m-m_1$. Let $H_Q$ denote the lattice height between its parallel bases.\footnote{The trapezoid multiplicities stated in \cite[Section~3, immediately before Theorem~3.1]{GS22} omit the lattice-height factor \(H_Q\). Indeed, the nonflat trivalent source vertex whose image is dual to \(Q\) has Mikhalkin multiplicity \(m_2H_Q\), by \cite[Definition~1.3]{GS22}. This vertex lies outside the cuspidal fragment, so its multiplicity occurs in the product over source vertices in \cite[Theorem~2.9, equation~(45)]{GS22}. Combining this contribution with the relevant cuspidal factor in \cite[equation~(20)]{GS22} gives the weights displayed below. When expressing the multiplicity of a pair $(\gamma,\Sigma)$ as a product over the ordinary triangles of \(\Sigma\), this contribution must instead be incorporated into \(\kappa(Q)\). Consequently, \cite[Theorem~3.1]{GS22} is not correct as stated with the subdivision multiplicities defined there: each summand associated with a subdivision containing a trapezoid \(Q\) must be multiplied by \(H_Q\).}
    Then
    \[
        \kappa(Q)=
        \begin{cases}
            H_Q(m+m_2),
            &\text{if the corner $b$ is incident to the long base},\\[2pt]
            \dfrac{H_Q(m+m_2)m_1}{m},
            &\text{if it is incident to the short base}.
        \end{cases}
    \]
\end{enumerate}

%There are two local possibilities for the path around a trapezoid: the pair of sides at the recursion corner contains either the long base or the short base. These exhaust the possibilities because the path uses two adjacent sides, and every vertex of a trapezoid lies on exactly one of its parallel bases. In each case the two incoming supporting lines are nonparallel, so their intersection uniquely determines the $4$-valent vertex of the reduced image. This is the local rigidity used in the recursion. It does not assert that the position of the flat vertex in a parametrization is determined by incidence alone. Indeed, a subdivision weight can combine the contributions of different parametrizations; see \cite[proof of Theorem~3.1, Step~4]{GS22}. This is why Definition~\ref{def:cuspidal-tropical-count} uses the finite lattice path sum.

\subsection{Kontsevich's count of rational plane curves}

\begin{definition}
    For $d\ge1$, let $N_d$ denote the number of irreducible rational
    algebraic plane curves over $\mathbb{C}$ of degree $d$ that pass
    through $3d-1$ points in general position.

    We denote by $N_d^{\trop}$ the number of rational tropical stable
    maps of degree $d$ that pass through $3d-1$ points in general
    position, counted with multiplicity. 
\end{definition}

The multiplicities used in the definition of $N_d^{\trop}$ are those
of \cite[Definitions~2.16 and~4.15]{Mi03}.

\begin{theorem}[{\cite[Section~5.2]{KM94} and \cite[Theorem~1]{Mi03}}]
For every $d\ge1$, the classical and tropical counts agree:
\[
    N_d=N_d^{\trop}.
\]
Their common value is determined by the initial condition $N_1=1$
and Kontsevich's recursion.
\end{theorem}

\subsection{ First formula for $T^{trop}_{d,2}$}

\begin{proposition}\label{prop-formula1}
For $d\geq 3$, the numbers $T_{d,2}^{\trop}$ satisfy
\[
    T_{d,2}^{\trop}
    = C_d^{\trop}
      +2\sum_{\substack{d_1+d_2=d\\ d_1,d_2>0}}
       \binom{d_1-1}{2}d_1d_2
       \binom{3d-4}{3d_2-3}
       N_{d_1}^{\trop}N_{d_2}^{\trop}.
\]
The sum is over ordered pairs $(d_1,d_2)$.
\end{proposition}

This formula is obtained by doing the computation over a target of type~\textup{(II)} in Figure \ref{fig:M12}, namely a loop joined by a bridge to the vertex carrying the retained markings
$1$ and $2$. Write $J$ for its loop length and $B$ for its bridge length.
We will choose the $3d-2$ point conditions $p_1,\ldots,p_{3d-2}$ in the
sufficiently stretched configuration used in the lattice-path algorithm and both $J$ and $B$ to be very large.

We will need the following lemma.

\begin{lemma}[Large loop and bridge]\label{lem:large-loop-bridge}
Fix sufficiently stretched general point conditions used in the lattice-path algorithm:
\[
    p_j=(s_j,-\varepsilon s_j),
    \qquad
    s_1<\cdots<s_{3d-2},
\]
where \(\varepsilon>0\) is sufficiently small and irrational,
and the successive gaps increase sufficiently rapidly. Let
\[
    \mathbf p=(p_1,\ldots,p_{3d-2}),
\]
and let $\Gamma_{J,B}$ denote the type~\textup{(II)} curve whose loop and bridge have lengths $J$ and $B$, respectively. There exists
$J_0>0$ such that, for every generic $J>J_0$, there exists $B_0(J)>0$
with the following property.

For every generic $B>B_0(J)$, every well-spaced tropical stable map
in the fiber of $\tau_{\Gamma,2}^{\trop}$ over $(\mathbf p,\Gamma_{J,B})$ with
nonzero local multiplicity contains:
\begin{enumerate}
    \item a contracted bounded edge $e_{\mathrm{cyc}}$ contained in
    its circuit;
    \item a contracted bounded separating edge $e_{\mathrm{br}}$
    whose removal separates the circuit from the retained markings
    $1$ and $2$, and whose length contributes to the target bridge
    length $B$ under the forgetful and stabilization morphism.
\end{enumerate}
\end{lemma}
% \begin{lemma}[Contracted edges for the two target types]\label{lem:contracted}
% Fix sufficiently stretched general point conditions
% $\mathbf p=(p_1,\ldots,p_{3d-2})$. Let $h\colon\mathsf C\to\mathbb R^2$
% be a well-spaced tropical stable map of nonzero local multiplicity in
% the fiber of $\tau_{\Gamma,2}^{\trop}$ over $(\mathbf p,\mathsf C')$.
% \begin{enumerate}[label=\textup{Type (\Roman*)},leftmargin=*]
% \item Suppose $\mathsf C'$ is a banana curve. Let $r_i$ be the retraction of
% marking $i$ to the circuit. Write $A_1,A_2$ for the two arcs from
% $r_1$ to $r_2$ and $L_1,L_2$ for their lengths. There exists $M>0$, depending
% only on $d$ and $\mathbf p$, such that for generic $L_1,L_2>M$
% each arc contains a contracted bounded edge.
% \item Suppose $\mathsf C'=\Gamma_{J,B}$ has a loop of length $J$ and a
% bridge of length $B$. There exists $J_0>0$ such that for every generic
% $J>J_0$ there exists $B_0(J)>0$ with the following property. For
% generic $B>B_0(J)$, the circuit contains a contracted bounded edge
% $e_{\mathrm{cyc}}$, and the path contributing to $B$ contains a
% contracted bounded edge $e_{\mathrm{br}}$ whose removal separates
% the circuit from both retained markings.
% \end{enumerate}
% \end{lemma}

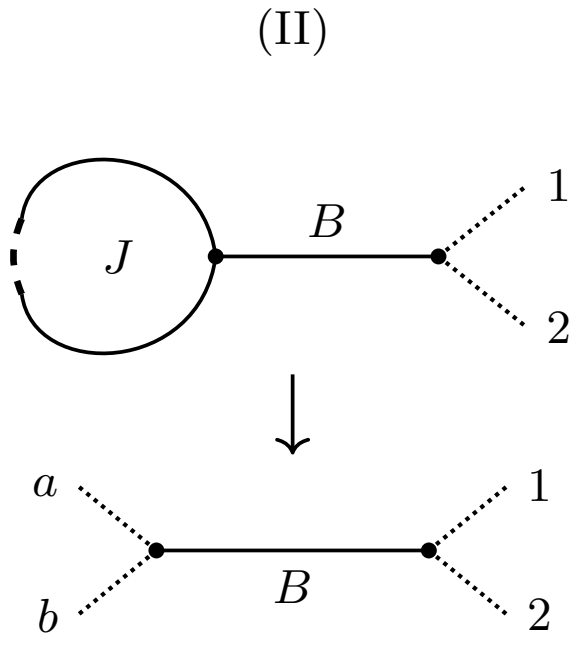
\begin{figure}[H]
\centering
\begin{tikzpicture}[x=1.06cm,y=1.04cm,line width=.7pt,every node/.style={font=\small},
markleg/.style={densely dotted,line width=.8pt},cutedge/.style={dashed,line width=1.25pt}]
  \node at (0,1.43) {\textup{(II)}};
  \draw (-.48,0) .. controls (-.58,.76) and (-1.62,.79) .. (-1.69,.24);
  \draw[cutedge] (-1.69,.24) .. controls (-1.76,.07) and (-1.76,-.07) .. (-1.69,-.24);
  \draw (-1.69,-.24) .. controls (-1.62,-.79) and (-.58,-.76) .. (-.48,0);
  \node at (-1.09,0) {$J$};
  \draw (-.48,0)--(.91,0) node[midway,above] {$B$};
  \draw[markleg] (.91,0)--(1.46,.45) node[right] {$1$};
  \draw[markleg] (.91,0)--(1.46,-.45) node[right] {$2$};
  \fill (-.48,0) circle (1.5pt) (.91,0) circle (1.5pt);
  \draw[->] (0,-.75)--(0,-1.26);
  \draw (-.85,-1.87)--(.85,-1.87) node[midway,below] {$B$};
  \draw[markleg] (-.85,-1.87)--(-1.34,-1.46) node[left] {$a$};
  \draw[markleg] (-.85,-1.87)--(-1.34,-2.28) node[left] {$b$};
  \draw[markleg] (.85,-1.87)--(1.34,-1.46) node[right] {$1$};
  \draw[markleg] (.85,-1.87)--(1.34,-2.28) node[right] {$2$};
  \fill (-.85,-1.87) circle (1.5pt) (.85,-1.87) circle (1.5pt);
\end{tikzpicture}
\caption{Cutting the dashed edge on the loop in type~\textup{(II)} produces
the ends $a,b$. After stabilization, the middle edge has length $B$ and
separates $\{a,b\}$ from $\{1,2\}$.}
\label{fig:large-lengths-loop-cut}
\end{figure}

\begin{proof}
Fix a generic $B$ and let $J$ grow.
By \cite[Proposition 6.1]{KM09} and \cite[Proposition 5.1]{CK26b}, if a degree $d$ elliptic tropical curve satisfying $3d-1$ generic point conditions has a large $j$-invariant, there must be a contracted edge in the cycle. Our tropical curve passes through $3d-2$ generic points, but in addition, it also satisfies the condition imposed by $B$. So again, if we momentarily drop the condition of $J$, we obtain a $1$-dimensional movement in the moduli space of well-spaced tropical curves as in \cite[Proposition 6.1]{KM09} and \cite[Proposition 5.1]{CK26b}. 
Therefore, we can apply the same arguments that are given there to deduce the existence of $e_{\mathrm{cyc}}$. 
Note that in the deficiency one situation, a crucial observation in \cite[Proposition 5.1]{CK26b} was that the genus zero curve we obtain by flattening the cycle is simple in the sense of Mikhalkin, see \cite[Definition 4.2]{Mi03}. This is still true in our setting because of the genericity of the conditions, as the non-simple tropical curves form a lower-dimensional polyhedral subcomplex of the moduli space of well-spaced tropical curves.

Now we consider an elliptic tropical curve satisfying all conditions and its contracted edge $e_{\mathrm{cyc}}$. Let $\sigma$ be its combinatorial type.
Cut $e_{\mathrm{cyc}}$, thus producing two new contracted ends which we call $a$ and $b$.
The rational tropical curve obtained like this passes through the $3d-2$ points and satisfies a cross-ratio condition among the contracted ends $1$, $2$ and $a$, $b$ (given by $B$), see Figure \ref{fig:large-lengths-loop-cut}. The end vertices of $a$ and $b$ are $3$-valent, so that their image looks like a crossing of two line segments. Say $a$ is adjacent to the line segment $L_1$ and $b$ to $L_2$.
Vice versa, given a rational tropical curve passing through the points and satisfying the cross-ratio, we can only glue it back to an elliptic tropical curve of type $\sigma$ if $b$ maps to $L_1$ and $a$ maps to $L_2$. That is, after cutting $e_{\mathrm{cyc}}$, we can equivalently consider a counting problem of rational tropical curves of degree $d$ passing through $3d-2$ points, satisfying $2$ line conditions, and a cross-ratio among four of the marked ends. This is the same situation as in \cite[Proposition 5.1]{GM053}, where we conclude that there has to be a contracted bounded edge contributing to the cross-ratio path, i.e. $B$. We deduce the existence of $e_{\mathrm{br}}$.

\end{proof}

\subsubsection{Proof of Proposition \ref{prop-formula1}}
Fix a combinatorial type contributing to $T_{d,2}^{\trop}$ and above the type (II) curve in $M_{1,2}^{trop}$. For large $J$ and $B$ we are in the setting of Lemma \ref{lem:large-loop-bridge}.  Cut first $e_{\mathrm{cyc}}$. Since this edge lies on the circuit, cutting it does not disconnect the source; rather, it produces a connected rational source with two new ends $a$ and $b$. After retaining only the markings $1,2,a,b$ and stabilizing, the resulting four-pointed rational curve has split
\[
    \{1,2\}\mid\{a,b\},
\]
and its bounded edge has length $B$.

Cutting $e_{\mathrm{br}}$ then separates the source into two rational
components: one contains the retained markings $1$ and $2$, and the
other contains the cycle-cut ends $a$ and $b$. 

We will show that the maps for which the component containing $a$ and $b$ has degree zero contribute exactly $C_d^{\trop}$. If both components have positive degree, let $d_1$ be the degree of the component containing $a$ and $b$, and let $d_2$ be the degree of the component containing $1$ and $2$. Then $d_1+d_2=d$, and these maps give the terms indexed by the ordered splitting $(d_1,d_2)$. The component containing $1$ and $2$ cannot have degree zero, since its
image contains the distinct points $p_1$ and $p_2$.

We record a determinant reduction that will be used in both cases.

\begin{lemma}\label{lem:loop-bridge-determinant}
Let $\ell_{\mathrm{cyc}}$ and $\ell_{\mathrm{br}}$ be the lengths
of the two contracted edges $e_{\mathrm{cyc}}$ and $e_{\mathrm{br}}$. Let $M$ be the matrix obtained from the augmented evaluation matrix by deleting the rows corresponding to $J$ and $B$ and the columns
corresponding to $\ell_{\mathrm{cyc}}$ and $\ell_{\mathrm{br}}$.
Then the absolute determinant of the augmented evaluation matrix is
$|\det M|$.
\end{lemma}

\begin{proof}
Choose integral coordinates on the well-spaced cone with
$\ell_{\mathrm{cyc}}$ and $\ell_{\mathrm{br}}$ as the first two
coordinates. We have
\[
    J=\ell_{\mathrm{cyc}}+J_0,
    \qquad
    B=\ell_{\mathrm{br}}+B_0,
\]
where $J_0$ and $B_0$ depend only on the remaining lengths.

Since both edges are contracted, varying either length leaves the
images of all incidence markings fixed. Thus the augmented evaluation
matrix has the block form
\[
\begin{array}{c|cc|c}
 & \ell_{\mathrm{cyc}} & \ell_{\mathrm{br}}
 & \text{remaining coordinates}\\
\hline
 J & 1 & 0 & *\\
 B & 0 & 1 & *\\
 \text{evaluation and remaining equations} & 0 & 0 & M
\end{array}.
\]
The upper-left block is the $2\times2$ identity matrix, so expansion
along the first two columns gives the asserted equality.
\end{proof}

\begin{comment}
We record a determinant reduction that will be used in both cases.
Let $\ell_{\mathrm{cyc}}$ and $\ell_{\mathrm{br}}$ be the lengths of the
two contracted edges. Then
\[
 J=\ell_{\mathrm{cyc}}+J_0,
 \qquad B=\ell_{\mathrm{br}}+B_0,
\]
where $J_0,B_0$ depend on the remaining lengths. The augmented evaluation matrix in a basis of the well-spaced moduli space of maps has the block form
\[
 \begin{array}{c|cc|c}
   &\ell_{\mathrm{cyc}}&\ell_{\mathrm{br}}&\text{remaining coordinates}\\
   \hline
   J&1&0&*\\
   B&0&1&*\\
   \text{evaluation and remaining equations}&0&0&M
 \end{array}.
\]
Expansion along the first two columns removes these two lengths and
the two target-length rows, leaving $|\det M|$. 

\end{comment}

Suppose that one of the two components has degree zero. Call it $D$. It cannot be the component containing $1$ and $2$. Since $D$ carries no original incidence markings, its only ends are the two cycle-cut ends $a,b$ and the bridge-cut end $q$. After stabilization, $D$ is therefore a stable genus-zero tree with three ends.

\begin{lemma}\label{lem: D-has-one-vertex}
    In the setting above, the component $D$ has one vertex. 
\end{lemma}
\begin{proof}
    Let $v$ be the number of vertices of $D$. Since $D$ is a tree, it has $v-1$ bounded edges, and therefore
\[
    \sum_{W\in V(D)}\operatorname{val}(W)
    =2(v-1)+3=2v+1.
\]
Stability requires every vertex of $D$ to have valence at least $3$,
so
\[
    3v\leq 2v+1.
\]
Hence $v=1$. 

\end{proof}

Thus $D$ consists of a
single trivalent vertex, which we denote by $G$. Regluing $a$ and $b$ produces the contracted self-loop $e_{\mathrm{cyc}}$ based at $G$, while regluing $q$ produces the contracted bridge $e_{\mathrm{br}}$ joining $G$ to a vertex $V$ of the positive-degree component. Thus the contracted loop and bridge share the vertex $G$. %Since $e_{\mathrm{br}}$ is contracted, $G$ and $V$ have the same image.

Deleting $G$ together with $e_{\mathrm{cyc}}$ and
$e_{\mathrm{br}}$ leaves a rational tropical stable map $R$ of degree $d$, with $V$ distinguished as the vertex at which the contracted bridge was attached. Since $D$ carries no original incidence markings, the map $R$ passes through all $3d-2$ prescribed points.

The two contributing local types of the original genus-one map are $C_{11}$ in Figure~\ref{fig:caseCresolutions} and $E_1$ in
Figure~\ref{fig:caseEresolutions}, by Proposition \ref{prop-codim0cases}. After deleting the contracted part, the attachment vertex $V$ is respectively a nonflat $4$-valent vertex, corresponding to a cuspidal fragment of
type~\textup{(A)}, or a flat $3$-valent vertex, corresponding to a cuspidal fragment of type~\textup{(B)}.

\begin{proposition}
    These curves appear exactly with multiplicity \eqref{eq:cuspidal-subdivision-multiplicity}. 
    
    Moreover, in case (B) and when $b$ is adjacent to the short base of a trapezoid, one always has $H_Q=1$. 
\end{proposition}

%We aim to show that these curves appear exactly with multiplicity \eqref{eq:cuspidal-subdivision-multiplicity}.

\begin{proof}
First, observe that, in both cases, the cone weight is $1/2$; see Table \ref{tab:lift-factors} and this factor
is cancelled by the factor $2$ in the first bullet of Corollary \ref{cor: correspondence-M12}. 
 
First, suppose that $V$ is four-valent with pairwise nonparallel directions, corresponding to the resolution $C_{11}$ in Figure~\ref{fig:caseCresolutions}. Its dual cell is a quadrilateral
$Q$ without parallel sides. Let $u$ and $v$ be the weighted direction
vectors, oriented away from $V$, of the two edges whose supporting
lines are fixed by the point constraints at this step of the
lattice-path reconstruction. Consider the rational tropical map
\[
    h\colon R\longrightarrow\mathbb{R}^2,
\]
and set $z=h(V)$. For $1\leq i\leq 3d-2$, let $x_i$ denote the
marking satisfying $h(x_i)=p_i$.

We construct three rational tropical curves from $R$. The first curve,
$R_0$, consists of $V$, the two branches carrying the directions $u$
and $v$, and all the vertices, edges, and markings connected to $V$
through either of these branches. Add at $V$ an unbounded edge of
weighted slope $-u-v$, so that $R_0$ is balanced.

The other two branches at $V$ give curves $R_1$ and $R_2$. For
$j=1,2$, let $R_j$ contain the entire part of $R$ lying on the
$j$-th such branch, including all its attached vertices, edges, and
markings, and prolong its attaching edge through the former position
of $V$ to an unbounded edge. Place a new marking $q_j$ on this
extended edge at the former attachment point and impose $h_j(q_j)=z,$ where $h_j\colon R_j\to\mathbb{R}^2$ denotes the resulting tropical
map. See Figure~\ref{fig:four-valent-three-pieces}.

\begin{figure}[htbp]
    \centering
    \begin{tikzpicture}[
        x=.83cm,
        y=.83cm,
        >=stealth,
        every node/.style={font=\small,inner sep=2pt},
        edge/.style={line width=.75pt},
        newend/.style={
            draw=blue!65!black,
            dashed,
            line width=.8pt
        }
    ]

    % The original four-valent curve.
    \begin{scope}[shift={(0,0)}]
        % The four directions at V are proportional to
        % v=(-2,1), u=(1,1), (1,-1), and (0,-1).
        \draw[edge]
            (-1.40,.70)--(0,0)--(.85,.85)
            (0,-1.20)--(0,0)--(.85,-.85);

        % The parts of the four branches away from V.
        \draw[edge]
            (-1.98,.70)--(-1.40,.70)--(-1.73,1.18)
            (.85,1.36)--(.85,.85)--(1.43,.85)
            (-.58,-1.20)--(0,-1.20)--(.34,-1.70)
            (.85,-1.38)--(.85,-.85)--(1.45,-.85);

        \fill (0,0) circle (1.5pt)
            node[right] {$V$};

        \node[above left] at (-.70,.35) {$v$};
        \node[above right] at (.43,.43) {$u$};
        \node at (0,-2.02) {$R$};
    \end{scope}

    \draw[->,thin] (1.83,.12)--(2.63,.12);

    % The curve R_0 obtained from the two incoming branches.
    \begin{scope}[shift={(5.06,1.37)}]
        \draw[edge]
            (-1.40,.70)--(0,0)--(.85,.85);

        \draw[edge]
            (-1.98,.70)--(-1.40,.70)--(-1.73,1.18)
            (.85,1.36)--(.85,.85)--(1.43,.85);

        % Since u+v=(-1,2), the balancing end has
        % direction -u-v=(1,-2).
        \draw[newend,->] (0,0)--(.48,-.96);

        \fill (0,0) circle (1.5pt)
            node[right] {$V$};

        \node[above left] at (-.70,.35) {$v$};
        \node[above right] at (.43,.43) {$u$};
        \node[right,text=blue!65!black]
            at (.36,-.72) {$-u-v$};
        \node at (1.82,1.06) {$R_0$};
    \end{scope}

    % The first outgoing branch.
    \begin{scope}[shift={(3.87,-1.56)}]
        \draw[edge]
            (0,0)--(.58,0)
            (0,0)--(0,-.56)
            (0,0)--(-.65,.65);

        \draw[newend,->]
            (-.65,.65)--(-1.08,1.08);

        \draw[
            fill=white,
            blue!65!black,
            line width=.85pt
        ]
            (-.65,.65) circle (2.0pt)
            node[right=2pt,text=black] {$q_1$};

        \node at (0,-.91) {$R_1$};
    \end{scope}

    % The second outgoing branch.
    \begin{scope}[shift={(6.49,-1.57)}]
        \draw[edge]
            (-.56,0)--(0,0)--(.50,-.40)
            (0,0)--(0,.74);

        \draw[newend,->]
            (0,.74)--(0,1.35);

        \draw[
            fill=white,
            blue!65!black,
            line width=.85pt
        ]
            (0,.74) circle (2.0pt)
            node[right=2pt,text=black] {$q_2$};

        \node at (0,-.91) {$R_2$};
    \end{scope}

    \end{tikzpicture}

    \caption{Construction of the curves $R_0,R_1$ and $R_2$.}
    \label{fig:four-valent-three-pieces}
\end{figure}
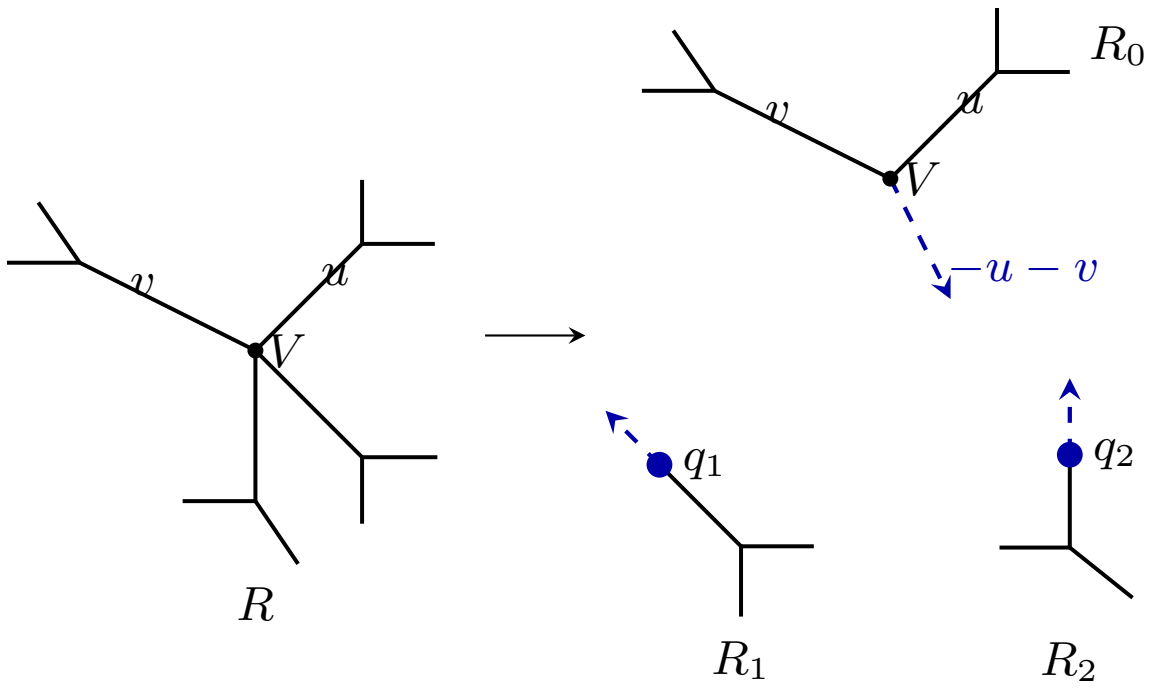

It is easy to see that the absolute determinant of the evaluation matrix of $R$ is the product of
the three evaluation multiplicities of $R_0,R_1$ and $R_2$. Applying Mikhalkin's trivalent vertex multiplicity, we see that our evaluation multiplicity is
\[
    \prod_{j=0}^{2}\ \prod_{\substack{W\text{ unmarked}\\
                              \text{trivalent in }R_j}}
           \operatorname{Area}_{\mathbb Z}(T_W)
    =|\det(u,v)|\prod_{\substack{T\in\Sigma\\T\text{ a triangle}}}
           \operatorname{Area}_{\mathbb Z}(T).
\]

It remains to identify $|\det(u,v)|$ with $\kappa(Q)$. Note that the edges corresponding to $u$ and $v$, being those fixed, are dual to the segments $[a,b]$ and $[b,c]$ respectively. In fact these two carry each one marked point corresponding to the point on $\gamma$. Write $a=(a_1,a_2), b=(b_1,b_2)$ and $c=(c_1,c_2)$. 

Write $\rho(x,y)=(-y,x)$. Then, up to sign,  $v$ and $u$ are $\rho(b-a)$ and $\rho(c-b)$,
respectively (see the discussion about the orientation of the image graph below to justify this). Since $\det\rho=1$ and $c-a=(b-a)+(c-b)$, we have
\[
\begin{aligned}
    |\det(u,v)|
       &=|\det(c-b,b-a)|=|\det(b-a,c-a)|\\
       &=\operatorname{Area}_{\mathbb Z}
            (\operatorname{conv}\{a,b,c\})=\kappa(Q).
\end{aligned}
\]
See also Figure \ref{fig:four-valent-marked-cubic}. The last equality is the type~\textup{(A)} factor in \eqref{eq:cuspidal-subdivision-multiplicity}. This proves the claimed equality of multiplicities for the resolution $C_{11}$.

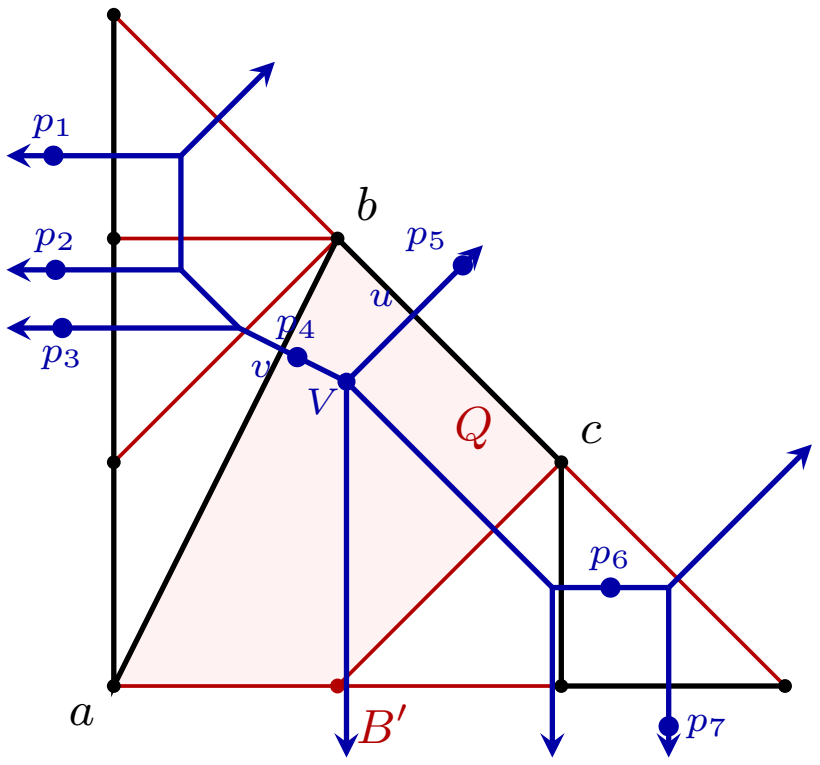
\begin{figure}[htbp]
    \centering
    % Use the photograph if it is beside the main .tex file.
    % Otherwise draw the same construction directly in TikZ.
    % \IfFileExists{Foto (9).pdf}{
    %     \includegraphics[page=1,trim={77.24bp 153.55bp 186.15bp 42.49bp},clip,width=.96\linewidth]{Foto (9).pdf}%
    % }{%
{
% The two planes are superimposed, as on the board; the marks are schematic.
\begin{tikzpicture}[x=1.48cm,y=1.48cm,>=stealth,
    every node/.style={font=\small},
    newside/.style={draw=red!70!black,line width=.7pt},
    initial/.style={draw=black,line width=1pt},
    dual/.style={draw=blue!65!black,line width=1pt},
    incmark/.style={circle,fill=blue!65!black,inner sep=1.35pt},
    num/.style={text=blue!65!black,font=\scriptsize,inner sep=1pt}]
  \coordinate (A) at (0,0); \coordinate (B) at (1,2);
  \coordinate (C) at (2,1); \coordinate (Bp) at (1,0);
  % Subdivision, followed by the original seven-segment path.
  \fill[red!5] (A)--(B)--(C)--(Bp)--cycle;
  \draw[newside] (0,2)--(B) (0,1)--(B) (A)--(2,0)
                 (Bp)--(C) (0,3)--(B) (C)--(3,0);
  \draw[initial] (0,3)--(0,2)--(0,1)--(A)--(B)--(C)--(2,0)--(3,0);
  \foreach \p in {(0,3),(0,2),(0,1),(A),(B),(C),(2,0),(3,0)}
    \fill \p circle (1.3pt);
  \fill[red!70!black] (Bp) circle (1.4pt);
  \node[below left] at (A) {$a$};
  \node[above right] at (B) {$b$};
  \node[above right] at (C) {$c$};
  \node[below right,text=red!70!black] at (Bp) {$B'$};
  \node[text=red!70!black] at (1.61,1.15) {$Q$};
  % The weighted slopes out of V along AB* and BC* are (-2,1) and (1,1).
  \coordinate (H1) at (.30,2.37); \coordinate (H2) at (.30,1.86);
  \coordinate (H3) at (.56,1.60); \coordinate (VV) at (1.04,1.36);
  \coordinate (K) at (1.96,.44); \coordinate (N) at (2.48,.44);
  \draw[dual] (H1)--(H2)--(H3)--(VV)--(K)--(N);
  \draw[dual,->] (H1)--(-.48,2.37);
  \draw[dual,->] (H2)--(-.48,1.86);
  \draw[dual,->] (H3)--(-.48,1.60);
  \draw[dual,->] (H1)--(.72,2.79);
  \draw[dual,->] (VV)--(1.65,1.97);
  \draw[dual,->] (N)--(3.12,1.08);
  \draw[dual,->] (VV)--(1.04,-.32);
  \draw[dual,->] (K)--(1.96,-.32);
  \draw[dual,->] (N)--(2.48,-.32);
  \fill[blue!65!black] (VV) circle (1.7pt);
  \node[num,below left] at (VV) {$V$};
  \node[incmark,label={[num]above:$p_1$}] at (-.27,2.37) {};
  \node[incmark,label={[num]above:$p_2$}] at (-.26,1.86) {};
  \node[incmark,label={[num]below:$p_3$}] at (-.23,1.60) {};
  \node[incmark,label={[num]above:$p_4$}] at (.82,1.47) {};
  \node[incmark,label={[num]above left:$p_5$}] at (1.56,1.88) {};
  \node[incmark,label={[num]above:$p_6$}] at (2.22,.44) {};
  \node[incmark,label={[num]right:$p_7$}] at (2.48,-.18) {};
  \node[num,below] at (.66,1.48) {$v$};
  \node[num,above left] at (1.28,1.67) {$u$};
\end{tikzpicture}
    }
    \caption{The black path $\gamma$, the additional subdivision edges in red, and the dual tropical cubic in blue. Marking $i$ lies on the tropical edge dual to segment $i$ of $\gamma$. The vector $v$ is dual to the segment $[a,b]$ and the vector $u$ is dual to the segment $[b,c]$.}
    \label{fig:four-valent-marked-cubic}
\end{figure}

Next consider the resolution $E_1$ in Figure~\ref{fig:caseEresolutions}. We will assume the edge of weight $m_1$ is bounded. The case when it is unbounded is similar (but simpler).

We first treat the configuration in which the recursion corner is
incident to the short base of the exceptional trapezoid $Q$.
Write $m$ and $m_1$ for the lattice lengths of its long and short
bases, respectively, and put $m_2=m-m_1$. Let $P,W,U$ be the first
nonflat vertices on the three branches from the flat vertex $V$,
of weights $m_1,m_2,m$, respectively, as in
Figure~\ref{fig:E1-short-base-configuration}. Thus the
branches towards $P$ and $W$ have the same direction, opposite to
that of the branch towards $U$. The vertex $W$ is dual to $Q$; its image lies between
$h(P)$ and $h(V)$ on their common ray.

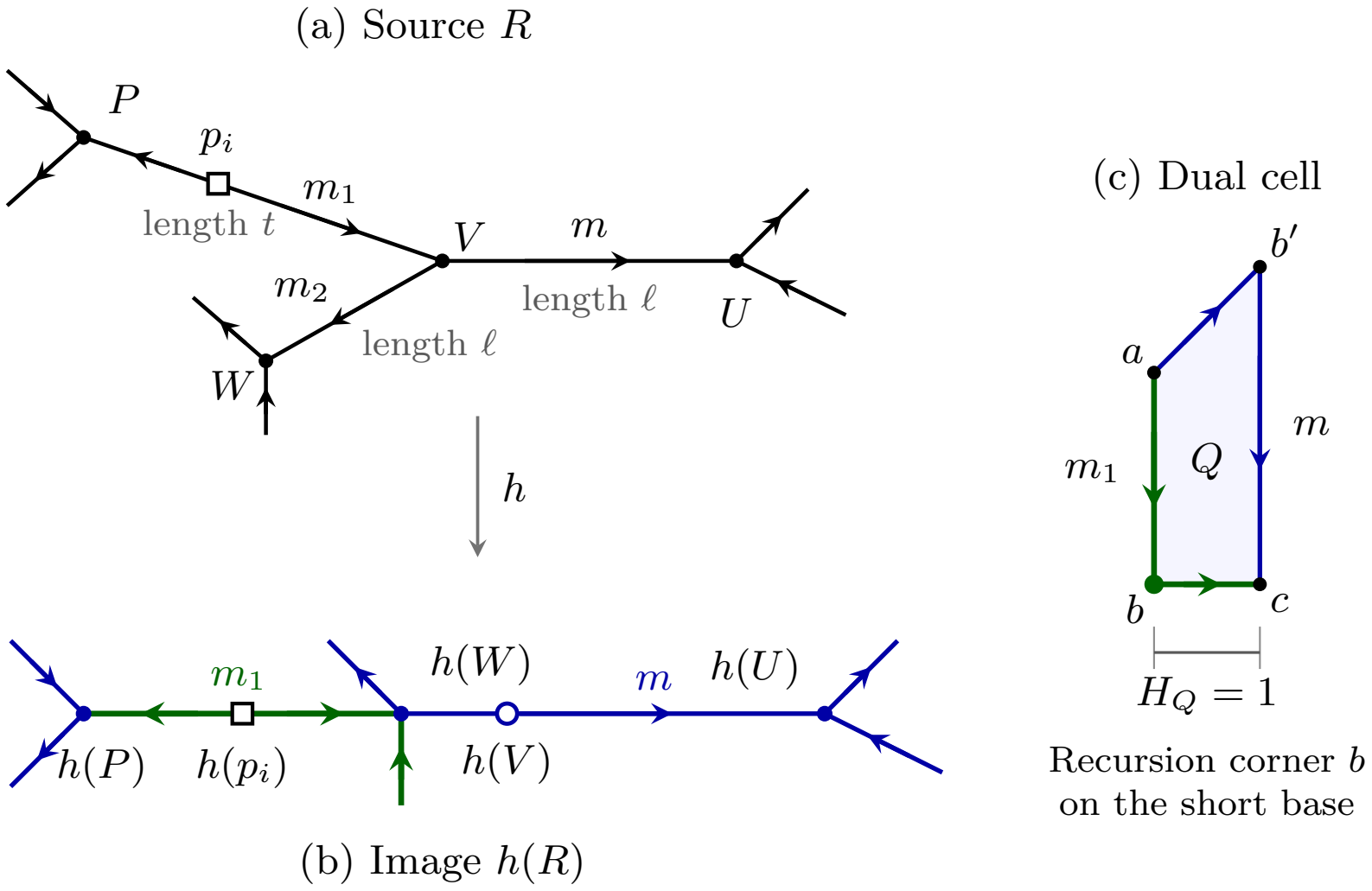
\begin{figure}[htbp]
  \centering
  \begin{tikzpicture}[
    x=.90cm,y=.90cm,>=stealth,
    every node/.style={font=\small,inner sep=2pt},
    branch/.style={line width=.85pt},
    image edge/.style={draw=blue!65!black,line width=1pt},
    fixed edge/.style={draw=green!40!black,line width=1.25pt},
    metric/.style={font=\footnotesize,text=black!65},
    panel/.style={font=\small},
    incidence/.style={rectangle,draw=black,fill=white,line width=.8pt,
                      minimum size=4.4pt,inner sep=0pt}
  ]
    % Draw an edge from #2 to #3, with an arrowhead inside the edge.
    \newcommand{\EoneArrow}[3]{%
      \draw[#1] (#2)--(#3);
      \path (#2)--(#3) coordinate[pos=.28] (arrowtail)
                        coordinate[pos=.64] (arrowtip);
      \draw[#1,->] (arrowtail)--(arrowtip);
    }

    % Use lowercase q here if the text reserves Q for the trapezoid.
    \newcommand{\EoneMarkName}{Q}
    % (a) The abstract source. The metric length t refers to all of VP.
    \begin{scope}[shift={(0,4.1)}]
      \coordinate (P) at (0,1.05);
      \coordinate (W) at (1.55,-.85);
      \coordinate (V) at (3.05,0);
      \coordinate (U) at (5.55,0);
      \path (P)--(V) coordinate[pos=.375] (srcMark);
      \coordinate (Pup) at (-.65,1.62);
      \coordinate (Pdown) at (-.65,.47);
      \coordinate (Wup) at (.93,-.31);
      \coordinate (Wdown) at (1.55,-1.48);
      \coordinate (Uup) at (6.16,.61);
      \coordinate (Udown) at (6.48,-.46);

      \EoneArrow{branch}{srcMark}{P}   \EoneArrow{branch}{srcMark}{V}
      \EoneArrow{branch}{V}{W}         \EoneArrow{branch}{V}{U}
      \EoneArrow{branch}{Pup}{P}       \EoneArrow{branch}{P}{Pdown}
      \EoneArrow{branch}{Wdown}{W}     \EoneArrow{branch}{W}{Wup}
      \EoneArrow{branch}{Udown}{U}     \EoneArrow{branch}{U}{Uup}

      \foreach \A in {P,W,V,U} \fill (\A) circle (1.6pt);
      \node[incidence] at (srcMark) {};
      \node[above=4pt] at (srcMark) {\( p_i \)};
      \node[above right=3pt] at (P) {\(P\)};
      \node[below left] at (W) {\(W\)};
      \node[above right] at (V) {\(V\)};
      \node[below=6pt] at (U) {\(U\)};
      \path (P)--(V) node[pos=.69,above=2pt] {\(m_1\)}
                      node[pos=.35,below=4pt,metric] {length \(t\)};
      \path (W)--(V) node[pos=.45,above left=1pt] {\(m_2\)}
                      node[pos=.46,below right=1pt,metric] {length \(\ell\)};
      \path (V)--(U) node[midway,above=3pt] {\(m\)}
                      node[midway,below=3pt,metric] {length \(\ell\)};
      \node[panel] at (2.80,1.98) {(a) Source \(R\)};
    \end{scope}

    \draw[->,black!55,line width=.7pt] (3.35,2.78)--(3.35,1.58)
      node[midway,right=3pt,text=black] {\(h\)};

    % (b) Local image. The outer stubs indicate germs at P, W, and U.
    \begin{scope}[shift={(0,.25)}]
      \coordinate (hP) at (0,0);
      \coordinate (hW) at (2.70,0);
      \coordinate (hV) at (3.60,0);
      \path (hP)--(hV) coordinate[pos=.375] (imgMark);
      \coordinate (hU) at (6.30,0);
      \coordinate (hPup) at (-.62,.62);
      \coordinate (hPdown) at (-.62,-.62);
      \coordinate (hWup) at (2.08,.62);
      \coordinate (hWdown) at (2.70,-.78);
      \coordinate (hUup) at (6.92,.62);
      \coordinate (hUdown) at (7.30,-.50);

      \EoneArrow{fixed edge}{imgMark}{hP}  \EoneArrow{fixed edge}{imgMark}{hW}
      \EoneArrow{image edge}{hW}{hU}
      \EoneArrow{image edge}{hPup}{hP}     \EoneArrow{image edge}{hP}{hPdown}
      \EoneArrow{fixed edge}{hWdown}{hW}   \EoneArrow{image edge}{hW}{hWup}
      \EoneArrow{image edge}{hUdown}{hU}   \EoneArrow{image edge}{hU}{hUup}

      \foreach \A in {hP,hW,hU} \fill[blue!65!black] (\A) circle (1.7pt);
      \draw[fill=white,draw=blue!65!black,line width=.9pt]
        (hV) circle (2.2pt);
      \node[incidence] at (imgMark) {};
      \node[below=5pt] at (imgMark) {\(h(p_i)\)};
      \node[below=5pt,xshift=4pt] at (hP) {\(h(P)\)};
      \node[above right=4pt] at (hW) {\(h(W)\)};
      \node[below=4pt] at (hV) {\(h(V)\)};
      \node[above left=3pt] at (hU) {\(h(U)\)};
      \node[above=3pt,text=green!40!black] at (1.32,0) {\(m_1\)};
      \node[above=3pt,text=blue!65!black] at (4.85,0) {\(m\)};
      \node[panel] at (3.05,-1.27) {(b) Image \(h(R)\)};
    \end{scope}

    % (c) Arrows give the order along each increasing lattice path.
    \begin{scope}[shift={(9.1,1.35)}]
      \coordinate (a) at (0,1.8);
      \coordinate (b) at (0,0);
      \coordinate (c) at (.90,0);
      \coordinate (bp) at (.90,2.7);
      \fill[blue!4] (a)--(b)--(c)--(bp)--cycle;
      \EoneArrow{fixed edge}{a}{b}  \EoneArrow{fixed edge}{b}{c}
      \EoneArrow{image edge}{a}{bp} \EoneArrow{image edge}{bp}{c}
      \foreach \A in {a,c,bp} \fill (\A) circle (1.5pt);
      \fill[green!40!black] (b) circle (2.1pt);
      \node[above left] at (a) {\(a\)};
      \node[below left] at (b) {\(b\)};
      \node[below right] at (c) {\(c\)};
      \node[above right] at (bp) {\(b'\)};
      \node[left=5pt] at (0,.96) {\(m_1\)};
      \node[right=5pt] at (.90,1.35) {\(m\)};
      \node at (.45,1.04) {\(Q\)};
      \draw[black!45,line width=.4pt]
        (0,-.36)--(0,-.72) (.90,-.36)--(.90,-.72);
      \draw[black!65,line width=.6pt] (0,-.58)--(.90,-.58)
        node[midway,below=3pt,text=black] {\(H_Q=1\)};
      \node[panel] at (.45,3.45) {(c) Dual cell};
      \node[align=center,font=\footnotesize] at (.45,-1.67)
        {Recursion corner \(b\)\\on the short base};
    \end{scope}
  \end{tikzpicture}
  \caption{The short-base configuration of $E_1$. Labels give weights and source metric lengths. The two left branches overlap: the image weight changes
    from $m_1$ to $m=m_1+m_2$ at $h(W)$, while $h(V)$ is an interior point of the weight-$m$ edge. The trapezoid $Q$ dual to $h(W)$. The green incoming
    image edges are dual to $[a,b]$ and $[b,c]$, with $b$ on the short base. The blue arrows show the two outgoing
    image edges at $h(W)$. The point $p_i$ is a marked point}
  \label{fig:E1-short-base-configuration}
\end{figure}

We orient the image edges as follows. Cut the reduced source at all its incidence markings. Every resulting connected component is a tree and contains a unique unbounded edge. Every vertex is thus connected to such unbounded edge via a unique path and we can orient the edges so that:
\begin{enumerate}
    \item[$\bullet$] every edge adjacent to a cut marking points away from that marking;
    \item[$\bullet$] every unbounded end points towards infinity;
    \item[$\bullet$] at every vertex dual to an ordinary triangle, two edges are incoming and one is outgoing;
    \item[$\bullet$] at every transverse crossing and at the vertex dual to the exceptional trapezoid $Q$, two edges are incoming and two are outgoing.
\end{enumerate}

See also \cite[Section~1.2, part~(3), and Lemma~1.2(v)]{GS22}. There is also an alternative description of this orientation in terms of the lattice-path recursion. Each side of the initial path \(\gamma\) is dual to an image edge carrying an incidence marking, and the two halves of that edge are oriented away from the marking. If a side is introduced when one polygon is inserted and is later used when a second polygon is inserted, we orient its dual edge from the vertex dual to
the first polygon towards the vertex dual to the second. The unbounded ends are oriented towards infinity. Thus, when a polygon is inserted at a corner \(a,b,c\) of the current path, the edges dual to \([a,b]\) and \([b,c]\) point into the vertex dual to the polygon, and the edges dual to the newly introduced sides point away from it. For a triangle, the edge dual to \([a,c]\) is the
unique outgoing edge. For a parallelogram, each old side is opposite
a new side, so each strand retains its direction through the crossing. For the exceptional trapezoid \(Q\), the recursion replaces \(a\to b\to c\) by \(a\to b'\to c\). Hence the edges dual to
\([a,b]\) and \([b,c]\) point into the four-valent vertex,
while those dual to \([a,b']\) and \([b',c]\) point away from it.

Put $C=h(R)$, with overlapping image edges assigned their total weights. Recall that the points
lie on the line
\[
    L=\{(x,y):y=-\varepsilon x\},
    \qquad 0<\varepsilon<1/d.
\]
Define $\phi(x,y)=\varepsilon x+y$. Above and below $L$ mean $\phi>0$ and $\phi<0$, respectively. For the sufficiently
stretched configuration, Ganor--Shustin prove that $C\cap L=\mathbf p$ and establish the following property, called \textup{(O2)} in \cite[proof of  Theorem 3.1]{GS22}: if $w_E=((w_E)_x,(w_E)_y)\in\mathbb Z^2$ is the
\emph{weighted} direction vector of an edge $E$ in the direction of its arrow, then
\begin{equation}\label{eq:E1-regular-orientation}
    \varepsilon(w_E)_x+(w_E)_y
    \begin{cases}
        >0,&\text{if }E\text{ lies above }L,\\
        <0,&\text{if }E\text{ lies below }L.
    \end{cases}
\end{equation}
Equivalently, $\phi$ increases along every arrow above $L$ and decreases along every arrow below $L$.

Since an image edge is dual to a lattice segment in $\Delta_d$, one always has $|(w_E)_x|\leq d$. If $E$ lies above $L$ and $(w_E)_y<0$, integrality would give
\[
    \varepsilon(w_E)_x+(w_E)_y
       \leq\varepsilon d-1<0,
\]
contrary to \eqref{eq:E1-regular-orientation}. So above $L$ we always have $(w_E)_y \geq 0$. Likewise, below $L$, we always have $(w_E)_y \leq 0$. %the inequality $(w_E)_y>0$ would give
%\[
%    \varepsilon(w_E)_x+(w_E)_y
%       \geq1-\varepsilon d>0,
%\]
%again a contradiction. Therefore
%\[
%    (w_E)_y\geq0\quad\text{above }L,
%    \qquad
%    (w_E)_y\leq0\quad\text{below }L.
%\]
%Consequently, at a fixed vertex above $L$, all the oriented
%incident vectors have nonnegative vertical components; at a
%fixed vertex below $L$, they all have nonpositive vertical
%components. This compares the vertical components of different
%vectors. It does not assert that the two coordinates of any
%one vector have the same sign.

At an ordinary trivalent vertex, let $a_1,a_2$ be the two incoming weighted directions, taken along their arrows, and let $b$ be the outgoing weighted direction. Since their vertical components have the same weak
sign,
\[
    |b_y|=|(a_1)_y|+|(a_2)_y|
       \geq\max\{|(a_1)_y|,|(a_2)_y|\}.
\]
At a transverse crossing, each incoming branch continues with the same weighted direction on its outgoing branch. We have
therefore obtained the inequality called \textup{(O3)} in
\cite[proof of Theorem~3.1, Step~3]{GS22}:
\begin{equation}\label{eq:E1-vertical-propagation}
    \max_{a\text{ incoming}}|a_y|
       \leq\max_{b\text{ outgoing}}|b_y|,
\end{equation}
at every vertex dual to an ordinary triangle or parallelogram.

At the lattice-path step inserting $Q$, the incoming image edges at $z=h(W)$ are dual to the two current path sides $[a,b]$ and $[b,c]$. Start with either of the two outgoing weighted directions $w$. At each subsequent ordinary vertex or crossing, \eqref{eq:E1-vertical-propagation} lets us choose an outgoing edge whose absolute vertical component is at least that of the incoming edge. Along this chain, the value of \(\phi\) strictly increases if the chain lies above \(L\), and strictly decreases if it lies below \(L\), by \eqref{eq:E1-regular-orientation}. The chain therefore cannot
return to $z$ and form a cycle, or reach another incidence marking. The chain thus reaches an unbounded end. Each end has vertical component of absolute value at most one. It follows that
\begin{equation}\label{eq:E1-outgoing-vertical-bound}
    |w_y|\leq1
    \qquad\text{for each outgoing weighted direction at }z.
\end{equation}

Let $\eta=(\eta_x,\eta_y)$ be a primitive lattice vector parallel to the bases of $Q$, and write $\rho(x,y)=(-y,x)$. The long base has lattice vector $\pm m\eta$, so its dual
outgoing edge has weighted direction $\pm\rho(m\eta)$. By \eqref{eq:E1-outgoing-vertical-bound},
\[
    |m\eta_x|\leq1.
\]
Since $m=m_1+m_2\geq2$ and $\eta_x$ is integral, we obtain
$\eta_x=0$. Thus the bases of $Q$ are vertical. Their lattice
height $H_Q$ is now their horizontal lattice distance. A side
joining the two bases has lattice vector $(\pm H_Q,k)$, whose image under $\rho$ has vertical component $\pm H_Q$. Applying \eqref{eq:E1-outgoing-vertical-bound} to the outgoing edge dual to the remaining transverse side gives $H_Q\leq1$. Since $Q$ is a nondegenerate lattice polygon, $H_Q$ is a positive integer.
Hence
\[
    H_Q=1.
\]

%Choose the horizontal orientation so that the weighted directions from $V$ towards $P,W,U$ are $(-m_1,0)$, $(-m_2,0)$ and $(m,0)$,
%respectively. 

We claim that there is necessarily one marking $p_i$ on the edge joining $P$ and $V$ and satisfying $x_p<x_{p_i}<x_w$. By~\textup{(O3)}, (see (\ref{eq:E1-vertical-propagation})) the absolute vertical component of each incoming direction is bounded by that of the sole outgoing direction. Applying this at $h(P)$ and recalling that the outgoing edge is horizontal, both incoming edges would also be horizontal, contradicting the nonflatness of \(P\). Finally, there cannot be a second marking between $h(P)$ and $h(U)$ because points in $\R^2$ are general.

Write $h(P)=(x_P,y_P)$ and denote the source metric length of $VP$ by $t$. Set
\[
    \ell_{VW}=\ell_{VU}=\ell,
    \qquad \ell_{VP}=t>\ell.
\]
Thus
\[
    x_V=x_P+m_1t,\qquad
    x_W=x_V-m_2\ell,\qquad
    x_U=x_V+m\ell,
    \qquad y_W=y_U=y_P.
\]

Let \(s\) be its source distance between $q$ and \(P\). Then
\[
    h(p_i)=(x_P+m_1s,y_P).
\]
The two segments of \(VP\) have lengths \(s\) and \(t-s\).
Passing from these two lengths to \((s,t)\) is an integral change of coordinates of absolute determinant one.

Cut at $V$ and prolong each of its three incident edges to an
unbounded edge. Denote the resulting rational curves containing
$P,W,U$ by $R_P,R_W,R_U$, respectively, retaining all their
original incidence markings. For $A\in\{P,W,U\}$, let
$\boldsymbol L_A$ denote the remaining length coordinates on
$R_A$, including the positions of its original markings along
edges, measured from the root $A$. In particular, \(p_i\) is retained on \(R_P\), and its position \(s\) is included in \(\boldsymbol L_P\). Integral coordinates on the well-spaced cone are
\[
    (x_P,y_P,\boldsymbol L_P,t,\ell,
        \boldsymbol L_W,\boldsymbol L_U).
\]
The relation $\ell_{VW}-\ell_{VU}=0$ is primitive, so the common
length $\ell$ is an integral coordinate and introduces no
additional lattice index.

We factor the evaluation map on all the original markings into
three linear maps as follows. First replace $t$ by $x_V=x_P+m_1t$, leaving all other coordinates unchanged. The absolute determinant of this map is $m_1$. Next replace the coordinates $(x_V,\ell)$ by $(x_W,x_U)$. The matrix is
\[
    \frac{\partial(x_W,x_U)}{\partial(x_V,\ell)}
       =\begin{pmatrix}
            1&-m_2\\
            1&m
         \end{pmatrix},
    \qquad
    \left|\det\begin{pmatrix}1&-m_2\\1&m\end{pmatrix}\right|
       =m+m_2.
\]
Thus the coordinates for the last map are
\[
    (x_P,y_P,\boldsymbol L_P,
       x_W,\boldsymbol L_W,x_U,\boldsymbol L_U).
\]
This last map evaluates the original markings on the three
curves. On $R_P$ their images depend only on
$(x_P,y_P,\boldsymbol L_P)$. On $R_W$ they depend on
$(x_W,\boldsymbol L_W)$ and the shared coordinate $y_P$;
the analogous statement holds for $R_U$. Ordering the evaluation
rows by these three sets of markings gives the block matrix
\[
    \begin{pmatrix}
        E_P&0&0\\
        *&E_W&0\\
        *&0&E_U
    \end{pmatrix}.
\]
Here $E_P$ is the ordinary square evaluation matrix of $R_P$, whereas $E_W$ and $E_U$ are the square evaluation matrices with
the vertical coordinate of their root fixed.
Consequently, the determinant of the full evaluation map is
\[ 
    m_1(m+m_2)|\det E_P|\,|\det E_W|\,|\det E_U|.
\]

For $A\in\{P,W,U\}$, write
\[
    \mu_A=
       \prod_{\substack{Z\text{ an unmarked}\\
                        \text{trivalent vertex of }R_A}}
          \operatorname{Area}_{\mathbb Z}(T_Z),
\]
where $T_Z$ is the triangle determined by the three weighted directions at $Z$. Every unmarked vertex of \(R_P\) is trivalent and has two incoming
edges and one outgoing edge. Starting from the prescribed marked points and following the arrows, each vertex is uniquely determined as the intersection of the supporting lines of its two incoming edges, which are nonparallel because the vertex is nonflat. Thus \(R_P\) is rigid, and \cite[Proposition~3.8]{GM053} gives \(\lvert\det E_P\rvert=\mu_P\). To compute the other two blocks, put $w_W=m_2$ and $w_U=m$. For $A\in\{W,U\}$, write
\[
    h_A(A)=(x_A,y_A).
\]
Here $y_A=y_P$. To compare $E_A$ with an ordinary point-evaluation matrix, temporarily allow $y_A$ to vary and add an auxiliary marking $q_A$ on the extended horizontal attaching edge. If $s_A$ denotes its distance from $A$, then
\[
    h_A(q_A)=(x_A\pm w_As_A,y_A).
\]
Let $\boldsymbol\xi_A$ denote the remaining coordinates of $R_A$,
including $x_A$ and its bounded-edge lengths. With columns ordered as
$(s_A,y_A,\boldsymbol\xi_A)$ and with the two evaluation rows of
$q_A$ written first, the full point-evaluation matrix has the form
\[
\begin{array}{c|cc|c}
 &s_A&y_A&\boldsymbol\xi_A\\
\hline
\operatorname{ev}_{q_A,x}
    &\pm w_A&0&*\\
\operatorname{ev}_{q_A,y}
    &0&1&0\\
\text{original evaluation rows}
    &0&*&E_A
\end{array}.
\]
Since Mikhalkin's multiplicity formula gives
\[
    |\det E_A|=\frac{\mu_A}{w_A}.
\]
and we obtain 
\begin{equation}\label{eq:E1-short-base-determinant}
    |\mathrm{det}(M)|=m_1(m+m_2)\,
          \mu_P\frac{\mu_W}{m_2}\frac{\mu_U}{m}.
\end{equation}

It remains to identify the vertex factors with the triangles of the Newton subdivision $\Sigma$ dual to $C$. The source vertex $W$ is trivalent, but its image is dual to the exceptional trapezoid $Q$. Its factor must therefore
be separated from the ordinary triangle factors of $\Sigma$.
If $v$ is either transverse weighted direction at $W$, then
$|v_y|=H_Q=1$, and hence
\[
    \operatorname{Area}_{\mathbb Z}(T_W)
       =|\det((m_2,0),v)|=m_2.
\]
All the other unmarked trivalent vertices of the three curves
correspond to ordinary triangles of $\Sigma$. It follows that
\[
    \mu_P\mu_W\mu_U
       =m_2
          \prod_{\substack{T\in\Sigma\\T\text{ a triangle}}}
             \operatorname{Area}_{\mathbb Z}(T).
\]
Substituting into \eqref{eq:E1-short-base-determinant} gives
\[
    |\det M|
       =\frac{m_1(m+m_2)}{m}
          \prod_{\substack{T\in\Sigma\\T\text{ a triangle}}}
             \operatorname{Area}_{\mathbb Z}(T)
       =\mu(\gamma,\Sigma).
\]
The last equality is precisely \eqref{eq:cuspidal-subdivision-multiplicity}.

Finally, we deal with the situation where the corner $b$ is incident to the long base of $Q$. 
Choose integral affine coordinates in the target in which the common primitive direction from $V$ to $U$ is $(1,0)$. Write $Y$ for the common second coordinate of the three branches. In these coordinates $x_W<x_V<x_U$,
and $x_P<x_W$ when the vertex $P$ is finite (which we are assuming for simplicity). See Figure \ref{fig:long-base-finite-P}.
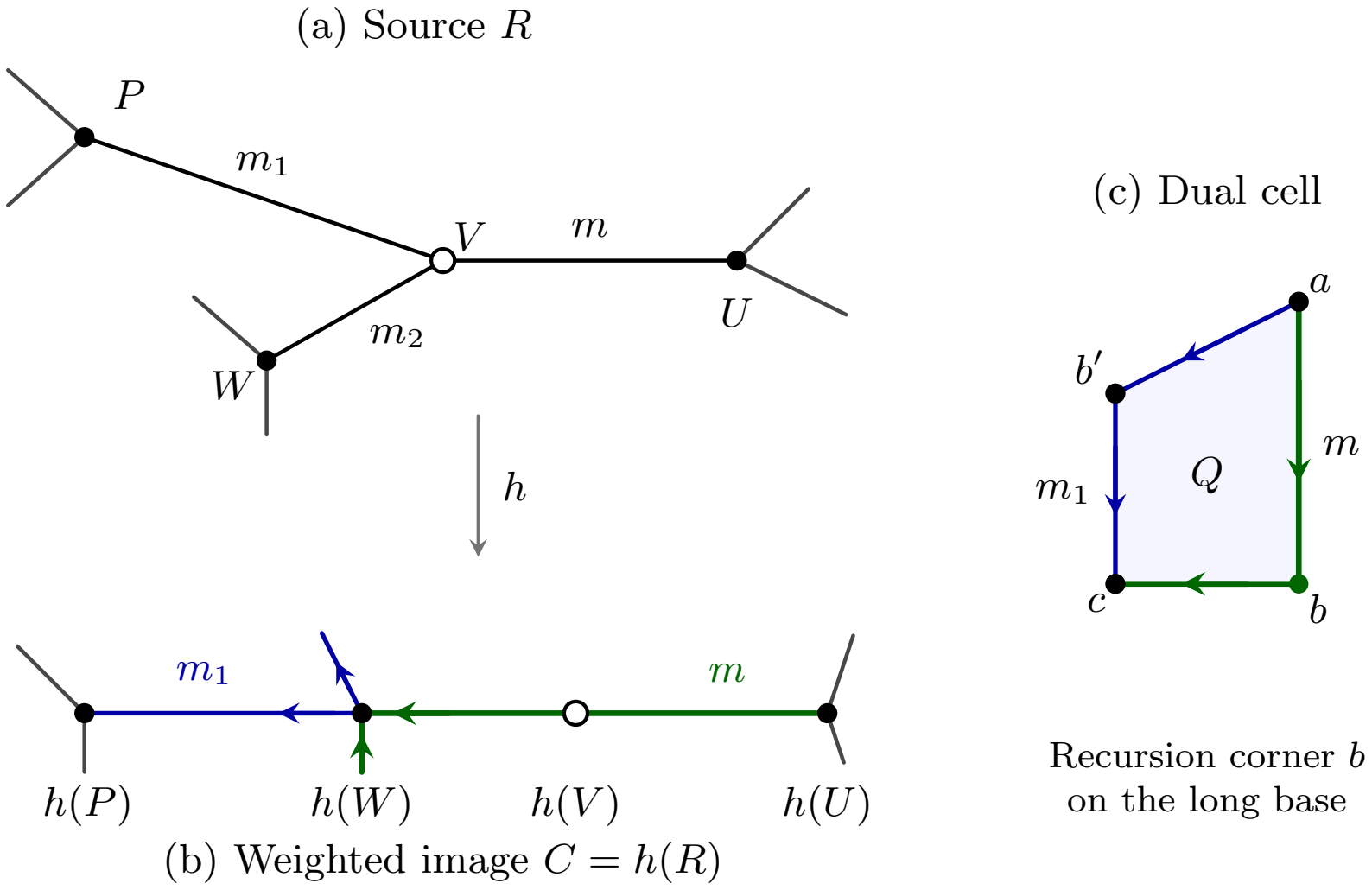
\begin{figure}[htbp]
  \centering
  \begin{tikzpicture}[
    x=.90cm,y=.90cm,>=stealth,line cap=round,line join=round,
    every node/.style={font=\small,inner sep=2pt},
    branch/.style={line width=.85pt},
    other/.style={draw=black!72,line width=.85pt},
    current/.style={draw=green!40!black,line width=1.25pt},
    new side/.style={draw=blue!65!black,line width=1pt},
    vertex/.style={circle,fill=black,inner sep=1.55pt},
    flat/.style={circle,draw=black,fill=white,line width=.8pt,inner sep=1.8pt}
  ]
    % Draw a whole side with one interior arrow from its first to its last vertex.
    \newcommand{\ELongPathSide}[3]{%
      \draw[#1] (#2)--(#3);
      \path (#2)--(#3) coordinate[pos=.28] (arrowtail)
                        coordinate[pos=.64] (arrowtip);
      \draw[#1,->] (arrowtail)--(arrowtip);
    }

    % (a) Abstract source. Directions in this panel have no metric meaning.
    \begin{scope}[shift={(0,4.1)}]
      \coordinate (P) at (0,1.05);
      \coordinate (W) at (1.55,-.85);
      \coordinate (V) at (3.05,0);
      \coordinate (U) at (5.55,0);
      \draw[branch] (P)--(V)--(U) (V)--(W);
      \draw[other] (-.65,1.62)--(P)--(-.65,.47)
                   (.93,-.31)--(W)--(1.55,-1.48)
                   (6.16,.61)--(U)--(6.48,-.46);
      \foreach \A in {P,W,U} \node[vertex] at (\A) {};
      \node[flat] at (V) {};
      \node[above right=4pt] at (P) {$P$};
      \node[below left] at (W) {$W$};
      \node[above right] at (V) {$V$};
      \node[below=6pt] at (U) {$U$};
      \path (P)--(V) node[midway,above=3pt] {$m_1$};
      \path (W)--(V) node[midway,below right=1pt] {$m_2$};
      \path (V)--(U) node[midway,above=3pt] {$m$};
      \node at (2.8,1.98) {(a) Source $R$};
    \end{scope}
    \draw[->,black!55,line width=.7pt] (3.35,2.78)--(3.35,1.58)
      node[midway,right=3pt,text=black] {$h$};

    % (b) Local image in adapted coordinates. Only the arrows at h(W)
    % are specified. The circle at h(V) lies on a single continuous edge.
    \begin{scope}[shift={(0,.25)}]
      \coordinate (iP) at (0,0);
      \coordinate (iW) at (2.36,0);
      \coordinate (iV) at (4.18,0);
      \coordinate (iU) at (6.32,0);
      \coordinate (Wlower) at (2.36,-.50);
      \coordinate (Wupper) at (2.02,.68);
      \draw[other] (iP)--++(-.57,.57) (iP)--++(0,-.50)
                   (iU)--++(.22,.66) (iU)--++(.14,-.42);
      \draw[new side] (iP)--(iW);
      \draw[current] (iW)--(iU);
      % Arrows on the horizontal edges are close to h(W).
      \draw[current,->] (3.10,0)--(2.62,0);
      \draw[new side,->] (2.13,0)--(1.65,0);
      \ELongPathSide{current}{Wlower}{iW}
      \ELongPathSide{new side}{iW}{Wupper}
      \foreach \A in {iP,iW,iU} \node[vertex] at (\A) {};
      \node[flat] at (iV) {};
      \node at (.03,-.78) {$h(P)$};
      \node at (2.36,-.78) {$h(W)$};
      \node at (4.18,-.78) {$h(V)$};
      \node at (6.32,-.78) {$h(U)$};
      \node[text=blue!65!black] at (1.02,.34) {$m_1$};
      \node[text=green!40!black] at (5.47,.34) {$m$};
      \node at (3.05,-1.27) {(b) Weighted image $C=h(R)$};
    \end{scope}

    % (c) Adapted dual coordinates. Both lattice paths run from a to c.
    \begin{scope}[shift={(9.1,1.35)}]
      \coordinate (a) at (1.23,2.40);
      \coordinate (b) at (1.23,0);
      \coordinate (c) at (-.33,0);
      \coordinate (bp) at (-.33,1.62);
      \fill[blue!4] (a)--(b)--(c)--(bp)--cycle;
      \ELongPathSide{current}{a}{b}     \ELongPathSide{current}{b}{c}
      \ELongPathSide{new side}{a}{bp}   \ELongPathSide{new side}{bp}{c}
      \foreach \A in {a,c,bp} \node[vertex] at (\A) {};
      \fill[green!40!black] (b) circle (2.1pt);
      \node[above right] at (a) {$a$};
      \node[below right] at (b) {$b$};
      \node[below left] at (c) {$c$};
      \node[above left] at (bp) {$b'$};
      \node[right=3pt] at (1.23,1.18) {$m$};
      \node[left=3pt] at (-.33,.78) {$m_1$};
      \node at (.45,.92) {$Q$};
      \node at (.45,3.32) {(c) Dual cell};
      \node[align=center,font=\footnotesize] at (.45,-1.67)
        {Recursion corner $b$\\on the long base};
    \end{scope}
  \end{tikzpicture}
  \caption{The long-base corner. The edge of weight $m_1$ is finite. All four images lie on $y=Y$, in the order $x_P<x_W<x_V<x_U$. From $V$, the branches to $P,W,U$ have weighted directions $(-m_1,0),(-m_2,0),(m,0)$, respectively.}
  \label{fig:long-base-finite-P}
\end{figure}

Start with the coordinates
\[
    (x_V,Y,\ell,t,\boldsymbol L_P,\boldsymbol L_W,\boldsymbol L_U),
\]
where $h(V)=(x_V,Y)$. Denote by $D(V)$ the absolute determinant of the change from
$(x_V,\ell,t)$ to $(x_P,x_W,x_U)$, where $\ell$ is the common minimum of the source lengths and $t$ is the third length. The three equations used to compute it are
\begin{equation}\label{eqn:change-coordinates}
 x_P=x_V-m_1\ell_{VP},\qquad x_W=x_V-m_2\ell_{VW},\qquad
 x_U=x_V+m\ell_{VU}.
\end{equation}

Given the image rational curve, the well-spacedness condition does not determine a priori which two of the three source lengths are minimal. There are three possibilities:
\[
\begin{array}{ll}
    \textup{(i)}&\ell_{VW}=\ell_{VU}<\ell_{VP},\\
    \textup{(ii)}&\ell_{VP}=\ell_{VU}<\ell_{VW},\\
    \textup{(iii)}&\ell_{VP}=\ell_{VW}<\ell_{VU}.
\end{array}
\]
For a fixed image, possibilities~\textup{(ii)} and \textup{(iii)} always occur together, at two distinct positions of the flat vertex. To see this, fix the endpoint images
$x_P<x_W<x_U$ and let $X=x_V$ vary in $(x_W,x_U)$. The source
lengths are
\[
    \ell_{VP}(X)=\frac{X-x_P}{m_1},\qquad
    \ell_{VW}(X)=\frac{X-x_W}{m_2},\qquad
    \ell_{VU}(X)=\frac{x_U-X}{m}.
\]
The position $X$ is not determined by the image or by its dual subdivision $\Sigma$. 

Suppose that possibility~\textup{(ii)} occurs at $X_a$. Near $x_W$ we have $\ell_{VW}(X)<\ell_{VP}(X)$, whereas at $X_a$ the inequality is reversed. Hence there is a unique $X_b\in(x_W,X_a)$ such that $\ell_{VP}(X_b)=\ell_{VW}(X_b)$. Since $\ell_{VP}$ is strictly increasing, $\ell_{VU}$ is strictly decreasing, and they agree at $X_a$, we have $\ell_{VP}(X_b)=\ell_{VW}(X_b)<\ell_{VU}(X_b)$. Thus possibility~\textup{(iii)} occurs at $X_b$.

Conversely, suppose that possibility~\textup{(iii)} occurs at $X_b$.
Since $x_P<x_W$, the equality
$\ell_{VP}(X_b)=\ell_{VW}(X_b)$ forces $m_1>m_2$. Therefore
\[
    \frac{d}{dX}\bigl(\ell_{VP}-\ell_{VW}\bigr)
       =\frac{1}{m_1}-\frac{1}{m_2}<0,
\]
and $\ell_{VP}(X)<\ell_{VW}(X)$ for every $X>X_b$. At $X_b$ we have
$\ell_{VP}<\ell_{VU}$, whereas near $x_U$ the inequality is reversed.
There is consequently a unique $X_a\in(X_b,x_U)$ such that
$\ell_{VP}(X_a)=\ell_{VU}(X_a)<\ell_{VW}(X_a)$, giving
possibility~\textup{(ii)}.

Using Equation \eqref{eqn:change-coordinates}, we see that the corresponding absolute determinant is :
\[
\begin{array}{c|c|c}
 &\text{lengths equal to }\ell&D(V)\\ \hline
 \textup{(i)}&\ell_{VW},\ell_{VU}&m_1(m+m_2)\\
 \textup{(ii)}&\ell_{VP},\ell_{VU}&m_2(m+m_1)\\
 \textup{(iii)}&\ell_{VP},\ell_{VW}&m(m_1-m_2).
\end{array}
\]
For a fixed image, either
\textup{(i)} occurs alone or \textup{(ii)} and \textup{(iii)} occur
together, in both cases
\[
  \sum_V D(V)=m_1(m+m_2).
\]

We compute the remaining evaluation blocks on the original source.
Write $w_P=m_1$, $w_W=m_2$, and $w_U=m$. There are three possibilities.
\begin{itemize}
    \item \emph{No marking on $VP$, $VW$, or $VU$.}
    The piece $R_U$ determines $Y$, so the absolute determinant is
    \begin{equation*}
        \Delta(V):=D(V)\,\mu_U
        \frac{\mu_W}{m_2}\frac{\mu_P}{m_1}.
    \end{equation*}

    \item \emph{A marking with $x_V<x_q<x_U$.} 
    The mark has a unique lift, on $VU$. Its vertical evaluation fixes
    $Y$, and its horizontal evaluation contributes the weight $m$.
    The absolute determinant is
    \[
        D(V)\,m\,\frac{\mu_U}{m}
        \frac{\mu_W}{m_2}\frac{\mu_P}{m_1}=\Delta(V).
    \]

    \item \emph{A marking with $x_W<x_q<x_V$.}
    The mark has two lifts, one on $VP$ and one on $VW$. Its vertical
    evaluation again fixes $Y$. Its horizontal evaluation contributes
    $m_1$ on $VP$ and $m_2$ on $VW$, giving absolute determinants
    \[
        \frac{m_1}{m}\Delta(V) \quad\text{and}\quad
        \frac{m_2}{m}\Delta(V),
    \]
    respectively. Their sum is $\Delta(V)$ since $m_1+m_2=m$.
\end{itemize}
Note that the inequality \(x_P<x_q<x_W\) is impossible. Indeed, the edge from
\(h(W)\) toward \(h(P)\) is outgoing at \(h(W)\), so by~\textup{(O2)} (see (\ref{eq:E1-regular-orientation}))
it cannot meet a marked point. After summing over the lifts of the marking, the contribution is always $\Delta(V)$.

We have
\[
    \operatorname{Area}_{\mathbb Z}(T_W)=m_2H_Q.
\]
Every other unmarked trivalent vertex of the three curves corresponds
to an ordinary triangle of \(\Sigma\). Therefore,
\[
    \mu_P\mu_W\mu_U
    =m_2H_Q
      \prod_{\substack{T\in\Sigma\\T\text{ a triangle}}}
        \operatorname{Area}_{\mathbb Z}(T).
\]
It follows that the total contribution associated with
\((\gamma,\Sigma)\) is
\[
    \frac{m_1(m+m_2)}{m_1m_2}\,\mu_P\mu_W\mu_U
    =H_Q(m+m_2)A_\Sigma.
\]
This concludes the proof.

\end{proof}

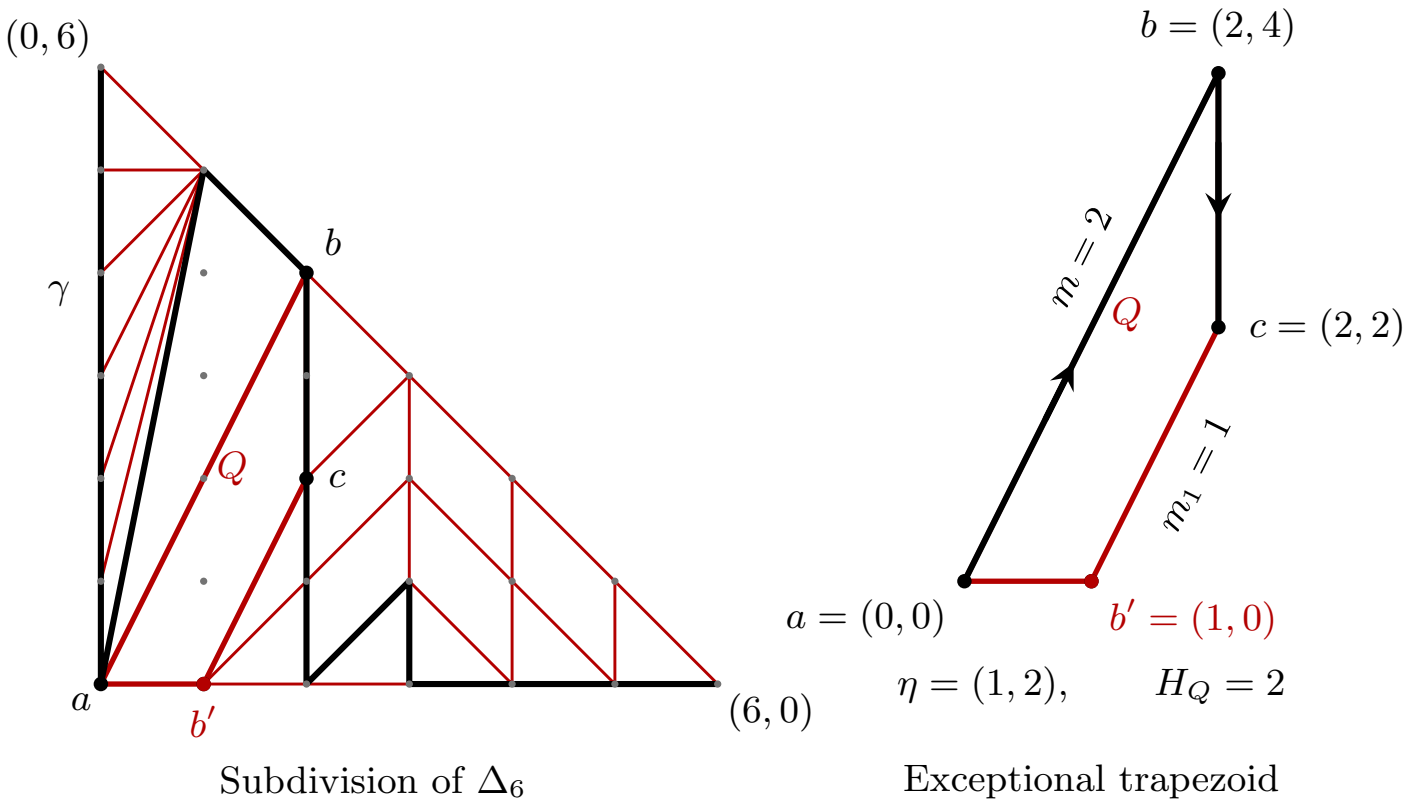
\begin{figure}[htbp]
\centering
\begin{tikzpicture}[
    scale=.8,transform shape,
    x=.85cm,y=.85cm,>=stealth,
    line cap=round,line join=round,
    every node/.style={font=\small,inner sep=2pt},
    subdivision/.style={draw=red!70!black,line width=.55pt},
    path edge/.style={draw=black,line width=1.15pt},
    exceptional/.style={draw=red!70!black,line width=1pt}
]
    % The full degree-six subdivision.
    \begin{scope}
        \draw[subdivision]
                (0,0)--(0,1)
                (0,0)--(1,0)
                (0,0)--(1,5)
                (0,0)--(2,4)
                (0,1)--(0,2)
                (0,1)--(1,5)
                (0,2)--(0,3)
                (0,2)--(1,5)
                (0,3)--(0,4)
                (0,3)--(1,5)
                (0,4)--(0,5)
                (0,4)--(1,5)
                (0,5)--(0,6)
                (0,5)--(1,5)
                (0,6)--(1,5)
                (1,0)--(2,0)
                (1,0)--(2,1)
                (1,0)--(2,2)
                (1,5)--(2,4)
                (2,0)--(2,1)
                (2,0)--(3,0)
                (2,0)--(3,1)
                (2,1)--(2,2)
                (2,1)--(3,2)
                (2,2)--(2,4)
                (2,2)--(3,3)
                (2,4)--(3,3)
                (3,0)--(3,1)
                (3,0)--(4,0)
                (3,1)--(3,2)
                (3,1)--(4,0)
                (3,2)--(3,3)
                (3,2)--(4,1)
                (3,3)--(4,2)
                (4,0)--(4,1)
                (4,0)--(5,0)
                (4,1)--(4,2)
                (4,1)--(5,0)
                (4,2)--(5,1)
                (5,0)--(5,1)
                (5,0)--(6,0)
                (5,1)--(6,0);
        \draw[exceptional]
            (0,0)--(2,4)--(2,2)--(1,0)--cycle;
        \draw[path edge]
            (0,6)--(0,5)--(0,4)--(0,3)--(0,2)--(0,1)
            --(0,0)--(1,5)--(2,4)--(2,2)--(2,1)--(2,0)
            --(3,1)--(3,0)--(4,0)--(5,0)--(6,0);

        \foreach \x in {0,...,6}{
            \pgfmathtruncatemacro{\ymax}{6-\x}
            \foreach \y in {0,...,\ymax}
                \fill[black!55] (\x,\y) circle (.85pt);
        }
        \foreach \p in {(0,0),(2,4),(2,2),(1,0)}
            \fill \p circle (1.7pt);

        \node[below left] at (0,0) {\(a\)};
        \node[above right=2pt] at (2,4) {\(b\)};
        \node[right=3pt] at (2,2) {\(c\)};
        \fill[red!70!black] (1,0) circle (1.7pt);
        \node[below=3pt,text=red!70!black] at (1,0) {\(b'\)};
        \node[text=red!70!black] at (1.28,2.1) {\(Q\)};
        \node[above left] at (0,6) {\((0,6)\)};
        \node[below right] at (6,0) {\((6,0)\)};
        \node[left=5pt,text=black] at (0,3.8) {\(\gamma\)};
        \node at (2.65,-.95) {Subdivision of \(\Delta_6\)};
    \end{scope}

    % Enlarged exceptional trapezoid; no change of lattice coordinates.
    \begin{scope}[shift={(8.4,1)},x=1.05cm,y=1.05cm]
        \coordinate (a) at (0,0);
        \coordinate (b) at (2,4);
        \coordinate (c) at (2,2);
        \coordinate (bp) at (1,0);

        \draw[exceptional] (a)--(b)--(c)--(bp)--cycle;
        \draw[path edge] (a)--(b)--(c);
        \draw[path edge,->] (.64,1.28)--(.86,1.72);
        \draw[path edge,->] (2,3.45)--(2,2.85);

        \foreach \p in {a,b,c,bp}
            \fill (\p) circle (1.7pt);

        \node[below left=2pt] at (a) {\(a=(0,0)\)};
        \node[above=4pt] at (b) {\(b=(2,4)\)};
        \node[right=5pt] at (c) {\(c=(2,2)\)};
        \fill[red!70!black] (bp) circle (1.7pt);
        \node[below right=2pt,text=red!70!black] at (bp)
            {\(b'=(1,0)\)};

        \path (a)--(b)
            node[pos=.60,sloped,above=5pt] {\(m=2\)};
        \path (bp)--(c)
            node[midway,sloped,below=5pt] {\(m_1=1\)};

        \node[text=red!70!black] at (1.28,2.10) {\(Q\)};
        \node at (1,-.82) {\(\eta=(1,2),\qquad H_Q=2\)};
        \node at (1,-1.58) {Exceptional trapezoid};
    \end{scope}
\end{tikzpicture}

\caption{An admissible degree-six subdivision with a trapezoid of
lattice height two. In the left panel, the initial lattice path
\(\gamma\) is black and the additional subdivision edges are red.
The right panel shows the current path sides \([a,b]\) and
\([b,c]\) in black and the new sides in red when \(Q\) is inserted;
the recursion corner \(b\) is incident to the long base.}
\label{fig:long-base-height-two}
\end{figure}

\begin{remark}\label{rem:long-base-height}
When the recursion corner \(b\) is incident to the long base of
\(Q\), the lattice height \(H_Q\) need not equal one.
Figure~\ref{fig:long-base-height-two} gives an admissible
example in degree six, with
\[
    Q=\operatorname{conv}\{a,b,c,b'\},\qquad
    a=(0,0),\quad b=(2,4),\quad c=(2,2),\quad b'=(1,0).
\]
The parallel bases \([a,b]\) and \([b',c]\) have lattice lengths
\(m=2\) and \(m_1=1\), respectively. Their common primitive
direction is \(\eta=(1,2)\), so
\[
    H_Q=\bigl|\det(\eta,b'-a)\bigr|
       =\bigl|\det((1,2),(1,0))\bigr|=2.
\]
\end{remark}

\begin{proof}[Proof of Proposition \ref{prop-formula1}]

Let \(R_1\) and \(R_2\) be the maps obtained by cutting the two contracted edges, forgetting the cut ends, and stabilizing,
with markings \(p_1,p_2\) on \(R_2\). Since both cut edges are contracted, all the cut ends have direction zero. Every noncontracted end of
\(R_i\) is therefore inherited from the original degree-\(d\) map and retains its direction vector among the three
degree directions of \(\mathbb P^2\). Summing the balancing conditions over all vertices of each component shows that it
has the same number of ends in each of these three directions.
Denote this common number by \(d_i>0\), and write \(n_i\) for
the number of original point conditions on \(R_i\). The case where one of the two $d_i$ is zero is already covered above. Suppose but $d_i$ are positive. General points impose $n_i\leq 3d_i-1$. Since
\[
       n_1+n_2=3d-2=(3d_1-1)+(3d_2-1),
\]
we have equality on both components. 

Notice that the very long contracted bridge separates the loop from the two marked points $1$ and $2$. That means, one of the components, say the one of degree $d_1$, was elliptic before cutting the loop, whereas the other contains the points $1$ and $2$. Moreover, because \(B\) is sufficiently large, no branch beyond the bridge can realize a minimum appearing in the well-spacedness condition. Hence this condition depends only on the edge lengths in \(R_1\); equivalently, before cutting the circuit, \(R_1\) itself is well-spaced.

We apply the determinant reduction established above to remove the columns corresponding to
\(\ell_{\mathrm{cyc}},\ell_{\mathrm{br}}\) and the rows corresponding to \(J,B\). The remaining determinant is computed using the remaining independent integral coordinates on the
well-spaced cone. In particular, removing these two columns does not remove the cycle-closing or well spacedness constraints on the other coordinates. The cone weight must also be included when computing the contribution.

Consider first the gluing at \(e_{\mathrm{br}}\). For general point
conditions, its image is a transverse intersection point \(z\) of the
images of \(R_1\) and \(R_2\), lying in the interior of an edge of each
curve. Let \(u_1,u_2\in\mathbb Z^2\) be the weighted direction vectors
of these two edges and set
\[
    I_z(R_1,R_2)=|\det(u_1,u_2)|.
\]

We explain explicitly why this factor occurs in the evaluation
determinant. Choose a starting vertex \(B_i\) on \(R_i\), write
\(X_i=h_i(B_i)\in\mathbb R^2\), and let \(\boldsymbol L_i\) denote the
remaining integral deformation coordinates of \(R_i\). Introduce an
attachment point \(q_i\) on the edge containing \(z\), and let \(s_i\)
be its distance from a fixed endpoint of that edge. There is an
integral matrix \(A_i\) such that
\[
    h_i(q_i)=X_i+A_i\boldsymbol L_i+s_i u_i.
\]
Since the bridge is contracted, its two endpoints have the same image.
The matching equation \(h_1(q_1)=h_2(q_2)\) is therefore equivalent to
\[
    X_2
    =
    X_1+A_1\boldsymbol L_1-A_2\boldsymbol L_2
       +s_1u_1-s_2u_2.
\]
Thus, after gluing, the two coordinates of \(X_2\) are replaced by the
two attachment-position parameters \(s_1,s_2\). The change of coordinates from the coordinates
\[
    (X_1,\boldsymbol L_1,\boldsymbol L_2,s_1,s_2)
\]
to the coordinates
\[
    (X_1,\boldsymbol L_1,\boldsymbol L_2,X_2)
\]
has matrix
\begin{equation}\label{eq: matrix-when-join-at-one-point}
T=
\left(
\begin{array}{c|ccc|cc}
 &X_1&\boldsymbol L_1&\boldsymbol L_2&s_1&s_2\\
\hline
X_1
    &I_2&0&0&0&0\\
\boldsymbol L_1
    &0&I&0&0&0\\
\boldsymbol L_2
    &0&0&I&0&0\\
X_2
    &I_2&A_1&-A_2&u_1&-u_2
\end{array}
\right).
\end{equation}
Subtracting the \(X_1\)-rows, the \(A_1\boldsymbol L_1\)-rows, and the \(-A_2\boldsymbol L_2\)-rows from the last two rows reduces \(T\) to an
identity block together with a block of determinant \( I_z(R_1,R_2)\).

Let \(E_i\) be the evaluation matrix of \(R_i\), computed using the
coordinates \((X_i,\boldsymbol L_i)\). Before imposing the matching
condition, the evaluation matrix is, up to a permutation of columns,
\[
    \begin{pmatrix}
        E_1&0\\
        0&E_2
    \end{pmatrix}.
\]
It follows that the evaluation matrix has determinant
\[
   |\det E_1|\,|\det E_2|\,I_z(R_1,R_2).
\]
after glueing.

For a fixed \(R_1\), the weighted sum over all genus-one well-spaced tropical curves with a contracted circuit whose stabilization after removing the circuit is \(R_1\) equals
\[
    \binom{d_1-1}{2}|\det E_1|
\]
by \cite[Proposition~5.3]{CK26b}. This sum includes the weights of the corresponding cones. Notice that the cone weight in Table \ref{tab:lift-factors} is determined entirely by the circuit. Attaching \(R_2\) along the contracted bridge does not change it, so the weight is the same for the genus-one curve \(R_1\) and for the full genus-one well-spaced tropical curve. 

In conclusion, fix \(R_1\), \(R_2\), and an intersection point \(z\) of their images. The total contribution of the genus-one well-spaced tropical curves obtained by gluing at \(z\), including both cone weights and evaluation multiplicities, is
\[
   \binom{d_1-1}{2}
   |\det E_1|\,|\det E_2|\,I_z(R_1,R_2).
\]
For each pair \((R_1,R_2)\), tropical B\'ezout's theorem gives
\[
    \sum_z I_z(R_1,R_2)=d_1d_2.
\]
Therefore, summing over all possible gluing points \(z\), we obtain
\[
    \binom{d_1-1}{2}d_1d_2
    |\det E_1|\,|\det E_2|.
\]
Since \(R_2\) contains the markings \(1\) and \(2\), its remaining
\(3d_2-3\) markings can be chosen from
\(\{3,\ldots,3d-2\}\) in
\[
    \binom{3d-4}{3d_2-3}
\]
ways. For each such choice, summing over all possibilities for \(R_1\)
and \(R_2\), with their evaluation multiplicities, gives
\[
    \binom{d_1-1}{2}
    \binom{3d-4}{3d_2-3}
    d_1d_2
    N_{d_1}^{\trop}N_{d_2}^{\trop}.
\]
Finally, summing over all ordered decompositions
\(d_1+d_2=d\) with \(d_1,d_2>0\), and including the factor \(2\)
from the correspondence for the type~\textup{(II)} target in
Corollary~\ref{cor: correspondence-M12}, proves the statement.

\end{proof}

\subsection{Curves with a fixed node}

\begin{definition}[{\cite[Section~2]{Vak98}}]
Fix a point \(p\in\mathbb P^2\) and \(3d-3\) further points
\(p_1,\ldots,p_{3d-3}\in\mathbb P^2\) in general position. Let
\(NP_d\) denote the number of irreducible rational plane curves
\(C\subset\mathbb P^2\) of degree \(d\) that pass through
\(p_1,\ldots,p_{3d-3}\) and have an ordinary node at \(p\).
\end{definition}

Vakil derived the following explicit recursion for the numbers \(NP_d\)
using a cross-ratio argument.

\begin{lemma}[{\cite[Equation~(3)]{Vak98}}]
\label{lem-formulaVakil}
For every \(d\geq 3\), the number \(NP_d\) is determined by the
lower-degree invariants \(NP_e\) and \(N_e\), with \(e<d\), through
the recursion
\begin{align*}
NP_d
={}&
\sum_{\substack{i+j=d\\ i,j>0}}
(ij-1)i
\left(
j\binom{3d-6}{3i-3}
-i\binom{3d-6}{3i-2}
\right)N_iN_j
\\
&+
\sum_{\substack{i+j=d\\ i,j>0}}
ij
\left(
2ij\binom{3d-6}{3i-4}
-i^2\binom{3d-6}{3i-3}
-j^2\binom{3d-6}{3i-5}
\right)NP_iN_j .
\end{align*}
Here, a binomial coefficient is understood to be zero whenever its
lower index is negative or greater than its upper index.
\end{lemma}

Our first goal is to establish a tropical correspondence theorem for the numbers \(NP_d\).

\begin{definition}\label{def:NP-tropical}
For \(d\geq3\), set
\[
    \Pi_d
    =
    \operatorname{conv}
    \bigl\{(0,0),(0,d-2),(2,d-2),(d,0)\bigr\},
\]
and choose
\[
    \lambda(x,y)=x-\varepsilon y,
    \qquad
    0<\varepsilon<1/d,\quad
    \varepsilon\notin\mathbb Q.
\]

Consider all \(\lambda\)-increasing lattice paths
\[
    \gamma\colon[0,3d-3]\longrightarrow\Pi_d
\]
from \((0,d-2)\) to \((d,0)\). Complete each path using
Mikhalkin's ordinary positive and negative lattice-path
recursions, with the primitive boundary paths of \(\Pi_d\)
as terminal paths.

Let \(\mathcal S_0(\gamma)\) denote the resulting subdivisions
whose dual tropical curves have connected genus-zero
parametrizing sources. Here the source is obtained by
separating the two crossing strands at every vertex dual
to a parallelogram.

For \(\Sigma\in\mathcal S_0(\gamma)\), define
\[
    \operatorname{mult}(\Sigma)
    =
    \prod_{\substack{T\in\Sigma\\T\text{ a triangle}}}
        \operatorname{Area}_{\mathbb Z}(T).
\]
Parallelograms contribute a factor of one. Set
\[
    \operatorname{mult}_{0,\mathrm{irr}}(\gamma)
    =
    \sum_{\Sigma\in\mathcal S_0(\gamma)}
        \operatorname{mult}(\Sigma),
    \qquad
    NP_d^{\trop}
    =
    \sum_\gamma
        \operatorname{mult}_{0,\mathrm{irr}}(\gamma).
\]
The degree ends are unlabelled. Finally, set
\(NP_1^{\trop}=NP_2^{\trop}=0\).
\end{definition}

\begin{proposition}\label{prop-NPtrop}
   
   The numbers $NP$ are equal to their tropical counterparts computed via lattice paths:
   $$NP_d^{\trop}=NP_d.$$
\end{proposition}

\begin{proof}
For \(d\geq3\), let
\[
    \pi\colon\mathbb F_1=\operatorname{Bl}_p\mathbb P^2
    \longrightarrow\mathbb P^2
\]
be the blow-up at the prescribed node, with exceptional divisor
\(E\), and let \(H\) denote the pullback of the class of a line.
Taking strict transforms identifies the curves counted by \(NP_d\)
with irreducible rational curves of class \(dH-2E\) through
\(3d-3\) general points. 

The class \(dH-2E\) has Newton polygon \(\Pi_d\). Mikhalkin's
correspondence and lattice-path theorems
\cite[Theorems~1 and~2]{Mi03} therefore identify this algebraic
count with \(NP_d^{\trop}\). For \(d\leq2\), both counts vanish.
\end{proof}

\subsection{Second formula for $T^{trop}_{d,2}$}

\begin{proposition}
    \label{prop-formula2}
For $d\geq 3$, the numbers $T_{d,2}^{\trop}$ satisfy the following equation:
    $$T_{d,2}^{\trop}=2\cdot \Big(2\cdot NP_d^{\trop}+\sum_{(d_1,d_2)}\binom{d_1d_2}{2}\binom{3d-4}{3d_1-2} N_{d_1}^{\trop}N_{d_2}^{\trop}\Big).$$

    The sum goes over ordered pairs $(d_1,d_2)$ satisfying $d_1,d_2>0$ and $d_1+d_2=d$.
\end{proposition}

We will need the following lemma.

\begin{lemma}[Two large arcs in type~\textup{(I)}]\label{lem:large-banana-arcs}
Fix sufficiently stretched general point conditions
\[
\mathbf p=(p_1,\ldots,p_{3d-2}),
\]
and let $\Gamma_{L_1,L_2}$ denote the type~(I) curve whose
two cycle edges have lengths $L_1$ and $L_2$, respectively.
There exists $L_2^0>0$ such that, for every generic
$L_2>L_2^0$, there exists $L_1^0(L_2)>0$ with the
following property.

For every generic $L_1>L_1^0(L_2)$, every well-spaced tropical stable map in the fiber of $\tau_{\Gamma,2}^{\trop}$ over $(\mathbf p,\Gamma_{L_1,L_2})$ with nonzero local multiplicity contains a contracted bounded edge on each of the two circuit
arcs $A_1,A_2$ corresponding to the two bounded edges of
$\Gamma_{L_1,L_2}$ under the forgetful and stabilization
morphism.
\end{lemma}

\begin{proof}
Fix a sufficiently large generic $L_2$ and let $L_1$ grow
on a ray of a fixed combinatorial type.
We first show that the circuit contains a contracted
bounded edge.

%We use the following consequence of the rational string argument \cite[proof of Proposition~5.1]{GM053}. On a rational curve through $3d-2$ general points, the noncontracted length of the path between any two prescribed markings is bounded. Indeed, if the curve has a contracted bounded edge, its length accounts for the only parameter. Otherwise, in an unbounded deformation only the edge leading to two unmarked unbounded ends can grow. This edge lies off every such path.

\smallskip\noindent\emph{Deficiency two.}
The circuit maps to a point, so both arcs consist of contracted edges. In fact there is exactly one edge on each arc. Otherwise two lengths on the same arc could be varied with their sum fixed, preserving all evaluations, both stabilized lengths, and the distances entering well-spacedness. 

\noindent\emph{Deficiency one.}
Flatten the circuit to its image interval $I$ by adding the weights of the strands. The resulting rational curve passes through the same $3d-2$ points \cite[proof of Proposition~5.1]{CK26b}.
Assume first the flat cycle consists of two strands.
Let the strands have constant weights $m,n$ and source lengths $s,t$. Orient both along the same primitive vector $u$. Their displacements agree, so $msu=ntu$ and hence $ms=nt$. Since the strands are $A_1,A_2$, then $mL_1=nL_2$, contrary to generality.
Assume the flat cycle consists of three non-contracted edges, as the third picture in Figure \ref{fig-casesforflatcycle}. This is the only case we still have to deal with.
After flattening, the edge hiding the cycle needs to have weight at least $3$. If the edge is bounded, the total lengths of the arcs $A_1$ and $A_2$ are also bounded. So it must be an end. But we cannot have a rational curve passing through $3d-2$ generic points with an end of weight $3$.

\begin{figure}

\centering
\begin{tikzpicture}[x=.78cm,y=.78cm,line width=.75pt,every node/.style={font=\small}]
  \draw (0,0) .. controls (.4,.68) and (1.6,.68) .. (2,0);
  \draw (0,0) .. controls (.4,-.68) and (1.6,-.68) .. (2,0);
  \fill (0,0) circle (1.4pt) (2,0) circle (1.4pt);
  \node at (1,.83) {$m$}; \node at (1,-.83) {$n$};
  \draw[->] (3.55,0)--(4.55,0);
  \draw[line width=1.2pt] (6.1,0)--(8.1,0);
  \fill (6.1,0) circle (1.4pt) (8.1,0) circle (1.4pt);
  \node at (7.1,.37) {$m+n$}; \node at (7.1,-.37) {$I$};
\end{tikzpicture}
    \caption{Flattening two strands of weights $m,n$.}
    \label{fig:flatcycle}
\end{figure}
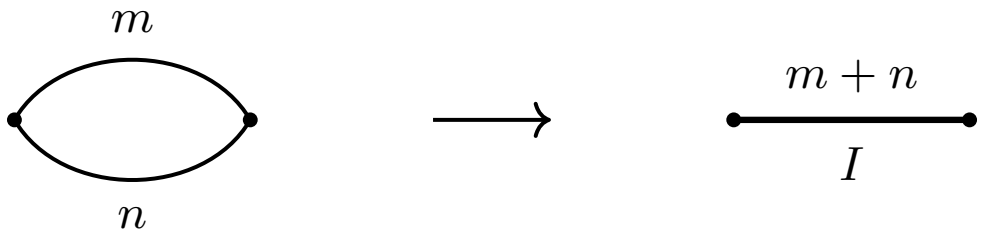

%By the rational string argument \cite[proof of Proposition~5.1]{GM053}, if its image moves arbitrarily far, the only bounded edge that can grow is an edge $e$ leading to two unmarked unbounded ends. All prescribed markings
%lie on the other side of $e$.

%Choose circuit vertices mapping to the endpoints of $I$. Each of the two paths between them traverses $I$, so every edge in the interior of the flattened interval has weight at least two. Thus $I$ cannot extend along a primitive end. If it grows along $e$, then $e$ has weight at least two. By balancing, the two ends at its far vertex must have the same direction, since the sum of two distinct plane degree directions is primitive. Their common image would be dual to
%a boundary edge of lattice length at least two, contrary to the unit boundary edges assumed for the subdivision in the flat case. Hence $I$ has bounded length. If every circuit edge were noncontracted, its source length would be at most the lattice length of $I$, bounding $J=L_1+L_2$. Thus the circuit contains a contracted bounded edge.

\noindent\emph{Deficiency zero.}
Fix $L_2$ and let $L_1$ grow. Suppose the circuit contains no contracted edge. The source is trivalent, and forgetting the constraint $L_1$ leaves a one-parameter family. This deformation moves a
single string, i.e.\ a path connecting two ends or a closed path not meeting any point condition, see \cite[Section 5]{KM09}. One edge at each moving vertex lies on
a fixed line. Following the other two edges gives a path that closes up or joins two unbounded ends. By \cite[proof of Proposition~6.1]{KM09}, a closed string has bounded motion. An open string can move arbitrarily far only when its two ends meet at the same vertex. Then only the edge attaching that vertex to the rest of the curve grows, and it lies off the circuit. In either case $J$ stays bounded, contrary to the growth of $L_1$.

\emph{The second edge.}
Cut a contracted circuit edge, say on $A_1$ after relabeling, and call the new markings $a,b$. The resulting rational curve has $3d$ markings. Retaining $1,2,a,b$ gives the split $\{1,a\}\mid\{2,b\}$ with middle edge of length $L_2$, see Figure \ref{fig:large-lengths-cuts}. 
As in the proof of Lemma \ref{lem:large-loop-bridge}, we consider rational curves now passing through $3d-2$ points, satisfying line conditions at $a,b$ and one cross-ratio condition
$L_2$. By \cite[Proposition]{GM053},
 $A_2$ then also contains a contracted bounded edge.

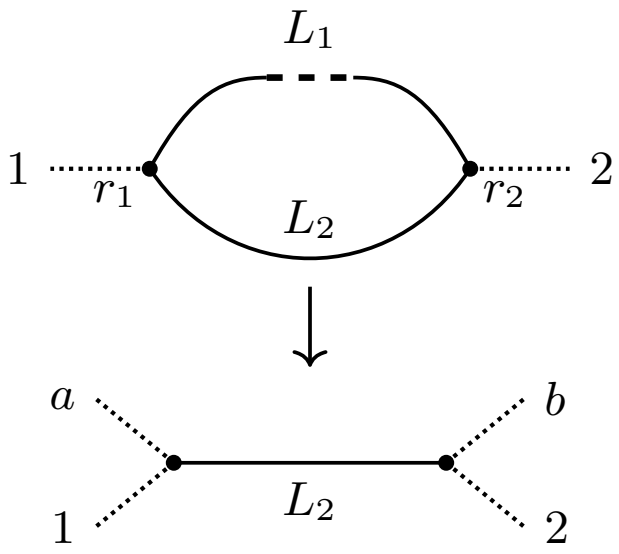
\begin{figure}[H]
\centering
\begin{tikzpicture}[x=1.06cm,y=1.04cm,line width=.7pt,every node/.style={font=\small},
markleg/.style={densely dotted,line width=.8pt},cutedge/.style={dashed,line width=1.25pt}]

  \draw (-1,0) .. controls (-.73,.50) and (-.53,.58) .. (-.27,.58);
  \draw[cutedge] (-.27,.58)--(.27,.58);
  \draw (.27,.58) .. controls (.53,.58) and (.73,.50) .. (1,0);
  \draw (-1,0) .. controls (-.5,-.76) and (.5,-.76) .. (1,0);
  \draw[markleg] (-1,0)--(-1.62,0) node[left] {$1$};
  \draw[markleg] (1,0)--(1.62,0) node[right] {$2$};
  \node at (0,.89) {$L_1$}; \node at (0,-.32) {$L_2$};
  \fill (-1,0) circle (1.5pt) (1,0) circle (1.5pt);
  \node[below left,inner sep=2pt] at (-1,0) {$r_1$};
  \node[below right,inner sep=2pt] at (1,0) {$r_2$};
  \draw[->] (0,-.75)--(0,-1.26);
  \draw (-.85,-1.87)--(.85,-1.87) node[midway,below] {$L_2$};
  \draw[markleg] (-.85,-1.87)--(-1.34,-1.46) node[left] {$a$};
  \draw[markleg] (-.85,-1.87)--(-1.34,-2.28) node[left] {$1$};
  \draw[markleg] (.85,-1.87)--(1.34,-1.46) node[right] {$b$};
  \draw[markleg] (.85,-1.87)--(1.34,-2.28) node[right] {$2$};
  \fill (-.85,-1.87) circle (1.5pt) (.85,-1.87) circle (1.5pt);

\end{tikzpicture}
\caption{Cutting a contracted edge on $A_1$ leaves $A_2$ as the
middle edge of the four-pointed rational curve.}
\label{fig:large-lengths-cuts}
\end{figure}

\end{proof}

Before beginning the proof of Proposition \ref{prop-formula2}, we record the following observation.

\begin{remark}
Let \(\gamma\) be a lattice path in \(\Pi_d\), and let
\(\Sigma\) be a compatible subdivision of \(\Pi_d\). The pair
\((\gamma,\Sigma)\) can be extended to a lattice path and a
subdivision in \(\Delta_d\) as follows. Prepend to \(\gamma\) the
vertical step $(0,d)\longrightarrow(0,d-2),$ which has lattice length two. Complete \(\Sigma\) by adjoining the trapezoid $\operatorname{conv}
    \bigl\{(0,d),(0,d-2),(1,d-2),(1,d-1)\bigr\}$
and the primitive triangle $\operatorname{conv}
    \bigl\{(1,d-2),(2,d-2),(1,d-1)\bigr\}.$
The remaining part of the path and subdivision agrees with
\((\gamma,\Sigma)\). 
\end{remark}

%Figure~\ref{fig-latticepathNP3} shows the unique allowed six-steps path and subdivision of
%\(\Pi_3\), its completion inside \(\Delta_3\) described in the
%preceding remark, and a parametrization of the resulting plane tropical curve.

%\end{example}

\begin{example}\label{ex-latticepathNP3}
The polygon
\[
    \Pi_3
    =
    \operatorname{conv}\{(0,0),(0,1),(2,1),(3,0)\}
\]
contains exactly seven lattice points. Consequently, the only
\(\lambda\)-increasing lattice path of length six is the path
with vertices
\[
    (0,1),(0,0),(1,1),(1,0),(2,1),(2,0),(3,0).
\]
Its unique completion consists of five triangles, each of
normalized lattice area one. The dual tropical curve is a
connected trivalent tree, and all its edges have weight one.
Hence this path has multiplicity one, giving
\(NP_3^{\trop}=1\).
Figure~\ref{fig-latticepathNP3} shows the path, its subdivision, their completions inside $\Delta_3$
and the dual tropical curve.

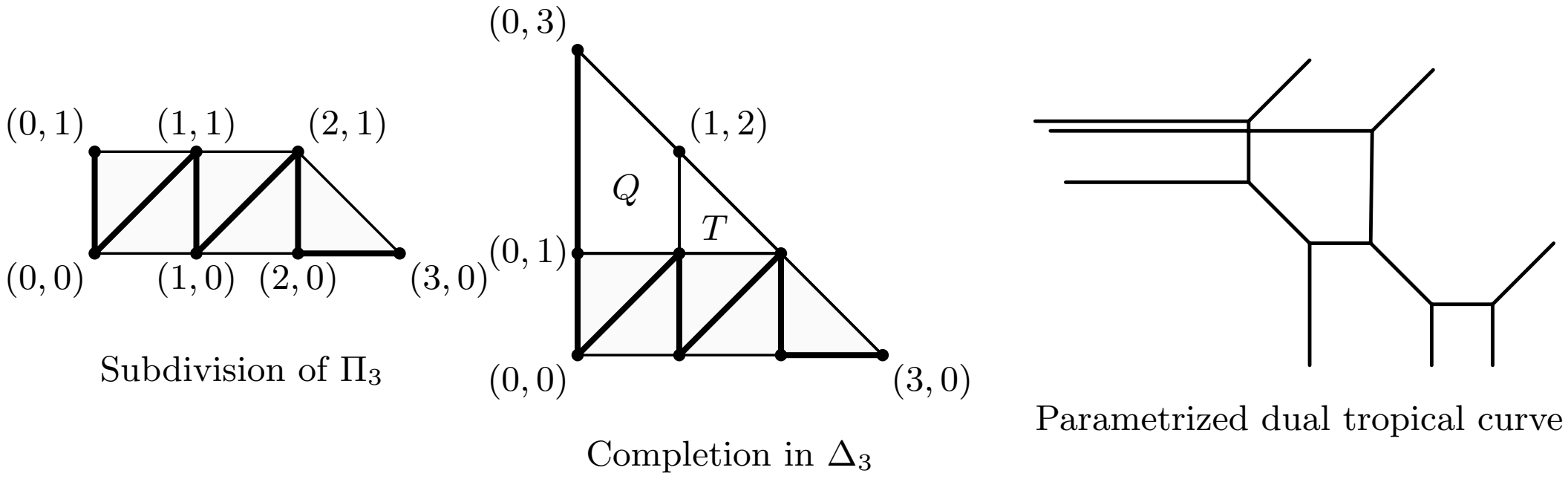
\begin{figure}[htbp]
    \centering
    \resizebox{.85\linewidth}{!}{%
    \begin{tikzpicture}[
        x=.90cm,y=.90cm,>=stealth,
        line cap=round,line join=round,
        every node/.style={font=\small,inner sep=2pt},
        subdivision/.style={
            draw=black,line width=.65pt
        },
        lattice path/.style={
            draw=black,line width=1.5pt
        },
        added cell/.style={
            draw=black,line width=.75pt
        },
        curve edge/.style={
            draw=black,line width=.9pt
        }
    ]
        % The subdivision of the upper-corner polygon Pi_3.
        \begin{scope}[shift={(0,1.15)}]
            \fill[black!2]
                (0,0)--(0,1)--(2,1)--(3,0)--cycle;

            \draw[subdivision]
                (0,0)--(0,1)--(2,1)--(3,0)--cycle;

            \draw[lattice path]
                (0,1)--(0,0)--(1,1)--(1,0)
                --(2,1)--(2,0)--(3,0);

            \foreach \p in {
                (0,1),(0,0),(1,1),(1,0),
                (2,1),(2,0),(3,0)
            }
                \fill \p circle (1.55pt);

            \node[above left] at (0,1) {\((0,1)\)};
            \node[below left] at (0,0) {\((0,0)\)};
            \node[above] at (1,1) {\((1,1)\)};
            \node[below] at (1,0) {\((1,0)\)};
            \node[above right] at (2,1) {\((2,1)\)};
            \node[below] at (2,0) {\((2,0)\)};
            \node[below right] at (3,0) {\((3,0)\)};

            \node at (1.45,-1.15)
                {Subdivision of \(\Pi_3\)};
        \end{scope}

        % Completion inside Delta_3.
        % The added cells Q and T are not shaded.
        \begin{scope}[shift={(4.75,.15)}]
            \fill[black!2]
                (0,0)--(0,1)--(2,1)--(3,0)--cycle;

            \draw[subdivision]
                (0,0)--(0,1)--(2,1)--(3,0)--cycle
                (0,0)--(1,1)--(1,0)--(2,1)--(2,0);

            \draw[added cell]
                (0,3)--(0,1)--(1,1)--(1,2)--cycle
                (1,1)--(2,1)--(1,2);

            \draw[subdivision]
                (0,3)--(3,0);

            \draw[lattice path]
                (0,3)--(0,1)--(0,0)--(1,1)--(1,0)
                --(2,1)--(2,0)--(3,0);

            \foreach \p in {
                (0,3),(0,1),(0,0),(1,2),(1,1),
                (1,0),(2,1),(2,0),(3,0)
            }
                \fill \p circle (1.55pt);

            \node[above left] at (0,3) {\((0,3)\)};
            \node[left] at (0,1) {\((0,1)\)};
            \node[below left] at (0,0) {\((0,0)\)};
            \node[above right] at (1,2) {\((1,2)\)};
            \node[below right] at (3,0) {\((3,0)\)};
            \node at (.48,1.62) {\(Q\)};
            \node at (1.35,1.25) {\(T\)};

            \node at (1.50,-1.00)
                {Completion in \(\Delta_3\)};
        \end{scope}

        % Parametrized plane tropical curve.
        % The two nearby horizontal strands overlap in the image
        % and are separated slightly in the drawing.
        \begin{scope}[shift={(9.25,1.25)}]
            \draw[curve edge]
                (0,1.20)--(2.10,1.20)--(2.70,1.80)
                (.30,.60)--(2.10,.60)--(2.10,1.20)
                (2.10,.60)--(2.70,0)--(3.30,0)
                (2.70,-1.20)--(2.70,0)
                (3.30,0)--(3.315,1.105)--(3.915,1.705)
                (3.30,0)--(3.90,-.60)--(4.50,-.60)
                --(5.10,0)
                (3.90,-1.20)--(3.90,-.60)
                (4.50,-1.20)--(4.50,-.60)
                (.15,1.105)--(3.315,1.105);

            \node at (2.60,-1.75)
                {Parametrized dual tropical curve};
        \end{scope}
    \end{tikzpicture}%
    }

    \caption{The unique six-step lattice path in \(\Pi_3\) and
    its completion into five unimodular triangles are shown on
    the left. In the middle, the path and subdivision are completed
    inside \(\Delta_3\) by adjoining the trapezoid \(Q\) and the
    primitive triangle \(T\). On the right is a parametrization
    of the resulting plane tropical curve.}
    \label{fig-latticepathNP3}
\end{figure}

\end{example}

\begin{proof}[Proof of Proposition \ref{prop-formula2}]

We compute the fibre over general point conditions and
an abstract tropical curve of type~\textup{(I)} in
\(\mathcal M_{1,2}^{\trop}\). Choose its two bounded-edge lengths to be sufficiently large and the point conditions in the sufficiently stretched
configuration used in the lattice-path algorithm:
\[
    p_j=(s_j,-\varepsilon s_j),
    \qquad
    s_1<\cdots<s_{3d-2},
\]
where \(\varepsilon>0\) is sufficiently small and irrational,
and the successive gaps increase sufficiently rapidly.
Thus \(p_1\) is the leftmost and highest prescribed point. By Lemma~\ref{lem:large-banana-arcs},
every contributing source curve contains two contracted bounded
edges on its circuit, one on each of the two arcs that become
the bounded edges of the stabilized type~\textup{(I)} curve.

Cutting these edges and stabilizing produces two rational
tropical stable maps
\[
    h_i\colon R_i\longrightarrow\mathbb R^2,
    \qquad i=1,2,
\]
of degrees \(d_1,d_2\), with \(d_1+d_2=d\).
We label the components so that \(R_i\) carries the retained
marking \(i\).

Suppose first that \(d_1=0\). As in Lemma~\ref{lem: D-has-one-vertex}, \(R_1\) has one vertex and its only ends are therefore marking \(1\) and the two cut ends. 

Write \(a,b\) for the corresponding attachment points on
\(R_2\). Since the edges that were cut are contracted, we have $ h_2(a)=h_2(b)=p_1.$

We claim that \(a\) and \(b\) lie on two distinct horizontal
ends of weight one. 

The map \(h_2\)  satisfies
\[
    \operatorname{ev}_i([h_2])=x_i,
    \qquad 2\leq i\leq 3d-2,
\]
together with
\[
    h_2(a)=x_1,
    \qquad
    h_2(a)-h_2(b)=0.
\]
Thus the relevant outputs of the residual matrix are
\[
    \bigl(
       \operatorname{ev}_{2},\ldots,
       \operatorname{ev}_{3d-2},
       h_2(a),h_2(a)-h_2(b)
    \bigr).
\]
Multiplying the two cycle-closure rows by \(-1\) and adding to them
the corresponding rows evaluating \(h_2(a)\) replaces these outputs by
\[
    \bigl(
       \operatorname{ev}_{2},\ldots,
       \operatorname{ev}_{3d-2},
       h_2(a),h_2(b)
    \bigr).
\]
This is an invertible integral row operation. Hence the ordinary
evaluation matrix of the rational curve \(h_2\), with \(a\) and \(b\)
regarded as additional markings, has nonzero determinant. Since
\([h_2]\) lies in the relative interior of its cone, every sufficiently
small and independent perturbation of the prescribed images of \(a\)
and \(b\), together with the fixed images \(x_2,\ldots,x_{3d-2}\), is
realized by a unique nearby map in the same cone.

We may therefore perturb the two prescribed images of \(a,b\)
slightly and independently along the line $y=-\varepsilon x$ of point conditions. Choose the perturbations so that these two points precede \(p_2\), with their separation sufficiently small compared with the subsequent gaps. The resulting configuration is again a stretched configuration for the ordinary lattice-path algorithm.

We claim that the first step of the associated lattice path is
\[
    (0,d)\longrightarrow(0,d-1).
\]
Otherwise, by \cite[Lemma~3.6]{GM052}, it joins \((0,d)\) to a
point \((1,h)\), with \(h\leq d-1\). As explained in
\cite[Proposition~3.8(a) and Remark~3.9]{GM052}, any subdivision compatible with the path and having nonzero multiplicity contains every vertical segment lying below \(\gamma\), and every triangle in the subdivision points to the left. In the strip \(0\leq x\leq1\), the left boundary has lattice length \(d\),
whereas the right boundary has lattice length \(h\). Each
parallelogram in the subdivision contributes equally to these two
lengths, while each triangle, because it has to point to the left, contributes a vertical side only on the right. Consequently, such a subdivision would require
\(h\geq d\), contradicting \(h\leq d-1\).

The first step is therefore vertical. Since it lies on the
boundary of \(\Delta_d\), its dual edge is a horizontal left
end. Every degree end has weight one, so this step must be
\(
    (0,d)\longrightarrow(0,d-1).
\)
Thus the edge carrying the first prescribed point is a
horizontal left end of weight one.

First choose the perturbation so that the image of \(a\) is
the leftmost point. The edge containing \(a\) is then a
horizontal left end of weight one. Next choose the opposite
ordering, so that the image of \(b\) is leftmost. The same
argument applies to the edge containing \(b\). Because both perturbations preserve the source combinatorial type, these conclusions also hold for the original map.

Moreover, the contracted edges corresponding to \(a\) and \(b\)
cannot both attach to the same edge \(e\) of \(R_2\). Indeed, in that case \(e\) would be an unbounded edge of weight one, and regluing the two contracted edges would produce a completely
contracted circuit. The corresponding cone weight is proportional to \(w_e-1\), and hence vanishes because \(w_e=1\); see Table \ref{tab:lift-factors}. Thus such a curve has weight zero
and does not contribute to the count.

At this point, the
subdivision associated with \(R_2\) contains the trapezoid with vertices
\[
    (0,d),\quad (0,d-2),\quad (1,d-2),\quad (1,d-1),
\]
and the triangle with vertices
\[
    (1,d-1),\quad (1,d-2),\quad (2,d-2).
\]
The remaining cells are triangles and parallelograms. Removing the
trapezoid and the adjacent triangle therefore gives precisely an
admissible subdivision of \(\Pi_d\), and this construction establishes
a multiplicity-preserving bijection with the lattice paths counted by
\(NP_d^{\trop}\).

Consequently, the maps for which \(R_1\) is contracted to \(x_1\)
contribute \(NP_d^{\trop}\). By symmetry, the maps for which \(R_2\) is contracted to \(x_2\) contribute another \(NP_d^{\trop}\).

Assume now that $d_1,d_2 >0$. Fix two rational tropical stable maps \(R_1,R_2\) of degrees
\(d_1,d_2>0\), carrying the retained markings \(1,2\), respectively.
Write
\[
    \mu_1=|\det E_1|,
    \qquad
    \mu_2=|\det E_2|
\]
for their evaluation multiplicities. We first compute their contribution before including the global factor \(2\) from the correspondence theorem \ref{cor: correspondence-M12}.

For general point conditions, the images of \(R_1\) and \(R_2\)
meet transversely, away from their vertices and markings.
Enumerate their intersection points as \(z_1,\ldots,z_s\).
At \(z_a\), let \(u_{a,1}\) and \(u_{a,2}\) be the weighted
direction vectors of the two crossing edges, and let
\(w_{a,1}\) and \(w_{a,2}\) be their weights. Set
\[
    i_a=|\det(u_{a,1},u_{a,2})|.
\]
Thus \(i_a\) is the local tropical intersection multiplicity
at \(z_a\).

The contributing configurations are the following.

\begin{enumerate}
    \item[$\bullet$] \emph{Two contracted edges at the same crossing,
    of type \((G1)\) in Figure \ref{fig:caseGresolutions}.}

    Insert two contracted bounded edges joining the point
    of \(R_1\) above \(z_a\) to the point of \(R_2\) above
    \(z_a\). These edges form a contracted circuit.

    Let \(P_a\) be the parallelogram dual to this crossing.
    Its Euclidean area is \(i_a\), and its two pairs of
    opposite sides have lattice lengths \(w_{a,1}\) and
    \(w_{a,2}\). Consequently, its boundary contains
    \(2w_{a,1}+2w_{a,2}\) lattice points. Pick's formula gives
    \[
        \#\bigl(\operatorname{Int}(P_a)\cap\mathbb Z^2\bigr)
        =i_a-w_{a,1}-w_{a,2}+1.
    \]
    The cone weight is one half of this number.

    After removing the two length coordinates corresponding to the contracted edges, the determinant calculation Equation \eqref{eq: matrix-when-join-at-one-point} gives the factor \(i_a\mu_1\mu_2\). The weighted contribution is
    therefore $\frac12
        \bigl(i_a-w_{a,1}-w_{a,2}+1\bigr)
        i_a\,\mu_1\mu_2.$

    \item[$\bullet$] \emph{A contracted circuit with an adjacent
    contracted bridge, of type \((G4)\) in Figure \ref{fig:caseGresolutions}.}

    At the same crossing \(z_a\), there are also configurations consisting of a circuit formed by two contracted edges, together with an adjacent contracted bridge. These fall into two families, according to which of the two crossing edges supplies the edge adjacent to the circuit.

    The additional bridge length is constrained by well-spacedness and is therefore not a free gluing parameter. The determinant must be computed on the well-spaced cone, with this relation imposed.
    The local calculation gives the intersection factor \(i_a\), in addition to the evaluation factors \(\mu_1\mu_2\), while the cone factor associated with
    the crossing edge of weight \(w_{a,j}\) is $\frac{w_{a,j}-1}{2}.$ Thus the two families contribute $\frac12 i_a(w_{a,1}-1)\mu_1\mu_2$ and $
        \frac12 i_a(w_{a,2}-1)\mu_1\mu_2,$
    respectively.

    \item[$\bullet$] \emph{Contracted edges at two distinct crossings,
    of type \((G7)\) in Figure \ref{fig:caseGresolutions}.}

    Choose two distinct intersection points \(z_a,z_b\).
    Insert one contracted bounded edge joining the two
    components at \(z_a\), and another joining them at \(z_b\).
    Since each component is a tree, the resulting connected
    source has genus one.

    Each gluing contributes its own intersection determinant.
    The local multiplicity is therefore $i_ai_b\,\mu_1\mu_2$. We count the pair of crossings only once, using \(a<b\).
\end{enumerate}

We now combine these contributions. At a fixed crossing \(z_a\),
the contributions of types \((G1)\) and \((G4)\), after factoring
out \(\mu_1\mu_2\), add up to
\[
\begin{aligned}
    &\frac12 i_a
       \bigl(i_a-w_{a,1}-w_{a,2}+1\bigr)
     +\frac12 i_a(w_{a,1}-1)
     +\frac12 i_a(w_{a,2}-1)\\
    &\hspace{3cm}
       =\frac12 i_a(i_a-1)
       =\binom{i_a}{2}.
\end{aligned}
\]

Adding the configurations supported at two distinct crossings,
the total contribution of the fixed pair \((R_1,R_2)\) is
\[
\begin{aligned}
    \mu_1\mu_2
    \left(
        \sum_{1\leq a<b\leq s}i_ai_b
        +\sum_{a=1}^{s}\binom{i_a}{2}
    \right)
    &=
    \frac{\mu_1\mu_2}{2}
    \left(
        \left(\sum_{a=1}^{s}i_a\right)^2
        -\sum_{a=1}^{s}i_a
    \right)\\
    &=
    \mu_1\mu_2
    \binom{\sum_{a=1}^{s}i_a}{2}.
\end{aligned}
\]
By tropical B\'ezout's theorem,
\[
    \sum_{a=1}^{s}i_a=d_1d_2.
\]
Hence the fixed pair contributes
\[
    \binom{d_1d_2}{2}\mu_1\mu_2.
\]

It remains to distribute the point conditions and sum over
the rational components. Each \(R_i\) carries \(3d_i-1\)
point conditions. Since \(R_1\) already carries marking \(1\)
and \(R_2\) already carries marking \(2\), we must choose
\(3d_1-2\) of the remaining \(3d-4\) markings for \(R_1\).
There are
\[
    \binom{3d-4}{3d_1-2}
\]
such choices. For each choice, summing the evaluation
multiplicities over the possible pairs \((R_1,R_2)\) gives
\[
    N_{d_1}^{\trop}N_{d_2}^{\trop}.
\]
Thus, for the fixed ordered splitting \((d_1,d_2)\), the
contribution before the global correspondence factor is
\[
    \binom{d_1d_2}{2}
    \binom{3d-4}{3d_1-2}
    N_{d_1}^{\trop}N_{d_2}^{\trop}.
\]

Finally, summing over all positive ordered splittings
\(d_1+d_2=d\) and including the correspondence factor \(2\)
gives
\[
    2\sum_{\substack{d_1+d_2=d\\d_1,d_2>0}}
    \binom{d_1d_2}{2}
    \binom{3d-4}{3d_1-2}
    N_{d_1}^{\trop}N_{d_2}^{\trop}.
\]
This is the contribution of the curves for which both
components have positive degree. 
\end{proof}

\begin{example}
    We check that the two formulas in Propositions \ref{prop-formula1} and \ref{prop-formula2} agree when $d=3$.

    For the formula in \ref{prop-formula1}, only the first summand $C_3^{\trop}$ contributes. By the lattice path count from \cite{GS22} (see Figure \ref{fig:paths}), we obtain $C_3=24$.

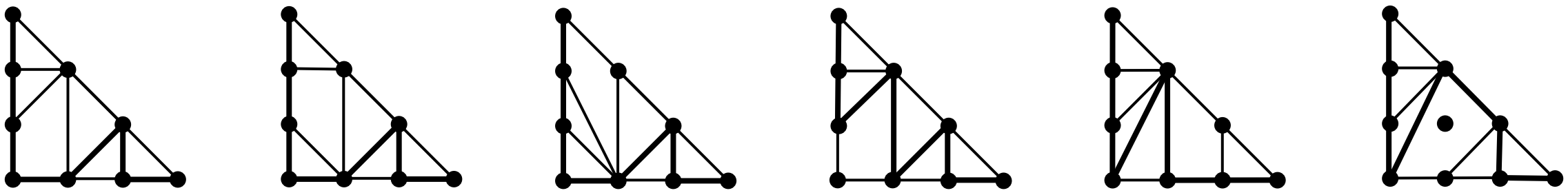
\begin{figure}
    \centering

\tikzset{every picture/.style={line width=0.75pt}} %set default line width to 0.75pt        

\begin{tikzpicture}[x=0.75pt,y=0.75pt,yscale=-1,xscale=1]
%uncomment if require: \path (0,784); %set diagram left start at 0, and has height of 784

%Shape: Circle [id:dp061667028077923014] 
\draw  [fill={rgb, 255:red, 0; green, 0; blue, 0 }  ,fill opacity=1 ] (387.32,21.13) .. controls (387.32,19.75) and (388.44,18.63) .. (389.82,18.63) .. controls (391.2,18.63) and (392.32,19.75) .. (392.32,21.13) .. controls (392.32,22.52) and (391.2,23.63) .. (389.82,23.63) .. controls (388.44,23.63) and (387.32,22.52) .. (387.32,21.13) -- cycle ;
%Shape: Circle [id:dp7059597734522096] 
\draw  [fill={rgb, 255:red, 0; green, 0; blue, 0 }  ,fill opacity=1 ] (387.32,41.13) .. controls (387.32,39.75) and (388.44,38.63) .. (389.82,38.63) .. controls (391.2,38.63) and (392.32,39.75) .. (392.32,41.13) .. controls (392.32,42.52) and (391.2,43.63) .. (389.82,43.63) .. controls (388.44,43.63) and (387.32,42.52) .. (387.32,41.13) -- cycle ;
%Shape: Circle [id:dp242661771215684] 
\draw  [fill={rgb, 255:red, 0; green, 0; blue, 0 }  ,fill opacity=1 ] (387.32,61.13) .. controls (387.32,59.75) and (388.44,58.63) .. (389.82,58.63) .. controls (391.2,58.63) and (392.32,59.75) .. (392.32,61.13) .. controls (392.32,62.52) and (391.2,63.63) .. (389.82,63.63) .. controls (388.44,63.63) and (387.32,62.52) .. (387.32,61.13) -- cycle ;
%Shape: Circle [id:dp8272087673396278] 
\draw  [fill={rgb, 255:red, 0; green, 0; blue, 0 }  ,fill opacity=1 ] (386.93,80.86) .. controls (386.93,79.48) and (388.05,78.36) .. (389.43,78.36) .. controls (390.81,78.36) and (391.93,79.48) .. (391.93,80.86) .. controls (391.93,82.24) and (390.81,83.36) .. (389.43,83.36) .. controls (388.05,83.36) and (386.93,82.24) .. (386.93,80.86) -- cycle ;
%Shape: Circle [id:dp11768255969813157] 
\draw  [fill={rgb, 255:red, 0; green, 0; blue, 0 }  ,fill opacity=1 ] (407.32,41.13) .. controls (407.32,39.75) and (408.44,38.63) .. (409.82,38.63) .. controls (411.2,38.63) and (412.32,39.75) .. (412.32,41.13) .. controls (412.32,42.52) and (411.2,43.63) .. (409.82,43.63) .. controls (408.44,43.63) and (407.32,42.52) .. (407.32,41.13) -- cycle ;
%Shape: Circle [id:dp4734790271844125] 
\draw  [fill={rgb, 255:red, 0; green, 0; blue, 0 }  ,fill opacity=1 ] (427.32,61.13) .. controls (427.32,59.75) and (428.44,58.63) .. (429.82,58.63) .. controls (431.2,58.63) and (432.32,59.75) .. (432.32,61.13) .. controls (432.32,62.52) and (431.2,63.63) .. (429.82,63.63) .. controls (428.44,63.63) and (427.32,62.52) .. (427.32,61.13) -- cycle ;
%Shape: Circle [id:dp49248012697986] 
\draw  [fill={rgb, 255:red, 0; green, 0; blue, 0 }  ,fill opacity=1 ] (447.32,81.13) .. controls (447.32,79.75) and (448.44,78.63) .. (449.82,78.63) .. controls (451.2,78.63) and (452.32,79.75) .. (452.32,81.13) .. controls (452.32,82.52) and (451.2,83.63) .. (449.82,83.63) .. controls (448.44,83.63) and (447.32,82.52) .. (447.32,81.13) -- cycle ;
%Shape: Circle [id:dp7547224634998133] 
\draw  [fill={rgb, 255:red, 0; green, 0; blue, 0 }  ,fill opacity=1 ] (427.32,81.13) .. controls (427.32,79.75) and (428.44,78.63) .. (429.82,78.63) .. controls (431.2,78.63) and (432.32,79.75) .. (432.32,81.13) .. controls (432.32,82.52) and (431.2,83.63) .. (429.82,83.63) .. controls (428.44,83.63) and (427.32,82.52) .. (427.32,81.13) -- cycle ;
%Shape: Circle [id:dp47903420116141093] 
\draw  [fill={rgb, 255:red, 0; green, 0; blue, 0 }  ,fill opacity=1 ] (406.93,80.86) .. controls (406.93,79.48) and (408.05,78.36) .. (409.43,78.36) .. controls (410.81,78.36) and (411.93,79.48) .. (411.93,80.86) .. controls (411.93,82.24) and (410.81,83.36) .. (409.43,83.36) .. controls (408.05,83.36) and (406.93,82.24) .. (406.93,80.86) -- cycle ;
%Shape: Circle [id:dp4629230481781984] 
\draw  [fill={rgb, 255:red, 0; green, 0; blue, 0 }  ,fill opacity=1 ] (486.98,20.91) .. controls (486.98,19.53) and (488.1,18.41) .. (489.48,18.41) .. controls (490.86,18.41) and (491.98,19.53) .. (491.98,20.91) .. controls (491.98,22.29) and (490.86,23.41) .. (489.48,23.41) .. controls (488.1,23.41) and (486.98,22.29) .. (486.98,20.91) -- cycle ;
%Shape: Circle [id:dp7852951098302954] 
\draw  [fill={rgb, 255:red, 0; green, 0; blue, 0 }  ,fill opacity=1 ] (486.98,40.91) .. controls (486.98,39.53) and (488.1,38.41) .. (489.48,38.41) .. controls (490.86,38.41) and (491.98,39.53) .. (491.98,40.91) .. controls (491.98,42.29) and (490.86,43.41) .. (489.48,43.41) .. controls (488.1,43.41) and (486.98,42.29) .. (486.98,40.91) -- cycle ;
%Shape: Circle [id:dp2708957677008713] 
\draw  [fill={rgb, 255:red, 0; green, 0; blue, 0 }  ,fill opacity=1 ] (486.98,60.91) .. controls (486.98,59.53) and (488.1,58.41) .. (489.48,58.41) .. controls (490.86,58.41) and (491.98,59.53) .. (491.98,60.91) .. controls (491.98,62.29) and (490.86,63.41) .. (489.48,63.41) .. controls (488.1,63.41) and (486.98,62.29) .. (486.98,60.91) -- cycle ;
%Shape: Circle [id:dp3254003254011689] 
\draw  [fill={rgb, 255:red, 0; green, 0; blue, 0 }  ,fill opacity=1 ] (486.98,80.91) .. controls (486.98,79.53) and (488.1,78.41) .. (489.48,78.41) .. controls (490.86,78.41) and (491.98,79.53) .. (491.98,80.91) .. controls (491.98,82.29) and (490.86,83.41) .. (489.48,83.41) .. controls (488.1,83.41) and (486.98,82.29) .. (486.98,80.91) -- cycle ;
%Shape: Circle [id:dp34564650980398803] 
\draw  [fill={rgb, 255:red, 0; green, 0; blue, 0 }  ,fill opacity=1 ] (506.98,40.91) .. controls (506.98,39.53) and (508.1,38.41) .. (509.48,38.41) .. controls (510.86,38.41) and (511.98,39.53) .. (511.98,40.91) .. controls (511.98,42.29) and (510.86,43.41) .. (509.48,43.41) .. controls (508.1,43.41) and (506.98,42.29) .. (506.98,40.91) -- cycle ;
%Shape: Circle [id:dp25183767167827165] 
\draw  [fill={rgb, 255:red, 0; green, 0; blue, 0 }  ,fill opacity=1 ] (526.98,60.91) .. controls (526.98,59.53) and (528.1,58.41) .. (529.48,58.41) .. controls (530.86,58.41) and (531.98,59.53) .. (531.98,60.91) .. controls (531.98,62.29) and (530.86,63.41) .. (529.48,63.41) .. controls (528.1,63.41) and (526.98,62.29) .. (526.98,60.91) -- cycle ;
%Shape: Circle [id:dp8173399988777972] 
\draw  [fill={rgb, 255:red, 0; green, 0; blue, 0 }  ,fill opacity=1 ] (546.98,80.91) .. controls (546.98,79.53) and (548.1,78.41) .. (549.48,78.41) .. controls (550.86,78.41) and (551.98,79.53) .. (551.98,80.91) .. controls (551.98,82.29) and (550.86,83.41) .. (549.48,83.41) .. controls (548.1,83.41) and (546.98,82.29) .. (546.98,80.91) -- cycle ;
%Shape: Circle [id:dp5947105443938426] 
\draw  [fill={rgb, 255:red, 0; green, 0; blue, 0 }  ,fill opacity=1 ] (526.98,80.91) .. controls (526.98,79.53) and (528.1,78.41) .. (529.48,78.41) .. controls (530.86,78.41) and (531.98,79.53) .. (531.98,80.91) .. controls (531.98,82.29) and (530.86,83.41) .. (529.48,83.41) .. controls (528.1,83.41) and (526.98,82.29) .. (526.98,80.91) -- cycle ;
%Shape: Circle [id:dp07402763745905638] 
\draw  [fill={rgb, 255:red, 0; green, 0; blue, 0 }  ,fill opacity=1 ] (506.98,80.91) .. controls (506.98,79.53) and (508.1,78.41) .. (509.48,78.41) .. controls (510.86,78.41) and (511.98,79.53) .. (511.98,80.91) .. controls (511.98,82.29) and (510.86,83.41) .. (509.48,83.41) .. controls (508.1,83.41) and (506.98,82.29) .. (506.98,80.91) -- cycle ;
%Shape: Circle [id:dp7329510193764053] 
\draw  [fill={rgb, 255:red, 0; green, 0; blue, 0 }  ,fill opacity=1 ] (588,20.28) .. controls (588,18.9) and (589.12,17.78) .. (590.5,17.78) .. controls (591.88,17.78) and (593,18.9) .. (593,20.28) .. controls (593,21.66) and (591.88,22.78) .. (590.5,22.78) .. controls (589.12,22.78) and (588,21.66) .. (588,20.28) -- cycle ;
%Shape: Circle [id:dp6677600045179547] 
\draw  [fill={rgb, 255:red, 0; green, 0; blue, 0 }  ,fill opacity=1 ] (588,40.28) .. controls (588,38.9) and (589.12,37.78) .. (590.5,37.78) .. controls (591.88,37.78) and (593,38.9) .. (593,40.28) .. controls (593,41.66) and (591.88,42.78) .. (590.5,42.78) .. controls (589.12,42.78) and (588,41.66) .. (588,40.28) -- cycle ;
%Shape: Circle [id:dp7116634093577088] 
\draw  [fill={rgb, 255:red, 0; green, 0; blue, 0 }  ,fill opacity=1 ] (588,60.28) .. controls (588,58.9) and (589.12,57.78) .. (590.5,57.78) .. controls (591.88,57.78) and (593,58.9) .. (593,60.28) .. controls (593,61.66) and (591.88,62.78) .. (590.5,62.78) .. controls (589.12,62.78) and (588,61.66) .. (588,60.28) -- cycle ;
%Shape: Circle [id:dp1256454341101172] 
\draw  [fill={rgb, 255:red, 0; green, 0; blue, 0 }  ,fill opacity=1 ] (588,80.28) .. controls (588,78.9) and (589.12,77.78) .. (590.5,77.78) .. controls (591.88,77.78) and (593,78.9) .. (593,80.28) .. controls (593,81.66) and (591.88,82.78) .. (590.5,82.78) .. controls (589.12,82.78) and (588,81.66) .. (588,80.28) -- cycle ;
%Shape: Circle [id:dp7826286991597071] 
\draw  [fill={rgb, 255:red, 0; green, 0; blue, 0 }  ,fill opacity=1 ] (608,40.28) .. controls (608,38.9) and (609.12,37.78) .. (610.5,37.78) .. controls (611.88,37.78) and (613,38.9) .. (613,40.28) .. controls (613,41.66) and (611.88,42.78) .. (610.5,42.78) .. controls (609.12,42.78) and (608,41.66) .. (608,40.28) -- cycle ;
%Shape: Circle [id:dp8003072573108168] 
\draw  [fill={rgb, 255:red, 0; green, 0; blue, 0 }  ,fill opacity=1 ] (628,60.28) .. controls (628,58.9) and (629.12,57.78) .. (630.5,57.78) .. controls (631.88,57.78) and (633,58.9) .. (633,60.28) .. controls (633,61.66) and (631.88,62.78) .. (630.5,62.78) .. controls (629.12,62.78) and (628,61.66) .. (628,60.28) -- cycle ;
%Shape: Circle [id:dp3902254004535026] 
\draw  [fill={rgb, 255:red, 0; green, 0; blue, 0 }  ,fill opacity=1 ] (648,80.28) .. controls (648,78.9) and (649.12,77.78) .. (650.5,77.78) .. controls (651.88,77.78) and (653,78.9) .. (653,80.28) .. controls (653,81.66) and (651.88,82.78) .. (650.5,82.78) .. controls (649.12,82.78) and (648,81.66) .. (648,80.28) -- cycle ;
%Shape: Circle [id:dp7186886910183333] 
\draw  [fill={rgb, 255:red, 0; green, 0; blue, 0 }  ,fill opacity=1 ] (608,60.28) .. controls (608,58.9) and (609.12,57.78) .. (610.5,57.78) .. controls (611.88,57.78) and (613,58.9) .. (613,60.28) .. controls (613,61.66) and (611.88,62.78) .. (610.5,62.78) .. controls (609.12,62.78) and (608,61.66) .. (608,60.28) -- cycle ;
%Shape: Circle [id:dp35353990571962113] 
\draw  [fill={rgb, 255:red, 0; green, 0; blue, 0 }  ,fill opacity=1 ] (628,80.28) .. controls (628,78.9) and (629.12,77.78) .. (630.5,77.78) .. controls (631.88,77.78) and (633,78.9) .. (633,80.28) .. controls (633,81.66) and (631.88,82.78) .. (630.5,82.78) .. controls (629.12,82.78) and (628,81.66) .. (628,80.28) -- cycle ;
%Shape: Circle [id:dp17401297859578835] 
\draw  [fill={rgb, 255:red, 0; green, 0; blue, 0 }  ,fill opacity=1 ] (608,80.28) .. controls (608,78.9) and (609.12,77.78) .. (610.5,77.78) .. controls (611.88,77.78) and (613,78.9) .. (613,80.28) .. controls (613,81.66) and (611.88,82.78) .. (610.5,82.78) .. controls (609.12,82.78) and (608,81.66) .. (608,80.28) -- cycle ;
%Straight Lines [id:da4575936798020751] 
\draw [line width=1.5]    (289.6,21.13) -- (289.6,81.13) ;
%Shape: Circle [id:dp4683766813057475] 
\draw  [fill={rgb, 255:red, 0; green, 0; blue, 0 }  ,fill opacity=1 ] (287.1,21.13) .. controls (287.1,19.75) and (288.21,18.63) .. (289.6,18.63) .. controls (290.98,18.63) and (292.1,19.75) .. (292.1,21.13) .. controls (292.1,22.52) and (290.98,23.63) .. (289.6,23.63) .. controls (288.21,23.63) and (287.1,22.52) .. (287.1,21.13) -- cycle ;
%Shape: Circle [id:dp01439535279098203] 
\draw  [fill={rgb, 255:red, 0; green, 0; blue, 0 }  ,fill opacity=1 ] (287.1,41.13) .. controls (287.1,39.75) and (288.21,38.63) .. (289.6,38.63) .. controls (290.98,38.63) and (292.1,39.75) .. (292.1,41.13) .. controls (292.1,42.52) and (290.98,43.63) .. (289.6,43.63) .. controls (288.21,43.63) and (287.1,42.52) .. (287.1,41.13) -- cycle ;
%Shape: Circle [id:dp17203732054993914] 
\draw  [fill={rgb, 255:red, 0; green, 0; blue, 0 }  ,fill opacity=1 ] (287.1,61.13) .. controls (287.1,59.75) and (288.21,58.63) .. (289.6,58.63) .. controls (290.98,58.63) and (292.1,59.75) .. (292.1,61.13) .. controls (292.1,62.52) and (290.98,63.63) .. (289.6,63.63) .. controls (288.21,63.63) and (287.1,62.52) .. (287.1,61.13) -- cycle ;
%Shape: Circle [id:dp12351273658610518] 
\draw  [fill={rgb, 255:red, 0; green, 0; blue, 0 }  ,fill opacity=1 ] (287.1,81.13) .. controls (287.1,79.75) and (288.21,78.63) .. (289.6,78.63) .. controls (290.98,78.63) and (292.1,79.75) .. (292.1,81.13) .. controls (292.1,82.52) and (290.98,83.63) .. (289.6,83.63) .. controls (288.21,83.63) and (287.1,82.52) .. (287.1,81.13) -- cycle ;
%Shape: Circle [id:dp5603464717728794] 
\draw  [fill={rgb, 255:red, 0; green, 0; blue, 0 }  ,fill opacity=1 ] (307.1,41.13) .. controls (307.1,39.75) and (308.21,38.63) .. (309.6,38.63) .. controls (310.98,38.63) and (312.1,39.75) .. (312.1,41.13) .. controls (312.1,42.52) and (310.98,43.63) .. (309.6,43.63) .. controls (308.21,43.63) and (307.1,42.52) .. (307.1,41.13) -- cycle ;
%Shape: Circle [id:dp38295346394623975] 
\draw  [fill={rgb, 255:red, 0; green, 0; blue, 0 }  ,fill opacity=1 ] (327.1,61.13) .. controls (327.1,59.75) and (328.21,58.63) .. (329.6,58.63) .. controls (330.98,58.63) and (332.1,59.75) .. (332.1,61.13) .. controls (332.1,62.52) and (330.98,63.63) .. (329.6,63.63) .. controls (328.21,63.63) and (327.1,62.52) .. (327.1,61.13) -- cycle ;
%Shape: Circle [id:dp6543884463128294] 
\draw  [fill={rgb, 255:red, 0; green, 0; blue, 0 }  ,fill opacity=1 ] (347.1,81.13) .. controls (347.1,79.75) and (348.21,78.63) .. (349.6,78.63) .. controls (350.98,78.63) and (352.1,79.75) .. (352.1,81.13) .. controls (352.1,82.52) and (350.98,83.63) .. (349.6,83.63) .. controls (348.21,83.63) and (347.1,82.52) .. (347.1,81.13) -- cycle ;
%Shape: Circle [id:dp0028687449598706616] 
\draw  [fill={rgb, 255:red, 0; green, 0; blue, 0 }  ,fill opacity=1 ] (327.1,81.13) .. controls (327.1,79.75) and (328.21,78.63) .. (329.6,78.63) .. controls (330.98,78.63) and (332.1,79.75) .. (332.1,81.13) .. controls (332.1,82.52) and (330.98,83.63) .. (329.6,83.63) .. controls (328.21,83.63) and (327.1,82.52) .. (327.1,81.13) -- cycle ;
%Shape: Circle [id:dp4516988514090733] 
\draw  [fill={rgb, 255:red, 0; green, 0; blue, 0 }  ,fill opacity=1 ] (307.1,81.13) .. controls (307.1,79.75) and (308.21,78.63) .. (309.6,78.63) .. controls (310.98,78.63) and (312.1,79.75) .. (312.1,81.13) .. controls (312.1,82.52) and (310.98,83.63) .. (309.6,83.63) .. controls (308.21,83.63) and (307.1,82.52) .. (307.1,81.13) -- cycle ;
%Straight Lines [id:da719812808474023] 
\draw [line width=1.5]    (289.6,81.13) -- (309.6,81.13) ;
%Straight Lines [id:da592315937895831] 
\draw [line width=1.5]    (329.6,81.13) -- (349.6,81.13) ;
%Straight Lines [id:da3230853866519894] 
\draw [line width=1.5]    (329.6,81.13) -- (329.6,61.13) ;
%Straight Lines [id:da4397565198510186] 
\draw [line width=1.5]    (309.6,81.13) -- (329.6,61.13) ;
%Straight Lines [id:da19788285799267136] 
\draw    (309.43,80.86) -- (289.43,60.86) ;
%Straight Lines [id:da6859167744380855] 
\draw    (309.43,80.86) -- (289.43,40.86) ;
%Straight Lines [id:da22943011198806373] 
\draw    (329.43,60.86) -- (309.43,40.86) ;
%Straight Lines [id:da31130036530731264] 
\draw    (309.43,80.86) -- (309.43,40.86) ;
%Straight Lines [id:da7874718137061245] 
\draw    (309.43,40.86) -- (289.43,20.86) ;
%Straight Lines [id:da3037428668161761] 
\draw    (329.43,60.86) -- (309.43,40.86) ;
%Straight Lines [id:da6795328120819453] 
\draw    (329.43,80.86) -- (309.43,80.86) ;
%Straight Lines [id:da2022550367684227] 
\draw [line width=1.5]    (389.82,21.13) -- (389.43,60.86) ;
%Straight Lines [id:da7700768503248736] 
\draw [line width=1.5]    (409.82,41.13) -- (389.43,60.86) ;
%Straight Lines [id:da018953166884429606] 
\draw [line width=1.5]    (409.82,41.13) -- (409.82,81.13) ;
%Straight Lines [id:da534946516276638] 
\draw [line width=1.5]    (429.43,60.86) -- (409.43,80.86) ;
%Straight Lines [id:da5271040909326752] 
\draw [line width=1.5]    (429.43,60.86) -- (429.43,80.86) ;
%Straight Lines [id:da44356725553937637] 
\draw [line width=1.5]    (449.43,80.86) -- (429.43,80.86) ;
%Straight Lines [id:da5703553125100339] 
\draw    (449.43,80.86) -- (389.43,20.86) ;
%Straight Lines [id:da3906028612877628] 
\draw    (389.43,80.86) -- (389.43,60.86) ;
%Straight Lines [id:da4357675572305397] 
\draw    (429.43,80.86) -- (389.43,80.86) ;
%Straight Lines [id:da2436383172124963] 
\draw    (409.82,41.13) -- (389.82,41.13) ;
%Straight Lines [id:da022887506434681848] 
\draw [line width=1.5]    (489.48,20.91) -- (489.43,80.86) ;
%Straight Lines [id:da8129491239027656] 
\draw [line width=1.5]    (509.43,40.86) -- (509.43,80.86) ;
%Straight Lines [id:da06186452474345738] 
\draw [line width=1.5]    (509.48,40.91) -- (489.43,80.86) ;
%Straight Lines [id:da8333139796586725] 
\draw [line width=1.5]    (549.43,80.86) -- (509.48,80.91) ;
%Straight Lines [id:da849493715743388] 
\draw    (549.43,80.86) -- (489.43,20.86) ;
%Straight Lines [id:da6975452553335418] 
\draw    (529.43,80.86) -- (529.43,60.86) ;
%Straight Lines [id:da46548197386129087] 
\draw    (489.43,80.86) -- (509.43,80.86) ;
%Straight Lines [id:da6141338866920056] 
\draw    (489.48,60.91) -- (509.48,40.91) ;
%Straight Lines [id:da9964908805248779] 
\draw    (489.48,40.91) -- (509.43,40.86) ;
%Straight Lines [id:da9728312967344604] 
\draw [line width=1.5]    (89.29,20.63) -- (89.29,80.63) ;
%Shape: Circle [id:dp12798651488661095] 
\draw  [fill={rgb, 255:red, 0; green, 0; blue, 0 }  ,fill opacity=1 ] (86.79,20.63) .. controls (86.79,19.25) and (87.91,18.13) .. (89.29,18.13) .. controls (90.67,18.13) and (91.79,19.25) .. (91.79,20.63) .. controls (91.79,22.01) and (90.67,23.13) .. (89.29,23.13) .. controls (87.91,23.13) and (86.79,22.01) .. (86.79,20.63) -- cycle ;
%Shape: Circle [id:dp4895847419514707] 
\draw  [fill={rgb, 255:red, 0; green, 0; blue, 0 }  ,fill opacity=1 ] (86.79,40.63) .. controls (86.79,39.25) and (87.91,38.13) .. (89.29,38.13) .. controls (90.67,38.13) and (91.79,39.25) .. (91.79,40.63) .. controls (91.79,42.01) and (90.67,43.13) .. (89.29,43.13) .. controls (87.91,43.13) and (86.79,42.01) .. (86.79,40.63) -- cycle ;
%Shape: Circle [id:dp6472642017619076] 
\draw  [fill={rgb, 255:red, 0; green, 0; blue, 0 }  ,fill opacity=1 ] (86.79,60.63) .. controls (86.79,59.25) and (87.91,58.13) .. (89.29,58.13) .. controls (90.67,58.13) and (91.79,59.25) .. (91.79,60.63) .. controls (91.79,62.01) and (90.67,63.13) .. (89.29,63.13) .. controls (87.91,63.13) and (86.79,62.01) .. (86.79,60.63) -- cycle ;
%Shape: Circle [id:dp6142031060262269] 
\draw  [fill={rgb, 255:red, 0; green, 0; blue, 0 }  ,fill opacity=1 ] (86.79,80.63) .. controls (86.79,79.25) and (87.91,78.13) .. (89.29,78.13) .. controls (90.67,78.13) and (91.79,79.25) .. (91.79,80.63) .. controls (91.79,82.01) and (90.67,83.13) .. (89.29,83.13) .. controls (87.91,83.13) and (86.79,82.01) .. (86.79,80.63) -- cycle ;
%Shape: Circle [id:dp5546859020960554] 
\draw  [fill={rgb, 255:red, 0; green, 0; blue, 0 }  ,fill opacity=1 ] (106.79,40.63) .. controls (106.79,39.25) and (107.91,38.13) .. (109.29,38.13) .. controls (110.67,38.13) and (111.79,39.25) .. (111.79,40.63) .. controls (111.79,42.01) and (110.67,43.13) .. (109.29,43.13) .. controls (107.91,43.13) and (106.79,42.01) .. (106.79,40.63) -- cycle ;
%Shape: Circle [id:dp0844390130081819] 
\draw  [fill={rgb, 255:red, 0; green, 0; blue, 0 }  ,fill opacity=1 ] (126.79,60.63) .. controls (126.79,59.25) and (127.91,58.13) .. (129.29,58.13) .. controls (130.67,58.13) and (131.79,59.25) .. (131.79,60.63) .. controls (131.79,62.01) and (130.67,63.13) .. (129.29,63.13) .. controls (127.91,63.13) and (126.79,62.01) .. (126.79,60.63) -- cycle ;
%Shape: Circle [id:dp11472315841478065] 
\draw  [fill={rgb, 255:red, 0; green, 0; blue, 0 }  ,fill opacity=1 ] (146.79,80.63) .. controls (146.79,79.25) and (147.91,78.13) .. (149.29,78.13) .. controls (150.67,78.13) and (151.79,79.25) .. (151.79,80.63) .. controls (151.79,82.01) and (150.67,83.13) .. (149.29,83.13) .. controls (147.91,83.13) and (146.79,82.01) .. (146.79,80.63) -- cycle ;
%Shape: Circle [id:dp01605821408642616] 
\draw  [fill={rgb, 255:red, 0; green, 0; blue, 0 }  ,fill opacity=1 ] (126.79,80.63) .. controls (126.79,79.25) and (127.91,78.13) .. (129.29,78.13) .. controls (130.67,78.13) and (131.79,79.25) .. (131.79,80.63) .. controls (131.79,82.01) and (130.67,83.13) .. (129.29,83.13) .. controls (127.91,83.13) and (126.79,82.01) .. (126.79,80.63) -- cycle ;
%Shape: Circle [id:dp995793256255833] 
\draw  [fill={rgb, 255:red, 0; green, 0; blue, 0 }  ,fill opacity=1 ] (106.79,80.63) .. controls (106.79,79.25) and (107.91,78.13) .. (109.29,78.13) .. controls (110.67,78.13) and (111.79,79.25) .. (111.79,80.63) .. controls (111.79,82.01) and (110.67,83.13) .. (109.29,83.13) .. controls (107.91,83.13) and (106.79,82.01) .. (106.79,80.63) -- cycle ;
%Straight Lines [id:da9186599709881825] 
\draw [line width=1.5]    (89.29,80.63) -- (109.29,80.63) ;
%Straight Lines [id:da6969279677459524] 
\draw [line width=1.5]    (129.29,80.63) -- (149.29,80.63) ;
%Straight Lines [id:da9208506765479293] 
\draw [line width=1.5]    (129.29,80.63) -- (129.29,60.63) ;
%Straight Lines [id:da6218901765009148] 
\draw [line width=1.5]    (109.29,80.63) -- (129.29,60.63) ;
%Straight Lines [id:da08374375577666338] 
\draw    (108.57,40.57) -- (88.57,60.57) ;
%Straight Lines [id:da37854326246409464] 
\draw    (109.29,80.63) -- (109.29,40.63) ;
%Straight Lines [id:da7522699526157577] 
\draw    (129.13,60.35) -- (109.13,40.35) ;
%Straight Lines [id:da33270022034998337] 
\draw    (108.57,40.57) -- (88.57,40.57) ;
%Straight Lines [id:da16862806618757842] 
\draw    (109.13,40.35) -- (89.13,20.35) ;
%Straight Lines [id:da7475595471806837] 
\draw    (149.29,80.63) -- (109.13,40.35) ;
%Straight Lines [id:da31552138494147386] 
\draw    (129.13,80.35) -- (109.13,80.35) ;
%Straight Lines [id:da9460721997347611] 
\draw    (349.6,81.13) -- (329.6,61.13) ;
%Straight Lines [id:da28261907252733254] 
\draw [line width=1.5]    (590,20) -- (590,80) ;
%Straight Lines [id:da9214583163221787] 
\draw [line width=1.5]    (610,40) -- (590.5,80.28) ;
%Straight Lines [id:da5256719536803919] 
\draw [line width=1.5]    (610.5,40.28) -- (630,60) ;
%Straight Lines [id:da9089601651348911] 
\draw [line width=1.5]    (630.5,60.28) -- (630,80) ;
%Straight Lines [id:da6505165773691571] 
\draw [line width=1.5]    (650.5,80.28) -- (630,80) ;
%Straight Lines [id:da5783268504642252] 
\draw    (650.08,80.14) -- (590.5,20.28) ;
%Straight Lines [id:da30698231136288834] 
\draw    (630,80) -- (590.42,80.14) ;
%Straight Lines [id:da6254828358771981] 
\draw    (630,60) -- (610.42,80.14) ;
%Straight Lines [id:da6426265161104954] 
\draw    (610,40) -- (590.42,60.14) ;
%Straight Lines [id:da39844755725839875] 
\draw    (610,40) -- (590,40) ;
%Straight Lines [id:da8161102647686374] 
\draw [line width=1.5]    (189.79,20.5) -- (189.79,80.5) ;
%Shape: Circle [id:dp14494673343700915] 
\draw  [fill={rgb, 255:red, 0; green, 0; blue, 0 }  ,fill opacity=1 ] (187.29,20.5) .. controls (187.29,19.12) and (188.41,18) .. (189.79,18) .. controls (191.17,18) and (192.29,19.12) .. (192.29,20.5) .. controls (192.29,21.88) and (191.17,23) .. (189.79,23) .. controls (188.41,23) and (187.29,21.88) .. (187.29,20.5) -- cycle ;
%Shape: Circle [id:dp4833971965325693] 
\draw  [fill={rgb, 255:red, 0; green, 0; blue, 0 }  ,fill opacity=1 ] (187.29,40.5) .. controls (187.29,39.12) and (188.41,38) .. (189.79,38) .. controls (191.17,38) and (192.29,39.12) .. (192.29,40.5) .. controls (192.29,41.88) and (191.17,43) .. (189.79,43) .. controls (188.41,43) and (187.29,41.88) .. (187.29,40.5) -- cycle ;
%Shape: Circle [id:dp662973012564758] 
\draw  [fill={rgb, 255:red, 0; green, 0; blue, 0 }  ,fill opacity=1 ] (187.29,60.5) .. controls (187.29,59.12) and (188.41,58) .. (189.79,58) .. controls (191.17,58) and (192.29,59.12) .. (192.29,60.5) .. controls (192.29,61.88) and (191.17,63) .. (189.79,63) .. controls (188.41,63) and (187.29,61.88) .. (187.29,60.5) -- cycle ;
%Shape: Circle [id:dp8993790312989253] 
\draw  [fill={rgb, 255:red, 0; green, 0; blue, 0 }  ,fill opacity=1 ] (187.29,80.5) .. controls (187.29,79.12) and (188.41,78) .. (189.79,78) .. controls (191.17,78) and (192.29,79.12) .. (192.29,80.5) .. controls (192.29,81.88) and (191.17,83) .. (189.79,83) .. controls (188.41,83) and (187.29,81.88) .. (187.29,80.5) -- cycle ;
%Shape: Circle [id:dp07028972718887272] 
\draw  [fill={rgb, 255:red, 0; green, 0; blue, 0 }  ,fill opacity=1 ] (207.29,40.5) .. controls (207.29,39.12) and (208.41,38) .. (209.79,38) .. controls (211.17,38) and (212.29,39.12) .. (212.29,40.5) .. controls (212.29,41.88) and (211.17,43) .. (209.79,43) .. controls (208.41,43) and (207.29,41.88) .. (207.29,40.5) -- cycle ;
%Shape: Circle [id:dp06558991503580647] 
\draw  [fill={rgb, 255:red, 0; green, 0; blue, 0 }  ,fill opacity=1 ] (227.29,60.5) .. controls (227.29,59.12) and (228.41,58) .. (229.79,58) .. controls (231.17,58) and (232.29,59.12) .. (232.29,60.5) .. controls (232.29,61.88) and (231.17,63) .. (229.79,63) .. controls (228.41,63) and (227.29,61.88) .. (227.29,60.5) -- cycle ;
%Shape: Circle [id:dp026444522292483064] 
\draw  [fill={rgb, 255:red, 0; green, 0; blue, 0 }  ,fill opacity=1 ] (247.29,80.5) .. controls (247.29,79.12) and (248.41,78) .. (249.79,78) .. controls (251.17,78) and (252.29,79.12) .. (252.29,80.5) .. controls (252.29,81.88) and (251.17,83) .. (249.79,83) .. controls (248.41,83) and (247.29,81.88) .. (247.29,80.5) -- cycle ;
%Shape: Circle [id:dp8407093375783745] 
\draw  [fill={rgb, 255:red, 0; green, 0; blue, 0 }  ,fill opacity=1 ] (227.29,80.5) .. controls (227.29,79.12) and (228.41,78) .. (229.79,78) .. controls (231.17,78) and (232.29,79.12) .. (232.29,80.5) .. controls (232.29,81.88) and (231.17,83) .. (229.79,83) .. controls (228.41,83) and (227.29,81.88) .. (227.29,80.5) -- cycle ;
%Shape: Circle [id:dp09188140305434866] 
\draw  [fill={rgb, 255:red, 0; green, 0; blue, 0 }  ,fill opacity=1 ] (207.29,80.5) .. controls (207.29,79.12) and (208.41,78) .. (209.79,78) .. controls (211.17,78) and (212.29,79.12) .. (212.29,80.5) .. controls (212.29,81.88) and (211.17,83) .. (209.79,83) .. controls (208.41,83) and (207.29,81.88) .. (207.29,80.5) -- cycle ;
%Straight Lines [id:da36561800780633846] 
\draw [line width=1.5]    (189.79,80.5) -- (209.79,80.5) ;
%Straight Lines [id:da8301835149541962] 
\draw [line width=1.5]    (229.79,80.5) -- (249.79,80.5) ;
%Straight Lines [id:da11333179135356375] 
\draw [line width=1.5]    (229.79,80.5) -- (229.79,60.5) ;
%Straight Lines [id:da24373632548712143] 
\draw [line width=1.5]    (209.79,80.5) -- (229.79,60.5) ;
%Straight Lines [id:da09913012285484113] 
\draw    (209.62,80.22) -- (189.62,60.22) ;
%Straight Lines [id:da3798897891801446] 
\draw    (209.79,40.5) -- (189.62,40.22) ;
%Straight Lines [id:da05368436855026881] 
\draw    (229.62,60.22) -- (209.62,40.22) ;
%Straight Lines [id:da05761786775143085] 
\draw    (209.62,80.22) -- (209.62,40.22) ;
%Straight Lines [id:da8859943334100003] 
\draw    (209.62,40.22) -- (189.62,20.22) ;
%Straight Lines [id:da529658039577813] 
\draw    (229.62,60.22) -- (209.62,40.22) ;
%Straight Lines [id:da5035118716122824] 
\draw    (229.62,80.22) -- (209.62,80.22) ;
%Straight Lines [id:da3234568127640165] 
\draw    (249.79,80.5) -- (229.79,60.5) ;

\end{tikzpicture}

    \caption{Lattice paths and compatible subdivisions to determine $C_3=24$ \cite{GS22}. The fourth and fifth picture from the left contribute a multiplicity of $6$, all others $3$, by definition of multiplicity of cuspidal tropical curves, see (\ref{eq:cuspidal-subdivision-multiplicity}). }
    \label{fig:paths}
\end{figure}

For right hand side, we have $NP_3^{\trop}=1$ by Example \ref{ex-latticepathNP3}. For the second sum, we can split the degree $3$ only in $2+1$, yielding $\binom{2}{2}\cdot \binom{5}{1}\cdot 1\cdot 1+\binom{2}{2}\cdot \binom{5}{4}\cdot 1\cdot 1=10$.
Thus the right hand side equals $2\cdot (2+10)=24$ and both sides agree as expected.
In particular, $T_{3,2}^{\trop}=24$.

\end{example}

\bibliographystyle{alphaurl}
\bibliography{genus1}

$\,$\
\noindent

$\,$\
\noindent
\textsc{Department of Pure Mathematics {\it \&} Mathematical Statistics, 
University of Cambridge, Cambridge, UK }

\textit{e-mail address:} \href{mailto:ac2758@cam.ac.uk}{ac2758@cam.ac.uk}

\textsc{Fachbereich Mathematik, Universit\"at T\"ubingen, Auf der Morgenstelle, 72076 T\"ubingen, Germany}

\textit{e-mail address:} 
\href{mailto:erin.dawson@math.uni-tuebingen.de}{erin.dawson@math.uni-tuebingen.de}
\href{mailto:hannah@math.uni-tuebingen.de}{hannah@math.uni-tuebingen.de}

$\,$\
\noindent

\end{document}